\documentclass[11pt]{amsart}
\usepackage[T1]{fontenc}
\usepackage{lmodern,amssymb,mathtools,mathrsfs,booktabs,microtype,enumitem}
\usepackage[hmargin=1in,vmargin=0.90in]{geometry}
\usepackage[hidelinks]{hyperref}
\newtheorem{theorem}{Theorem}[section]
\newtheorem{proposition}[theorem]{Proposition}
\newtheorem{corollary}[theorem]{Corollary}
\newtheorem{lemma}[theorem]{Lemma}
\theoremstyle{definition}\newtheorem{example}[theorem]{Example}
\newcommand{\C}{\mathbb C}
\newcommand{\F}{\mathbb F}

\newcommand{\cP}{\mathcal P}
\newcommand{\cT}{\mathcal T}
\newcommand{\hH}{\widehat H_{x,s}}
\DeclareMathOperator{\Ind}{Ind}
\DeclareMathOperator{\GL}{GL}
\DeclareMathOperator{\SO}{SO}
\DeclareMathOperator{\Spin}{Spin}
\DeclareMathOperator{\PSO}{PSO}
\DeclareMathOperator{\Irr}{Irr}
\DeclareMathOperator{\Hom}{Hom}
\DeclareMathOperator{\Cor}{Cor}
\theoremstyle{plain}

\theoremstyle{definition}

\newtheorem{remark}[theorem]{Remark}

\numberwithin{equation}{section}
\renewcommand{\dim}{\operatorname{dim}}

\newcommand{\cE}{\mathcal{E}}

\newcommand{\Z}{\mathbb{Z}}
\newcommand{\Q}{\mathbb{Q}}
\newcommand{\id}{\mathrm{id}}

\newcommand{\ff}{\mathfrak{f}}
\newcommand{\End}{\operatorname{End}}

\newcommand{\red}{\operatorname{red}}

\newcommand{\infl}{\operatorname{Inf}}
\newcommand{\Uch}{\operatorname{Uch}}

\newcommand{\Stab}{\operatorname{Stab}}

\newcommand{\ad}{\operatorname{ad}}

\newcommand{\cusp}{\operatorname{cusp}}

\newcommand{\SL}{\operatorname{SL}}

\newcommand{\Aut}{\operatorname{Aut}}

\newcommand{\cH}{\mathcal{H}}
\newcommand{\cG}{\mathcal{G}}

\newcommand{\aff}{\mathrm{aff}}
\newcommand{\unr}{\mathrm{nr}}
\newcommand{\qs}{\mathrm{qs}}
\newcommand{\veeU}{\mathbin{\sim_{\!u}}}
\hypersetup{pdftitle={Enhanced Jordan decomposition and affine Hecke algebras at depth zero},pdfauthor={Manish Mishra}}
\title[Enhanced Jordan decomposition and affine Hecke algebras]{Enhanced Jordan Decomposition for Bruhat--Tits Quotients and Affine Hecke Algebras at Depth Zero}
\author{Manish Mishra}
\email{manish@iiserpune.ac.in}
\address{Department of Mathematics, Indian Institute of Science Education and Research Pune, Dr. Homi Bhabha Road, Pashan, Pune 411 008, India}
\thanks{The author was partially supported by SERB Core Research Grant (CRG/2022/000415) and ANRF MATRICS Grant ANRF/ARGM/2025/000365/MTR.}
\date{4 December 2026}
\begin{document}
\begin{abstract}
Digne and Michel uniquely characterized Lusztig's Jordan decomposition of
characters for connected reductive groups with connected centre. In joint
work with Arote~\cite[Theorem~1.1]{AM26}, the author constructed, for connected reductive
groups in characteristic at least five and with arbitrary centre, a Jordan
decomposition determined by a rational pinning and a fixed global
normalization. This gives bijections from rational Lusztig series to the
ordinary unipotent characters of the full semisimple centralizers in the
dual group, compatible with Harish--Chandra induction.

Applications to depth-zero supercuspidal representations of $p$-adic
reductive groups also involve the quotients of compact Bruhat--Tits point
stabilizers by the pro-unipotent radicals of their connected parahoric
subgroups. We construct an enhanced Jordan correspondence for the cuspidal
inducing representations of these quotients in characteristic at least
five. With a fixed global cuspidal normalization, any rational pinning of
the connected quotient determines a bijection with a specified unipotent
sector of a finite central enhancement of the dual semisimple transporter.
The enhancement records the actual component action, including its
inner-diagonal part. The correspondence matches connected constituents
by Jordan decomposition and preserves the projective action of their
stabilizers on the multiplicity spaces. It is independent of the
auxiliary regular embeddings and coverings, is compatible with
transport and with restriction and induction for component subgroups,
and satisfies an explicit change-of-pinning law. We also give a
criterion for recovering the finite part of a depth-zero inducing
datum when an enhanced Langlands parameter has been reduced to the
essentially unipotent case.

For component actions admitting rational pinned representatives and the
specified rational comparisons, we also construct the correspondence on
all rational series, organized by component orbits of connected
Harish--Chandra series.

For a tamely ramified connected reductive group whose absolute Weyl
group has order prime to the residue characteristic, we recover and
refine Ohara's comparison of the affine Hecke factors of depth-zero
types with those of unipotent types for connected reductive groups
splitting over an unramified extension. The supports of the simple
reflections and the normalization of their generators characterize
the affine comparison.
\end{abstract}

\maketitle
\clearpage
\setcounter{tocdepth}{1}
\tableofcontents
\clearpage
\section{Introduction}\label{sec:introduction}
Lusztig's Jordan decomposition describes the irreducible characters of a
connected finite reductive group in terms of semisimple parameters and
unipotent characters. Let $N=\mathbf N(\ff)$ for a connected
reductive group over a finite field $\ff$ of characteristic $p$, and let $M=\mathbf N^*(\ff)$
be the group of rational points of its dual. A semisimple element $s\in M$
indexes a rational Lusztig series $\mathcal E(N,s)$. When $\mathbf N$ has
connected centre, Digne and Michel proved that Lusztig's bijections
\[
 \mathcal E(N,s)\longrightarrow\Uch(C_M(s))
\]
are uniquely determined by a set of character-theoretic properties
\cite[Theorem~7.1]{DM90}. Here $\Uch$ denotes the set of unipotent
characters.

For a connected group $\mathbf N$ with arbitrary centre, the algebraic
centralizer of $s$ can itself be disconnected. Lusztig obtained a
bijection with the unipotent characters of the full rational centralizer
by comparing the fibres over orbits of unipotent characters of its
identity component \cite[\S\S11--13]{Lus88}. In joint work with Arote
\cite[Theorem~1.1]{AM26}, the author showed that in characteristic
$p\geq5$ one can choose a global normalization for $\mathbf N$ and its
rational Harish--Chandra Levi subgroups. With this normalization, a
rational pinning $\cP$ determines a bijection
$J^N_{s,\cP}:\mathcal E(N,s)\to\Uch(C_M(s))$ for every $s$. These bijections commute with Harish--Chandra induction.

Now suppose that $\mathbf N$ is the identity component of a
possibly disconnected reductive group $\mathbf E$ over $\ff$.
Given $\rho\in\Irr(N)$, how does one distinguish the irreducible
representations of $E=\mathbf E(\ff)$ lying over $\rho$? If $E/N$
is nontrivial cyclic and $\rho$ is invariant under $E$, it has
several extensions to $E$, differing by characters of $E/N$. Lusztig studies such extensions for unipotent characters
in \cite{LusDisconnected}.

In general, choose intertwiners for the components stabilizing $\rho$.
Their products can differ from the prescribed group law by scalars.
These scalars can affect even the number of irreducibles lying over
$\rho$. For example, consider two central extensions of $C_2\times C_2$
by $\{\pm1\}$. The nontrivial character of the kernel lies under four
irreducibles in the direct product $\{\pm1\}\times(C_2\times C_2)$.
In the quaternion group $Q_8$ it lies under a single irreducible and
occurs there with multiplicity two on restriction
(cf.~\cite[\S9(c)]{Lus88}). Clifford theory accounts for this difference
through the projective action on the multiplicity space. Our aim is to
carry this action through Jordan decomposition. In a related endoscopic
formulation, Solleveld describes a rational series of a disconnected
group by essentially unipotent representations equipped with equivariant
structures \cite[Theorem~3.7]{SolFiniteEndoscopy}.

Disconnected finite reductive groups occur in the construction of supercuspidal
representations over a non-archimedean local field $F$ with residue
field $\ff$. Yu's construction
starts with a depth-zero supercuspidal datum in a twisted Levi subgroup
and incorporates characters of positive depth along a tower of twisted
Levi subgroups \cite{YuTame}. It exhausts the supercuspidal representations
when the group splits tamely and $p$ does not divide the order of its
absolute Weyl group \cite{FintzenTypes}. The finite part of the depth-zero
datum is a representation of a compact vertex stabilizer modulo the
pro-unipotent radical of its connected parahoric. Its restriction to the
connected reductive quotient contains a cuspidal character
\cite{MoyPrasadDepthZero}.

Fujii used finite Jordan decomposition together with the local Langlands
correspondence for unipotent supercuspidals to parametrize depth-zero
supercuspidals of simple adjoint groups splitting over an unramified
extension. His map from enhanced depth-zero cuspidal parameters is
surjective, and he proves bijectivity in several cases
\cite{FujiiDepthZero}. This suggests two questions. How can one recover an
individual representation of the compact stabilizer from unipotent
data? How much of the Hecke algebra of a depth-zero type is
determined by the ordinary Jordan orbit of its cuspidal constituent?
Theorems~\ref{thm:intro-finite} and~\ref{thm:intro-affine} address
these questions in turn.

\subsection{The cuspidal finite correspondence}
Let $G$ be a tamely ramified connected reductive group over $F$. Let $x$ be a
point of the enlarged Bruhat--Tits building whose image in the reduced
building is a vertex. Write
\[
 E_x=G(F)_x/G(F)_{x,0+},\qquad
 N=G(F)_{x,0}/G(F)_{x,0+},\qquad
 \Omega_x=E_x/N.
\]
Thus $E_x$ comes from the full compact point stabilizer, $N$ is the
connected reductive quotient, and $\Omega_x$ is finite abelian. A
representation of $E_x$ is cuspidal over $N$ if its restriction contains
a cuspidal constituent of $N$.

Choose a rational pinning $\cP$ of $\mathbf N$. Conjugation by $E_x$
induces an action of $\Omega_x$ on the based root datum of $\mathbf N$,
since inner automorphisms act trivially on this datum. Duality gives
a pinned action of $\Omega_x$ on $M=\mathbf M(\ff)$, where
$\mathbf M=\mathbf N^*$.
For a semisimple $s\in M$, let $B_s\leq\Omega_x$ stabilize its
$M$-conjugacy class, and let $E_{x,s}$ be its inverse image in $E_x$.
Put
\[
 H_0=C_M(s),\qquad H=C_{M\rtimes\Omega_x}(s),\qquad
 K=C_{\mathbf M}(s)^\circ(\ff),\qquad \Gamma_s=H/K.
\]
An element of $H$ is a pair $(g,b)$ with $g\in M$ and
$b\in\Omega_x$ such that $g\,b(s)g^{-1}=s$. Thus $H/H_0\simeq B_s$.
The two successive quotients in $K\subset H_0\subset H$ play different
roles. The group $H_0/K$ comes from the components of the algebraic
centralizer and already enters the connected Jordan correspondence
$J^N_{s,\cP}$. The quotient $H/H_0$ comes from components of the
compact stabilizer that preserve the rational series.

The group $H$ records these symmetries. To record also the scalars
in the multiplication of intertwiners, we construct a finite central
extension
\[
 1\longrightarrow\mu_s\longrightarrow
 \widehat H^{\mathrm{diag}}_{x,s,\cP}
 \longrightarrow H\longrightarrow1
\]
pulled back from $\Gamma_s$. Its inverse image of $H_0$ is
$H_0\times\mu_s$. Let $\iota_s:\mu_s\hookrightarrow\C^\times$
be the tautological character and put
\[
 \mathcal E_{\mathrm{cusp}}(N,s)
   =\mathcal E(N,s)\cap\Irr_{\mathrm{cusp}}(N),\qquad
 \mathcal U_s^{\mathrm{cusp}}
   =J^N_{s,\cP}\bigl(\mathcal E_{\mathrm{cusp}}(N,s)\bigr).
\]
Thus $u\in\Uch(H_0)$ belongs to $\mathcal U_s^{\mathrm{cusp}}$ precisely
when its Jordan preimage is cuspidal in $N$. For a set $X$ of characters
of a normal subgroup, $\Irr(\,\cdot\mid X)$ denotes the irreducible
characters whose restriction contains a member of $X$.

\begin{theorem}[Cuspidal finite correspondence]\label{thm:intro-finite}
Let $p\geq5$. One can choose a single cuspidal normalization on the
standard pinned finite groups such that, for every $G$, $x$ and $s$
as above, any rational pinning $\cP$ of $\mathbf N$ determines a
bijection
\[
 \mathcal J^{\mathrm{cusp}}_{x,s,\cP}:
 \Irr(E_{x,s}\mid\mathcal E_{\mathrm{cusp}}(N,s))
 \xrightarrow{\ \sim\ }
 \Irr\bigl(\widehat H^{\mathrm{diag}}_{x,s,\cP}
       \mid\mathcal U_s^{\mathrm{cusp}}\boxtimes\iota_s\bigr).
\]
A character lying over $\rho$ maps to one lying over
$J^N_{s,\cP}(\rho)\boxtimes\iota_s$, with the same simple projective
multiplicity module. The bijection is compatible with transport of the
based finite data and with twisting by characters of $B_s$. For
subgroups of $B_s$ it respects restriction, induction and the associated
Mackey decompositions. Under the identifications of
Subsection~\ref{diag:sec:choices}, it is independent of the auxiliary
regular embeddings, $z$-extensions and sections. Its dependence on
$\cP$ is given by Proposition~\ref{diag:prop:pinning}.
\end{theorem}

Several irreducible representations of $E_{x,s}$ may lie over the
same cuspidal character $\rho$ of $N$. What distinguishes them is the
projective action of the stabilizer of $\rho$ in $B_s$ on the
$\rho$-multiplicity space. The global normalization specifies how to
compare this action with its counterpart on the unipotent side.
On each standard simple factor $X$, we supplement the normalization
of \cite[Corollary~9.2]{AM26} by fixing an extension of each prescribed cuspidal
character $\theta$ to $X\rtimes E_\theta$, where $E_\theta$ is its
full stabilizer among the allowed diagram and field automorphisms.
We make this choice once per orbit and transport it to all vertices
where the factor occurs.
Proposition~\ref{diag:prop:cuspidal-auxiliary-descent} establishes the
comparison for the pinned action, and Theorem~\ref{diag:thm:main}
incorporates the inner-diagonal part of the component action at $x$.

To see how the bijection can be used in the depth-zero Langlands
correspondence, suppose that an enhanced cuspidal parameter of depth
zero gives rise to toral data and essentially unipotent inducing data
for an auxiliary group. The resulting multiplicity space
carries an action of the auxiliary intertwining algebra.
To apply the inverse bijection, we must specify how the intertwiners
of $J^N_{s,\cP}(\rho)\boxtimes\iota_s$ in
$\widehat H^{\mathrm{diag}}_{x,s,\cP}$ act on that same space.
Section~\ref{sec:cuspidal-langlands-interface} shows that, once the
unipotent character, the toral character and the stabilizer have been
matched, a grading-preserving isomorphism of the two intertwining
algebras determines this action. Applying the inverse bijection and then inducing from
$E_{x,s}$ to $E_x$, we obtain an irreducible representation over the
$\Omega_x$-orbit of $\mathcal E(N,s)$. Its inflation to $G(F)_x$
gives the finite part of the depth-zero inducing datum.

\subsection{How the component action enters the correspondence}
The passage from $E_x$ to the based root datum loses information.
For example, a representative of a component may act on $\mathbf N$
by conjugation by a rational point of $\mathbf N_{\rm ad}$ which
does not lift to $N$. Such an automorphism acts trivially on the
based root datum but can permute the characters of $N$ in a rational
series. Moreover, the product of two chosen representatives may
differ from the representative of their product by an element of $N$.
The central extension in Theorem~\ref{thm:intro-finite} accounts for
both effects.

To separate them, choose an equivariant regular embedding
$\mathbf N\hookrightarrow\mathbf Y$ with connected centre and put
$Y=\mathbf Y(\ff)$. In the enlarged group $YE_x$ every component
$b\in\Omega_x$ has a representative $p_b$ preserving the pinning,
since $Y$ maps onto $\mathbf N_{\rm ad}(\ff)$. Write $\sigma_b$
for conjugation by $p_b$ on $Y$. For representatives $r_b\in E_x$
we can then write
\[
 r_b=y_bp_b,\qquad p_bp_c=z_{b,c}p_{bc},
 \qquad y_b\in Y,\quad z_{b,c}\in Z(\mathbf Y)(\ff).
\]
The elements $y_b$ account for the inner-diagonal action and the
$z_{b,c}$ measure the failure of the $p_b$ to form a homomorphism.

Choose a rational lift $\widetilde s$ of $s$ to the dual of
$\mathbf Y$, and let $\omega_{\widetilde s}$ be the central character
of its Lusztig series. An element $h=(g,b)\in H$ fixes $s$, but
its lift can change $\widetilde s$ by an element of the central
kernel of $\mathbf Y^*\to\mathbf M$. By finite-torus duality this
element defines a character $\eta_h$ of $Y/N$
(see~\eqref{diag:eq:gamma}). For $h,h'$ with images $b,c$ in $B_s$,
put
\[
 a_s(h,h')=
 \eta_h\bigl(\sigma_b(y_c)\bigr)\,
 \omega_{\widetilde s}(z_{b,c})^{-1}.
\]
The inverse of this cocycle defines the central extension. The first
factor explains why we use the full quotient $\Gamma_s$. Even when $h\in H_0$, the character $\eta_h$ can
detect the inner-diagonal part of $r_c$. Both factors are determined
before choosing a character in $\mathcal E_{\mathrm{cusp}}(N,s)$.

The next step is to see this same cocycle in the representation
theory of $E_{x,s}$. Fix $\rho\in\mathcal E_{\mathrm{cusp}}(N,s)$
and choose a cuspidal representation $\Pi$ of $Y$ in the series of
$\widetilde s$ whose restriction contains $\rho$.
On restriction to the image of the simply connected cover of the
derived group, the tensor product of the distinguished simple-factor
characters occurs with multiplicity one. For each pinned automorphism
carrying $\Pi$ to a character twist of itself, we normalize the
intertwiner on $V_\Pi$ by prescribing its restriction to this
constituent. The extensions chosen on the simple factors give the
multiplication law on the constituent. Schur's lemma then gives
the same law on all of $V_\Pi$.

Let $v$ be the unipotent character of $K$ corresponding to $\Pi$,
and let $J$ be its stabilizer in $H$. The quotient $J/K$ parametrizes
the pairs consisting of a component and a character twist that
preserve $\Pi$. Let $E_0$ be the subgroup of $E_{x,s}$ preserving
the set of constituents of $\Pi|_N$. For a representation $V$ of
$E_0$ over this set, $J/K$ acts projectively on
$\Hom_N(V_\Pi,V)$. Replacing the pinned lifts $p_b$ by $r_b=y_bp_b$
in the intertwining operators gives precisely the multiplier
$a_s^{-1}$ on this space.

On the dual side, the construction of
\cite[Proposition~8.5]{AM26} and
Proposition~\ref{diag:prop:cuspidal-auxiliary-descent} gives an
extension of $v$ to $J$. Tensoring it with this same multiplicity
space and letting $\mu_s$ act by $\iota_s$ gives an ordinary
representation of the inverse image of $J$ in
$\widehat H^{\mathrm{diag}}_{x,s,\cP}$. Clifford induction then gives
the correspondence on individual irreducibles
(Subsection~\ref{diag:sec:equivalence}).

\subsection{Extending the correspondence to all rational series}
Suppose that the representatives $p_b$ can be chosen in $E_x$ itself.
Taking $r_b=p_b$ makes $y_b=1$, so only the central character in the
formula for $a_s$ remains. Let $P_s$ be the group of pinning-preserving
lifts of $B_s$ in $E_x$. Its kernel over $B_s$ is $Z(\mathbf N)(\ff)$.
Writing $\omega_s$ for the common central character of $\mathcal E(N,s)$,
we obtain the simpler description
\[
 Q_s=P_s/\ker(\omega_s),\qquad
 \widehat H_{x,s}=H\times_{B_s}Q_s .
\]
In the fibre product, the two entries have the same image in $B_s$.
Section~\ref{s:targets} describes the resulting central extension.
On cuspidal characters its correspondence in the tautological sector
agrees with Theorem~\ref{thm:intro-finite}.

For a noncuspidal character $\rho$ of $N$, choose a cuspidal pair
$(L,\tau)$ such that $\rho$ occurs in $R_L^N\tau$. The constituents
of this induction are parametrized by the simple modules of its
endomorphism algebra. A component can move the inducing pair, so
the comparison with the unipotent endomorphism algebra must respect
transport between pairs. Even for a fixed pair, the supports of the
Hecke operators leave a scalar ambiguity on the elements stabilizing
the chosen chamber. Rescaling these operators by a character of the
chamber stabilizer can change which constituents are paired. We choose
the Howlett--Lehrer comparisons compatibly with transport, passage
to Levi subgroups and the cuspidal normalization.

In addition to the cuspidal hypotheses, we impose
\textup{(P)} and \textup{(R)} of
Section~\ref{s:issues}. The first specifies the rational
pinning-preserving lifts just used. The second concerns the actions
on constituents under regular embeddings and central coverings,
where one must work with the images of the maps on rational points.
Under these hypotheses, Theorem~\ref{t:serieswise-main} gives a
bijection for each $B_s$-orbit of Harish--Chandra series in
$\mathcal E(N,s)$. Indeed, distinct translates of a series are
disjoint, so one can first construct the correspondence for its
stabilizer and then induce to $E_{x,s}$ and $\widehat H_{x,s}$.

There is a further question if one starts with a specified
irreducible representation of a disconnected Levi subgroup.
To recover the multiplicity of an individual constituent after
parabolic induction, one must also compare the component actions
on the induction multiplicity spaces. Appendix~\ref{s:disconnected-HC}
gives a criterion for this compatibility.

\subsection{The affine Hecke algebra at depth zero}
We now return to reductive groups over $F$. The comparison of affine
Hecke algebras uses a different feature of Jordan decomposition.
Within a fixed rational series the degree formula multiplies all
character degrees by the same constant. It therefore preserves the
ratios of degrees that determine the parameters of the affine Hecke
algebra.

Let $G$ split over a tamely ramified extension of $F$ and assume
$p\nmid |W_{\rm abs}(G)|$. In this subsection $M$ denotes a Levi
subgroup of $G$. Fix a point $x_0$ of its enlarged building whose
image in the reduced building is a vertex. Let $\rho_M$ be an
irreducible representation of $K_M=M(F)_{x_0}$ inflated from the
finite quotient and lying over a cuspidal constituent $\bar\rho$
of the connected reductive quotient. A $0$-generic embedding of the
building of $M$ into that of $G$ at $x_0$ completes the datum
$\Sigma$ defining the depth-zero type. This genericity ensures that
the connected reductive quotients of $M$ and $G$ at $x_0$ agree.

Write $\mathcal H^{\rm aff}_\rho$ for the affine factor of the type
Hecke algebra in the presentation of Adler--Fintzen--Mishra--Ohara
\cite{AFMO24a}, building on Morris \cite{MorrisAlgebras}. The
directions of the split centre of $M$ define a relative apartment
through $x_0$. The relevant walls bounding the chamber of $x_0$
index the simple reflections. For each such reflection $r$, the
Hecke functions supported on its double coset form a line. This
line contains a unique generator $T_r$ satisfying
$(T_r+1)(T_r-q_r)=0$ with $q_r>1$.

In Section~\ref{sec:finite-depthzero-to-unipotent-hecke} we start
with an elliptic maximal torus $\bar T$ of the connected quotient
and a character $\bar\theta$ for which
$\langle\bar\rho,R_{\bar T}(\bar\theta)\rangle\ne0$. We choose
a member of the ordinary Jordan orbit of $\bar\rho$. From these
data we construct a depth-zero unipotent type on a group $H_\theta$
and identify its relative apartment with that of $\Sigma$. We call
the resulting datum, including this identification, a
\emph{unipotent realization} of $\Sigma$. When $p\geq5$, the ordinary
Jordan orbit consists of the irreducible constituents of the pinned
Jordan label $J(\bar\rho)$ restricted to the rational points of the
identity component of the dual centralizer.

\begin{theorem}[Affine comparison]\label{thm:intro-affine}
The datum $\Sigma$ admits a unipotent realization on a connected
reductive $F$-group $H_\theta$ splitting over a finite unramified
extension. For every such realization $c$, the identification of
relative apartments induces a parameter-preserving isomorphism $f_c$
of based affine Coxeter systems. Writing $\mathcal H^{\rm aff}_c$
for the affine factor of the unipotent type, there is a unique unital
algebra isomorphism
\[
  \Psi_c:\mathcal H^{\rm aff}_\rho\xrightarrow{\ \sim\ }
  \mathcal H^{\rm aff}_c
\]
carrying each simple support line to the line of the corresponding wall.
It sends $T_r$ to $T_{f_c(r)}$. For two realizations $c,d$ the resulting
comparison is $\Theta_{d,c}=\Psi_d\Psi_c^{-1}$, and
$\Theta_{e,d}\Theta_{d,c}=\Theta_{e,c}$ for any three realizations.
\end{theorem}

Ohara established the isomorphism of affine Hecke algebras by
identifying the relevant walls, reflections and parameters
\cite[Theorem~4.4.1]{ohara2025}. We give an independent proof and
characterize the isomorphism between the affine subalgebras inside
the two type Hecke algebras. Once the walls have been matched, the
quadratic relation fixes the scale of the generator on each support
line. This also gives canonical transition maps between the
unipotent realizations of a fixed source datum.

To compare the parameters, we follow Ohara's idea of computing a
degree ratio at each wall. The wall is relevant precisely when the
rank-one induction has two constituents of unequal degrees. The
larger degree divided by the smaller is then the parameter.
Clifford theory shows that passing from the full compact stabilizer
to the connected finite quotient preserves this ratio. The Jordan
degree formula and the identification of relative apartments give
the same ratio at the corresponding unipotent wall. This proves
the comparison using only the ordinary Jordan orbit of $\bar\rho$.
Theorems~\ref{thm:affine-actual-unipotent-type}
and~\ref{thm:canonical-affine-comparison} give the construction and
uniqueness of $\Psi_c$.

The elements of length zero form the stabilizer of the chosen chamber.
The full type Hecke algebra also depends on this group and on the
multiplier of its intertwiners. In
Corollary~\ref{cor:source-rewritten-affine-only} we retain this group
and multiplier from the source and transport its action on the
affine factor through $\Psi_c$. Comparing the full type Hecke
algebras would require identifying these additional data on the
two sides.

\section{Finite quotients and normalization data}\label{s:issues}
All finite representations are over $\C$. Algebraic groups over $\ff$
are written in bold when this is needed to distinguish them from their
groups of rational points. A rational semisimple parameter means a
rational conjugacy class in the finite connected dual. The notation
$\Irr(E\mid X)$ denotes the irreducibles of $E$ whose restriction
to a specified normal subgroup has a constituent in $X$.

\subsection{The finite stabilizer extension}
Let $\mathcal G/F$ be connected reductive and tamely ramified, and let
$x$ be an enlarged building point whose reduced image is a vertex. Set
\[
 K_x=\mathcal G(F)_x,\quad K_x^0=\mathcal G(F)_{x,0},\quad
 K_x^+=\mathcal G(F)_{x,0+},\qquad E_x=K_x/K_x^+,\quad N=K_x^0/K_x^+.
\]
The group $N=\mathbf N(\ff)$ is the connected reductive quotient.
The enlarged point stabilizer $K_x$ is compact. Its quotient by $K_x^0$
embeds, by the Kottwitz homomorphism, in
$X^*(Z(\widehat{\mathcal G})^{I_F})^{\Phi}$; hence
\[
 1\longrightarrow N\longrightarrow E_x\longrightarrow\Omega_x
       \longrightarrow1
\]
is an actual finite extension with $\Omega_x$ abelian
\cite{HainesRapoport2008Parahoric}.
The stabilizer of the image of $x$ in the reduced building can
properly contain $K_x$. It is $K_x$ that gives the finite group $E_x$.

Choose a rational pinning $\cP$ of $\mathbf N$. Conjugation by
the compact stabilizer induces rational algebraic automorphisms of
$\mathbf N$, restricting to the usual inner action of $N$.
The pinning selects a representative of each outer automorphism
class, giving an action of $\Omega_x$ on the based root datum and,
by duality, on $\mathbf M$. A lift in $E_x$ can differ from this
pinned action by an inner-diagonal automorphism. Section~\ref{s:targets}
treats the case in which one can choose pinning-preserving lifts
in $E_x$. Section~\ref{diag:sec:setup} constructs the cuspidal
correspondence for arbitrary lifts by recording the inner-diagonal
action in the central extension.

\subsection{Connected Jordan input}
The connected input is the pinned Jordan decomposition of Arote and Mishra \cite[Theorem~1.1]{AM26}. It applies to every connected reductive group in characteristic $p\ge5$, including the rational Levi subgroups of rational parabolics and the rational simple factors over their return fields. Its cuspidal matching and assembly are given in \cite[Theorems~4.1 and~9.1]{AM26}. Fix $\mathcal D$, consisting of the source coefficient, additive-character and GGGR data and the transported target tests $\cT$. By \cite[\S15, proof of Theorem~1.1]{AM26}, these data extend to a simultaneous choice $\mathcal D_{\rm HL}$ of Howlett--Lehrer comparisons. Relative to these global data a rational pinning $\cP$ determines a bijection
\[
 J^N_{s,\cP}:\mathcal E(N,s)\longrightarrow\operatorname{Uch}(H_0),\qquad H_0=C_M(s).
\]
An irreducible character of $H_0$ is unipotent if its restriction to $C_{\mathbf M}(s)^\circ(\ff)$ contains a unipotent constituent. For $u=J^N_{s,\cP}(\rho)$ the degree formula gives $\rho(1)=|N|_{p'}u(1)/|H_0|_{p'}$. The map also satisfies the ordinary Deligne--Lusztig scalar-product identities and is equivariant under the pinned field, graph and factor maps that transport the normalization. For a rational parabolic $\mathbf V$ with Levi $\mathbf L$, and $s\in L^*$, the full map satisfies
\[
 J^N_{s,\cP} R^{N}_{L\subset V}
 =R^{H_0}_{C_{L^*}(s)\subset C_{V^*}(s)}
       J^L_{s,\cP_L},
\]
compatibly with stages. An adjoint pinning change by $a$ twists the target by $\chi_{a,s}^{-1}$ in the forward-pairing convention of \cite[Theorem~1.1 and (13.6)]{AM26}. For a fixed connected pair $(\rho,u)$, equivariance under pinned automorphisms gives a correspondence between stabilizers. Schur's lemma leaves a scalar ambiguity in the intertwiner for each stabilizing automorphism. The relative normalization below specifies how to identify the corresponding intertwining lines.

\subsection{Normalization for cuspidal characters and for all characters}
We use the following notation for the finite groups and connected
Jordan correspondence in
Theorem~\ref{thm:intro-finite}.
\begin{enumerate}
\item[\textup{(F)}] Use the actual finite stabilizer extensions
$1\to N\to E_x\to\Omega_x\to1$ in the tame vertex setting, with
$\Omega_x$ abelian. Conjugation is induced by an action of $E_x$ on
$\mathbf N$ by rational algebraic automorphisms, whose restriction to
$n\in N$ is $\operatorname{Int}(n)$. The finite dual and its Frobenius
are determined by the root datum of the connected quotient with
its Frobenius action. Choose any rational pinning of $\mathbf N$.
\item[\textup{(C)}] Use the connected Jordan decomposition and
cuspidal matching of \cite[Theorems~1.1, 4.1 and~9.1]{AM26} in
characteristic $p\geq5$, including the actual source quotient coordinates,
the full adjoint target tests, and equivariance under automorphisms and
central twists. The local simple-factor extension results used below
are proved or invoked in Section~\ref{sec:cuspidal-obstruction} and
Lemma~\ref{l:fullanchor}.
\end{enumerate}
Fix on the standard based finite models the cuspidal normalization
\begin{equation}\label{e:cuspidal-global-data}
 \mathcal D_{\mathrm{cusp}}=(\mathcal D,\mathcal D_{\rm ext}).
\end{equation}
Here $\mathcal D$ is the connected normalization, and $\mathcal D_{\rm ext}$
consists of extensions on the full marked simple-factor stabilizers,
as specified in Section~\ref{s:relative}. Restriction to the stabilizers occurring at
each vertex gives the local choices. Proposition~\ref{diag:prop:cuspidal-auxiliary-descent}
shows how the extensions descend to the rational image of the
simply connected cover. Theorem~\ref{diag:thm:main} constructs
the cuspidal bijection from these data.

To extend the correspondence to all rational series in
Sections~\ref{s:noncusp}--\ref{s:serieswise}, we impose two further
conditions.
\begin{enumerate}
\item[\textup{(P)}] Every relevant component has a rational lift
preserving the chosen pinning, compatibly with the stipulated transports.
Such a pinning is called admissible for this source-pushout construction.
The actual central defects of the lifts are retained as in
Section~\ref{s:targets}.
\item[\textup{(R)}] For the vertices under consideration, assume the
equivariant regular embeddings, maps from the simply connected
derived covers and rational transports of parameters used in
Theorems~\ref{t:ncglobal} and~\ref{t:ncdescent}. The comparisons of
constituent spaces and component actions are made on the images of
these maps on rational points. For a finite central covering this
image can be a proper subgroup of the rational points of the
geometric image.
\end{enumerate}
For this correspondence we fix the global normalization
\begin{equation}\label{e:limited-global-data}
 \mathcal D_{\rm tot}=
 \bigl(\mathcal D,\mathcal D_{\rm HL}^{\star},
                         \mathcal D_{\rm ext}^{\rm all}\bigr).
\end{equation}
Here $\mathcal D_{\rm HL}^{\star}$ is a coherent choice supplied by
Theorem~\ref{t:unrestricted-HL-existence}, and
$\mathcal D_{\rm ext}^{\rm all}$ consists of the relative extension
classes on full marked factor stabilizers specified before
Theorem~\ref{t:relativeall}. On cuspidal characters these data restrict to
\eqref{e:cuspidal-global-data}. On each Harish--Chandra series the
chosen algebra comparisons and relative extensions together determine
the pairing of the induced constituents.

Theorem~\ref{t:serieswise-main} organizes the resulting bijection
by component orbits of connected Harish--Chandra series.
To compare induction from a specified enhanced cuspidal
representation of a proper disconnected Levi, one must also
compare the actions on the induction multiplicity spaces.
Appendix~\ref{s:disconnected-HC} gives the criterion.

\section{Scalar enhancements for rational pinned components}\label{s:targets}
In this section assume \textup{(P)}, and let $\sigma$ be the resulting rational pinned-component action. The source-pushout construction described here is the specialization of the general cuspidal enhancement in Section~\ref{diag:sec:setup} when pinned lifts lie in the actual source. It is also the target used in the all-character results under \textup{(P)},\textup{(R)}. Set $Z_N=Z(\mathbf N)^F$. With a section $b\mapsto r_b$ of these lifts, write $r_b r_c=z_x(b,c)r_{bc}$ with $z_x(b,c)\in Z_N$. Changing section gives a central coboundary. On the stabilizer $B_s$ of the rational $M$-conjugacy class of $s$, the series central character $\omega_s$ is invariant. Define
\[
 \beta_s(b,c)=\omega_s(z_x(b,c)),\qquad
 H=C_{M\rtimes\Omega_x}(s),\qquad
 1\longrightarrow H_0\longrightarrow H\longrightarrow B_s\longrightarrow 1 .
\]
Write $E_{x,s}$ for the inverse image of $B_s$ in $E_x$. The projection $H\to B_s$ is onto since an element sending $s$ to a rational conjugate can be corrected by an element of $M$. The class $[\beta_s]$ measures the scalar that the ordinary target omits.

Let $P_s\subset E_x$ denote the pinning-preserving lifts over $B_s$, with kernel $Z_N$. Put $Q_s=P_s/\ker(\omega_s)$ and $Z_s=\omega_s(Z_N)\subset\C^\times$. The target retaining the source scalar is the ordinary finite group
\begin{equation}\label{e:push}
 \hH=H\times_{B_s}Q_s,\qquad
 1\longrightarrow H_0\times Z_s\longrightarrow\hH\longrightarrow B_s\longrightarrow1 .
\end{equation}
We consider representations on which $Z_s$ acts by the inclusion
$\iota_s:Z_s\hookrightarrow\C^\times$. The factor $Q_s$ records
how the lifts multiply in $E_x$. For example, replacing $r_b$ by
$t_b r_b$ with $t_b\in Z_N$ multiplies its image in $Q_s$ by
$\omega_s(t_b)$. Thus even a change of lifts invisible on the
based root datum has a specified effect on the scalar coordinates
in \eqref{e:push}.

For a corresponding pair $\rho,u=J^N_{s,\cP}(\rho)$, identify the full inertia quotients with $B\subset B_s$ by connected equivariance. Write $[\kappa_\rho]$ for the split-action class on $N\rtimes B$, and $[c_u^H]$ for the class calculated in the inverse image in $H$. Our factor set convention is $T_bT_c=c(b,c)\pi(r_b r_c r_{bc}^{-1})T_{bc}$. Thus the actual source, ordinary target and source-pushout target give, respectively,
\begin{equation}\label{e:classes}
 [c_\rho^{E_x}]=[\kappa_\rho][\beta_s|_B]^{-1},\qquad
 [c_u^H],\qquad
 [c_{u\boxtimes\iota_s}^{\hH}]=[c_u^H][\beta_s|_B]^{-1}.
\end{equation}
Indeed a pinned covariance operator for $b$ is available on the same vector space for either source presentation; division by $\pi(z_x(b,c))$ gives the first formula. Tensoring a section of the ordinary target inertia with the lift to $Q_s$ multiplies its defect by $\beta_s(b,c)$, giving the third. Comparing with $H$ requires $[\kappa_\rho]=[\beta_s|_B][c_u^H]$. Comparing with \eqref{e:push} requires $[\kappa_\rho]=[c_u^H]$. The common class is allowed to be nontrivial.

\begin{example}[A scalar defect changes the number of enhancements]\label{ex:scalar-defect}
Let $B=C_2\times C_2$. A multiplier whose two generator lifts
anticommute gives a twisted group algebra isomorphic to $M_2(\C)$;
the untwisted algebra is $\C[B]\simeq\C^4$. They have respectively
one and four simple modules. Such a multiplier is realized by the
tautological central character of the quaternion extension of $B$.
Thus discarding a central scalar defect can change the number of
irreducibles, even when the action on the connected kernel is unchanged.
The fibre product \eqref{e:push} retains precisely that scalar datum.
\end{example}
\subsection{Extending the unipotent character to its stabilizer}
Assume \textup{(F)}, \textup{(C)} and \textup{(P)}, with $p\geq5$,
and put $K=(C_{\mathbf M}(s)^\circ)^\Phi$. We first construct an
extension on the dual side. This will reduce the comparison of
Clifford classes to an extension problem for a single cuspidal
character of $N$. We use Proposition~\ref{diag:prop:cuspidal-auxiliary-descent}
for the identifications of the rational stabilizers and their actions.
 
Choose a cuspidal unipotent $v\in\Irr(K)$ and its paired source diagonal orbit. Let $B_0$ be the full common orbit stabilizer, $H_{B_0}$ its inverse image in $H$, $I=I_{H_0}(v)$, $J=I_{H_{B_0}}(v)$, and $A=I/K$. In particular $J/I=B_0$. Let $\lambda_{\cT}$ be the fixed-test extension of $v$ to $I$, and $u_*=\Ind_I^{H_0}\lambda_{\cT}$. Write $\rho_*$ for the prescribed source origin. Pinning-preserving transports fixing the orbit fix its semisimple Whittaker anchor; equivariance of the matching fixes $\rho_*$. On a reductive quotient this also follows from the transported product of the factor origins and the unique zero coset in the actual covering orbit \cite[Proposition~7.1 and Theorem~9.1]{AM26}; see Proposition~\ref{prop:patch-zero-coset-descent}.

\begin{proposition}\label{p:target}
The prescribed test system gives an ordinary extension $\widetilde\lambda_{\cT}$ of $\lambda_{\cT}$ to $J$. Its induction to $H_{B_0}$ extends $u_*$. This construction commutes with transport of the test system and with restriction to inverse images of subgroups of $B_0$.
\end{proposition}
\begin{proof}
Let $Y=(\mathbf K/Z(\mathbf K))^\Phi$ for $\mathbf K=C_{\mathbf M}(s)^\circ$. The unipotent $v$ pulls back from its unique adjoint unipotent label. In the proof of the actual-inertia pullback in \cite[Proposition~8.5 and its proof]{AM26}, the local joint field--graph tests and ordinary tensor permutations give a representation of $Y$ extended by the entire stabilizer of this label in the pinned automorphism group acting on its rational factors. The construction precedes restriction to $I$. Each $j\in J$ induces a rational algebraic automorphism on the adjoint quotient, and its pinned part preserves the adjoint label by uniqueness. Pull back the same representation along the conjugation homomorphism from $J$, including the inner part. Its restriction to $I$ is exactly $\lambda_{\cT}$. Since $H_{B_0}=H_0J$ and $H_0\cap J=I$, Mackey restriction gives $u_*$ with multiplicity one and no other summand. Transport and subgroup restriction use the same operators. In particular if an alternative prescription also extends to $J$, the ratio of the two extensions on $J$ is a character of $J/K$. Its restriction to $A$ has trivial transgression. The two internal characters can nevertheless be different.
\end{proof}

Use the positive commutator pairing $\alpha_+$ of the actual regular embedding, with its common orbit extension as in Appendix~\ref{app:finite-background}. The forward pairing in \cite[(13.6) and Theorem~13.7]{AM26} is its inverse, so the common internal label of $\rho$ is $\xi=\alpha_+(c_{\cP}(\rho))^{-1}$ and its target is $u_\xi=\Ind_I^{H_0}(\lambda_{\cT}\otimes\xi)$. Write $B=(B_0)_\xi$, $u_\xi^\#=u_\xi\boxtimes\iota_s$, and let $\kappa_*$ denote the multiplier of $\rho_*$ for $N\rtimes B_0$.
\begin{corollary}\label{c:reduction}
On the full inertia of each prescribed label,
\[
 [c_{\rho_\xi}^{E_x}]\,[c_{u_\xi^\#}^{\hH}]^{-1}
       =\operatorname{res}_{B}^{B_0}[\kappa_*].
\]
Consequently comparison at every internal label of the orbit is equivalent to $[\kappa_*]=1$ on $B_0$.
\end{corollary}
\begin{proof}
In Lemma~\ref{lem:patch-projective-origin-anchor}, use $\lambda_{\cT}$ as the internal base point. Proposition~\ref{p:target} gives trivial external class there. For a section of $J/K\to B_0$ with defect $d$ in $A$, both label classes acquire $[\xi\circ d]^{-1}$ on $B$. The crossed source and the source-pushout target both acquire $[\omega_s\circ z_x]^{-1}$. Cancelling these factors gives the formula, and $\xi=1$ has inertia $B_0$.
\end{proof}

The inverse internal-label convention is essential: a source factor $[\chi d]$ matches the target factor $[(\chi^{-1})d]^{-1}$. Pairing the same raw coordinate instead leaves the factor $[\chi d]^2$, which need not vanish when $A$ has odd order.
 
\section{Cuspidal obstruction comparison}\label{sec:cuspidal-obstruction}
By Corollary~\ref{c:reduction}, to prove equality of the two
Clifford classes on each cuspidal orbit it suffices to show that the
distinguished cuspidal character $\rho_*$ extends to $N\rtimes B_0$.
We first treat the extension problem on the rational simple factors
of the simply connected cover. The main case is a split spin group
on which a graph automorphism and a field automorphism act together.
The final step, Proposition~\ref{p:cor}, combines these calculations
when the components permute the factors.

\subsection{The smaller-field spectrum of a cuspidal spin character}
Outside the exceptional split-spin case, cyclic actual action images and the generic split type-$A$ origin are treated by Lemmas~\ref{lem:patch-source-effective-image} and~\ref{lem:patch-whittaker}; split $E_6$ is treated by Proposition~\ref{prop:patch-E6-fixed-extension}. For the split type-$A$ convention use the ordinary Whittaker character on a regular cuspidal orbit \cite[\S17.2]{AM26}. In a split spin factor use the vector graph involution $\gamma$; a transposition in triality is carried to it by a based isomorphism. The odd-primary triality case is covered by \cite[Lemma~6.2]{spath}.

Let $X=\Spin_{2n}^+(Q)$ with $n\ge4$, and consider a noncyclic graph--field Sylow $2$-group $P$ preserving a cuspidal character. Use \cite[Lemma 6.3]{spath} to write $P=\langle\gamma,F_0|_X\rangle$, $F=F_0^{2k}$, with $F_0$ fixing the simply connected centre. Write $q_0$ for the defining field size of $F_0$, so $Q=q_0^{2k}$. Let $s$ represent the rational series in the adjoint dual $\mathbf H$, and put $A(s)=C_{\mathbf H}(s)/C_{\mathbf H}(s)^\circ$.

\paragraph{The family $\mathfrak C_0$.}
Let $C$ be the geometric class of $s$, in the notation of \cite[Definition~6.7]{spath}. Suppose $C\in\mathfrak C_0$. By \cite[Propositions~6.21 and~7.7, Corollary~7.8]{spath}, a $P$-invariant character failing to extend to $X\rtimes P$ belongs to an exceptional diagonal orbit of size two, and the existence of such an orbit forces $|A(s)|=4$. We show that every cuspidal character in the rational series then has diagonal orbit of size four.

Choose a lift $\check s$ to the simply connected cover $\mathbf H_{\rm sc}$. The commutator $\check h\check s\check h^{-1}\check s^{-1}$, for $h\in C_{\mathbf H}(s)$, embeds $A(s)$ into $Z(\mathbf H_{\rm sc})$. The kernel on $C_{\mathbf H}(s)$ is the image of $C_{\mathbf H_{\rm sc}}(\check s)$, which is connected and has the same dimension as $C_{\mathbf H}(s)$. The map is $F$-equivariant since $F(\check s)$ differs from $\check s$ by a central element. Here $F$ acts trivially on the centre, so $A(s)^F=A(s)$. The semisimple characters in the rational series form one diagonal orbit. Its connected unipotent label is trivial by \cite[Lemma~2.7(a)]{malle}, so its inertia in $A(s)^F$ is the whole group. The regular-embedding orbit formula \cite[Theorem~3.17(c)]{spath} therefore gives orbit size $|A(s)^F|=4$. By \cite[Theorem~1]{malle}, every cuspidal character in this series has the same automorphism stabilizer as a semisimple character in the series. Restricting to diagonal automorphisms gives orbit size four, as claimed. Hence every $P$-invariant cuspidal member in $\mathfrak C_0$ extends to $X\rtimes P$.

For the split-spin calculation below assume $C\in\mathfrak C_1$. The parameter description for this family is given in \cite[Proposition~6.10 and Lemma~6.11]{spath}.

\begin{theorem}\label{t:spectrum}
In the vector cover there is an $F$-rational lift $t\in\SO_{2n}$ of $s$. Its $+1$ and $-1$ eigenspaces each have dimension $2d>0$. On the other eigenvalues consider the permutation
\[
 T(\lambda)=-\lambda^{q_0},\qquad
 \{\lambda,\lambda^{-1}\}\longmapsto
 \{T(\lambda),T(\lambda)^{-1}\}.
\]
For each orbit of reciprocal pairs let $r$ denote its length and $m$ the multiplicity of either eigenvalue in a pair. Then
\begin{equation}\label{e:rank}
 n=2d+\sum rm,\qquad
 T^r(\lambda)=\lambda^{-1},\qquad
 2^{v_2(2k)}\mid r.
\end{equation}
The sum is nonempty. Either $d=1$ or $d\ge4$, and either $m=1$ or $m\ge3$. In particular $n$ is even. If the connected centralizer is nontoral, then, with $a=2^{v_2(2k)}$,
\[
 n\ \ge\ \min\{2+3a,\,8+a\}.
\]
\end{theorem}
\begin{proof}
Sp\"ath's Proposition 6.10 gives an order-two geometric component group whose commutator image in the simply connected dual is the vector kernel $\langle h_0\rangle$. Hence each element of the adjoint centralizer lifts in $\SO$ to an element commuting with $t$; in particular $t$ and $-t$ are not $\SO$-conjugate. The corrected smaller-field map $F_0'\in \PSO^F F_0$ acts on $t$ by $-t$, by part (iii) of that proposition. Its $2k$-th power is $F$ followed by an inner adjoint automorphism. Since $F(t)=\pm t$ and $(F_0')^{2k}(t)=t$, the negative alternative would give the excluded conjugacy. This proves rationality of the vector lift.

The vector centralizer is disconnected: its quotient by the central vector scalars maps onto the disconnected adjoint centralizer. In odd characteristic the orthogonal centralizer decomposes on the $\pm1$ spaces and the remaining reciprocal pairs. The latter supply connected $\GL_m$ groups, and the determinant-one condition on the former yields a disconnected group only when both spaces occur. Both multiplicities are even by determinant one and the even total dimension. Inner and vector graph maps preserve eigenvalue multisets, while the field part raises eigenvalues to $q_0$. Since $F_0'(t)=-t$, the multiset is stable under $T$, proving equality of the two multiplicities and the rank count. If there were no other eigenvalues, exchanging the two equal eigenspaces would conjugate $t$ to $-t$ over the algebraic closure; one can correct the determinant by a reflection centralizing $t$.

On eigenvalues $T^{2k}$ acts as the $Q$-power map. On an orbit of $r$ reciprocal pairs, the first return under $F$ has length $r/g$, where $g=\gcd(r,2k)$. Its action on the two orientations is $(T^r)^{2k/g}$. A return fixing the orientations yields a split scalar torus on the returned $\GL_m$ factor; restriction of scalars has positive split rank and passage through the central isogeny preserves that rank. This contradicts the connected-cover cuspidality criterion \cite[Lemma~2.7(b)]{malle}. Therefore the return reverses the orientations. This proves both assertions in \eqref{e:rank} and makes every such rational factor unitary.

The rational $\pm1$ spaces are individually $F$-stable. The connected centralizer must admit a cuspidal unipotent label. On a rational orthogonal factor of rank $d\ge4$ this requires square rank with its cuspidal rational sign; rank two gives factors of type $A_1$, and rank three gives split or unitary dimension four, neither of which admits a cuspidal unipotent label. Rank one is a torus. On a unitary factor the dimension $m$ is triangular, so $m=2$ is excluded. These are the ordinary cuspidal unipotent classifications \cite{malle}. Nontorality requires $d\ge4$ or some $m\ge3$. The nonempty sum and $a\mid r$ give the bound.
\end{proof}

\subsection{The prescribed origin in the toral case}
\begin{theorem}\label{t:identity}
In the setting of Theorem~\ref{t:spectrum}, suppose $C_{\PSO_{2n}}(s)^\circ$ is a torus. On the cuspidal orbit, the prescribed matching with the semisimple orbit is the identity. In particular its origin is the pinned generic cuspidal character. Normalizing its intertwiners on its Whittaker line gives an ordinary extension over the full pinned orbit stabilizer preserving the datum. In Sp\"ath's exceptional pair this is the unique extendible member.
\end{theorem}
\begin{proof}
Torality gives $d=m=1$. By Theorem~\ref{t:spectrum} and its proof, the whole adjoint centralizer has vector lifts commuting with $t$. These preserve the individual eigenspaces away from $\pm1$. Let $S$ be the scalar torus on these reciprocal pairs, acting trivially on the four-dimensional sum of the $\pm1$ spaces. Its image in the adjoint group is $F$-stable. The entire adjoint centralizer belongs to its Levi centralizer, whose geometric derived type is at most $D_2=A_1\times A_1$. The minimal Levi cover used in \cite[Theorem~6.3]{AM26} is contained in this Levi. Its simply connected rational derived factors are therefore of type $\mathrm{SL}_2$ over their return fields, including a possible Frobenius interchange. An embedded rank-two root subsystem here can only have factors of type $A_1$.

On each such factor the cuspidal orbit has the ordinary Whittaker origin. Indeed a cuspidal lift to $\GL_2$ is generic, its restriction is multiplicity-free, and exactly one constituent contains the fixed Whittaker character. This is the regular type-$A$ rule of \cite[\S17.2]{AM26}. The positive Alvis--Curtis dual of that constituent is the constituent itself by cuspidality. Thus the matching on this orbit is the identity by diagonal equivariance. Equivalently, for a rank-one non-quasi-isolated toral reduction the two signed induction maps from the torus coincide. Products and unique lifting inside a fixed series give the identity on the Levi orbit, including its central character.

Finally the ambient matching is defined by
$\mathcal T_s^{\rm ss} m_L (\mathcal T_s^{\rm cusp})^{-1}$. Both outer maps are restrictions of the same signed Lusztig induction. Since $m_L$ is the identity on the Levi orbit, the displayed composite is the identity on the corresponding orbit in $X$. This determines which of the two equivariant bijections of the two-element orbit occurs, since the transposition also preserves the orbit. At the pinned ambient semisimple member, cuspidality identifies the pinned regular member with its positive Alvis--Curtis dual. Every pinned graph--field stabilizer preserves the trace Whittaker datum. Fixing the Whittaker functional uniquely scales each intertwiner, and uniqueness proves multiplication. Sp\"ath's Proposition 7.7 and Corollary 7.8 distinguish the two members by extendibility.
\end{proof}
\begin{corollary}\label{c:small}
There is no exceptional cuspidal $\mathfrak C_1$ obstruction in odd spin rank. In ranks four and six every exceptional cuspidal orbit has the normalized source extension of Theorem~\ref{t:identity}. For a toral connected target centralizer the fixed-test target origin is trivial and has the trivial external extension. For a whole toral packet in the standing common-orbit setup these two anchors prescribe the relative pairing and its internal labels by Lemma~\ref{lem:patch-projective-origin-anchor}; on coupled groups use Proposition~\ref{prop:patch-zero-coset-descent} and Lemma~\ref{lem:patch-restriction-one}.
\end{corollary}
In higher rank Theorem~\ref{t:identity} applies whenever the connected
centralizer is toral. For a nontoral centralizer we distinguish two
questions. Vanishing of the obstruction gives an extension of the
specified invariant character. Choosing one such extension fixes
the scalars of its external intertwiners, as in Section~\ref{s:relative}.

\begin{example}[The toral and nontoral examples over the field of order 25]\label{ex:small}
Take $q_0=5$, $Q=25$, and $\lambda$ of order $13$ in $\F_{625}^\times$. Use two anisotropic planes over $\F_{25}$ for the eigenvalues $+1,-1$, respectively. On the other summands take reciprocal pairs $\{\lambda,\lambda^{-1}\}$ and $\{-\lambda^5,-\lambda^{-5}\}$, each with multiplicity $m$. These are realized by scalar multiplication on $m$ copies of the norm plane for each pair. The total number of anisotropic planes is $2+2m$, hence the quadratic space is split of dimension $4+4m$. Let $s$ be the projective image of this vector element. Since $25\equiv-1\pmod {13}$, the pairs are unitary and $T$ interchanges them, with $T^2$ reversing orientations. The fifth-power multiset is the negative multiset, different from the original one since $5\not\equiv\pm1\pmod {13}$. Thus neither vector spectrum has an $\F_5$-rational representative. The geometric half-field test of \cite{spath} puts this class in $\mathfrak C_1$: its geometric class is stable under the field and vector graph maps, but no rational vector lift is available at the smaller field. For rational orbit stability at $Q$, the fifth-power image and the negative have matching primary isometry data, including two anisotropic sign spaces. They are orthogonally conjugate over $\F_{25}$, and a rational reflection in a sign space corrects the determinant. Such a reflection also proves stability under the vector graph involution.

For $m=1$ this is split $D_4(25)$, with an elliptic connected torus and internal group of order two. The characters are cuspidal: a proper rational parabolic Levi containing $s$ would have a positive-dimensional split central torus inside that elliptic torus. Theorem~\ref{t:identity} picks the extendible member for $\langle\gamma,F_5\rangle$ and supplies its normalization.

For $m=3$ the same construction gives split $D_8(25)$ with two unitary dimension-three contributions. The connected centralizer admits the cuspidal unipotent labels $(2,1)$ on both unitary factors, and its connected centre is anisotropic. Lifting to the connected-centre regular embedding and using cuspidal Jordan decomposition yields a cuspidal orbit (the split rank of the added central torus cancels in the Levi comparison). The rank bound is thus sharp as a bound for the first nontoral configuration. The example concerns a single rational factor. At a vertex with a central quotient one must also check that the parameter lifts through the corresponding dual map.
\end{example}

\subsection{The graph--field commutator in rank eight}\label{s:rank8}
For commuting automorphisms $a,b$ fixing an irreducible character $\theta$, set
\[
 e_\theta(a,b)=T_aT_bT_a^{-1}T_b^{-1}\in\C^\times ,
 \qquad T_a\pi(h)T_a^{-1}=\pi(a(h)).
\]
Schur's lemma makes $e_\theta(a,b)$ independent of the scales of the two intertwiners. Let $y$ be the pinned semisimple member of the paired orbit, and $\rho=m_X^{-1}(y)$ the prescribed cuspidal member of \cite[Theorem~4.1]{AM26}. We use the trace Whittaker datum preserved by the pinned graph and field maps.

\begin{theorem}[The prescribed rank-eight member]\label{t:eight}
Suppose $p>3$, $X=\Spin_{16}^{+}(Q)$, and the exceptional smaller-field hypotheses of Theorem~\ref{t:spectrum} hold. If the connected centralizer is nontoral, then
\[
                         e_\rho(\gamma,F_0)=+1.
\]
In particular $\rho$ extends to $X\rtimes P$. Together with Theorem~\ref{t:identity} this settles the degree-two comparison on the exceptional graph--field Sylow subgroup in rank eight, including the $Q=25$, $m=3$ case of Example~\ref{ex:small}.
\end{theorem}

\subsubsection{The Levi and the two prescribed inputs}
By \eqref{e:rank}, rank eight forces $d=1$ and a single $T$-orbit with $r=2$, $m=3$. In fact the nonempty sum rules out $d\ge4$; a nontoral contribution requires $rm\ge6$, which uses all remaining rank. The two reciprocal pairs are individually stable under $F$, with their orientations reversed. Put $C=C_{\mathbf X^*}(s)$. For clarity, its minimal containing Levi is
\[
                        \mathbf L^*=C_{\mathbf X^*}(Z(C)^\circ).
\]
Indeed $C$ contains a maximal torus, so $Z(C)^\circ$ is a torus; and for any Levi containing $C$, its connected centre commutes with $C$ and belongs to $C$ since it centralizes $s$. This proves minimality. The vector-lift calculation in Theorem~\ref{t:spectrum} shows that the elements above $C$ commute with $t$. On the two sign planes its connected vector centralizer is $\SO_2^2$. Simultaneous reflection on those planes belongs to the full vector centralizer, inverting both tori. On each reciprocal triple the scalar torus of $\GL_3$ is fixed by the full centralizer. There is no component interchanging different eigenvalues. Therefore $Z(C)^\circ$ is the image of the two scalar tori, and its Levi centralizer has derived type
\[
                                D_2\, A_2\, A_2 .
\]
The component group of $C$ has order two. Frobenius acts trivially on this component group and Lang's theorem gives $C=C^\circ C^\Phi$ (here $\Phi$ is the dual Frobenius). Thus this Levi cover also agrees with the cover of the rational centralizer used in \cite[\S4.2]{ruh}.

Let $\mathbf L$ be a rational Levi in duality with $\mathbf L^*$. Its derived group is simply connected. Write $\mathbf S$ for the product of its two $A_2$ factors, and $\mathbf R$ for the product of $Z(\mathbf L)^\circ$ with its $D_2$ derived factors. Then
\begin{equation}\label{e:Lproduct}
  L=\mathbf L^F= U\times R,\qquad
  U=\mathbf S^F=\mathrm{SU}_3(Q)\times\mathrm{SU}_3(Q),\qquad R=\mathbf R^F .
\end{equation}
To check this rational equality, the kernel of multiplication $\mathbf S\times\mathbf R\to\mathbf L$ identifies with a subgroup of $Z(\mathbf S)=\mu_3^2$. Frobenius preserves each factor and acts by $-Q$ on its centre. Since $Q=q_0^{2k}$ and $p>3$, $Q\equiv1\pmod3$. Thus $F-1$ is invertible on the kernel. Both its fixed points and its first Frobenius cohomology vanish, giving \eqref{e:Lproduct}. The two subgroups in this product are preserved by all the semilinear maps of the Levi below, by their geometric definitions.

Write $\mathcal T_s=\epsilon_{\mathbf X}\epsilon_{\mathbf L}R_{\mathbf L}^{\mathbf X}$ for signed Lusztig induction, and $w$ for the cuspidal unipotent character labelled $(2,1)$ of $\mathrm{SU}_3(Q)$. With $W=w\boxtimes w$ there is a single $\lambda\in\Irr(R)$ such that
\begin{equation}\label{e:bothinputs}
 \tau_y=\mathcal T_s^{-1}(y)=1_U\boxtimes\lambda,\qquad
 \tau_c=\mathcal T_s^{-1}(\rho)=W\boxtimes\lambda .
\end{equation}
To prove that the same character $\lambda$ occurs in both formulas, pull the fixed rational Levi series back by multiplication in \eqref{e:Lproduct}. Pullback of torus characters corresponds to the dual map on semisimple parameters, hence sends this series into the product series with that parameter (equivalently use central-isogeny functoriality of Lusztig induction). The projection of the parameter to the adjoint dual of $\mathbf S$ is trivial because it is scalar on each triple. Its unipotent semisimple label is $1$ and its unique cuspidal unipotent label on each unitary factor is $(2,1)$. On $\mathbf R_{\rm der}$ the rational factors have type $A_1$, including a possible return factor. The rank-one matching on their cuspidal orbits is the identity by the Whittaker and Alvis--Curtis argument of Theorem~\ref{t:identity}. By the product construction of the matching on the simply connected derived Levi, the two $R$-characters thus lie above the same derived constituent. They lie in the same fixed $R$-series, where \cite[Proposition~6.2]{AM26} identifies the lift. More explicitly, the common derived member is both cuspidal and semisimple; the lift below $\tau_y$ is semisimple by the product description. The lift below $\tau_c$ is generic for a suitable Whittaker datum since the common derived constituent is generic and the maximal unipotent subgroup is the same. It is cuspidal since its restriction to the derived group has only cuspidal constituents and rational parabolic radicals lie in that group. Its positive Alvis--Curtis dual is therefore itself, so it too is semisimple. Uniqueness of its semisimple lift gives equality on all of $R$. Finally the ambient matching is defined by conjugating the Levi matching by $\mathcal T_s$. This identifies the two endpoints in \eqref{e:bothinputs} for the specified $y$.

\subsubsection{A genuine action on the unitary tensor}
For $K_3=\mathrm{SU}_3(Q)$ we have $Z(K_3)=1$ and the group of diagonal outer automorphisms has order $\gcd(3,Q+1)=1$. The remaining standard field and graph automorphisms form one cyclic group on $K_3$: in its pinned unitary model the graph is the $Q$-power field map on rational points. A generator of this cyclic automorphism group preserves $w$, the unique unipotent cuspidal character. Choose an intertwiner and multiply it by a scalar so that its power at the cyclic order is the identity. With the inner operators supplied by $K_3$ this gives an honest action over all inner, field and graph automorphisms; the trivial centre identifies $K_3$ with the inner automorphism group. Tensor this representation with itself and use the ordinary flip. This gives honest operators on $W$ for the wreath product, including maps exchanging the two copies with inner or field parts. In particular the operators on $W$ for any two commuting induced automorphisms of $U$ commute. Equation~\eqref{e:bothinputs} now implies, for commuting automorphisms $a,b$ of $L$ induced as above and fixing the two characters,
\begin{equation}\label{e:sameR}
       e_{\tau_c}(a,b)=e_{\lambda}(a|_R,b|_R)=e_{\tau_y}(a,b).
\end{equation}
This equality permits a nontrivial scalar on the remaining factor at this stage of the argument.

\subsubsection{Equivariant induction and removal of the inner correction}
Replace $F_0|_X$ by its pure field part $f$ if it has a graph part. The generated group together with $\gamma$ is the same, and multiplying the second generator by $\gamma$ leaves its alternating pairing with $\gamma$ unchanged. The rational series is stable under both. Choose the generator $f_1$ of its pure field stabilizer as a power of the pinned prime-field Frobenius, so $f$ is a power of $f_1$ and $F$ a power of $f_1$. The pure graph is in the stabilizer. In this split, nontrialitarian simply connected group, this is the graph and field case of \cite[Corollary 4.2]{ruh}.

Apply \cite[Lemma 4.6, Remark 4.7 and Proposition 4.8]{ruh} in an equivariant regular embedding. There is a choice of the rational Levi and its stable series for $f_1$, and
\[
       x\in\mathbf X^{f_1}\subset X,\qquad
       g=\operatorname{Int}(x)\gamma
\]
preserving that Levi and that Levi series. In particular $f(x)=x$ and $g$ commutes with $f$. This step uses an inner lift in the simply connected group itself. Commutation of their outer images would not suffice.

For the ordinary-character application take a splitting field of characteristic zero and an auxiliary prime $\ell\ne p$ outside the orders of the finite groups in the series construction (in particular $|\mathbf X^{*\Phi}|$ and $|X|$). The idempotents then isolate the ordinary rational series. The full centralizer is contained in $\mathbf L^*$ as verified above, and the order of the corrected graph is invertible in the coefficient field. Ruhstorfer's Theorem 5.8 gives an actual diagonal action on the cohomological Morita bimodule $\mathcal M$ for the corrected graph and field group. Restrict it to $\langle g,f\rangle$. Its functor on ordinary simple characters is precisely the signed induction $\mathcal T_s$ by \cite[Corollary 5.9]{ruh}; the degree sign is the sign taking irreducibles to positive irreducibles. This application uses the one extended bimodule for both endpoints.

Explicitly, write $S_a$ for its diagonal operator. Given covariance operators $T_a$ on an invariant $L$-module $V_\tau$, the rule $m\otimes v\mapsto S_a(m)\otimes T_a(v)$ is balanced on $\mathcal M\otimes_{\C L}V_\tau$. Since $S_aS_b=S_{ab}$, it transfers exactly the multiplier of $T$. The two ambient characters are fixed by the pinned subgroup: $y$ by its pinning and $\rho$ by the equivariance of the prescribed matching. They are fixed by rational inner conjugation as well. Invertibility and equivariance of the Morita functor give stability of both particular Levi preimages. Combining this transfer with \eqref{e:sameR} gives
\[
           e_\rho(g,f)=e_{\tau_c}(g,f)=e_{\tau_y}(g,f)=e_y(g,f).
\]
For either ambient character $\chi$, we can take $T_g=\pi_\chi(x)T_\gamma$. The field intertwiner commutes with $\pi_\chi(x)$ since $f(x)=x$. Thus $e_\chi(g,f)=e_\chi(\gamma,f)$, even if the corrected graph has larger order than the pinned involution.

It remains to evaluate $e_y$. The pinned regular member paired with $y$ by positive Alvis--Curtis duality has a one-dimensional Whittaker space. Fixing its Whittaker functional gives a genuine extension over $P$. Its Alvis--Curtis dual extends at the level of virtual characters: take the alternating sum of the Harish--Chandra induction--restriction modules, grouping standard parabolics in $P$-orbits, acting on each unipotent-radical invariant space by its stabilizer and inducing over the orbit. Restriction to $X$ gives $\pm y$. The multiplicity spaces of $y$ in genuine summands are projective $P$-modules with inverse multiplier to that of $y$. Their dimensions annihilate that class by taking determinants. Their signed sum is $\pm1$, so the class of $y$ vanishes. Consequently $e_y(\gamma,f)=1$. This proves Theorem~\ref{t:eight}: the scalar is $+1$ for the original graph and field intertwiners; since $P$ is abelian and generated by them, its entire alternating class vanishes. In Sp\"ath's exceptional two-member configuration the prescribed origin is therefore the extendible member.

\begin{corollary}[Reduction to higher rank]\label{c:ten}
The rank-eight calculation and the toral comparison prove the exceptional degree-two comparison through rank eight and in every odd rank. The cases outside these calculations have even rank at least ten. They are treated in Theorem~\ref{t:uniformspin}.
\end{corollary}
\begin{proof}
Combine Theorems~\ref{t:spectrum}, \ref{t:identity} and \ref{t:eight}. For the local obstruction on the pinned field--graph action, restriction to a Sylow subgroup detects its primary part by restriction--corestriction. The exceptional case in question is the $2$-primary one.
\end{proof}
\subsection{The prescribed source obstruction in arbitrary spin rank}\label{s:uniform}
We evaluate the same commutator when the two sign spaces have dimension $2d$ and the reciprocal pairs have arbitrary allowed multiplicities. There are two steps. First remove the unitary unipotent labels without splitting the rational Levi. Then transport an extension between two prescribed characters of a reductive group with a single orthogonal derived factor.

Use the notation of Theorem~\ref{t:spectrum} and write $X=\mathbf X^F$, $C=C_{\mathbf X^*}(s)$. We may assume $n\ge 8$, since the smaller ranks are covered by Theorem~\ref{t:identity}. Put $\mathbf L^*=C_{\mathbf X^*}(Z(C)^\circ)$ and let $\mathbf L$ be its dual Levi. On the sum of the sign spaces the centralizer has no connected central torus: for $d\ge4$ its identity component there is semisimple, and for $d=1$ a simultaneous reflection inverts both sign tori. Off the sign spaces the entire centralizer preserves each eigenspace of the vector lift $t$, by Theorem~\ref{t:spectrum}. Its connected centre is the image of the independent scalar tori on the reciprocal pairs. Taking their centralizer therefore gives
\begin{equation}\label{e:leviuniform}
  \mathbf L_{\rm der}=\mathbf D\times\mathbf S,\qquad
  \mathbf D\text{ of type }D_{2d},\quad
  \mathbf S\text{ of type }\prod_{\{\lambda,\lambda^{-1}\}} A_{m_\lambda-1}.
\end{equation}
Factors of rank zero are omitted. The product on the derived group is direct because $\mathbf X$ is simply connected. Both summands are preserved by the automorphisms used below. Indeed $d=1$ gives $A_1^2$ and $d\ge4$ gives an irreducible $D_{2d}$, whereas the unitary blocks of positive rank have $m_\lambda\ge3$. On each Frobenius cycle in $\mathbf S$ the return is unitary by \eqref{e:rank}. The two orthogonal sign factors of the dual centralizer have the same rational Witt type: their cuspidal rank is $d=a^2$ with sign $(-1)^a$, including the anisotropic planes for $d=1$. Their orthogonal sum is split. Thus for $d\ge4$ we have $D=\mathbf D^F=\Spin_{4d}^+(Q)$, and for $d=1$ its derived type is split $A_1^2$. These assertions concern the groups in the Levi cover, before any quotient by an external vertex component.

Retain the commuting corrected graph and field maps $g=\operatorname{Int}(x)\gamma$ and $f$, with $f(x)=x$, and let $A=\langle g,f\rangle$ as in Section~\ref{s:rank8}. The same construction applies to \eqref{e:leviuniform}: $n\ne4$, the rational series is stable, $C/C^\circ$ has order two and $C=C^\circ C^\Phi$. Hence the full centralizer is in the minimal Levi required in \cite[\S4 and Theorem 5.8]{ruh}. Write $L=\mathbf L^F$ and $\tau_y,\tau_c$ for the actual inverse images by signed induction of the pinned semisimple member $y$ and its prescribed partner $\rho_*$. Both are $A$-stable. Moreover $\tau_y$ extends to $L\rtimes A$. Indeed the commutator for $y$ is one by the Whittaker and Alvis--Curtis calculation, and stays one for $g,f$ since $f(x)=x$. The extended bimodule identifies the commutators on $y$ and $\tau_y$, and an alternating class on the abelian group generated by $g,f$ is determined by this pair.

\begin{lemma}[Removing the unitary labels]\label{l:strip}
Set $\mathbf B=\mathbf L/\mathbf S$, $B=\mathbf B^F$, $U=\mathbf S^F$. There are irreducibles $b_y,b_c$ of $B$ in the same rational Lusztig series and an honest representation $W$ of $L\rtimes A$ such that, on $L$,
\[
       \tau_y=\operatorname{Inf}_B^L b_y,\qquad
       \tau_c=W|_L\otimes\operatorname{Inf}_B^L b_c .
\]
The two $B$-characters are $A$-stable and have the same central character on $Z(\mathbf B)^F$. Their restrictions to $D$ are multiplicity-free and their constituents correspond under the cuspidal matching on $D$. Furthermore $b_y$ extends to $B\rtimes A$.
\end{lemma}
\begin{proof}
Lang's theorem gives $L/U=B$ and the derived group of $\mathbf B$ is $\mathbf D$. On a rational unitary factor of $U$ the parameter projects to the identity in its adjoint dual, because $t$ is scalar on the corresponding eigenspaces. One may also see this on restriction to $\mathbf L_{\rm der}$, an isotypy with dual projection, by \cite[Proposition 4.6]{sftv}. By the derived product matching in \cite[Theorem~6.3 and Proposition~7.1]{AM26}, all constituents of $\tau_c|_U$ are copies of the product $w$ of the unique cuspidal unipotent staircase labels. For $\tau_y$ the product label is $1_U$. The statement includes the empty product.

Let $Y=(\mathbf S_{\rm ad})^F$. The unique adjoint unipotent lift $w_{\rm ad}$ of $w$ restricts irreducibly under $U\to Y$ by unipotent isotypy. It extends over its pinned factor stabilizer: on a unitary return factor the pinned field and graph maps generate a cyclic group, so one rescales a generator intertwiner to its order. Ordinary tensor permutations assemble the equal factors. Equivalently, apply the full adjoint test construction in \cite[Proposition~8.5 and its proof]{AM26}. Conjugation on the adjoint factors pulls this genuine representation back to $L\rtimes A$, giving $W$. In particular $W$ is trivial on $D$ and restricts to $w$ on $U$. The multiplicity space $\Hom_U(W,V_{\tau_c})$ carries the action $l\cdot h=\tau_c(l)h W(l)^{-1}$, trivial on $U$. Evaluation gives the claimed tensor decomposition with $b_c$ irreducible. The analogous assertion for $b_y$ is immediate. This also gives $A$-stability, and an extension of $\tau_y$ factors through $B\rtimes A$ because it already kills $U$.

We next show that $b_y$ and $b_c$ lie in the same rational series of $B$. This will identify their central characters on $Z(\mathbf B)^\Phi$. Consider the central isogeny
\[
  v:\mathbf L\longrightarrow\mathbf B\times\mathbf S_{\rm ad},
       \qquad l\longmapsto(l\bmod\mathbf S,\operatorname{Ad}_{\mathbf S}(l)).
\]
The two characters of $L$ just obtained are the pullbacks of $b_y\boxtimes1$ and $b_c\boxtimes w_{\rm ad}$. Write $t_y,t_c\in\mathbf B^{*\Phi}$ for their respective $B$-parameters. By \cite[Proposition 4.6]{sftv}, $v^*(t_y,1)$ and $v^*(t_c,1)$ are rationally conjugate, since the two pullbacks are in the same fixed $L$-series. The dual isogeny restricts injectively to $\mathbf B^*\times1$: the quotient $\mathbf L\to\mathbf B$ has a connected kernel on compatible maximal tori (a maximal torus of $\mathbf S$), hence the dual inclusion of those tori is injective. Lift a rational conjugator geometrically through $v^*$, writing its first component as $h$. Then $h t_yh^{-1}=t_c$ and $h^{-1}\Phi(h)\in Z(\mathbf B^*)$. This defect belongs to any rational maximal torus of $\mathbf B^*$ containing $t_y$. Lang's theorem on that torus changes $h$ to a rational conjugator with the same effect. Thus $t_y,t_c$ give the same rational series, hence the same series central character. Finally, restricting the two tensor formulas to $D\times U$ identifies the $D$-constituents, with their multiplicities, via the actual derived matching and the multiplicity-free restriction of \cite[Proposition~6.2]{AM26}. The use of Lang's theorem on the torus allows the initial lift of the conjugator to be geometric.
\end{proof}

\begin{lemma}[Transfer on the orthogonal inertia group]\label{l:inertiatransfer}
In the setting of Lemma~\ref{l:strip}, suppose $d\ge4$. Then $b_c$ extends to $B\rtimes A$.
\end{lemma}
\begin{proof}
Choose $\eta$ below $b_y|_D$ and its matched $\theta$ below $b_c|_D$. The dual parameter on $D$ is the projection of the sign-block element, with equal orthogonal eigenspaces of dimension $2d$. It is quasi-isolated: its connected centralizer contains the semisimple full-rank subsystem $D_dD_d$. Its two classical factors are separately rational, of the same cuspidal type. This is the separate equal-factor row with no middle unitary factor in \cite[\S21, Lemma~21.1 and the family table]{AM26}. The rational diagonal group
\[
                 \Delta=\mathbf D_{\rm ad}^F/\operatorname{ad}(D)
                          \simeq C_2^2
\]
acts freely on the diagonal orbit of $\theta$, and likewise on that of $\eta$. Indeed the projective centralizer has the simultaneous reflection and the exchange of the two equal eigenspaces, giving geometric component group of order four. Frobenius fixes this group by its commutator embedding into the centre of the split simply connected group of even rank. The connected cuspidal unipotent label is unique and fixed by these components; the semisimple label is trivial and also fixed. Regular-embedding branching therefore gives four members in each orbit. This freeness is asserted for the whole rational diagonal group of $D$, irrespective of the subgroup realized by $B$.

Choose a transported pinning and prime-field model on $D$ for which $\eta$ is the pinned semisimple member. This is possible by diagonal transitivity of the semisimple orbit, and the matched origin for this pinning is $\theta$. Let
\[
   T=B\rtimes A,\qquad J=I_T(\eta)=I_T(\theta),\qquad I=J\cap B .
\]
The equality follows from equivariance of the matching under the induced rational inner-diagonal and pinned transports. For $j\in J$, its action on $D$ decomposes into a rational inner-diagonal automorphism and a pinned graph--field part $e_j$. The pinned part preserves the rational series and the relevant diagonal orbit: inner-diagonal conjugation fixes the series and acts within each diagonal orbit. Consequently $e_j$ fixes the pinned semisimple member $\eta$ and its matched $\theta$. Freeness then forces the inner-diagonal part to be inner by $D$. In particular
\begin{equation}\label{e:coreinertia}
  \operatorname{Ad}_D(j)=\operatorname{Int}(d_j)e_j\quad(d_j\in D),
             \qquad I=D Z(\mathbf B)^F .
\end{equation}
For the last identity, $B$ acts on $D$ by rational inner-diagonal maps. If $l\in I$ acts by $\operatorname{Int}(d_l)$, then $d_l^{-1}l$ centralizes the derived group. Its algebraic centralizer in $\mathbf B$ is $Z(\mathbf B)$; equivalently its rational adjoint image is trivial. The action of $\mathbf D_{\rm ad}^F$ on $D$ is faithful here. The converse inclusion in $I$ is immediate.

The pinned projection $j\mapsto e_j$ is a homomorphism into the pinned graph--field stabilizer. Its image $E$ is abelian, since $D$ is split of rank $2d\ge8$ with diagram group of order two. Both $\theta$ and $\eta$ extend over $D\rtimes E$: the orbit-size-four case in \cite[\S7.3, proof of Theorem 6.1]{spath} gives extension for each invariant member on a noncyclic Sylow $2$-subgroup; odd Sylow subgroups are cyclic and restriction--corestriction detects the primary obstruction. The result holds for our transported pinning by conjugation. Write $S_\eta(e)$ and $S_\theta(e)$ for genuine pinned operators from these two extensions.

An extension of $b_y$ to $T$ acts on its unique $\eta$-space by a representation $V_y$ of $J$. There are scalars $t_j$ with
\begin{equation}\label{e:scalarswap}
 V_y(j)=t_j\pi_\eta(d_j)S_\eta(e_j),\qquad
 V_c(j):=t_j\pi_\theta(d_j)S_\theta(e_j).
\end{equation}
To verify multiplication put $z_{j,k}=d_j e_j(d_k)d_{jk}^{-1}\in Z(D)$. The factors $\pi_\eta(d_j)S_\eta(e_j)$ acquire the scalar $\omega_\eta(z_{j,k})$. The factors for $\theta$ acquire the same scalar since $\eta,\theta$ lie in the same $D$-series. Thus the same $t_j$ make $V_c$ multiplicative. The same central-character identity removes the ambiguity in $d_j$. On $I$ write $j=dz$ with $z\in Z(\mathbf B)^F$. Taking $d_j=d$ gives $V_c(j)=\omega_{b_y}(z)\pi_\theta(d)$. By Lemma~\ref{l:strip} this is the action on the actual $\theta$-space of $b_c$. Thus equality on $Z(D)$ gives the multiplication law, while equality on $Z(\mathbf B)^F$ identifies the restriction to $I$.

Since $b_y$ is $A$-stable and its $D$-constituents form one $B$-orbit, $T=BJ$. Clifford theory and Mackey restriction now give
\[
       \left.(\Ind_J^T V_c)\right|_B
                 =\Ind_I^B(V_c|_I)=b_c .
\]
This constructs an extension of the prescribed character, even when $A$ permutes the individual constituents on $D$.
\end{proof}

\begin{theorem}[The prescribed exceptional commutator]\label{t:uniformspin}
Under the hypotheses of Theorem~\ref{t:spectrum} with $p>3$, in every rank the prescribed cuspidal source origin satisfies
\[
             e_{\rho_*}(\gamma,F_0)=1.
\]
In particular it extends over the graph--field Sylow group $P$. This includes $d=4$, $r=2$, $m=1$ in rank ten whenever the spectral datum is realized.
\end{theorem}
\begin{proof}
The toral cases are Theorem~\ref{t:identity}. In the remaining cases use Lemma~\ref{l:strip}. For $d\ge4$, Lemma~\ref{l:inertiatransfer} supplies an extension of $b_c$. For $d=1$ the derived factors are of type $A_1$, and the matched cuspidal and semisimple $D$-constituents coincide, as in Theorem~\ref{t:identity}. In this case $b_c=b_y$: both lie over the same derived constituent in the same fixed $B$-series. The lift on the cuspidal side is generic for a Whittaker datum by restriction to the same maximal unipotent subgroup. It is cuspidal since every conjugate derived constituent is cuspidal and rational parabolic radicals lie in the derived group. It is therefore also semisimple by Alvis--Curtis duality. The lift on the semisimple side is semisimple by the same argument. Apply uniqueness of the semisimple lift in the fixed series \cite[Proposition~6.2]{AM26}. Thus $b_c$ extends in this case also, with no restriction on the unitary multiplicities or their return lengths.

Inflate the extension to $L\rtimes A$ and tensor with the genuine $W$ of Lemma~\ref{l:strip}. This extends $\tau_c$. The equivariant bimodule of Section~\ref{s:rank8} gives $e_{\rho_*}(g,f)=1$ on the ambient group, and $f(x)=x$ gives $e_{\rho_*}(\gamma,f)=1$. Restoring a graph part in $F_0$ leaves this alternating commutator unchanged. Since $P$ is abelian on these two generators this proves the assertion.
\end{proof}

\begin{example}[A rank-ten rational factor]\label{ex:rankten}
Over $\F_{25}$ take two split eight-dimensional spaces with eigenvalues $+1,-1$ and the two norm planes for $\lambda,-\lambda^5$ from Example~\ref{ex:small}, with $\lambda$ of order thirteen. The total orthogonal space is split of dimension twenty. The two sign spaces are isometric over $\F_{25}$; on the planes the fifth power exchanges the two reciprocal pairs after negation. The rational conjugacy and determinant correction of Example~\ref{ex:small} apply verbatim, using a reflection on a sign space. Neither lift $t,-t$ has fifth-power-stable spectrum. The same smaller-field criterion places the projective parameter in $\mathfrak C_1$. Its connected centralizer has the two split $D_4$ factors, each with its cuspidal unipotent label, and anisotropic connected centre from the two norm planes. After passage to a connected-centre regular embedding, the added connected central torus contributes the same split rank on both sides of the cuspidality criterion \cite[Lemma 2.7]{malle}. Restriction gives a cuspidal orbit of $\Spin_{20}^{+}(25)$. Here $U=1$, the derived Levi is $\Spin_{16}^{+}(25)$, and the calculation is precisely \eqref{e:coreinertia}--\eqref{e:scalarswap}. This realizes the first orthogonal case on a finite rational factor. Applying that particular datum to a specified vertex requires its rational parameter to descend through the vertex quotient.
\end{example}

\subsection{Combining source obstructions on rational factors}
Let $D=(\mathbf N_{\rm der}^{\rm sc})^F=\prod D_j$. The product $\theta_0=\boxtimes_j\theta_j$ of the transported prescribed members occurs once in $\rho_*|_D$ (pullback along $D\to N$); Proposition~\ref{diag:prop:cuspidal-auxiliary-descent} proves this using the actual rational image and the connected quotient coordinates. Let $S_j=(B_0)_j$, and $k_j\in H^2(S_j,\C^\times)$ be the split-action obstruction on $\theta_j$, pulled back from its actual action image.
\begin{proposition}\label{p:cor}
With one index per $B_0$-orbit of rational factors,
\[
 [\kappa_*]=\prod_{[j]}\Cor_{S_j}^{B_0} k_j.
\]
If $B_0$ is elementary abelian of exponent two, only the individually fixed rational factors contribute. For $B_0=C_2^2$, comparison of the full prescribed cuspidal orbit holds precisely when the number of fixed factors with nontrivial pulled-back class is even.
\end{proposition}
\begin{proof}
Multiplicity-one restriction identifies the scalar intertwining extensions, by restricting the covariance operators to the unique $\theta_0$-submodule. This uses the actual pullback, even if $D\to N$ has proper rational image. For one orbit choose $t_i$ taking $j$ to $i$, and projective intertwiners $U_h$ of multiplier $c_j$ on $S_j$. The tensor operator over $b$ uses ordinary permutation and $U_{h(b,i)}$, with $h(b,i)=t_{bi}^{-1}bt_i$. Its multiplier at $b,c$ is $\prod_i c_j(h(b,ci),h(c,i))$, the cochain formula for corestriction. Distinct orbits multiply. For $B_0$ elementary abelian, every alternating bicharacter on $S_j$ extends to $B_0$ using a vector-space complement. Alternating bicharacters classify the degree-two classes. For a proper $S_j$, corestriction of a restricted class is its even-index power, hence trivial. Finally $H^2(C_2^2,\C^\times)$ has order two. Apply Corollary~\ref{c:reduction}.
\end{proof}

\begin{corollary}[Cuspidal class comparison for the source-pushout target]\label{c:fullcus}
Assume \textup{(F)}, \textup{(C)} and \textup{(P)}, with the cuspidal normalization of \eqref{e:cuspidal-global-data} and $p\geq5$. Use the actual cuspidal orbit-extension and multiplicity-one comparisons proved in Proposition~\ref{diag:prop:cuspidal-auxiliary-descent}. On every prescribed cuspidal orbit,
\[
       [\kappa_*]=1,\qquad
       [c_{\rho_\xi}^{E_x}]=[c_{u_\xi^\#}^{\hH}]
          \quad\text{on the full inertia of every internal label }\xi .
\]
\end{corollary}
\begin{proof}
For each rational factor use the local extension cases recalled before Theorem~\ref{t:spectrum}. For a split spin factor the diagonal-orbit calculation at the start of Section~\ref{sec:cuspidal-obstruction} gives the prescribed member's extension in $\mathfrak C_0$. In $\mathfrak C_1$, Theorem~\ref{t:uniformspin} gives its extension on the noncyclic Sylow group. Primary detection, pullback along the actual action and Proposition~\ref{p:cor} give the first equality. Corollary~\ref{c:reduction} gives the second, including the common internal transgression and source central scalar. These two individual classes can be nontrivial.
\end{proof}

\section{Relative cuspidal extensions and transport}\label{s:relative}
Fix the connected normalization of Section~\ref{s:issues}.
Corollary~\ref{c:fullcus} identifies the two obstruction classes.
Two multiplicative identifications of the intertwining lines can
differ by a character of the common inertia quotient. We choose
these identifications simultaneously by extending the distinguished
cuspidal characters on the simple factors, and then compute the
effect of changing the rational pinning.

\subsection{A choice on simple groups before restriction to a vertex}
For a standard pinned rational simply connected simple return factor $X$, write $E(X)$ for the group of the allowed pinned diagram and field automorphisms acting on its finite group. Return-field rotations are included. Mark a prescribed cuspidal origin $\theta$ and let $E_\theta$ denote its full stabilizer among these transports of the based data. Here and below, transport carries the coefficient and connected test data with the pinning. An isomorphism of vertex data transports the actual rational extension, induces the based dual map and the corresponding map on the common orbit extension, and, in the source-pushout setting of \textup{(P)}, acts on $Q_s$ by the map induced from the source. Rational conjugacies of the semisimple representative and of $v$ are allowed. 

\begin{lemma}[Extension on the full pinned factor stabilizer]\label{l:fullanchor}
For every standard rational simply connected simple return factor $X$ in characteristic $p\geq5$, the prescribed cuspidal origin $\theta$ has an ordinary extension to $X\rtimes E_\theta$.
\end{lemma}
\begin{proof}
Apply the extension results to the full stabilizer of this marked character. On split type $A$ the fixed Whittaker line gives the extension. On split $E_6$ use Proposition~\ref{prop:patch-E6-fixed-extension}; twisted standard type $A$ and $E_6$ have cyclic pinned field--graph image. The other cyclic cases are immediate over $\C$. For split spin, restriction to a noncyclic Sylow $2$-subgroup reduces to a vector graph and field pair, up to based diagram transport. Use the established nonexceptional cases and Theorem~\ref{t:uniformspin} on the very same prescribed origin. For split $D_4$, a Sylow $2$-subgroup of the diagram image is carried to the vector involution, and \cite[Lemma 6.2]{spath} gives extendibility on every odd Sylow subgroup of the stabilizer, including the triality--field case. Indeed a Sylow subgroup of the stabilizer is the intersection with a suitable Sylow subgroup of the full group of pinned automorphisms. Restriction--corestriction in $H^2(E_\theta,\C^\times)$ detects each primary part; it applies also when $E_\theta$ itself is nonabelian. For the other split types $B,C,E_7,E_8,F_4,G_2$, the pinned field image is cyclic. The twisted types ${}^2A,{}^2D,{}^2E_6,{}^3D_4$ have cyclic pinned field--graph image on their rational groups. The exceptional Suzuki, Ree and exceptional graph cases occur only in characteristics two and three and are outside the present range. This proves the claim on the factor before restriction to any vertex subgroup.
\end{proof}

\paragraph{A global external normalization $\mathcal D_{\rm ext}$.}
Fix once a standard finite based model per rational simple pinned isomorphism type and a total order of the elements of $X\rtimes E(X)$ on that model. These are ordinary finite test lists shared by every vertex. Compare character values by the lexicographic order on their real and imaginary parts in the fixed complex realization. The model includes the fixed connected data being transported, so $E(X)$ here acts on its allowed character markings. In each orbit choose the representative with least character row on $X$. If a transported full-stabilizer source extension has already been prescribed on this orbit, use it, in particular the Whittaker extension where prescribed. Otherwise take the least row among the extensions of this representative to $X\rtimes E_\theta$, restricting the fixed test list to this subgroup. Lemma~\ref{l:fullanchor} makes this a finite nonempty set; distinct irreducible characters have distinct rows. Equivalently one may fix a single extension class per such orbit. The order supplies an explicit convention independent of vertices, their inertia subgroups, and induction paths. Choosing the global lists is additional normalization data.

Transport the chosen class to all other representatives and based realizations. Two transports to the same marked factor differ by $e\in E_\theta$. On $X\rtimes E_\theta$ the discrepancy is conjugation by $(1,e)$ and therefore fixes every extension character of that group. This proves independence from the transport, including loops acting nontrivially on a smaller vertex inertia group. In a realized representation an extension class specifies the complement operators uniquely: two identifications on the underlying irreducible $X$-space differ by a scalar. In particular, the operators obtained on two subgroups agree on their intersection.

\begin{theorem}[Simultaneous relative cuspidal normalization]\label{t:relativeglobal}
Assume \textup{(F)}, \textup{(C)} and \textup{(P)}, and fix $\mathcal D_{\rm ext}$ and the transported target tests $\cT$. These data and the pinning determine a multiplicative relative identification of the actual scalar Clifford extensions on every cuspidal label inertia for $\widehat H_{x,s}$. It commutes with the based transports just specified, with restriction of component subgroups, and with descent through the actual derived covering group. In particular, the relative transport class at the origin vanishes for this transport groupoid.
\end{theorem}
\begin{proof}
Proposition~\ref{diag:prop:cuspidal-auxiliary-descent} constructs the
actual common orbit extension and its genuine source and target systems
from the fixed simple-factor extensions and the connected quotient
coordinates. In particular it proves the rational descent used here.
For one orbit of rational factors, choose based identifications $t_j$
with a representative. On position $j$, the factor operator for $b$ is
the chosen operator at $t_{bj}^{-1}bt_j$, followed by the ordinary
permutation. The identity
\[
 (t_{bcj}^{-1}b t_{cj})(t_{cj}^{-1}c t_j)
       =t_{bcj}^{-1}bc t_j
\]
proves multiplication. Restriction to the unique prescribed occurrence
space identifies the resulting intertwining lines with those on the
actual rational quotient, preserving multiplication and all based
transports. The target is the pullback of the full adjoint test
representation to the actual inertia group, as in
Proposition~\ref{p:target}.

In the notation of Subsection~\ref{diag:sec:embedding}, condition
\textup{(P)} permits $p_b=r_b$ and $y_b=1$. Consequently
\eqref{diag:eq:cocycle} gives $a_s^{-1}=\beta_s$, and
\eqref{diag:eq:Hhat} identifies its tautological sector with
\eqref{e:push}. The source and target constructions of
Propositions~\ref{diag:prop:source-equivalence}
and~\ref{diag:prop:target-equivalence} use the same actual projective
multiplicity module. They therefore give the required multiplicative
identification on every internal label inertia, including the common
internal transgression. The choice laws of
Subsection~\ref{diag:sec:choices} identify the operators themselves under
auxiliary refinements and section changes.

All constructions use fixed full-stabilizer extensions before
restriction to vertex subgroups. They commute with the stipulated
transports and subgroup restrictions, and Clifford induction has its
usual Mackey decomposition. These fixed references make the relative
transport class at the origin trivial.
\end{proof}

\begin{example}[The two external signs in rank ten]
In Example~\ref{ex:rankten} the full standard graph--field group is $\langle\gamma,F_5\rangle=C_2^2$. Both generators fix the prescribed member. Its four extensions are distinguished by the two independent signs on these generators. For example, order the cosets as $X,X\gamma,XF_5,X\gamma F_5$. On each of the two middle cosets take the first nonzero character value in the fixed order on $X$. Such a value exists: for a unitary realization $\pi_\theta$ and a unitary implementing operator $T$, matrix-coefficient orthogonality gives $|X|^{-1}\sum_{x\in X}|\operatorname{tr}(\pi_\theta(x)T)|^2=1$. The least-row prescription chooses the lexicographically smaller of $z$ and $-z$ at each of the two entries. The operator on the last coset is then determined by multiplication. Thus the calculation $e_\theta(\gamma,F_5)=1$ and the choice of the two signs enter at distinct steps.
\end{example}

\paragraph{Dependence on the extensions of the simple factors.}
Write $C_0=\operatorname{im}(B_0\to\operatorname{Aut}_{\rm pin}(\mathbf N))$
for the effective pinned action on the given cuspidal orbit.

With the action on the ineffective kernel fixed, other relative identifications on one orbit differ by $\widehat C_0$. For a transport stabilizer $\mathcal A$ its invariant identifications, now nonempty, form a torsor under $(\widehat C_0)^{\mathcal A}$. If a full source factor choice is twisted by $\delta\in\widehat{E_\theta}$, the corresponding source twist on $C_0$ is the product, over the factor orbits using that choice, of
\[
          b\longmapsto\prod_{j\text{ in the orbit}}
                    \delta(t_{bj}^{-1}b t_j).
\]
Here automorphisms inside $\delta$ are read on the representative factor. With the target fixed the relative identification changes by the inverse character; restriction gives its effect at each label. There is no additional scalar from central gluing.

If additional source operators are prescribed only on subgroups $P_i\le E_\theta$, compare those prescribed extensions with the restrictions of one full extension. Write $\epsilon_i$ for the required twisting characters. A full choice realizes all the prescriptions precisely when
\begin{equation}\label{e:externalprescr}
    \prod_i\epsilon_i(p_i)=1\quad\text{whenever }p_i\in P_i
           \text{ and }\prod_i p_i=1\text{ in }E_\theta^{\rm ab}.
\end{equation}
Indeed the proposed character on the direct sum of the $P_i^{\rm ab}$ must descend to its image in $E_\theta^{\rm ab}$. Every character of that subgroup extends to the finite abelian group, by divisibility of $\C^\times$. When the restriction condition holds, the least compatible character row therefore determines a full extension. For example, characters of $S_3$ of degree one are trivial on its $C_3$ subgroup, so a pure-triality prescription cannot in general be adjusted by twisting on $S_3$. The target normalization $\cT$ includes the pure-triality test. If a Brauer, GGGR or cohomological construction prescribes a source operator on a subgroup, its scalar must agree with that of the restricted extension. The criterion above tests this agreement.

\subsection{Which choices change the pairing of irreducibles?}
Fix a connected pair $\rho,u$. The relative extension data
$\mathcal D_{\rm ext}$ determine an identification of intertwining
lines, but two such identifications can give the same pairing of
irreducible representations. We first describe the twists that
preserve the pairing. We then give a multiplicity-one criterion
under which a virtual representation of the two inertia groups
over their common quotient determines the identification itself.

\begin{proposition}[Dependence of the irreducible correspondence]\label{p:visibletwist}
Let $B$ be the abelian inertia quotient of a matched connected label, and let $c$ be the common multiplier in the convention of \eqref{e:classes}. Put
\[
 R_c=\{r\in B : c(r,b)c(b,r)^{-1}=1\text{ for every }b\in B\}.
\]
Two multiplicative relative identifications differing by $\nu\in\widehat B$ induce the same bijection of the irreducibles above this orbit precisely when $\nu|_{R_c}=1$. In particular a nondegenerate commutator pairing gives a unique bijection on the irreducibles above that orbit. When $[c]=1$, every nontrivial relative twist changes the bijection.
\end{proposition}
\begin{proof}
Write $T_b$ for the standard units of the inverse twisted group algebra $\C^{c^{-1}}[B]$. Its centre has basis $T_r$ for $r\in R_c$, by commuting a linear combination with every $T_b$. Changing the identification acts on these basis elements by $\nu(r)$ or its inverse according to the direction of comparison. A finite twisted group algebra over $\C$ is semisimple, so its simple modules are distinguished by their central characters. Every $T_r$ is invertible and hence has nonzero scalar on each simple module. Thus a twist trivial on $R_c$ fixes all simple modules, and a twist nontrivial there fixes none. Clifford induction is a bijection from these simple labels to the irreducibles over the specified connected orbit.
\end{proof}
For twists coming from the global factor choices one first takes the product of the factor characters described above, then inflates and restricts to $B$ and to $R_c$. Only the image of this map acts on the packet. For example, a common nondegenerate multiplier on $C_2^2$ gives the $M_2(\C)$ fibre of Example~\ref{ex:scalar-defect} and has $R_c=1$. Its unique simple label on each side is already paired without choosing an external extension. Normalizing the intertwining lines themselves is a stronger requirement.

\begin{proposition}[A test on the matched pair]\label{p:pairedtest}
Let $S,T$ be the actual source and enriched target inertia groups of a matched label, with common quotient $B$ and kernels $N_S,N_T$, respectively. Write $\rho$ and $v$ for the representations of these kernels (thus $v=u\boxtimes\iota_s$ on the enriched side). Form
\[
 P=S\times_B T,\qquad K_0=N_S\times N_T,\qquad W=\rho^\vee\boxtimes v.
\]
Multiplicative identifications of the two scalar Clifford extensions over $B$, preserving the central scalars, are equivalent to extension classes of $W$ to $P$. Suppose we are given a virtual $P$-module $D$, compatible with transport, such that
\[
   \langle D|_{K_0},W\rangle=\varepsilon\in\{1,-1\}.
\]
Then $D$ determines the relative identification without a choice in $\mathcal D_{\rm ext}$. This rule commutes with transport and with subgroup restrictions over which the same test is restricted.
\end{proposition}
\begin{proof}
For $(s,t)\in P$ choose a source intertwiner $A_s$ and take $A_t'$ in the corresponding target class over $t$ under the identification. On $W=\Hom(V_\rho,V_v)$ the operator is $f\mapsto A_t'f A_s^{-1}$. Common rescaling cancels, the group law follows by multiplication of the two classes, and on $K_0$ the prescribed action is recovered. Conversely, the covariance line of $(s,t)$ on $W$ is the tensor product of the dual source line and the target line. An extension supplies a nonzero element of this line, or equivalently an isomorphism between the lines; the representation law gives multiplicativity and the restriction to $K_0$ gives descent to the scalar Clifford extensions. Equivalence of extensions does not change the result, since $W$ is irreducible on $K_0$.

In the cuspidal setting of Corollary~\ref{c:fullcus}, equality of the two Clifford classes gives an extension $W_0$ of $W$ to $P$. Choose any such extension. The virtual multiplicity space $M=\Hom_{K_0}(W_0,\varepsilon D)$ is an honest virtual $B$-representation of rank one, using conjugation on the Hom space. Its virtual determinant is a character of $B$. Select
\[
                        W_D=W_0\otimes\det M .
\]
Twisting $W_0$ by $\nu$ twists $M$ by $\nu^{-1}$ and its determinant by $\nu^{-1}$ since its virtual rank is one. Thus $W_D$ is independent of $W_0$. Restrictions to inverse images of subgroups of $B$ keep $K_0$ and the signed rank, and commute with the determinant. This is the relative form of the signed multiplicity-one determinant in \cite[Proposition~8.2]{AM26}.
\end{proof}

\paragraph{Comparing prescribed extensions.}
Let a finite group $B$ act on $Q$, and let
$\widetilde\theta_1,\widetilde\theta_2$ be ordinary extensions of
an irreducible $Q$-representation $\theta$ to $Q\rtimes B$.
Identify their restrictions on the same space $V_\theta$.
Schur's lemma gives scalars $\nu(b)$ such that
\[
 \widetilde\theta_2(b)=\nu(b)\widetilde\theta_1(b).
\]
Their group laws make $\nu$ a character of $B$, and the extension
classes agree precisely when $\nu=1$. To test this, suppose that
$Q_0\leq Q$ is $B$-stable and that a $B$-stable irreducible
$\psi$ of $Q_0$ has a prescribed ordinary extension
$\widetilde\psi$ to $Q_0\rtimes B$. If
\[
 \dim\Hom_{Q_0}(V_\psi,V_\theta)=1,
\]
the two actions on this line are
$f\mapsto\widetilde\theta_i(b)f\widetilde\psi(b)^{-1}$.
They differ by $\nu(b)$, so equality of their prescribed actions
forces $\nu=1$. The same conclusion holds for a common nonzero
line in $V_\theta$ preserved by both extensions with identical
operator actions. Thus a specified one-dimensional test can identify
a geometric extension with the one prescribed by
$\mathcal D_{\rm ext}$; its existence is a separate condition from
extendibility.

For the rank-eight pair of Section~\ref{s:rank8}, the adjoint unipotent tests normalize both unitary factors. Indeed, $\mathrm{SU}_3(Q)$ maps isomorphically on rational points to its adjoint form here since $\gcd(3,Q+1)=1$. Use the test extension of its label $(2,1)$ on both copies and the ordinary flip. To isolate the scalar ambiguity in signed induction, work with the corrected group $\langle g,f\rangle$. The two Levi preimages are $\tau_y=1_U\boxtimes\lambda$ and $\tau_c=W_U\boxtimes\lambda$, where $W_U=w\boxtimes w$. Tensoring by the normalized $W_U$ relates their extensions. Transport an extension of the semisimple endpoint backwards on the $\tau_y$ summand of the Morita equivalence, apply this tensor operation, and transport forwards on the $\tau_c$ summand.

A scalar character multiplying the bimodule action on both summands cancels in this composite. More precisely, changing the two actions by characters $\delta_y,\delta_c$ changes the resulting corrected-group extension by $\delta_c\delta_y^{-1}$. The backward functor contributes the inverse of the first character and the forward functor contributes the second. In the ordinary semisimple series these are distinct stable simple bimodule summands. Multiplying the action on just one by a character still defines an abstract equivariant bimodule for the corrected action. Thus equivariance and the underlying signed-induction map alone do not fix the ratio. A geometric choice would therefore have to fix the relative action on the two summands and descend from the corrected lifts to the pinned generators. It is open whether the rank-eight pair admits a pinned test as in Proposition~\ref{p:pairedtest}. The correspondence constructed here uses the full-stabilizer extensions fixed in $\mathcal D_{\rm ext}$. Proposition~\ref{p:visibletwist} describes exactly which changes of these extensions affect the pairing at a vertex.

\subsection{Change of pinning with the source representation fixed}
A change of pinning can be compared in two ways. Transport of the
whole pinned datum carries the source character along with it.
Here we fix $E_x$ and its representation and vary only the pinning.
Since the two admissible pinnings can give different extensions
$Q_s$, we compare them on their fibre product over $B_s$.

Let $\cP_0,\cP_1$ be admissible on the same component group in question. Identify their dual based root data and corresponding $s$, so the ordinary centralizer $H$ is identified. Use the standing equivariant regular embedding $N\subset Y=\widetilde{\mathbf N}^F$ with connected centre, taking the model for the second pinning by transport of the first. The element of $\mathbf N_{\rm ad}^F$ taking $\cP_0$ to $\cP_1$ has a lift $t\in Y$ by Lang's theorem. For $b\in B_s$ choose normalized pinning-preserving rational sections $r_b^i$ in $E_x$. Write $\sigma_b$ for the first action, also on $Y$, so the transported action on $Y$ is $\sigma_b^1=\operatorname{Int}(t)\sigma_b\operatorname{Int}(t)^{-1}$. Set
\begin{equation}\label{e:pinningcochain}
  n_b=r_b^1(r_b^0)^{-1}\in N,\quad
  k_b=t\sigma_b(t)^{-1}\in Y,\quad c_b=n_b k_b^{-1}\in Z(\widetilde{\mathbf N})^F .
\end{equation}
Indeed $n_b$ and $k_b$ implement the same inner correction on $\mathbf N$, by uniqueness of the based representative of the component action for $\cP_1$. A regular embedding has the same derived group, so its algebraic centralizer of $\mathbf N$ is its centre.

Write $Q_i$ for the scalar group of \eqref{e:push} for $\cP_i$, $q_b^i$ for the image of $r_b^i$, $\beta_i$ for its scalar cocycle, and $\widehat H_i=H\times_{B_s}Q_i$. For $h=(m,b)\in H$, let $\eta_h\in(Y/N)^\vee$ be the character attached by the regular-embedding pairing to the rational central defect
\[
 \widetilde m\,{}^b\widetilde s\,\widetilde m^{-1}\widetilde s^{-1}
\]
for a rational lift $\widetilde s$ and any rational lift $\widetilde m$. Thus $\eta_{hh'}=\eta_h\,{}^b\eta_{h'}$, where $ {}^b\eta=\eta\circ\sigma_b^{-1}$. Let $\widetilde\omega$ be the central character of the series of $\widetilde s$ on $Y$. With the sign convention of Section~\ref{s:targets}, for $z\in Z(\widetilde{\mathbf N})^F$,
\begin{equation}\label{e:centralcov}
     \eta_h(\sigma_b(z))\,\widetilde\omega(\sigma_b(z))=\widetilde\omega(z).
\end{equation}
This is equality of the central characters of the transported series and the corresponding central twist. On a $v$-transporter it follows from the covariance equation for $\Pi$. For all of $H$ one can use the unique semisimple character in the connected-centre series: it transports under $b$ to its twist by $\eta_h$.

\begin{theorem}[The external pinning-change character]\label{t:pinningline}
On $\mathcal H_{10}=\widehat H_1\times_H\widehat H_0$ there is a character given, in the above sections, by
\begin{align}
  h_{10}(h)&=\eta_h(\sigma_b(t))\,\widetilde\omega(c_b),\label{e:h10}\\
  \Theta_{10}(h,z_1 q_b^1,z_0 q_b^0)
       &=z_1 z_0^{-1} h_{10}(h),\qquad z_i\in Z_s .\label{e:theta10}
\end{align}
It is independent of the two sections, of $t$ above the given adjoint element and of the lift of $s$ in the chosen regular embedding. For the normalized cuspidal correspondence of Theorem~\ref{t:relativeglobal}, write $\mathcal J_i(\pi)$ for the target of a fixed source irreducible above the cuspidal orbit. With projections $p_i:\mathcal H_{10}\to\widehat H_i$,
\begin{equation}\label{e:pinningpacket}
              p_1^*\mathcal J_1(\pi)
                \simeq \Theta_{10}\otimes p_0^*\mathcal J_0(\pi).
\end{equation}
On $H_0$ the character is the prescribed change-of-pinning twist. On a triple fibre product the characters for successive changes multiply to the character for their composite.
\end{theorem}
\begin{proof}
Since $k_b\sigma_b(k_{b'})=k_{bb'}$, the actual section law gives
\[
   \beta_1(b,b')/\beta_0(b,b')
       =\widetilde\omega\big(c_b\sigma_b(c_{b'})c_{bb'}^{-1}\big).
\]
For $h,h'$ above $b,b'$, the $\eta$ part of $h_{10}(h)h_{10}(h')/h_{10}(hh')$ is $\eta_h(\sigma_b(k_{b'}))$. Since $n_{b'}\in N$ and $n_{b'}=c_{b'}k_{b'}$, this is $\eta_h(\sigma_b(c_{b'}))^{-1}$. Equation~\eqref{e:centralcov} gives
\[
       h_{10}(h)h_{10}(h')/h_{10}(hh')
                =\beta_1(b,b')/\beta_0(b,b').
\]
This proves multiplicativity of \eqref{e:theta10}, even if the scalar classes differ on $B_s$. A section change $r_b^i\mapsto a_b^i r_b^i$ multiplies $h_{10}$ by $\omega_s(a_b^1)/\omega_s(a_b^0)$ and $z_1/z_0$ by its inverse. Replacing $t$ by $zt$ with $z$ rational central changes \eqref{e:h10} by one by \eqref{e:centralcov}. Changing $\widetilde s$ by a central lift character $\mu\in(Y/N)^\vee$ replaces $\widetilde\omega$ by $\widetilde\omega\mu|_{Z(Y)}$ and $\eta_h$ by $\eta_h\,{}^b\mu/\mu$. The changes cancel since $c_b=n_b\sigma_b(t)t^{-1}$. For $h\in H_0$, $h_{10}(h)=\eta_h(t)$; this is $\alpha_+(t)(h)=\chi_{t,s}^{-1}(h)$ in the conventions of Sections~\ref{sec:introduction} and~\ref{s:targets}.

For the packet identity work on the actual orbit transporter $J$, writing $e=(\eta_h,b)\in E_\Pi=J/K$. In a model of the regular-embedding representation $\Pi$ over the orbit, let $S_e^0$ denote the operators in Theorem~\ref{t:relativeglobal}. Their covariance equation is
\[
 S_e^0\Pi(y)(S_e^0)^{-1}=\eta_h(\sigma_b(y))\Pi(\sigma_b(y))
 \qquad(y\in Y).
\]
Transport by $\operatorname{Int}(t)$ carries the distinguished subspace for $\cP_0$ to that for $\cP_1$. On the split actions this is a based isomorphism. The normalized restriction on that subspace and uniqueness on $\Pi$ therefore give
\[
    S_e^1=\Pi(t)S_e^0\Pi(t)^{-1}
         =\eta_h(\sigma_b(t))^{-1}\Pi(k_b)S_e^0 .
\]
Here $E_\Pi$ is identified pointwise in the two descriptions, since inner conjugation acts trivially on $Y/N$ and preserves the isomorphism class of $\Pi$. Keep the same actual source module $V$ on the orbit and $a\in\Hom_N(\Pi,V)$. In the common-orbit equivalence its two multiplicity operators are
\[
    L_i(e)a=V(r_b^i)\,a\,(S_e^i)^{-1}.
\]
The map $L_0(e)a$ intertwines $N$. Substituting $r_b^1=n_b r_b^0$ and the formula for $S_e^1$ gives $L_1(e)=h_{10}(h)L_0(e)$, using $n_bk_b^{-1}=c_b$. On the target, the fixed test on $J$ is identical under the based dual identification. The tautological central actions contribute $z_1/z_0$, proving \eqref{e:pinningpacket} before Clifford induction. Inflation along the surjective projections commutes with induction from their inverse-image subgroups and tensoring by $\Theta_{10}$ commutes with induction. This proves the formula on the full packet, also when the source is first taken on its series or orbit inertia. It uses genuine source representations even when the multiplicity modules are projective.

For a third pinning choose compatible lifts with $t_{20}=t_{21}t_{10}$. The two ratios of multiplicity operators telescope. Directly, $n_{20,b}=n_{21,b}n_{10,b}$ and $k_{20,b}=k_{21,b}k_{10,b}$ with the middle action transported, so $c_{20,b}=c_{21,b}c_{10,b}$. Conjugating the middle action does not affect evaluation by a character of $Y/N$. This proves $\Theta_{21}\Theta_{10}=\Theta_{20}$ after pullback to the triple product on all of $H$. In particular a closed sequence of these changes gives the identity after identifying the initial and final target coordinates.
\end{proof}

For a rational inner change $t\in N$ one can use $r_b^1=t r_b^0t^{-1}$. Then $c_b=1$ and $\eta_h(\sigma_b(t))=1$, so the formula gives the natural identification in those sections. For an adjoint change the cochain $h_{10}$ on $H$ has coboundary the inflated ratio of the two scalar cocycles on $B_s$. The central coordinates in \eqref{e:theta10} supply precisely the factor required for an ordinary character. The formula compares admissible rational pinnings on the common components without assuming adjoint conjugation lifts to an automorphism of the actual disconnected source.

\section{Cuspidal correspondence for arbitrary rational component actions}
\label{diag:sec:setup}
Let $k=\mathbb F_q$ have characteristic $p\geq5$, let $\mathbf N$
be connected reductive over $k$, and consider a finite extension
\begin{equation}\label{diag:eq:E}
 1\longrightarrow N=\mathbf N(k)\longrightarrow E
 \longrightarrow\Omega\longrightarrow1,
\end{equation}
with $\Omega$ abelian. Assume that conjugation on $N$ is induced by an
action of $E$ on $\mathbf N$ by $k$-algebraic automorphisms, restricting
to $\operatorname{Int}(n)$ for $n\in N$. The vertex extension of
Section~\ref{s:issues} is obtained by taking
\[
 E=E_x=G(F)_x/G(F)_{x,0+},\qquad
 N=G(F)_{x,0}/G(F)_{x,0+},
\]
where $G$ is tamely ramified and the enlarged-building point $x$
projects to a reduced vertex. The compact enlarged-point stabilizer is
used in this formula.

An irreducible representation of $E$ is cuspidal over $N$ if its
restriction contains a cuspidal constituent. Fix a rational pinning
$\cP$ of $\mathbf N$. To treat components whose representatives
move $\cP$, we enlarge $N$ by a regular embedding and compare
the resulting pinned action with the given action of $E$.

Fix the connected cuspidal normalization $\mathcal D$ of
\cite[Corollary~9.2]{AM26} and
the relative cuspidal extension data $\mathcal D_{\rm ext}$ of
Section~\ref{s:relative}, and write
\[
 \mathcal D_{\cusp}=(\mathcal D,\mathcal D_{\rm ext}).
\]
The connected source origins and their quotient coordinates are those
of \cite[Theorem~4.1 and Proposition~7.1]{AM26}; the target tests
and inverse diagonal pairing are those of
\cite[Proposition~8.5 and Theorem~9.1]{AM26}. The full pinned
simple-factor extensions are furnished by Lemma~\ref{l:fullanchor}.
Restriction under an isotypy is taken on its actual rational image,
using \cite[Theorem~4.12]{Klu21}.

Let $M=\mathbf M(k)$ be the connected finite dual, and fix a semisimple
element $s\in M$. Relative to $\cP$,
removing the inner-diagonal part of each component gives a pinned
action $\sigma$ with covariant dual action $\tau$. Set
\[
 \begin{gathered}
 B_s=\Stab_\Omega([s]_M),\qquad E_s=E\times_\Omega B_s,\qquad
 H=C_{M\rtimes\Omega}(s),\\
 H_0=C_M(s),\qquad K=C_{\mathbf M}(s)^\circ(k),\qquad
 \Gamma_s=H/K .
 \end{gathered}
\]
Thus $H/H_0=B_s$. Write
\[
 \cE_{\cusp}(N,s)=\cE(N,s)\cap\Irr_{\cusp}(N),\qquad
 \mathcal U_s^{\cusp}=J^N_{s,\cP}(\cE_{\cusp}(N,s)).
\]
The latter set retains the ambient cuspidality condition: a unipotent
character of a semisimple centralizer belongs to it exactly when its
connected Jordan preimage is cuspidal.

\begin{theorem}[Cuspidal correspondence for arbitrary component actions]
\label{diag:thm:main}
Fix the connected cuspidal normalization and the full-stabilizer
extension data specified above. For every extension \eqref{diag:eq:E}
there is an explicit finite central enhancement
\[
 1\longrightarrow\mu_s\longrightarrow
 \widehat H^{\mathrm{diag}}_{E,s,\cP}\longrightarrow H
 \longrightarrow1
\]
whose inverse image of $H_0$ is $H_0\times\mu_s$. In the sector of
the tautological character $\iota_s:\mu_s\hookrightarrow\C^\times$
there is a normalized bijection
\begin{equation}\label{diag:eq:main}
 \Irr(E_s\mid\cE_{\cusp}(N,s))
 \xrightarrow{\;\sim\;}
 \Irr\bigl(\widehat H^{\mathrm{diag}}_{E,s,\cP}
          \mid\mathcal U_s^{\cusp}\boxtimes\iota_s\bigr).
\end{equation}
It pairs a connected constituent $\rho$ with
$J^N_{s,\cP}(\rho)\boxtimes\iota_s$ and transports the actual simple
projective multiplicity module.

The comparison respects component-subgroup restriction and induction,
their Mackey decompositions, component-character twists, and transport
of the based finite data with the fixed normalization. The explicit
sector identifications of Subsection~\ref{diag:sec:choices} make it
independent of sections, rational semisimple lifts, auxiliary regular
embeddings and $z$-extensions. Its change under an arbitrary rational
pinning is given by Proposition~\ref{diag:prop:pinning}. Induction
from $E_s$ to $E$ assembles the $\Omega$-orbit of the rational series.

If $E$ admits rational pinned representatives, the correspondence
agrees with the source-pushout correspondence of
Theorem~\ref{t:relativeglobal}, after enlargement of the scalar group
in its tautological sector when necessary.
\end{theorem}

For the vertex extension write
\[
 \widehat H^{\mathrm{diag}}_{x,s,\cP}
       :=\widehat H^{\mathrm{diag}}_{E_x,s,\cP};
 \qquad E_s=E_{x,s}.
\]
The scalar extension is pulled back from $\Gamma_s$, so it includes
mixed terms between the internal components $H_0/K$ and the external
components $B_s$. We construct the extension in
Subsection~\ref{diag:sec:cocycle} and then identify its cocycle
in the action on multiplicity spaces in
Subsection~\ref{diag:sec:equivalence}. The independence statement
concerns the auxiliary embeddings and coverings used in this
construction. It does not assert functoriality under arbitrary
central isotypies.

\subsection{A regular embedding for the actual extension}\label{diag:sec:embedding}
The $E$-action on $Z(\mathbf N)$ factors through $\Omega$. Choose an embedding
$j_0:Z(\mathbf N)\hookrightarrow\mathbf T_0$ into a $k$-torus, by dualizing
a surjection from a permutation lattice onto its character module.
In $\mathbf T=\prod_{d\in\Omega}\mathbf T_0$ use
\[
 j(z)_d=j_0(dz),\qquad (b\cdot t)_d=t_{db}.
\]
This is equivariant, including when the centre is nonsmooth. Set
\begin{equation}\label{diag:eq:reg}
 \mathbf Y=(\mathbf N\times\mathbf T)/
 \{(z,j(z)^{-1}):z\in Z(\mathbf N)\},\qquad Y=\mathbf Y(k).
\end{equation}
Its centre is connected and its derived group agrees with that of $\mathbf N$.
The $E$-action extends; for $n\in N$ it is conjugation. Thus
\[
 \widetilde E=(Y\rtimes E)/\{(n^{-1},n):n\in N\}
\]
contains $Y$ and $E$, with $\widetilde E=YE$, $Y\cap E=N$, and
$\widetilde E/Y=\Omega$.

Every component in $\widetilde E$ has a representative preserving the
induced pinning: the correcting rational adjoint element lifts to $Y$
by Lang's theorem for $Z(\mathbf Y)$. Choose such representatives $p_b$ with
$p_1=1$, and denote their conjugations by $\sigma_b$. Then
\begin{equation}\label{diag:eq:z}
 p_bp_c=z_{b,c}p_{bc},\quad z_{b,c}\in Z:=Z(\mathbf Y)(k),\qquad
 z_{b,c}z_{bc,d}=\sigma_b(z_{c,d})z_{b,cd}.
\end{equation}
The $\sigma_b$ form a genuine action. Choose an actual section $r_b$
in $E$ and write
\begin{equation}\label{diag:eq:y}
 r_b=y_bp_b,\qquad y_b\in Y,\qquad y_1=1.
\end{equation}
Its multiplication defect is
\begin{equation}\label{diag:eq:n}
 n_{b,c}=r_br_cr_{bc}^{-1}
 =y_b\sigma_b(y_c)z_{b,c}y_{bc}^{-1}\in N.
\end{equation}
No centrality of $y_b$ or $n_{b,c}$ is assumed.
Set $X=(Y/N)^\vee$, with
\[
 {}^b\eta=\eta\circ\sigma_b^{-1},\qquad
 (\eta,b)(\nu,c)=(\eta\,{}^b\nu,bc).
\]

\subsection{Cuspidal descent for the auxiliary pinned action}
\label{diag:sec:anchor}
The following proposition derives the auxiliary comparison from the
full-stabilizer extensions on rational simple factors and the connected
source-coordinate formula.

\begin{proposition}[Cuspidal auxiliary descent for a pinned action]
\label{diag:prop:cuspidal-auxiliary-descent}
Let $\mathbf N$ be a connected reductive group over $k=\mathbb F_q$,
$p\geq5$, and let a finite group $B$ act by $k$-rational algebraic
automorphisms preserving a rational pinning $\mathcal P$. Put
$N=\mathbf N(k)$. Use the cuspidal coordinates and target tests of
\cite[Propositions~7.1 and~8.5, Theorem~9.1]{AM26}, together with
the fixed extensions of the prescribed cuspidal origins
to their full pinned simple-factor stabilizers. These are the full-stabilizer extensions of Lemma~\ref{l:fullanchor},
with the relative normalization fixed in Section~\ref{s:relative}.

The following statements hold.
\begin{enumerate}
\item An equivariant regular embedding
$\mathbf N\hookrightarrow\mathbf Y$ with connected centre exists.
Writing $Y=\mathbf Y(k)$ and $D=(Y/N)^\vee$, let
$\Pi\in\operatorname{Irr}(Y)$ have cuspidal restriction to $N$, let
$B_0\leq B$ be the full stabilizer of its constituent orbit, and put
\[
 E_\Pi=\{(\eta,b)\in D\rtimes B_0:
       \Pi\circ\sigma_b^{-1}\simeq\Pi\otimes\eta\},\qquad
 A=E_\Pi\cap D.
\]
There is a prescribed genuine system $S_e$ on $V_\Pi$ satisfying
\[
 S_{(\eta,b)}\Pi(y)S_{(\eta,b)}^{-1}
    =\eta(\sigma_b(y))\Pi(\sigma_b(y)),\qquad S_eS_f=S_{ef}.
\]
The $A$-fixed constituent is the prescribed connected cuspidal
origin $\rho_*$, and the $A$-eigenspaces are precisely the
irreducible $N$-constituents of $\Pi$.

\item Let $\mathbf Y^*\twoheadrightarrow\mathbf N^*$ be the dual
central quotient, $s\in\mathbf N^*(k)$, and
$\widetilde s\in\mathbf Y^*(k)$ a lift giving the series of $\Pi$.
Put $M=\mathbf N^*(k)$,
$K=C_{\mathbf N^*}(s)^\circ(k)$,
$H_0=C_M(s)$, and $H=C_{M\rtimes B}(s)$, using the dual pinned
action and restricting to the orbit stabilizer when necessary.
Let $v\in\operatorname{Uch}(K)$ be the connected-centre Jordan
label of $\Pi$, after the central-isogeny identification, and put
$J=I_H(v)$, $I=I_{H_0}(v)$. There is an actual isomorphism
\[
 J/K\simeq E_\Pi,\qquad I/K\simeq A,
\]
including the extension laws. The fixed target tests give a genuine
extension $V_v$ of $v$ to $J$ whose restriction to $I$ is the
prescribed internal extension.

\item The source system in (1), the target system in (2), and the
inverse diagonal coordinate of connected Jordan decomposition give
a multiplicative comparison on each cuspidal label inertia for the
\emph{pinned split} action. These constructions are compatible with
restriction of $B$, based transport, and refinements of the auxiliary
central coverings. All restrictions along a covering are taken
on its image on rational points.
\end{enumerate}
\end{proposition}

\begin{proof}
We construct the equivariant embedding first. A multiplicity-one
constituent then fixes the scalars of the source operators. We then identify the group indexing these
operators with the quotient $J/K$ of the stabilizer on the dual side.

\emph{Regular embeddings.}
Choose a $k$-embedding $Z(\mathbf N)\hookrightarrow\mathbf T_0$
into a torus. Take the product of its $B$-translates to obtain a
$B$-equivariant embedding into a $k$-torus $\mathbf T$. Then
\[
 \mathbf Y=(\mathbf N\times\mathbf T)/
       \{(z,j(z)^{-1}):z\in Z(\mathbf N)\}
\]
has connected centre, the same derived group, and the required
action. This group-scheme construction also handles a nonsmooth
centre. Lang's theorem makes
$Y\twoheadrightarrow\mathbf N_{\rm ad}(k)$ surjective.

\emph{The prescribed source origin on the actual derived image.}
Let $\mathbf N_{\rm sc}\to\mathbf N_{\rm der}$ be the simply
connected covering and set
$Q=\operatorname{im}(\mathbf N_{\rm sc}(k)\to N)$.
This is a $B$-stable normal subgroup of $Y$. Restriction to $Q$
is multiplicity-free by the rational isotypy theorem
\cite[Theorem~4.12]{Klu21}, applied to
$\mathbf N_{\rm sc}\to\mathbf Y$.
Its constituents are cuspidal: the relevant rational parabolic
unipotent radicals lie in the derived group and are identified under
the covering, so a nonzero proper-parabolic invariant subspace would
contradict cuspidality upstairs.
Since $Y$ surjects onto the rational adjoint group, the constituents
on the simply connected covering form a full product of diagonal
orbits on the rational simple return factors. Twists in $D$ are
trivial on $Q$, so this product is $B_0$-stable.

Choose the prescribed origin on each marked factor orbit. Covariance
of the connected matching makes their product $\theta_0$
$B_0$-fixed. The fixed full-stabilizer factor extensions, followed
by ordinary tensor permutations, extend $\theta_0$ to
$\mathbf N_{\rm sc}(k)\rtimes B_0$. Its kernel contains the
kernel of $\mathbf N_{\rm sc}(k)\to Q$, because $\theta_0$ is
an occurring constituent; hence the extension descends to
$Q\rtimes B_0$. Write $R_b$ for these operators.

We check that this is the prescribed origin downstairs. For a
group $\mathbf L$ with simply connected derived group
$\mathbf L_{\rm der}$, the source-coordinate formula
\cite[Proposition~7.1]{AM26} gives
\[
 c_L(\rho)=c_{L_{\rm der}}(\theta)\pmod{H_DA_0},
 \quad H_D=\operatorname{ad}(L)/
                   \operatorname{ad}(L_{\rm der}(k)),
\]
where $A_0$ stabilizes the chosen derived origin. Thus the
zero-coordinate character restricts to the \emph{actual}
$H_D$-orbit containing $\theta_0$. Clifford theory and
multiplicity-freeness show that $\theta_0$ occurs there once.

For general $\mathbf N$, we construct a $B$-equivariant
$z$-extension by taking the fibre product of the $B$-translates
of a $z$-extension. Starting with
$f_0:\mathbf L_0\to\mathbf N$ with connected central torus
kernel, set
\[
 \mathbf L=\{(n,(\ell_b)_{b\in B}):
                f_0(\ell_b)=\sigma_b(n)\text{ for all }b\},
\]
with $c(n,(\ell_b))=(\sigma_c(n),(\ell_{bc}))$.
Its kernel is a product of tori. Projection to $\mathbf L_0$
is a central surjection with torus kernel, so the derived group
of $\mathbf L$ is simply connected. Lift the pinning. Lang's
theorem gives $L\twoheadrightarrow N$, and the zero-coordinate
calculation applies to the inflated character. The simply connected
derived group and its rational image are canonically the same as
those used to define $Q$. This proves that the distinguished
$\rho_*$ is precisely the constituent containing $\theta_0$.

\emph{Multiplication on the full self-twist extension.}
For $e=(\eta,b)\in E_\Pi$, every covariance operator for the
first formula in (1) preserves the unique $\theta_0$-subspace.
Its restriction is nonzero and can be uniquely rescaled to $R_b$.
Call this operator $S_e$. Both $S_eS_f$ and $S_{ef}$ have the same
covariance. Their ratio is scalar by Schur's lemma, and it is one
on the $\theta_0$-space. Hence $S_eS_f=S_{ef}$.
For $a\in A$, $S_a$ is the identity on that space. The usual
dimension calculation
\[
 \dim\operatorname{End}_N(V_\Pi)
   =\sum_{\eta\in D}\dim\operatorname{Hom}_Y
                         (\Pi,\Pi\otimes\eta)=|A|
\]
and the distinct conjugation eigencharacters of the $S_a$ identify
$\mathbb C[A]$ with $\operatorname{End}_N(V_\Pi)$.
Its eigenspaces are the multiplicity-free constituents; the
trivial eigenspace is $\rho_*$ by the preceding paragraph.
This proves (1). If $\mathbf N$ is a torus, then $Q=1$ and
$\Pi$ is one-dimensional. In this case the normalization gives
$R_b=S_e=1$.

\emph{The actual target extension.}
Write $\mathbf Z=\ker(\mathbf Y^*\to\mathbf N^*)$.
It is a connected central torus, and finite-torus duality
identifies $\mathbf Z(k)$ with $D$. Lang's theorem supplies
$\widetilde s$ and rational lifts $\widetilde g$ of every
$g\in M$. For $h=(g,b)\in H$ define
\[
 z_s(h)=\widetilde g\,\tau_b(\widetilde s)
               \widetilde g^{-1}\widetilde s^{-1}\in\mathbf Z(k).
\]
The lift is immaterial and
$z_s(hh')=z_s(h)\tau_b(z_s(h'))$. Thus
$h\mapsto(\eta_{z_s(h)},b)$ is a homomorphism.
Its kernel is $K$: the connected centralizer of $\widetilde s$
maps onto $C_{\mathbf N^*}(s)^\circ$ with connected kernel
$\mathbf Z$, and Lang's theorem makes this surjective on
rational points.

Connected-centre Jordan decomposition is equivariant for the
pinned action and for central parameter twists. Consequently
$h$ fixes $v$ exactly when $(\eta_{z_s(h)},b)$ fixes $\Pi$ in
the twist-and-component sense. Conversely, such a self-twist
identity of $\Pi$ forces rational conjugacy of
$\tau_b(\widetilde s)$ and $z\widetilde s$; its rational
conjugator supplies the required $h$. The homomorphism above therefore induces an isomorphism
$J/K\simeq E_\Pi$. In particular, it identifies the extension laws
on the two sides, as in
Lemma~\ref{lem:patch-actual-twist-identification} for the auxiliary
action constructed here.

The actual-inertia construction of
\cite[Proposition~8.5]{AM26} gives the target extension by pulling back the genuine
representation of the full automorphism stabilizer of the adjoint
unipotent label. Apply that same representation to the conjugation
map from $J$. Its restriction to $I$ is the prescribed test
extension, so (2) follows without a centralizer complement.

\emph{Comparison and refinement.}
For a section of $E_\Pi\to B_0$ with defect $d(b,c)\in A$,
the source constituent of $A$-coordinate $\chi$ has multiplier
$\chi(d(b,c))$. Connected cuspidal torsor assembly
\cite[Theorem~9.1]{AM26} uses the inverse coordinate on the target, so the corresponding
target multiplier is
$(\chi^{-1}(d(b,c)))^{-1}=\chi(d(b,c))$.
The common representation of $E_\Pi$ therefore supplies the
multiplicative comparison for the split pinned action.
For the extension $E$, the section defect $n_{b,c}$ enters the
calculation in Lemma~\ref{diag:lem:actual}.

All source normalizations were restrictions of the same full
factor extensions. Restriction of $B$ restricts these operators;
factor permutations use ordinary tensor permutations. For two
$z$-extensions, the fibre product has the same pinned simply
connected derived group. Rational surjectivity identifies the
actual adjoint images, and the quotient-coordinate formula
therefore identifies the same distinguished constituent. The
restriction of an intertwining line to that multiplicity-one
constituent is an isomorphism preserving multiplication and is
independent of the scalar of its embedding. Hence both refinements
give the same prescribed source operators. Target tests commute
with the same transports by their full-stabilizer construction.
Regular-embedding central defects commute with refinement by
their displayed formula; changing a covering character by a
quotient character gives the corresponding central-parameter
transport. This proves the stated compatibility after the
canonical identifications of the auxiliary models.
\end{proof}

\subsection{A parameter-defined cocycle on all components}\label{diag:sec:cocycle}
Write $\pi:\mathbf Y^*\to\mathbf M$ for the dual regular embedding and
$\mathbf T^*=\ker\pi$. This is a connected central torus.
Choose a rational semisimple lift $\widetilde s$ of $s$.
For $h=(g,b)\in H$, choose a rational lift $\widetilde g$ and put
\begin{equation}\label{diag:eq:gamma}
 t_s(h)=\widetilde g\,\tau_b(\widetilde s)
       \widetilde g^{-1}\widetilde s^{-1},\qquad
 \eta_h=\eta_{t_s(h)},\qquad
 \gamma_s(h)=(\eta_h,b).
\end{equation}
Finite-torus duality identifies $\mathbf T^*(k)$ with $X$.
The convention is that multiplication of the parameter by $t$ tensors
the source representation by $\eta_t$.
Proposition~\ref{diag:prop:cuspidal-auxiliary-descent} proves that
$\gamma_s$ is a homomorphism with
kernel $K$, identifying $\Gamma_s$ with its image in $X\rtimes\Omega$.

Let $\omega=\omega_{\widetilde s}$ be the common central character on
$Z$ of the rational Lusztig series upstairs. The relation
\eqref{diag:eq:gamma} implies
\begin{equation}\label{diag:eq:central}
 \eta_h(\sigma_b(z))\,\omega(\sigma_b(z))=\omega(z)
                      \qquad(z\in Z).
\end{equation}
Indeed $\tau_b(\widetilde s)$ and $t_s(h)\widetilde s$ are rationally
conjugate; central-character compatibility with automorphisms and twists
gives this equality. Thus \eqref{diag:eq:central} holds on the entire rational series.

Define
\begin{equation}\label{diag:eq:cocycle}
 a_s(h,h')=
 \frac{\eta_h(\sigma_b(y_c))}{\omega(z_{b,c})},
                  \qquad h\mapsto b,\quad h'\mapsto c.
\end{equation}
It factors through $\Gamma_s$ in both variables.

\begin{proposition}\label{diag:prop:cocycle}
The function $a_s$ is a normalized finite-valued $2$-cocycle.
It is trivial on $H_0\times H_0$ and whenever one argument lies in $K$.
\end{proposition}
\begin{proof}
For three elements with component images $b,c,d$, use the multiplication
of $\eta_h$ and \eqref{diag:eq:z}. The ratio of the two cocycle sides is
\[
 \eta_h\!\left(\sigma_b(y_c\sigma_c(y_d)y_{cd}^{-1})\right)
 \frac{\omega(z_{c,d})}{\omega(\sigma_b(z_{c,d}))}.
\]
By \eqref{diag:eq:n}, the first character evaluates
$\sigma_b(z_{c,d})^{-1}$ modulo $N$. Equation \eqref{diag:eq:central}
makes the ratio one. The normalization and triviality statements follow
from $y_1=z_{b,1}=z_{1,b}=1$ and $\gamma_s(K)=1$.
All character values in \eqref{diag:eq:cocycle} have finite order.
\end{proof}

Choose a finite cyclic $\mu_s\subset\C^\times$ containing these values.
Define
\begin{equation}\label{diag:eq:Hhat}
 \widehat H^{\mathrm{diag}}_{E,s,\cP}=\mu_s\times_{a_s^{-1}}H,\qquad
 (z,h)(z',h')=(zz'a_s(h,h')^{-1},hh').
\end{equation}
Equivalently it is $H\times_{\Gamma_s}\widehat\Gamma_s$ for
$\widehat\Gamma_s=\mu_s\times_{a_s^{-1}}\Gamma_s$.
The relevant sector has tautological central character.
The preimage of $H_0$ is $H_0\times\mu_s$ and $K$ embeds normally.
The formula for $a_s$ depends only on $s$, the finite-torus
characters and the chosen lifts. The same central extension
therefore serves every cuspidal constituent in the series.

\subsection{The actual multiplicity module}\label{diag:sec:equivalence}
Fix a cuspidal $\Pi\in\Irr(Y)$ and its connected unipotent label $v$.
Write
\[
 \Gamma=\{(\eta,b)\in X\rtimes B_0:
       \Pi\circ\sigma_b^{-1}\simeq\Pi\otimes\eta\},\qquad
 A=\Gamma\cap X,
\]
where $B_0$ is the stabilizer of the constituent packet of $\Pi|_N$.
Proposition~\ref{diag:prop:cuspidal-auxiliary-descent} gives genuine operators
\[
 S_eS_f=S_{ef},\qquad
 S_{(\eta,b)}\Pi(y)S_{(\eta,b)}^{-1}
       =\eta(\sigma_b(y))\Pi(\sigma_b(y)).
\]
Put $T_a=S_{(a,1)}$ and let $W_\chi$ be its eigenspace of coordinate
$\chi\in A^\vee$. These are the actual $N$-constituents and the origin
has coordinate $1$. Define
\begin{equation}\label{diag:eq:U}
 U_e=\Pi(y_b)S_e.
\end{equation}
This implements conjugation by the actual $r_b$ on $N$.

\begin{lemma}[Actual multiplication]\label{diag:lem:actual}
On $\Gamma=J/K$, where $J=I_H(v)$, let $a$ denote the restriction of
$a_s$. Then
\begin{equation}\label{diag:eq:Uproduct}
 U_eU_f=a(e,f)\Pi(n_{b,c})U_{ef}.
\end{equation}
\end{lemma}
\begin{proof}
The covariance of $S_e$ and \eqref{diag:eq:n} give
\[
 \begin{split}
 U_eU_f
 &=\eta(\sigma_b(y_c))\Pi(y_b\sigma_b(y_c))S_{ef}\\
 &=\eta(\sigma_b(y_c))\omega(z_{b,c})^{-1}
       \Pi(n_{b,c})\Pi(y_{bc})S_{ef}.
 \end{split}
\]
\end{proof}

\begin{proposition}[Source equivalence]\label{diag:prop:source-equivalence}
Let $E_0$ be the preimage of $B_0$ in $E_s$.
Its representations whose $N$-constituents occur in $\Pi|_N$ form a
category equivalent to the $a^{-1}$-projective $\Gamma$-representations.
The functor on an actual $E_0$-representation $V$ is
\begin{equation}\label{diag:eq:Hom}
 \mathcal M_V=\Hom_N(V_\Pi,V),\qquad
 L_e(f)=V(r_b)fU_e^{-1},\qquad
 L_eL_f=a(e,f)^{-1}L_{ef}.
\end{equation}
\end{proposition}
\begin{proof}
Covariance makes $L_e(f)$ an $N$-map.
Multiplication gives $a(e,f)^{-1}$ from \eqref{diag:eq:Uproduct};
the two $n_{b,c}$ operators cancel by $N$-equivariance of the Hom map.

Conversely, for an $a^{-1}$-projective module $\mathcal M$, set
\begin{equation}\label{diag:eq:inverse}
 V=(V_\Pi\otimes\mathcal M)^A,
       \qquad a\in A\text{ acting as }T_a\otimes L_a .
\end{equation}
Let $N$ act on the first factor, and let $r_b$ act as $U_e\otimes L_e$
for any $e\in\Gamma$ over $b$. The mixed commutator scalars on the two
factors are inverse, so this preserves the $A$-invariants.
For $e'=ae$, the identities
\[
 U_aU_e=a(a,e)U_{ae},\qquad
 L_aL_e=a(a,e)^{-1}L_{ae}
\]
show that the tensor operator changes only by $T_a\otimes L_a$.
It is thus independent of $e$. The opposite multipliers cancel in
\eqref{diag:eq:Uproduct}, giving exactly the original relation
$r_br_c=n_{b,c}r_{bc}$. These operators define an $E_0$-representation.

Evaluation from \eqref{diag:eq:inverse} with
$\mathcal M=\Hom_N(V_\Pi,V)$ to $V$ is an isomorphism on each
multiplicity-free $N$-summand of $V_\Pi$. The same decomposition gives
the inverse isomorphism for projective modules.
\end{proof}

Let $I=I_{H_0}(v)$ and let $\widetilde v$ be the prescribed ordinary
extension of $v$ to $J=I_H(v)$. Proposition~\ref{diag:prop:cuspidal-auxiliary-descent} identifies
$J/K=\Gamma$ and $I/K=A$, including their group laws.

\begin{proposition}[Target equivalence]\label{diag:prop:target-equivalence}
The same projective module $\mathcal M$ gives an ordinary representation
of the preimage $\widehat J$ in \eqref{diag:eq:Hhat}, by
\begin{equation}\label{diag:eq:targetrep}
 (z,j)\longmapsto z\bigl(\widetilde v(j)
                    \otimes L_{\gamma_s(j)}\bigr).
\end{equation}
Induction to $\widehat H^{\mathrm{diag}}_{E,s,\cP}$ gives the target equivalence
over the $H$-orbit of $v$. Simple modules yield individual irreducibles,
and the comparison lies over the prescribed connected Jordan map.
\end{proposition}
\begin{proof}
The projective multiplier of $L$ is exactly the scalar in the group
law \eqref{diag:eq:Hhat}; $\widetilde v$ is ordinary. Thus the displayed
formula is an ordinary representation, and Clifford theory supplies
the equivalence over the orbit of $v$.

On the source constituent $W_\chi$, the internal coordinate of
$\Hom_N(V_\Pi,V)$ is $\xi=\chi^{-1}$, since $L_a(f)=fT_a^{-1}$.
On the target, restriction to $I$ gives $\widetilde v|_I\otimes\xi$.
Its induction to $H_0$ is exactly the inverse-coordinate cuspidal
assembly of the connected theorem. Both anchors are the prescribed
ones, so the label is $J^N_{s,\cP}(\rho)$.
Restriction to $W_\chi$ identifies the $\xi=\chi^{-1}$ eigenspace
of $\mathcal M_V$ with $\Hom_N(W_\chi,V)$. The target multiplicity
space over $u_\xi$ is this same eigenspace, with the same actual
stabilizer action. Thus the orbit assembly retains the individual
inducing multiplicity module.
\end{proof}

\begin{proof}[Proof of Theorem~\ref{diag:thm:main}]
For each orbit of the connected unipotent labels $v$, the two
propositions and Clifford induction from $E_0$ to $E_s$ pair every
irreducible once. Connected regular-embedding descent identifies
the corresponding orbits of diagonal source packets.
Restrict to those whose connected preimages are cuspidal.
The connected theorem identifies that locus, and the actions match
through the same projective module. Induction from the series
stabilizer passes from $E_s$ to $E$.

Restriction to component subgroups restricts the same operators, and
induction uses the same Mackey indices. Component-character twists
tensor the same module. The explicit choice and transport laws are
proved in Subsection~\ref{diag:sec:choices}.
\end{proof}

\subsubsection{The mixed term and the individual inertia}
For $a\in A$ and $e$ over $b$,
\[
 U_eT_aU_e^{-1}=({}^ba)(y_b)^{-1}T_{{}^ba}.
\]
Thus on source coordinates one has
\begin{equation}\label{diag:eq:affine}
 b\star\chi=\operatorname{ev}_{y_b}\,{}^b\chi,
             \qquad \operatorname{ev}_{y_b}(a)=a(y_b).
\end{equation}
The target coordinate $\xi=\chi^{-1}$ has the inverse translation.
This is the rational diagonal-character correction.

Let $B$ stabilize a coordinate under \eqref{diag:eq:affine}, choose
$e_b\in\Gamma$ above $b$, and set $d_{b,c}=e_be_ce_{bc}^{-1}\in A$.
In the convention $T_bT_c=c_\rho(b,c)\rho(n_{b,c})T_{bc}$, the
actual multiplier on $W_\chi$ is
\begin{equation}\label{diag:eq:single}
 c_\rho(b,c)=a(e_b,e_c)a(d_{b,c},e_{bc})^{-1}\chi(d_{b,c}).
\end{equation}
This follows from
$U_{d_{b,c}}U_{e_{bc}}=a(d_{b,c},e_{bc})U_{d_{b,c}e_{bc}}$.
In particular, the factor $a(d_{b,c},e_{bc})^{-1}$ arises when
the product of the two section lifts is written as $d_{b,c}e_{bc}$.
It is trivial for a cocycle inflated from $B_s$, but can contribute
for an inner-diagonal action. The multiplicity algebra has multiplier
$c_\rho^{-1}$.

\subsection{Choice laws and auxiliary independence}\label{diag:sec:choices}
Write $\delta q(h,h')=q(h)q(h')/q(hh')$.
If $a'_s=(\delta q)a_s$, the explicit target isomorphism is
\begin{equation}\label{diag:eq:gauge}
 \mu_s\times_{a_s^{-1}}H\longrightarrow
 \mu'_s\times_{(a'_s)^{-1}}H,\qquad
 (z,h)\longmapsto(q(h)z,h),
\end{equation}
after a common finite enlargement of the scalar groups. Enlargement
does not change the tautological sector: the same twisted group
algebra describes it.

\begin{proposition}[Section and semisimple-lift changes]\label{diag:prop:choices}
The following choice laws hold.
\begin{enumerate}[label=\textup{(\alph*)}]
\item Replacing $r_b$ by $m_br_b$, $m_b\in N$, leaves $a_s$ unchanged.
One has $U'_e=\Pi(m_b)U_e$ and the operators on $\mathcal M_V$ are unchanged.
\item Replacing $p_b$ by $t_bp_b$, $t_b\in Z$, gives
\[
 y'_b=y_bt_b^{-1},\quad
 z'_{b,c}=t_b\sigma_b(t_c)z_{b,c}t_{bc}^{-1},\quad
 a'_s=(\delta q)a_s,\qquad q(h)=\omega(t_b)^{-1}.
\]
The operator $U_e$ changes by the same scalar $q(h)$.
\item Replacing $\widetilde s$ by $t\widetilde s$,
$t\in\mathbf T^*(k)$, gives
\[
 \eta'_h=({}^b\eta_t)\eta_t^{-1}\eta_h,\qquad
 a'_s=(\delta q)a_s,\qquad q(h)=\eta_t(y_b).
\]
The upstairs representation becomes $\Pi\otimes\eta_t$, with the
same restriction to $N$, and its $U_e$ changes by $q(h)$.
\end{enumerate}
\end{proposition}
\begin{proof}
Part (a) uses triviality of $\eta_h$ on $N$.
For (b), the ratio of the cocycles is
\[
 \eta_h(\sigma_b(t_c))^{-1}
 \omega(t_b)^{-1}\omega(\sigma_b(t_c))^{-1}\omega(t_{bc}),
\]
which equals the asserted coboundary by \eqref{diag:eq:central}.
For (c), use $\omega'=\omega\,\eta_t|_Z$. The ratio is
\[
 \frac{\eta_t(y_c)}
 {\eta_t(\sigma_b(y_c))\eta_t(z_{b,c})}
 =\frac{\eta_t(y_b)\eta_t(y_c)}{\eta_t(y_{bc})},
\]
where the equality uses $\eta_t(n_{b,c})=1$.
The formulas for $U_e$ follow from its definition.
The cochains thus specify the intertwining operators and the
induced identifications of simple modules.
\end{proof}

\begin{proposition}[An arbitrary change of rational pinning]
\label{diag:prop:pinning}
For $\cP'=\operatorname{Int}(t)\cP$, take $t\in Y$ lifting the rational adjoint change
and choose
\[
 p'_b=tp_bt^{-1},\qquad
 y'_b=y_b\sigma_b(t)t^{-1},\qquad z'_{b,c}=z_{b,c}.
\]
After based identification of the dual groups, set
\begin{equation}\label{diag:eq:pinning}
 q_t(h)=\eta_h(\sigma_b(t))^{-1}.
\end{equation}
Then $a'_s=(\delta q_t)a_s$, and \eqref{diag:eq:gauge} identifies the
correspondences with the actual source representation fixed.
On $H_0$ it recovers the inverse of the forward diagonal character
in the connected pinning-change law.
\end{proposition}
\begin{proof}
The transported source anchor is $S'_e=\Pi(t)S_e\Pi(t)^{-1}$, so
\[
 U'_e=\Pi(y_b\sigma_b(t))S_e\Pi(t)^{-1}
     =\eta_h(\sigma_b(t))^{-1}U_e.
\]
Substitution into \eqref{diag:eq:cocycle} gives the coboundary.
On $A$, one has $T'_a=a(t)^{-1}T_a$; a fixed source constituent
therefore has $\chi'=\operatorname{ev}_t^{-1}\chi$ and target
coordinate $\xi'=\operatorname{ev}_t\xi$.
Forward source conjugation has the opposite target translation.
This gives the change-of-pinning law with the source character fixed.
The conjugation by $t$ takes place in $Y$, so the argument also
applies when the adjoint change of pinning does not act on $E$.
\end{proof}

\subsubsection{Regular embeddings and covering refinements}
Two equivariant embeddings $Z(\mathbf N)\hookrightarrow\mathbf T_i$
admit the common torus
\[
 \mathbf T=(\mathbf T_1\times\mathbf T_2)/
       \{(j_1(z),j_2(z)^{-1}):z\in Z(\mathbf N)\}.
\]
It contains both $\mathbf T_i$ with their copies of $Z(\mathbf N)$ identified.
The resulting regular embedding receives both $\mathbf Y_i$ and their enlarged
extensions over $E$.

Choose one rational semisimple lift in the common dual group, project to
both models, and compare with the initially chosen lifts by
Proposition~\ref{diag:prop:choices}(c). The pinning sections in the common
enlarged group differ by central elements, so part (b) applies.
Finite-torus duality and the central characters restrict compatibly,
identifying \eqref{diag:eq:cocycle} in the common model.

To compare the source constituents, consider a regular
inclusion $\mathbf Y_i\hookrightarrow\mathbf Y$ with both centres
connected. Lang's theorem gives
\[
                         Y=Y_iZ(\mathbf Y)(k).
\]
The multiplication map has connected kernel $Z(\mathbf Y_i)$.
An irreducible of $Y$ thus restricts irreducibly to $Y_i$, with the
extra centre acting by scalars. The same $N$-space and prescribed
origin space identify the normalized $S_e$ by uniqueness.
The full-adjoint target tests are also the same.

For $z$-extensions, their fibre product identifies the pinned simply
connected derived groups. The actual quotient-coordinate formula
identifies the same distinguished constituent, and restriction of an
intertwining line to its unique occurrence space preserves multiplication.
This proves independence of the auxiliary coverings, including
when a covering has proper image on rational points.

\subsection{Pinned actions and a diagonal test case}\label{diag:sec:recovery}
When $E$ admits rational pinned representatives, take $p_b=r_b$.
Then $y_b=1$ and $z_{b,c}\in Z(\mathbf N)(k)$, so
\[
 a_s(h,h')^{-1}=\omega_s(z_{b,c}).
\]
The enhancement is pulled back from $B_s$ and identifies with
$H\times_{B_s}Q_s$ of \eqref{e:push}, up to enlargement of the
scalar roots in their tautological sector.

\begin{example}[The exceptional pair of $\SL_2(\mathbb F_7)$]
Let $N=\SL_2(7)$ and $E=N\rtimes\langle g\rangle$, where $g$ has
order two and acts by $D=\operatorname{diag}(-1,1)\in\GL_2(7)$.
Take $Y=\GL_2(7)$ and $p_g=D^{-1}g$. Then
$\sigma_g=1$, $y_g=D$ and $z_{g,g}=1$.
The element $g$ induces the nontrivial diagonal automorphism of $N$.

For the nonsplit involution $s\in\operatorname{PGL}_2(7)$, the internal component group
is $H_0/K=C_2$. Its nontrivial self-twist is
$\eta=\operatorname{Legendre}\circ\det$, with $\eta(D)=-1$.
On the internal-external component group $C_2\times C_2$,
\[
 a((\eta,1),(1,g))=-1,\qquad
 a((1,g),(\eta,1))=1.
\]
The component lifts therefore anticommute in the tautological sector.
Its twisted group algebra is $M_2(\C)$ and has one simple module,
whose internal restriction contains both signs.
This matches the single source irreducible over the exceptional cuspidal
pair, interchanged by $g$. The pure diagram action would fix both
internal labels. The mixed term records both the component orbit and the multiplicity.
\end{example}

\section{Cuspidal inducing data and enhanced Langlands parameters}
\label{sec:cuspidal-langlands-interface}

Let $G$ be a tamely ramified connected reductive group over a
non-archimedean local field $F$ with residue characteristic $p\geq5$.
Let $x$ be a point of the enlarged building whose image $[x]$ in the
reduced building is a vertex, and put
\[
 K_x=G(F)_x,\qquad K_x^0=G(F)_{x,0},\qquad
 K_x^+=G(F)_{x,0+},\qquad
 E_x=K_x/K_x^+,\qquad N_x=K_x^0/K_x^+.
\]
An irreducible $\varrho$ of $E_x$ lying above a cuspidal character
$\rho$ of $N_x$ gives, by inflation, the finite part of a depth-zero
supercuspidal inducing datum. Let $s$ index the rational series of $\rho$. Taking the
$\mathcal E(N_x,s)$-part of $\varrho|_{E_{x,s}}$ gives its
Clifford correspondent for the series stabilizer.
Theorem~\ref{diag:thm:main} sends this correspondent to an irreducible in the tautological sector of
$\widehat H^{\mathrm{diag}}_{x,s,\cP}$, retaining both
$J^{N_x}_{s,\cP}(\rho)$ and its actual simple multiplicity
module. In particular, the action on this module includes the
inner-diagonal contribution in \eqref{diag:eq:single}.

The stabilizer $G(F)_{[x]}$ of the reduced vertex is compact
modulo the centre and can properly contain
$K_x$. A full supercuspidal inducing datum also records the
representation of the appropriate compact-mod-centre stabilizer and
its central character. These additional choices enter the standard
depth-zero compact-induction construction
\cite{MoyPrasadDepthZero}. The finite correspondence identifies the
compact quotient data; the central and unramified information is
retained in the local construction.

\subsection{The comparison required by an enhanced parameter}

Suppose that a rigid cuspidal enhanced depth-zero parameter has been
reduced to toral data and an essentially unipotent auxiliary datum.
Applying an essentially unipotent correspondence produces auxiliary
inducing data with their own inertia groups and multiplicity modules.
For the disconnected groups in his setting, Fujii constructs an
isomorphism between the relevant group-side and parameter-side
intertwining algebras \cite[\S5, Corollary~5.10]{FujiiEUC}.
To compose this construction with Theorem~\ref{diag:thm:main}, the
auxiliary finite datum must be identified with the enhanced target
attached to the ambient pair $(x,s)$.

The comparison can be made at the level of the two intertwining
algebras. First match the unipotent character and its rational
component orbit, together with the character supplied by the toral
part of the parameter. The question is then whether the operators
on the auxiliary multiplicity space satisfy the multiplication law
prescribed by the central extension at $(x,s)$.

More precisely, put $u=J^{N_x}_{s,\cP}(\rho)$ and
$U=u\boxtimes\iota_s$ on $H_0\times\mu_s$. Theorem~\ref{diag:thm:main}
identifies the inertia quotient of $U$ in
$\widehat H^{\mathrm{diag}}_{x,s,\cP}$ with
$B=I_{E_{x,s}}(\rho)/N_x$. A matched auxiliary seed must retain
the internal coordinate of $u$ as well as the same quotient $B$.
Use the same Hom convention for the two multiplicity algebras, and write
\begin{equation}\label{eq:llc-interface-algebras}
 \mathcal A_{\mathrm{diag}}
       =\bigoplus_{b\in B}\mathcal L_b^{\mathrm{diag}},
 \qquad
 \mathcal A_{\mathrm{aux}}
       =\bigoplus_{b\in B}\mathcal L_b^{\mathrm{aux}}.
\end{equation}
Each homogeneous space is one-dimensional, and its nonzero elements
are invertible. The multiplication on
$\mathcal A_{\mathrm{diag}}$ is the one attached to the individual
connected seed. In particular, in the convention of
\eqref{diag:eq:single}, its multiplier is $c_\rho^{-1}$.
Thus the choice of the individual constituent enters twice,
through its inertia quotient $B$ and through the value of its
internal character on the section defect in \eqref{diag:eq:single}.

\begin{proposition}[Transport of the auxiliary multiplicity module]
\label{prop:llc-multiplicity-interface}
Suppose that the auxiliary construction supplies the matched seed,
the specified central character, and a simple
$\mathcal A_{\mathrm{aux}}$-module $M_{\mathrm{aux}}$.
A degree-preserving algebra isomorphism
\[
 \Theta:\mathcal A_{\mathrm{diag}}
                 \xrightarrow{\sim}\mathcal A_{\mathrm{aux}}
\]
determines an individual finite cuspidal inducing representation
over the corresponding ambient connected orbit. It is obtained by
transporting $M_{\mathrm{aux}}$ along $\Theta$ and applying the
inverse correspondence of Theorem~\ref{diag:thm:main}.

In homogeneous bases with multiplication cocycles
$c_{\mathrm{diag}}$ and $c_{\mathrm{aux}}$, such an isomorphism
exists precisely when their classes in $H^2(B,\mathbb C^\times)$
coincide. It is specified by a cochain $f:B\to\mathbb C^\times$
satisfying
\begin{equation}\label{eq:llc-interface-cochain}
 \frac{f(b)f(c)}{f(bc)}
       =\frac{c_{\mathrm{diag}}(b,c)}
              {c_{\mathrm{aux}}(b,c)}.
\end{equation}
Two such comparisons differ by a character of $B$.
\end{proposition}
\begin{proof}
Choose homogeneous basis elements $T_b^{\mathrm{diag}}$ and
$T_b^{\mathrm{aux}}$. A degree-preserving isomorphism has the form
$T_b^{\mathrm{diag}}\mapsto f(b)T_b^{\mathrm{aux}}$.
Preservation of products is exactly
\eqref{eq:llc-interface-cochain}. The ratio of two solutions is a
character. Restriction of scalars along $\Theta$ carries
$M_{\mathrm{aux}}$ to a simple
$\mathcal A_{\mathrm{diag}}$-module. The finite Clifford
correspondence reconstructs the irreducible over the matched seed
orbit, and Theorem~\ref{diag:thm:main} identifies its ambient source
representation. Every step uses the given module itself.
\end{proof}

Since $B$ is abelian, the cochain in
\eqref{eq:llc-interface-cochain} can be constructed from the
commutator values on a set of cyclic generators.

\begin{theorem}[Explicit cochains for finite abelian inertia groups]
\label{thm:abelian-interface-cochain}
Write
\[
 B=\langle b_1\rangle\times\cdots\times\langle b_r\rangle,
 \qquad |b_i|=n_i,
\]
and let $\alpha:B\times B\to\C^\times$ be a normalized
$2$-cocycle. A cochain $f:B\to\C^\times$ with
\[
 \delta f(b,c)=\frac{f(b)f(c)}{f(bc)}=\alpha(b,c)
\]
exists if and only if
\begin{equation}\label{eq:abelian-cochain-commutators}
 \alpha(b_i,b_j)=\alpha(b_j,b_i)\qquad(i<j).
\end{equation}
When these equalities hold, form
\[
 E_\alpha=\C^\times\times_\alpha B,\qquad
 (z,b)(z',c)=(zz'\alpha(b,c),bc),\qquad u_i=(1,b_i),
\]
and choose $\lambda_i\in\C^\times$ satisfying
\[
 \lambda_i^{n_i}=p_i,
 \qquad p_i=\prod_{j=0}^{n_i-1}\alpha(b_i^j,b_i).
\]
For $b=b_1^{a_1}\cdots b_r^{a_r}$ with $0\leq a_i<n_i$, define
$K(b)$ by
\[
 u_1^{a_1}\cdots u_r^{a_r}=(K(b),b).
\]
Then
\begin{equation}\label{eq:abelian-cochain-formula}
 f(b)=\frac{\prod_i\lambda_i^{a_i}}{K(b)}
\end{equation}
satisfies $\delta f=\alpha$. If $\alpha$ has root-of-unity values,
the $\lambda_i$ and $f$ may also be chosen with root-of-unity values.
\end{theorem}
\begin{proof}
The commutator of $(1,b)$ and $(1,c)$ in $E_\alpha$ is
$\alpha(b,c)\alpha(c,b)^{-1}$. All commutators are central,
so this function is an alternating bicharacter of $B$.
It is identically one precisely when it is one on the generator
pairs in \eqref{eq:abelian-cochain-commutators}. Necessity also
follows because every coboundary on an abelian group is symmetric.

Under \eqref{eq:abelian-cochain-commutators}, the lifts $u_i$
commute and satisfy $u_i^{n_i}=(p_i,1)$. Every element of
$E_\alpha$ has a unique expression
\[
 z\,u_1^{a_1}\cdots u_r^{a_r},
 \qquad z\in\C^\times,\quad 0\leq a_i<n_i.
\]
Since reducing an exponent uses only $u_i^{n_i}=p_i$, the rule
\[
 z\,u_1^{a_1}\cdots u_r^{a_r}
       \longmapsto z\prod_i\lambda_i^{a_i}
\]
is a homomorphism $E_\alpha\to\C^\times$ restricting to the
identity on its central subgroup. Its value on $(1,b)$ is
\eqref{eq:abelian-cochain-formula}. Applying it to
$(1,b)(1,c)=(\alpha(b,c),bc)$ gives
\[
 f(b)f(c)=\alpha(b,c)f(bc).
\]
If $\alpha$ has root-of-unity values, each $p_i$ and all its
$n_i$-th roots are roots of unity, and $K(b)$ is a finite product
of values of $\alpha$. This proves the final assertion.
\end{proof}

The scalar $K(b)$ can be computed directly from the cocycle.
Putting $b_{<i}=\prod_{k<i}b_k^{a_k}$, sequential multiplication gives
\[
 K(b)=\prod_{i=1}^r\ \prod_{j=0}^{a_i-1}
            \alpha(b_{<i}b_i^j,b_i).
\]
Empty products are one; the formula includes all mixed factors.

\begin{corollary}[A commutator criterion for transport of multiplicity modules]
\label{cor:llc-interface-pairings}
Suppose that the connected seeds, internal coordinates, toral
characters and inertia quotients of the two multiplicity algebras
in \eqref{eq:llc-interface-algebras} have been identified as in
Proposition~\ref{prop:llc-multiplicity-interface}. Choose homogeneous
bases with identity element in degree $1$, and write
$B=\prod_i\langle b_i\rangle$ as above. A degree-preserving
isomorphism exists if and only if
\begin{equation}\label{eq:llc-interface-pairings}
 \frac{c_{\mathrm{diag}}(b_i,b_j)}
      {c_{\mathrm{diag}}(b_j,b_i)}
 =
 \frac{c_{\mathrm{aux}}(b_i,b_j)}
      {c_{\mathrm{aux}}(b_j,b_i)}
 \qquad(i<j).
\end{equation}
When these equalities hold, apply
\eqref{eq:abelian-cochain-formula} to
$\alpha=c_{\mathrm{diag}}c_{\mathrm{aux}}^{-1}$. The resulting
isomorphism is
\[
 T_b^{\mathrm{diag}}\longmapsto f(b)T_b^{\mathrm{aux}}.
\]
Two such comparisons differ by a character of $B$.
\end{corollary}
\begin{proof}
For the ratio cocycle, condition
\eqref{eq:abelian-cochain-commutators} is precisely
\eqref{eq:llc-interface-pairings}. Theorem~\ref{thm:abelian-interface-cochain}
therefore supplies a solution of \eqref{eq:llc-interface-cochain},
and Proposition~\ref{prop:llc-multiplicity-interface} gives the
isomorphism and its character ambiguity.
\end{proof}

For cyclic $B$, the generator-pair condition is empty, so matched
finite multiplicity algebras admit such a comparison. For
$B\simeq C_2^r$, it suffices to check the $\binom r2$ values in
\eqref{eq:llc-interface-pairings}; the power relations are absorbed
by the square roots in \eqref{eq:abelian-cochain-formula}.

For a single enhanced parameter, the comparison thus has two steps.
First identify the auxiliary unipotent character, including its
internal component label, the toral character and the inertia
quotient with the corresponding data at $(x,s)$. Then compare the
commutators in \eqref{eq:llc-interface-pairings}. On the ambient
side these commutators are computed from \eqref{diag:eq:single},
including both the contribution of the section defect $d_{b,c}$
and the mixed factor $a(d_{b,c},e_{bc})^{-1}$ in $c_\rho$.

Once these equalities hold, \eqref{eq:abelian-cochain-formula}
gives a comparison. Its choice matters for individual enhancements.
Multiplying $f$ by a character of $B$ twists the transported module
by that character, and Proposition~\ref{p:visibletwist} describes
when the resulting irreducible is unchanged. A local Langlands
construction for a family of parameters must verify the commutator
equalities for its auxiliary data and choose the comparisons
compatibly with conjugation, central characters, toral transport
and the fixed normalization.

\section{Clifford classes for the prescribed noncuspidal map}\label{s:noncusp}

Assume \textup{(F)}, \textup{(C)}, \textup{(P)} and \textup{(R)}
of Section~\ref{s:issues}. Fix the connected map $J=J^N_{s,\cP}$
of \cite[Theorem~1.1]{AM26} with a coherent choice of
Howlett--Lehrer comparisons $\mathcal D_{\rm HL}$ as in
\cite[\S15]{AM26}. For each $\rho\in\mathcal E(N,s)$ we ask whether
the Clifford classes of $\rho$ and $J(\rho)\boxtimes\iota_s$ agree
on their common inertia quotient $B$. In \eqref{e:classes} both
classes contain the factor $[\beta_s|_B]^{-1}$. Cancelling it
reduces the question to comparing the split action on $N\rtimes B$
with the action above $B$ in $H$.

The answer can depend on $\mathcal D_{\rm HL}$. We first express
the ratio of the two classes on a diagonal orbit in terms of one
character of the internal component group of a stabilizer. We then
reduce the possible discrepancies to signs on split spin factors.
Theorem~\ref{t:spin-BT-choice} exhibits a vertex at which changing
the connected normalization reverses such a sign. Section~\ref{s:universal-HL}
constructs a coherent normalization for which the signs are all $+1$.

\subsection{One reference character on a diagonal orbit}
Fix a diagonal orbit in $\mathcal E(N,s)$. For the moment suppose
that its covering character $\Pi$ corresponds to the connected unipotent orbit of $v\in\Irr(K)$ used by $J$, where $K=(C_{\mathbf M}(s)^\circ)^\Phi$. Writing $B_0$ for the stabilizer of this orbit in $B_s$, put
\[
 1\longrightarrow A=I/K\longrightarrow E=J_v/K
       \longrightarrow B_0\longrightarrow1,\qquad
 I=I_{H_0}(v),\quad J_v=I_{H_{B_0}}(v).
\]
Identify this extension, including multiplication, with the regular-embedding self-twist extension $E_\Pi$ of $\Pi$. Suppose the source has genuine twisting operators $S_e$ on $\Pi$ in the convention of Theorem~\ref{t:pinningline}, and fix an extension $V$ of $v$ to $J_v$. These are the reference systems in the common-orbit calculation of Appendix~\ref{app:finite-background}. The orbit of $v$ is the one given by coherent orbit descent \cite[Corollary~12.14]{AM26}. Theorem~\ref{t:ncglobal} establishes these reference hypotheses uniformly.

Let $\rho_\chi$ be the $\chi$-eigenspace constituent for $S_a$, $a\in A$, and put $u_\eta=\Ind_I^{H_0}(V|_I\otimes\eta)$. Thus $\rho_1$ is a reference member. For a section of $E\to B_0$ denote its defect by $d$.
\begin{proposition}[The inverse diagonal slope for the prescribed map]\label{p:ncorbit}
There is one $\varepsilon\in(\widehat A)^{B_0}$, determined by $J(\rho_1)=u_\varepsilon$, such that
\[
                  J(\rho_\chi)=u_{\varepsilon\chi^{-1}}
                  \quad(\chi\in\widehat A).
\]
On $B=(B_0)_\chi$, the ratio of the actual source and enriched-target Clifford classes is $\operatorname{res}^{B_0}_B[\varepsilon\circ d]$. Thus the two classes agree for every member of the orbit if and only if
\begin{equation}\label{e:ncorigin}
    \varepsilon|_{D_{B_0}}=1,\qquad
    D_{B_0}=[E,E]/[A,E]\ \subseteq A/[A,E].
\end{equation}
\end{proposition}
\begin{proof}
For $y$ in the rational connected-centre regular embedding $Y$ put $a_y(a)=a(y)$, identifying $a$ with its actual self-twist. The relation $S_a\Pi(y)=a(y)\Pi(y)S_a$ shows that $\Pi(y)$ sends the space of $\rho_\chi$ to that of $\rho_{\chi a_y}$. The evaluation characters $a_y$ fill $\widehat A$, since $A\subseteq(Y/N)^\vee$. With the forward pairing of \cite[(13.6) and Theorem~13.7]{AM26}, the diagonal character on $I/K$ is $a_y^{-1}$. Indeed, transport both the pinning and the character by $y$, identify the based dual data, and then return to $\cP$ by the fixed-character change-of-pinning law of Section~\ref{s:issues}. This gives $J({}^y\rho)=J(\rho)\otimes\chi_{y,s}$ with $\chi_{y,s}|_A=a_y^{-1}$. This step uses transport of the whole target Hecke presentation, including its length-zero units. Thus the slope is inversion even for the noncuspidal constituents. Both reference origins are $B_0$-stable by the genuine reference actions, hence $\varepsilon$ is invariant. On $B$ the split source class is $[\chi(d)]$, by multiplication of the $S_e$ on the eigenspace. The ordinary target class is $[(\varepsilon\chi^{-1})(d)]^{-1}$ by induction of the inertia coefficient. Their ratio is $[\varepsilon(d)]|_B$. At $\chi=1$ the inertia is $B_0$. The transgression vanishes there precisely when $\varepsilon$ extends to $E$, by the section formula for an extending character. Since $B_0$ is abelian, this is equivalent to triviality on $[E,E]$: characters of the image of $A$ in $E^{\rm ab}$ extend to that finite abelian group. Invariance already gives triviality on $[A,E]$.
\end{proof}

There is a finite trace calculation for the actual $\varepsilon$. For $a\in A$ choose $i_a\in I$ above $a$. Let $X_H$ be the actual target Harish--Chandra induction for the series of $J(\rho_1)$. Take in its endomorphism algebra the primitive \emph{central} idempotent $p$ corresponding under the prescribed based comparison to the source label $\rho_1$. Let $m$ be the dimension of that simple Hecke module and $\Theta_V$ the character of $V$. Then
\begin{equation}\label{e:nctrace}
  \varepsilon(a)=\frac{1}{m|K|}\sum_{k\in K}
     \overline{\Theta_V(i_a k)}\,
     \operatorname{Tr}_{X_H}\!\bigl(p\,X_H(i_a k)\bigr).
\end{equation}
Indeed the trace divided by $m$ is $u_\varepsilon(i_a k)$. In its restriction to $K$ the $v$-block occurs once; on that block the trace is $\varepsilon(a)\Theta_V(i_a k)$. The other stable blocks give matrix coefficients of inequivalent $K$-irreducibles, and the moved blocks give zero trace. Schur orthogonality on $K$ and a unitary realization give $|K|^{-1}\sum_k|\Theta_V(i_a k)|^2=1$. This proves the formula independently of the lift. It suffices to test commutators of lifts of generator pairs of $B_0$, since modulo $[A,E]$ the commutator pairing is alternating and bimultiplicative. Each resulting number must equal one.

\subsection{The common stabilizer for every prescribed orbit}
In applying Proposition~\ref{p:ncorbit} we use the connected-cover map defined by the positive Hecke labels of \cite[Theorem~12.13 and Corollary~12.14]{AM26}. Coherent orbit descent then identifies the required orbit directly. Put $C=H_0/K$, $P=H/K$ and let $P_S$ denote the inverse image of $S\le B_s$ in $P$. The group $C$ is abelian. Use an equivariant regular embedding $N\subset Y$ as in Section~\ref{s:relative}. We use the transports of \textup{(C)} and apply \cite[Theorem~A]{spath} to the rational simple factors in its quasi-simple range.

\begin{theorem}[Reduction for every prescribed diagonal orbit]\label{t:ncglobal}
Let $O$ be any diagonal orbit in $\mathcal E(N,s)$ and $B_0$ its stabilizer in $B_s$. Fix a rational lift $\widetilde s$, and a covering character $\Pi$ in its series above $O$. There is a representative $v\in\operatorname{Uch}(K)$ under $J(O)$ for which the actual central-defect map identifies
\[
             E=I_{H_{B_0}}(v)/K\ \simeq\ E_\Pi .
\]
When the rational source factors satisfy the hypotheses of \cite[Theorem~A]{spath}, the two systems of operators in Proposition~\ref{p:ncorbit} exist. Consequently \eqref{e:ncorigin} is necessary and sufficient on every such orbit, with $\varepsilon$ from the prescribed idempotent in \eqref{e:nctrace}. This applies also when the components permute the inducing parabolics.
\end{theorem}
\begin{proof}
Write $\pi:\widetilde{\mathbf M}\to\mathbf M$ for the dual central quotient, $D=(Y/N)^\vee$, and $\eta_z\in D$ for the character dual to a rational point $z$ of its kernel. For $h=(g,b)\in H$ choose a rational lift $\widetilde g$ and put
\[
 z_h=\widetilde g\,{}^b\widetilde s\,\widetilde g^{-1}\widetilde s^{-1}.
\]
It belongs to the central kernel, and $z_{hh'}=z_h\,{}^bz_{h'}$. The map $h\mapsto(\eta_{z_h},b)$ embeds $P$ in $D\rtimes B_s$. Indeed, at $b=1$ the centralizer of $\widetilde s$ is connected, maps onto $C_{\mathbf M}(s)^\circ$ with connected kernel, and is surjective on rational points there by Lang's theorem. Its rational unipotent characters identify with those of $K$ by unipotent isotypy. All these identifications commute with rational conjugation.

Use $v=J^{\rm HC}_{\widetilde s}(\Pi)$ under this last identification. Here $J^{\rm HC}$ on $Y$ is the map given by the common normalized positive Tits label. By coherent orbit descent \cite[Corollary~12.14, $(\mathrm O_{\rm HC})$]{AM26}, the $K$-constituents below $J(O)$ are precisely $C\cdot v$. This statement holds for the fixed $\mathcal D_{\rm HL}$ downstairs.

We check covariance for the \emph{combined} twist and component, since equality of the two kernels at $b=1$ would not identify the extensions. Pinned transport on the connected-centre covering pair takes the positive-core comparisons to those on the transported pair by \cite[Corollary~14.13]{AM26}. Tensoring with a central-parameter character $\eta_z$ also transports these comparisons between the two covering series. On a cuspidal coefficient this is the central-twist axiom of classical cuspidal JD. On an induced module the tensor twist identifies its convolution algebra with the one for the twisted inducing coefficient: it takes each relative double-coset line to the line with the same index. Under the same identification on the dual side the connected centralizer is unchanged. The normalized generator on a simple line is determined by its quadratic relation with parameter $Q_r>1$ and its support, so twist transports it exactly. On the connected-centre cover these positive generators generate the full algebra. The simple labels consequently transport also for a twist changing the covering series. This is the twist argument in the proof of $(\mathrm O_{\rm HC})$, applied between the two series. For pinned transport use the transported chamber on both sides; neither step takes a projective action on a single downstairs induction. Finally rational conjugation by $\widetilde g$ identifies the transported dual parameter with $z_h\widetilde s$. Altogether,
\[
        J^{\rm HC}_{\widetilde s}({}^b\Pi\otimes\eta_{z_h}^{-1})
                       ={}^h v .
\]
Thus $h$ fixes $v$ exactly when the transported covering character is $\Pi\otimes\eta_{z_h}$. Every $(\eta_z,b)\in E_\Pi$ occurs in this way: equality of the covering representations implies rational conjugacy of the transported parameter and $z\widetilde s$, giving the required $\widetilde g$. The twist inertia projects onto $B_0$, since covering irreducibles above the same downstairs constituent differ by a character of $Y/N$. This proves the identification, with multiplication inherited from $D\rtimes B_s$. Only the orbit given by \cite[Corollary~12.14]{AM26} enters this identification.

For the source reference use Proposition~\ref{prop:patch-uniform-twist-source}. In detail, $\Pi$ restricts with multiplicity one on each constituent of its pullback to the rational simply connected derived cover. The constituent set is a full product of diagonal orbits, since $Y$ maps onto the rational adjoint group. It is $B_0$-stable because all twists in $D$ are trivial on that cover. On the rational factors take the extendible diagonal transversal, transported over factor orbits, and use ordinary tensor permutation. The resulting constituent is fixed and extends over $B_0$. Its extension descends to the rational covering image since the original constituent occurs in the pullback. Requiring each twisting operator on $\Pi$ to equal that extension on the unique constituent space gives $S_e S_f=S_{ef}$ by Schur's lemma. On the other side every connected unipotent $v$ extends to its actual inertia by \cite[Theorem~3.3]{spath}, using the rational closed embedding of the ambient finite-field group into $\mathrm{PGL}$ as in its Corollary~3.8 and Lemma~\ref{lem:patch-actual-twist-identification}. These are auxiliary extensions. Two choices on either side differ by a character of $E$, whose restriction kills $[E,E]$. Proposition~\ref{p:ncorbit} now applies to the prescribed map.
\end{proof}

\begin{corollary}[Cases independent of the Hecke normalization]\label{c:ncglobalbound}
Put $A=E\cap C$. The order of the full-orbit reference discrepancy divides
\[
    \gcd\!\left(\exp(\textstyle\bigwedge^2 B_0),\ 
         \exp\bigl([E,E]/[A,E]\bigr)\right),\qquad \exp(1)=1 .
\]
In particular, the Clifford classes agree on every singleton
diagonal orbit and on every orbit for which $P_{B_0}$ is abelian.
If $C=1$, they agree throughout the series. This includes all
unipotent labels for a connected geometric centralizer. These
conclusions hold for every coherent choice of $\mathcal D_{\rm HL}$.
\end{corollary}
\begin{proof}
By Proposition~\ref{p:ncorbit} the pairing factors through the commutator map from $\bigwedge^2 B_0$ onto $[E,E]/[A,E]$. The self-twist eigenspaces form a torsor under $\widehat A$, so a singleton has $A=1$. If $C=1$ this holds on every orbit, and an abelian $P_{B_0}$ has abelian subgroups. The shared central pushout in \eqref{e:classes} can still contribute to both actual classes.
\end{proof}

\subsection{The regular-character orbit in every semisimple series}
For Harish--Chandra data with generic origin, use the Whittaker normalization of \cite[Theorem~14.6]{AM26}. Write $\rho_{\rm g}$ for the constituent selected by the pinned ordinary Gelfand--Graev representation in $\mathcal E(N,s)$. A regular character here is a member of its diagonal orbit. The parameter $s$ itself may have a nontoral connected centralizer.

\begin{lemma}[The prescribed origin of a generic cuspidal support]\label{l:nctoralcusp}
If a cuspidal $\tau$ in a rational series of a rational Levi $L$ contains the inherited pinned Whittaker character, then $C_{\mathbf L^*}(s)^\circ$ is a torus, $\tau$ is the prescribed origin of its diagonal orbit, and $J^L(\tau)=1_{C_{L^*}(s)}$.
\end{lemma}
\begin{proof}
A lift to a connected-centre regular embedding is both generic and cuspidal: the unipotent subgroup is the same, and the restriction is a sum of diagonal conjugates of $\tau$, all cuspidal. Its positive Alvis--Curtis dual is itself by cuspidality, so it is semisimple as well. Connected-centre JD sends its semisimple character to the trivial unipotent character, which must be cuspidal by \cite[Lemma~2.7]{malle}. A connected reductive group of positive semisimple rank over a finite field has a proper rational Borel, so its trivial character has nonzero Harish--Chandra restriction. The covering centralizer and therefore $C_{\mathbf L^*}(s)^\circ$ are tori.

We verify the origin of the cuspidal matching. In a toral series the connected-centre lift has just one character. Its restriction is the regular diagonal orbit; on a cuspidal such orbit positive Alvis--Curtis duality fixes each member. To see that the cuspidal matching on this orbit is the identity, first take a simply connected simple source. In the minimal Levi cover of the full geometric centralizer, the parameter is still regular and is quasi-isolated. In each adjoint simple factor its image is regular (the roots do not change under central isotypy) and quasi-isolated by \cite[Proposition~2.3]{bonqi}. The affine-diagram criterion \cite[Corollary~4.3 and Table~I]{bonqi} now forces type $A$: at a regular point the vanishing-wall set is empty, so the component action is transitive on all vertices of each affine diagram. It preserves the highest-root marks and the affine mark is one. Among irreducible reduced systems only type $A$ has all marks one. Torus factors require no choice.

Cuspidality is preserved on passing to the minimal Levi series by the signed-induction step of \cite[Theorem~6.3]{AM26}, and under the derived restriction used there, since the rational parabolic radicals lie in the derived group. On the rational type-$A$ return factors the regular cuspidal orbit uses the ordinary pinned Whittaker datum in \cite[\S17.2]{AM26}, also in unitary type. The selected cuspidal member equals its positive Alvis--Curtis dual, and equivariance makes the matching the identity on this orbit. Products and unique lifting within the fixed cuspidal series preserve the identity. The two matching maps from the minimal Levi are restrictions of the same signed Lusztig-induction bijection, so conjugating the identity by them gives the identity on the original cuspidal orbit. This argument uses the minimal Levi cover of \cite[Theorem~6.3]{AM26}, which need only be Frobenius-stable. For general $L$ apply the same product, derived lifting and $z$-extension construction of \cite[Proposition~7.1]{AM26}; ordinary Whittaker spaces are preserved on the common unipotent subgroup and through the central quotient. The prescribed origin is thus the pinned semisimple member, which here is the pinned generic member $\tau$. The connected target coefficient is the trivial character of a torus. Its fixed-test extension factors through the trivial adjoint semisimple group; the zero internal label gives the trivial character of the entire rational centralizer in $L^*$.
\end{proof}

\begin{theorem}[Comparison on the regular orbit]\label{t:ncreg}
For every rational semisimple parameter $s$, the actual Clifford classes agree on the full inertia of every regular character in $\mathcal E(N,s)$ for the map with the stated Whittaker prescription. If $C_{\mathbf M}(s)^\circ$ is a torus, this proves the noncuspidal construction on the entire series for every rational torus type.
\end{theorem}
\begin{proof}
Choose a rational lift $\widetilde s$. The connected-centre series contains a unique regular covering character $\Pi_{\rm g}$, of pinned Whittaker multiplicity one \cite[Ch.~14]{DM91}. Its restriction contains $\rho_{\rm g}$ and gives the whole regular orbit (the unipotent subgroup is unchanged, and changing the lift twists by a character trivial on it). All central twists and pinned transports preserve regularity. Hence $E_{\Pi_{\rm g}}=P$ in the defect model of Theorem~\ref{t:ncglobal}: every $h$ gives the prescribed central twist of the unique regular member in its covering series. In particular $A=C$ and $B_0=B_s$. Normalize the source operators to fix the Whittaker line; they are genuine and $\rho_1=\rho_{\rm g}$. In particular $\rho_{\rm g}$ is $B_s$-fixed.

Choose a standard rational cuspidal support $(L,\tau)$ of $\rho_{\rm g}$ with $s\in L^*$ after rational conjugation. Harish--Chandra restriction of the pinned Gelfand--Graev representation to $L$ is the inherited one \cite[Theorem~2.1]{BR}. Adjunction and the occurrence of $\rho_{\rm g}$ force $\tau$ to have this Whittaker datum. Lemma~\ref{l:nctoralcusp} gives the actual trivial target coefficient. Let $Q=C_{V^*}(s)$ be the rational centralizer-intersection parabolic for this induction, so $X_H=\Ind_Q^{H_0}1$. Its connected parabolic in $C_{\mathbf M}(s)^\circ$ has torus Levi and is a rational Borel $\mathbf B_K$. Write $B_K=\mathbf B_K^\Phi$ and $P^0_{\rm ch}=N_{H_0}(\mathbf B_K)$. Then
\[
       B_K=Q\cap K,\qquad B_K\subset Q\triangleleft P^0_{\rm ch},
       \qquad P^0_{\rm ch}/B_K\simeq C .
\]
Indeed $Q$ normalizes its connected Borel, $K$ is transitive on the rational Borels, and $P^0_{\rm ch}\cap K=B_K$. Normality follows from the abelian quotient $C$.

In the target induction the length-zero units for the trivial coefficient are the right coset translations by $P^0_{\rm ch}/Q$, up to inversion according to the algebra convention. To see all of these units, correct a Borel-normalizing representative by $B_K$ to preserve the rational Levi torus of that Borel. This is possible by rational unipotent conjugacy of Levi tori in the Borel. The corrected representatives are precisely the chamber-preserving component representatives in the balanced induction model of \cite[Lemma~12.3 and Proposition~12.4]{AM26}; their coefficient action is trivial, and changing the representative by $Q$ has no effect. The simultaneous fixed subspace of the units is therefore
\[
       \C[H_0/P^0_{\rm ch}]\ \subset\ \C[H_0/Q]=X_H .
\]
The source Whittaker line in the induction is one-dimensional by adjunction, and its normalized length-zero units act as one. It is carried by the prescribed comparison to the simple label for $u_{\rm g}=J(\rho_{\rm g})$, of multiplicity one in $X_H$. Hence $u_{\rm g}$ occurs with multiplicity one in the displayed fixed subspace. This subspace is the permutation representation on the rational Borel subgroups of $C_{\mathbf M}(s)^\circ$. Conjugation makes the same permutation space a genuine $H$-module, including components which move the chosen parabolic. By equivariance $u_{\rm g}$ is $H$-invariant, so its unique submodule extends it to $H$.

Since $A=C$, $u_{\rm g}|_K$ is irreducible. Take the extension just obtained for the target reference $V$. Then $u_1=u_{\rm g}$ and $\varepsilon=1$. Proposition~\ref{p:ncorbit} gives the result on every full label inertia. When the connected centralizer is toral its connected-centre lift has just the trivial unipotent label, so the series is precisely this orbit. In that case the chamber set is a point and $J(\rho_{\rm g})=1_{H_0}$.
\end{proof}

\begin{example}[A noncuspidal order-three test at a split vertex]\label{ex:ncE6}
Use the split $E_6^3$ central vertex over $\mathbb Q_{13}$ with the following cocharacter lattice and a split parameter. The lattice is the inverse image of $\{(i,j,i+j)\}\subset (P^\vee/Q^\vee)^3$. Recall the finite dual $\mathbf M=\mathrm{SL}_3^9/D$. Write the centre exponents in three blocks of size three. For $V_0=\{x\in\F_3^3:\sum x_i=0\}$, $l(x)=x_0-x_1$,
\[
 D=\{(x,y,z)\in V_0^3:l(x)=l(y)=-l(z)\}.
\]
Let $r$ rotate a triple by $(x_2,x_0,x_1)$; the two vertex components act by $a=(r,1,r)$ and $b=(1,r,r)$. Put $\zeta=3\in\F_{13}$, $R=\operatorname{diag}(1,\zeta,\zeta^2)$, $S=\operatorname{diag}(1,2,7)$, and take the image of
\[
                  (R,R,R;\ R,R,R;\ \zeta S,S,S).
\]
All factors are regular in the split torus. Multiplication of $R$ by $\zeta$ is rational conjugation by a determinant-one three-cycle. The trace of $S$ is $10\ne0$, so its three scalar translates have distinct traces. The connected centralizer is the split torus. All constituents below occur in induction from the proper rational Borel and are noncuspidal.

Record a transporter by its central defect in the simply connected cover and its component in $D\rtimes\langle a,b\rangle$. The kernel is $K$ by the connected torus centralizer of the lift. At component one the last block vanishes, hence
\[
 A=\{(x{\bf1},y{\bf1},0):x,y\in\F_3\},\qquad {\bf1}=(1,1,1).
\]
All these exponents are realized by rational three-cycles in the first two blocks. For $v=(-1,1,0)$ and $z=(-v,-v,v)$, the elements $(z,a)$ and $(z,b)$ are also realized: rotating the last block gives defect $v$ and the three-cycles supply the first two blocks. The group $A$ is central and, with $[g,h]=ghg^{-1}h^{-1}$,
\[
       [(z,a),(z,b)]=(a-1)z-(b-1)z=(-{\bf1},{\bf1},0)=c_A .
\]
The parameter has a rational lift in the simply connected dual, so its series central character is trivial by central-character duality and $\beta_s=1$. With $\omega=\exp(2\pi i/3)$ write $\chi_{k,l}(x{\bf1},y{\bf1},0)=\omega^{kx+ly}$. All nine have full inertia. For the prescribed Whittaker system the target character is $\chi_{k,l}^{-1}$; the actual source and enriched-target multipliers both have alternating value $\omega^{-k+l}$ on $(a,b)$. Three matched pairs have trivial class and six have nontrivial class.

There is a check independent of the Whittaker choice. Interchanging the first two blocks preserves the lattice, parameter and pinning, interchanges $a,b$, and sends $c_A$ to $-c_A$. For any system of comparisons as in \cite[\S15]{AM26} covariant under this based interchange, the image of the pinned generic constituent is fixed by it. Its character $\varepsilon$ therefore satisfies $\varepsilon(c_A)=\varepsilon(c_A)^{-1}$, hence $\varepsilon(c_A)=1$ by odd order. Even if that prescription translates the reference, the equality of classes survives.
\end{example}

\begin{corollary}[Transport can force the reference comparison]\label{c:ncsym}
In Proposition~\ref{p:ncorbit} let $\Gamma$ consist of allowed transports preserving the orbit, actual extension diagram and prescribed map. Then $\varepsilon|_{D_{B_0}}$ factors through $(D_{B_0})_\Gamma$, the quotient by all $(g-1)D_{B_0}$, $g\in\Gamma$. In particular, if an allowed transport acts by inversion on a cyclic odd-order $D_{B_0}$, comparison holds for every label of the orbit.
\end{corollary}
\begin{proof}
Transport the discrepancy at the source reference. Its image is the discrepancy at another $B_0$-fixed label of the orbit, where Proposition~\ref{p:ncorbit} gives the same class. Thus the class is $\Gamma$-invariant even if the reference systems move. Its alternating character on $\bigwedge^2 B_0$ is $\varepsilon$ composed with the natural commutator map $\bigwedge^2 B_0\to D_{B_0}$, which is onto by definition. This map is functorial since changing lifts changes commutators only by $[A,E]$. Surjectivity gives the assertion on $D_{B_0}$. Inversion leaves no odd-order coinvariants.
\end{proof}

\begin{example}[A whole nontoral series at the coupled vertex]\label{ex:ncnontoral}
At the same split $E_6^3$ vertex of Example~\ref{ex:ncE6}, replace its last three matrices by $(\zeta I_3,I_3,I_3)$ and keep the first six copies of $R$. The parameter still lifts rationally and $\beta_s=1$. Its connected centralizer has derived type $A_2^3$, with three split factors from the last triple. It has $3^3$ connected unipotent labels, the ordered triples of the three partitions of $3$, by unipotent isotypy. The internal group $C$ still consists of $(x{\bf1},y{\bf1},0)$: no nonidentity scalar translate of $I_3$ is conjugate to $I_3$, and the first two blocks realize all the previous defects by three-cycles. The stabilizer modulo $K$ still has lifts $(z,a),(z,b)$ as in that example. In the central last block the defect of rotation is now read directly from $(\zeta,1,1)$. Hence
\[
              [P,P]=\langle c_A\rangle,\qquad
              c_A=(-{\bf1},{\bf1},0),\qquad C\simeq C_3^2 .
\]
The internal components act trivially on all connected labels: each has a representative acting only on the first six factors. Thus $A=C$ above each triple. The external $a,b$ both rotate the three last factors in the same direction. The three constant triples have $B_0=C_3^2$ and the other $24$ have the cyclic kernel of this rotation for $B_0$. Each triple has nine internal labels, all with inertia $B_0$.

All $243$ characters are noncuspidal. Indeed the parameter is in the dual split Borel torus. In the ambient dual Borel its centralizer is the connected Borel of the connected centralizer (the torus and the root groups on which $s$ is trivial). Every connected unipotent character here is in the split principal series of the three type-$A_2$ factors. By restriction and Frobenius reciprocity every target character therefore occurs in induction from this Borel of $K$. The prescribed Harish--Chandra identity gives occurrence of its source partner in induction from the proper ambient torus.

For a constant triple, the allowed block interchange from Example~\ref{ex:ncE6} fixes that triple, the parameter and the target diagonal orbit. Covariance of $J$ fixes the paired source orbit as a set. The interchange sends $c_A$ to $-c_A$, so Corollary~\ref{c:ncsym} forces $\varepsilon(c_A)=1$ for each of the three triples, also for the triple $((2,1),(2,1),(2,1))$. Theorem~\ref{t:ncglobal} supplies the common extension without selecting a classical covering label. In the source coordinates $\chi_{k,l}$ of Example~\ref{ex:ncE6}, the two actual alternating values are both $\exp(2\pi i(-k+l)/3)$. Of the $27$ full-inertia pairs, nine have trivial class and eighteen have nontrivial class of order three. The remaining $216$ pairs compare on cyclic inertia. This verifies the prescribed map on the entire series, including the unipotent labels outside the regular orbit, for every global choice covariant under the indicated interchange.
\end{example}

\subsection{Transport through all rational parabolics of a type}
There is a propagation argument within a rational series even when the components move the inducing parabolic. Write $\Delta_\rho=[\kappa_\rho]/[c^H_{J(\rho)}]$, also the discrepancy for the two actual groups by \eqref{e:classes}. For a set $\mathcal I$ of rational parabolic types, let $F_{\mathcal I}^N$ be the sum of ordinary Harish--Chandra induction after restriction for those types, once per type. Types on $\mathbf M$ are identified by duality.

\begin{theorem}[Parabolic restriction and Alvis--Curtis duality]\label{t:ncflags}
Let $S\le B_s$ fix $\rho,\rho'$ and preserve $\mathcal I$. Put $m=\langle\rho',F_{\mathcal I}^N\rho\rangle$. Then
\[
      \left(\Delta_{\rho'}|_S\,/\,\Delta_\rho|_S\right)^m=1 .
\]
More particularly, let $\rho^\dagger$ denote the irreducible Alvis--Curtis dual with positive sign. Its full inertia equals that of $\rho$, and there
\[
                              \Delta_{\rho^\dagger}=\Delta_\rho .
\]
Consequently the Whittaker prescription also compares the entire semisimple-character orbit at every rational parameter $s$.
\end{theorem}
\begin{proof}
There is an actual target construction for $J F_{\mathcal I}^N J^{-1}$. For an $H_0$-module $W$ in the target sector take
\[
 F_{\mathcal I}^{H,s}W=
  \bigoplus_{\substack{\mathbf P^*\ {\rm rational},\
              {\rm type}(\mathbf P^*)\in\mathcal I\\ s\in P^*}}
           W^{C_{U_{P^*}}(s)},\qquad
 U_{P^*}=(R_u\mathbf P^*)^\Phi .
\]
The summands are indexed copies of the indicated subspaces. The action transports the parabolic and acts on its subspace. For each fixed type the $H_0$-orbits of the indexing parabolics correspond to the rational $L^*$-classes $t$ in $L^*\cap M\cdot s$, where $M\cdot s$ denotes the rational $M$-conjugacy class. Indeed $s$-fixed cosets in $M/P^*$ modulo $C_M(s)$ correspond to $P^*$-conjugacy classes in $P^*\cap M\cdot s$. Projection to a rational Levi gives exactly the indicated $L^*$-classes. A $p'$-element in $P^*$ is conjugate by its unipotent radical to its projected Levi element: apply conjugacy of complements in the preimage of the cyclic $p'$-subgroup generated by the projection. The stabilizer of a parabolic containing $s$ is $C_{P^*}(s)$, and its quotient by $C_{U_{P^*}}(s)$ is the Levi centralizer after choosing a rational Levi containing $s$. Thus each orbit contributes induction after restriction for exactly the centralizer-intersection parabolic attached to $t$.

On the source only those rational series $t$ can occur in the Harish--Chandra restriction of $\rho$, by rational-series compatibility. Apply the prescribed induction identity at each $t$ and its adjoint for the projection of restriction to that series. On the target the restriction is already in the unipotent sector: its restriction to the connected Levi is ordinary Harish--Chandra restriction of the unipotent $K$-constituents. Indeed the roots of the parabolic radical fixed by $s$ give exactly the radical of the connected centralizer parabolic. Thus there is no further target projection. Since each $J^L_t$ is an isometry, it cancels in the composition. Summing over the rational classes, and then the types, gives on characters
\[
                  J F_{\mathcal I}^N=F_{\mathcal I}^{H,s}J .
\]
This accounts also for several Levi classes above one ambient class.

A projective extension of $W$ to $H_S$ with multiplier inflated from $S$ acts on the target sum with the same multiplier: each operator takes invariants to invariants in the transported summand. On the source use the identical construction over all rational parabolics of the chosen types with summands $V^{U_P}$. Its connected restriction is $F_{\mathcal I}^N V$. On either side a fixed constituent of multiplicity $m>0$ has a multiplicity space with multiplier the original class divided by the constituent class. Its determinant makes the $m$th power of that quotient trivial. The two multiplicities agree by the character identity above. Taking the quotient of the two conclusions proves the first assertion; $m=0$ imposes no condition.

In the alternating parabolic formula for Alvis--Curtis duality \cite[Ch.~8]{DM91}, group types by the number of rational simple roots in the Levi type (equivalently use a common overall sign). These sets are invariant under every pinned component. The signed sum applied to $\rho$ is $\pm\rho^\dagger$, and duality commutes with the component action and is involutive; thus the two full inertias coincide. The multiplicities of $\rho^\dagger$ in the separate type sums have signed sum $\pm1$. Their common divisor is therefore one. The first assertion gives the equality of discrepancies. The positive duals of the regular orbit are precisely the semisimple orbit, so Theorem~\ref{t:ncreg} applies. All duality operators in this argument act on the connected group.
\end{proof}

At a prime $\ell$, the first assertion propagates equality between characters fixed by a Sylow subgroup whenever an invariant set of rational types gives multiplicity prime to $\ell$. One may iterate this implication or combine several multiplicities by their gcd. The calculation involves ordinary connected induction and restriction; it requires neither a fixed inducing flag nor chosen intertwiners on a lower Levi. It gives no relation along a step on which all tested multiplicities are divisible by $\ell$.

\begin{corollary}[One rational factor of absolute type $A_1$]\label{c:ncrankone}
Suppose the simple factors of the derived group of $C_{\mathbf M}(s)^\circ$ form a single Frobenius cycle, all of type $A_1$. With the Whittaker normalization the source and target Clifford classes agree throughout the rational series for all component actions satisfying the hypotheses of this section.
\end{corollary}
\begin{proof}
Up to unipotent isotypy and evaluation on one return factor the connected centralizer has just the trivial and Steinberg unipotent characters. In the connected-centre covering series these give the semisimple and regular characters, respectively: the torus averages for the two characters in \cite[Ch.~14]{DM91} transfer by the Jordan scalar products to the torus averages for $1$ and Steinberg. They are distinct since the return factor has positive rank. Both are fixed as connected labels by every internal component. Restricting the two covering characters gives two diagonal orbits and exhausts the rational series, since every other lift of the parameter is a central twist. Regular embeddings use the same unipotent radicals, and restriction commutes with the alternating parabolic formula (the rational parabolic flag sets identify via the common derived group). Thus the two downstairs orbits are the regular and semisimple orbits. Apply Theorems~\ref{t:ncreg} and~\ref{t:ncflags}.
\end{proof}

\subsection{Propagation from a cuspidal support and a multiplicity criterion}
There is also an argument for general, possibly nontoral, connected centralizers. Fix a prescribed pair $\rho,u=J(\rho)$ with full inertia $B$. For the following induction argument on a subgroup $S\le B$ suppose:
\begin{itemize}
\item On the split source there is a rational parabolic $P$ with Levi $L$, an inducing character $\tau$ and lifts of $S$ preserving that parabolic, Levi and coefficient up to equivalence. Use an actual parabolic transporter covering $S$ with the ordinary parabolic as kernel, and its quotient by the unipotent radical as inducing extension. On the ordinary target require the corresponding data for the parabolic $C_{P^*}(s)$ of \cite[Theorem~1.1, (1.1)]{AM26}, the coefficient $J^L(\tau)$ and its transporter.
\item The two inducing Clifford classes on $S$ agree for these extensions, and the two induced modules $X_N,X_H$ contain the prescribed pair. For a cuspidal seed use Corollary~\ref{c:fullcus} whenever the inherited Levi satisfies its hypotheses and gives exactly these extensions.
\end{itemize}
For example, take a common standard based Levi and parabolic preserved by $S$, an $S$-invariant $\tau$, and $s\in L^*$ whose rational $L^*$-class is $S$-stable. On the target choose corrections in $L^*$ taking the transported element back to $s$. They preserve the centralizer-intersection parabolic; projection along its radical gives the actual Levi centralizer extension. On the split source the inducing extension is $L\rtimes S$. Thus the Levi comparison needed here is precisely its split-source/ordinary-target formulation, with its own inherited rational hypotheses.

\begin{proposition}\label{p:ncHC}
For such a presentation from a cuspidal pair, suppose that the actual transports on both endomorphism algebras carry the indexed Mackey supports by the same geometric permutation in the based presentations of \cite[Theorem~13.1]{AM26}. Then the classes of every prescribed constituent pair fixed by $S$ agree on $S$. This applies to the common based standard-parabolic presentation above with its based geometric relative-Weyl identification.

More generally let $S_j\le B$ admit inducing modules for the prescribed pair with actual projective operators of matched scalar class. The lower Levi may vary with the induction, and its coefficient may be noncuspidal provided the corresponding Clifford classes agree. Write $m_j=\langle X_{N,j},\rho\rangle=\langle X_{H,j},u\rangle>0$, as supplied by the connected Harish--Chandra identity. Without identifying actions on Hecke generators one has
\begin{equation}\label{e:ncgcd}
  \operatorname{ord}\!\left([c_\rho^{E_x}]/[c_{u^\#}^{\hH}]\right)
   \ \mid\ \gcd\!\left(\exp(\textstyle\bigwedge^2 B),
                         \{[B:S_j]\,m_j\}_j\right),
   \qquad u^\#=u\boxtimes\iota_s .
\end{equation}
A subgroup on which the first assertion or a direct comparison applies can contribute $[B:S_j]$ alone.
\end{proposition}
\begin{proof}
Projective induction on the parabolic transporter supplies operators on the induced module with the inducing multiplier, by the single-double-coset restriction formula. Adjust cochains to use the same representative on the two sides. On a fixed isotypic block write an operator as $T_b\otimes M_b$. The constituent multiplier is the inducing multiplier divided by the multiplier on its multiplicity space: the section defect acts on the constituent factor only. The induced action on the matrix algebra of that multiplicity space is conjugation by $M_b$.

Use the chosen presentations through $\mathcal B\rtimes\Omega$ of \cite[Theorem~13.1]{AM26} to identify the endomorphism algebras, matching the positive and length-zero support generators. In the based stable-parabolic case, transport of convolution kernels carries the double coset of a representative $w$ to the double coset of its transported representative, with conjugation on coefficient values. The correction on the target is built into the map on the dual pair. The based relative-Weyl identification for these pairs commutes with transport and rational inner conjugation. This gives the stated common permutation. For each $b$ the ratio of the two actions then preserves the generator lines individually. It fixes every simple isomorphism class by equivariance of the connected Jordan map on the entire series \cite[Theorem~1.1]{AM26}. The one-dimensional Hecke character taking $T_r\mapsto q_r$, $U_\omega\mapsto1$ detects every rescaling of the generators. Hence the ratio is identity. The actions on corresponding matrix blocks are conjugate by the prescribed algebra isomorphism, so their projective multiplier classes agree. The induction algebras in \cite[Theorem~13.1]{AM26} are untwisted even when the external Clifford classes are nontrivial.

For the bound, determinants of $M_b$ show that the multiplier on an $m_j$-dimensional multiplicity space has $m_j$-th power a coboundary. Thus the restricted discrepancy has order dividing $m_j$. Restriction followed by corestriction raises a class to $[B:S_j]$ for trivial scalar coefficients. Finally $H^2(B,\C^\times)=\Hom(\bigwedge^2 B,\C^\times)$. This proves \eqref{e:ncgcd}. The bound applies to moved parabolics whenever actual projective operators of matched class are constructed on both inductions, for instance in the opposite-pair setting of Theorem~\ref{thm:patch-opposite-pair-operators}. Stability of a cuspidal-support conjugacy class alone does not supply these operators.
\end{proof}

\subsection{Central descent of the prescribed discrepancy}
Put $D=(\mathbf N_{\rm der}^{\rm sc})^F$. Its algebraic dual is the adjoint semisimple quotient of $\mathbf M$. Write $s_D$ for the image of $s$ and $J^D$ for the map with the factor data of the same descended prescribed system. The two rational centralizers $C_M(s)$ and $C_{D^*}(s_D)$ can have different component groups.

\begin{lemma}[Branching for the prescribed map]\label{l:ncbranch}
If $\theta$ occurs in the pullback of $\rho$ to $D$, then $J^N(\rho)$ occurs once in the pullback of $J^D(\theta)$ along $C_M(s)\to C_{D^*}(s_D)$. Here $D^*$ denotes the rational points of the adjoint dual. Here $J^N$ is obtained by diagonal-invariant descent as in \cite[Proposition~14.11]{AM26}.
\end{lemma}
\begin{proof}
First assume that the derived group is simply connected, so $D\triangleleft N$. Put $\bar H=C_{D^*}(s_D)$, $H'=\operatorname{im}(H_0\to\bar H)$ and $\bar K=(C_{\mathbf D^*}(s_D)^\circ)^\Phi$. The map to the adjoint dual has central torus kernel. On connected centralizers it is surjective with that kernel, by the common root groups and the quotient of maximal tori. Lang's theorem gives rational surjectivity. In particular $\bar K\subset H'\triangleleft\bar H$, since $\bar H/\bar K$ is abelian. The torus kernel acts trivially on the unipotent sector. Write $u=J^N(\rho)$ also for its character on $H'$.

Choose an inducing cuspidal pair $(L,\tau)$ for $\rho$, put $D_L=D\cap L$, and choose $\tau_0$ below $\tau|_{D_L}$ such that $\theta$ occurs in $X_D=R_{D_L}^D\tau_0$. Such a choice exists by restriction of induced functions, using $N=DL$. By the proof of \cite[Proposition~14.11]{AM26}, the summands of $X_N|_D$, $X_N=R_L^N\tau$, associated to the different $\tau_0$ have disjoint constituents. The $\theta$-space in $\rho|_D$ occurs once by regular-embedding branching. Restriction to this space gives an injection
\[
 \Hom_N(\rho,X_N)\ \lhook\joinrel\longrightarrow\ \Hom_D(\theta,X_D).
\]
It intertwines $\operatorname{End}_N(X_N)$ via the fixed-subalgebra embedding in $\operatorname{End}_D(X_D)$: each such endomorphism restricts to this summand, and the chosen space generates $\rho$ over $N$.

On the target the balanced induction in the same proposition has the form $X=\Ind_Q^{\bar H}\sigma$, where $Q$ is the inertia of the connected cuspidal coefficient in the inducing Levi times the connected parabolic radical. Take the coefficient corresponding to $\tau_0$. For $Q'=Q\cap H'$ the small module is $X'=\Ind_{Q'}^{H'}(\sigma|_{Q'})$, by the cuspidal quotient-coordinate law and restriction of the fixed-test coefficient. For translated cuspidal members one transports the entire coefficient by the diagonal law. The summand of $X|_{H'}$ supported on $H'Q$ identifies with $X'$ by restriction of functions. Projection to it gives an injection
\[
 \Hom_{\bar H}(\bar u,X)\ \lhook\joinrel\longrightarrow\
             \Hom_{H'}(\bar u|_{H'},X'),\qquad \bar u=J^D(\theta).
\]
Indeed its translates exhaust the coset summands. The injection intertwines the small target endomorphism algebra. Its positive generators have representatives in $\bar K\subset H'$ and its length-zero generators have representatives in $H'$ after multiplication by an element of the inducing inertia. Their large double cosets lie in $H'Q$ and hence the operators preserve the coset summands. On the identity summand they give exactly the small generators by the fixed-algebra construction in \cite[Proposition~14.11, (14.9)--(14.10)]{AM26}. Restriction preserves the connected positive generators and the balanced relation gives the translation with its restricted coefficient. Equivalently one sums over right $Q$-cosets in $H'Q$, whose representatives in $H'$ are unique modulo $Q'$. There is no index in this restriction of operators.

By \cite[Proposition~14.11]{AM26}, the comparison for the smaller algebras is the restriction of the comparison for the larger ones along these two embeddings. By the source injection the simple multiplicity module for $u$ occurs in the restricted simple module for $\bar u$. By the target injection it occurs in $\Hom_{H'}(\bar u|_{H'},X')$. The isotypic decomposition of $X'$ now gives $u\subset\bar u|_{H'}$. To compute multiplicities, induce $\bar u$ from the extension of a connected unipotent constituent to its inertia, including the internal linear character. Mackey restriction to $H'\supset\bar K$ gives one irreducible per double coset. Distinct double cosets have disjoint $H'$-orbits of connected constituents, proving multiplicity one.

For general $N$ take the equivariant $z$-extension of Lemma~\ref{lem:patch-equivariant-z-extension}. It surjects on rational points and has derived group $\mathbf N_{\rm der}^{\rm sc}$. On the dual side $\mathbf M\hookrightarrow\breve{\mathbf M}$ has torus quotient and the same derived group. The two connected centralizers have the same root groups. On maximal tori the quotient is $\breve{\mathbf M}/\mathbf M$ with connected kernel, so the same holds on the connected centralizers. Thus $\breve H_0=H_0\breve K$ and $H_0\cap\breve K=K$ by Lang. Connected unipotent labels restrict irreducibly and bijectively under this isotypy. Corresponding connected-label inertias have the same component quotient. Mackey restriction therefore gives an irreducible on $H_0$ from each unipotent irreducible of $\breve H_0$, preserving the distinct internal characters. The inflation argument at the end of the proof of \cite[Proposition~14.11]{AM26} identifies this restriction with the prescribed $J^N(\rho)$. Apply the first part upstairs and pull back to $H_0$.
\end{proof}

\begin{theorem}[Product formula on arbitrary central gluings]\label{t:ncdescent}
Use the standing hypotheses of Theorem~\ref{t:ncglobal} and the descended prescribed system. Write $D=\prod_j X_j$, with one rational group $X_j$ per Frobenius cycle of absolute simple factors. Let $O$ be a diagonal orbit with stabilizer $B_0$. Take the transported extendible-transversal constituent $\theta=\boxtimes_j\theta_j$ of the covering representation over $O$. Let $S_j=(B_0)_j$ and let $\phi_j:S_j\to T_j$ be its effective pinned graph--field action on $X_j$. In the local discrepancy $\Delta_j$ use $\theta_j,J^{X_j}(\theta_j)$, the split source $X_j\rtimes T_j$ and the actual target $C_{X_j^*\rtimes T_j}(s_j)$ for the projected parameter $s_j$. For every $\rho\in O$ with full inertia $B_\rho$,
\begin{equation}\label{e:ncfactors}
 \Delta_\rho=\operatorname{res}_{B_\rho}^{B_0}
       \prod_{j\bmod B_0}\Cor_{S_j}^{B_0}\phi_j^*(\Delta_j).
\end{equation}
In particular a cyclic effective group $T_j$ contributes one, regardless of the size of $S_j$.
\end{theorem}
\begin{proof}
Use the twisting operators of Theorem~\ref{t:ncglobal} constructed from this $\theta$. Its space belongs to $\rho_1$ since the self-twist operators restrict to the identity there. Both characters are $B_0$-stable. On the source, restriction of projective operators to the unique $\theta$-space identifies the two multipliers; equivalently both reference source characters extend. On the target pull a projective extension of the stable $J^D(\theta)$ back along
\[
 C_{M\rtimes B_0}(s)\ \longrightarrow\ C_{D^*\rtimes B_0}(s_D).
\]
By Lemma~\ref{l:ncbranch} the unique $J^N(\rho_1)$-space is preserved since its isomorphism class is fixed. The restricted projective extension has the same multiplier on $B_0$. This compares the actual section defects even when the homomorphism has proper image. Thus $\Delta_{\rho_1}=\Delta^D_\theta$. Proposition~\ref{p:ncorbit} gives its restriction on each $B_\rho$.

The product rule in \cite[Proposition~14.11 and \S15]{AM26} gives $J^D(\theta)=\boxtimes_j J^{X_j}(\theta_j)$. On a factor stabilizer the parameter class is $T_j$-stable, and the corrections of a given pinned map form a coset of $C_{X_j^*}(s_j)$. Thus the local target over $S_j$ is the pullback of the one over $T_j$. On one orbit choose transports $r_i$ from $j$ to $i$ with rational inner corrections on the target matching the parameters. For $h$ over $b\in B_0$ the operator on the $i$-th tensor entry uses the $j$-coordinate of $r_{bi}^{-1}h r_i$. For $h,h'$ over $b,c$ these coordinates compose by cancellation of $r_{ci}$ at the intermediate entry. If $c_j$ is the local multiplier pulled back to $S_j$, the tensor multiplier is
\[
       \prod_i c_j(t_{bci}^{-1}bt_{ci},\,t_{ci}^{-1}ct_i),
        \qquad t_i\in B_0\text{ the image of }r_i .
\]
The kernel coordinates act by the ordinary representation. The same formula on the split source uses pinned transports. It is the cochain formula for corestriction; taking the quotient and multiplying proves \eqref{e:ncfactors}. Rotation of factors in restriction of scalars realizes a rational return-field automorphism in the algebraic pinned setup of Theorem~\ref{t:ncglobal}.
\end{proof}

\subsection{A multiplicity-one Levi for every split type-\texorpdfstring{$A$}{A} label}
\begin{theorem}\label{t:ncA}
For $X=\mathrm{SL}_n(Q)$, with the Whittaker convention of Theorem~\ref{t:ncreg}, the prescribed comparison holds on every orbit for every abelian pinned graph--field action satisfying the hypotheses of Theorem~\ref{t:ncglobal}.
\end{theorem}
\begin{proof}
It suffices to work on the stabilizer of an individual character $\rho$, with $u=J^X(\rho)$. If the effective group is noncyclic it contains the pure graph involution $\gamma$ and is generated by $\gamma$ and a pure field map $f$. Indeed projection to the cyclic field group has kernel contained in $\langle\gamma\rangle$. Equality of the classes is detected by their alternating value on this pair.

Lift $s\in\mathrm{PGL}_n(Q)$ to $t\in\mathrm{GL}_n(Q)$. Let $a$ index the $Q$-Frobenius orbits of the eigenvalues, of degrees $d_a$ and multiplicities $m_a$. The connected centralizer on rational points is the product of the $\mathrm{GL}_{m_a}(Q^{d_a})$ modulo rational scalars, by Lang. The rational component group $C$ consists of $z\in\F_Q^\times$ for which $zt$ is rationally conjugate to $t$. It permutes the primary factors by scalar multiplication. A connected constituent $v$ below $u$ is given by partitions $\lambda(a)\vdash m_a$. Its inertia in $C$ is $A=\operatorname{Stab}_C(\lambda)$. Restriction of $u$ to $K$ has one copy of each member of $C\cdot v$, by the extension of $v$ to its inertia.

Decompose the natural module into ordered $t$-stable blocks numbered by the rows $i\ge1$: in block $i$ take dimension $\lambda_i(a)$ over $\F_{Q^{d_a}}$ from primary space $a$. Omit empty blocks. Choose bases so that the decomposition is standard, conjugating $s$ rationally in the dual if necessary. Let $L,L^*$ be the corresponding standard Levis, $P^\pm$ the opposite parabolics, and $H_L=C_{L^*}(s)$ on rational points. The component image of $H_L$ is exactly $A$: a scalar is realizable block by block precisely when it preserves all the functions $a\mapsto\lambda_i(a)$. Realizability follows by conjugacy of semisimple matrices with the same primary multiplicities over the finite field. Set $K_L=H_L\cap K$, $U_H^\pm=C_{U_{P^{*\pm}}}(s)$ and $P_K^\pm=K_L U_H^\pm$. They are the corresponding connected centralizer parabolics on rational points.

We claim that $(V_u)^{P_K^+}$ has dimension one. On the connected constituent labelled by $\mu$ its dimension is
\[
                          \prod_a K_{\mu(a),\lambda(a)},
\]
where $K_{\alpha,\beta}$ is the ordinary Kostka number. Indeed the flags in each primary factor are the flags of row block sizes $\lambda_i(a)$. The multiplicities in their permutation module are Young's rule: in the split type-$A$ Hecke algebra the parabolic trivial-module induction has the usual symmetric-group multiplicities by deformation. The quotient by rational scalars leaves these flags unchanged. Each factor vanishes unless $\mu(a)$ dominates $\lambda(a)$ and equals one for equality. For $\mu$ in the $C$-orbit of $\lambda$, simultaneous dominance forces equality everywhere, by going around each cycle of a permutation carrying $\lambda$ to $\mu$. Thus precisely the connected constituent $v$ contributes, with multiplicity one. The same calculation works for $P_K^-$. Each line bears a character of $H_L/K_L$. These two characters are equal: opposite unipotent averaging is invertible between the two invariant spaces and commutes with $H_L$, and hence restricts to an isomorphism on their $K_L$-invariants. For invertibility apply the connected Howlett--Lehrer opposite-parabolic theorem on each $K$-constituent, or on the regular module and then on its summands \cite{HL1994}. Denote this common character of $H_L$ by $\eta$.

Here $\tau=(J^L)^{-1}(\eta)$ belongs to the semisimple-character orbit. In the regular embedding of $L$ in the product of its general linear blocks, its covering connected unipotent label is trivial since $\eta|_{K_L}=1$, by the covering-orbit law of Theorem~\ref{t:ncglobal}. On a product of general linear groups the ordinary torus scalar products determine the unipotent labels (all are uniform), and the trivial connected label gives the semisimple covering character. Restriction gives exactly its semisimple diagonal orbit as in Corollary~\ref{c:ncrankone}. Thus Theorem~\ref{t:ncflags} applies to the prescribed pair $(\tau,\eta)$. Frobenius reciprocity and the line calculation show that $u$ occurs exactly once in $\Ind_{H_L U_H^+}^{H_0}\eta$. The connected prescribed induction identity gives exactly the same multiplicity for $\rho$ in $R_{L\subset P^+}^X\tau$.

It remains to compare these inductions under the actual graph and field transports. Represent the pinned graph by $h\mapsto J_n h^{-t}J_n^{-1}$ with signed antidiagonal $J_n$ of determinant one, defined over the prime field. Replace $J_n$ by $J_L=\operatorname{diag}(J_{n_1},\ldots,J_{n_r})$ for the block dimensions and denote the resulting graph map by $g$. Then $g=\operatorname{Int}(x)\gamma$ with $x=J_LJ_n^{-1}\in X$ fixed by $f$. The map $g$ induces the pinned graph on each Levi block, inverts the radical torus, and interchanges $P^+,P^-$. Use the analogous correction in the dual. To avoid imposing an order relation on the corrected lift, pull back along $\mathbb Z^2\to\langle\gamma,f\rangle$ on the two generators. Changing $\gamma$ to $g$ gives an isomorphism of the pulled-back extensions over $\mathbb Z^2$: the lifts $x\gamma$ and $f$ commute. The identical inner-correction argument identifies the two dual centralizer extensions. The alternating value on the original generators is detected on $\mathbb Z^2$.

For either generator the parameter admits a correcting element in $L^*$. Indeed a transporter preserving $v$ exists by stability of $u$ and transitivity of $C$ on its connected constituents. On eigenvalues its operation is field power or inversion followed by multiplication by one rational scalar. On the unipotent labels it carries each partition to the same partition at the new index: field and inverse-transpose fix the split general linear unipotent labels, as is also seen on the flag characters by Young's triangular rule. Consequently the corrected eigenvalue multisets agree in every row block. Rational blockwise conjugacy gives the required Levi correction. Every such correction preserves the unordered pair on the target. It transports the two invariant lines just constructed, so fixes the isomorphism class of their common $H_L$-character. Equivariance of $J^L$ fixes $\tau$ under the corresponding pinned maps of $L$. On the Levi these actions and their duals factor through the pinned graph--field group there. Pulling back its comparison gives equal inducing classes over $\mathbb Z^2$ for $L\rtimes\mathbb Z^2$ and $C_{L^*\rtimes\mathbb Z^2}(s)$.

Finally induce on the unordered opposite pair with these projective coefficients. The unitary part of opposite unipotent averaging identifies the two induced realizations; the reverse operator is its inverse, and transport commutes with polar decomposition. These operators therefore retain the inducing multiplier, as in Theorem~\ref{thm:patch-opposite-pair-operators}. On the target one may verify invertibility directly in the common $H_L$-covariant function model: on each coset of $H_L K$ the two realizations restrict to the connected opposite inductions for $K_L\subset K$, and averaging is the connected operator there. The subgroup $C_{L^*\rtimes\mathbb Z^2}(s)$ maps onto $\mathbb Z^2$ by the blockwise conjugacy just proved and intersects $H_0$ in $H_L$, as required. The proof with unitary parts uses only the two parabolics and also works over the pulled-back base. Restriction to the unique $\rho$- and $u$-spaces now gives equal alternating values. This proves the assertion, including when the internal character $\eta$ is nontrivial.
\end{proof}

\subsection{Reduction to a sign on split spin factors}
\begin{corollary}\label{c:ncspinonly}
Under the hypotheses of Theorem~\ref{t:ncglobal}, for the ordinary graph--field actions with the prescribed Whittaker and descent conventions, the discrepancy on every full inertia has order dividing two. Only a split spin return factor with a noncyclic effective graph--field image and internal stabilizer of order two can contribute. In even rank its internal stabilizer must be the fixed line of the graph on the covering centre. At rank four use the pinning transport identifying the relevant involution with the vector graph.
\end{corollary}
\begin{proof}
For each rational simple factor let $Z$ be the geometric centre (on points) of the simply connected cover of its adjoint dual. The component group of the semisimple centralizer embeds in $Z$ by the covering commutator \cite[Corollary~2.9]{bonqi}. The local discrepancy has order dividing both $\exp Z$ and $\exp(\bigwedge^2 T_j)$ by Corollary~\ref{c:ncglobalbound}, taking $T_j$ itself as external group. The field image is cyclic. For a split factor the abelian diagram image is cyclic of order at most two, except for a possible order-three triality image on $D_4$. A subgroup of a product of a cyclic field group with a cyclic diagram group of order $e$ has exterior square of exponent dividing $e$, by the cyclic projection and its kernel. In the triality case $\exp Z=2$, so the contribution is one. In twisted types $\prescript{2}{}{A},\prescript{2}{}{D},\prescript{2}{}{E}_6,\prescript{3}{}{D}_4$ the allowed diagram centralizer of the twisting element is generated by it. On rational points this generator is a field power, so the pinned return group is cyclic. This includes twisted $D_4$ since the centralizer in $S_3$ of either twisting element is cyclic. Among split groups with a diagram involution, type $A$ is settled by Theorem~\ref{t:ncA}; in $E_6$ the covering centre has order three. This leaves split $D_n$, $n\ge4$, with a graph involution and a field generator $f$ of even order.

Take the pure graph $\gamma$ and pure field $f$ generating $T_j$ in this case. Let $A_j$ be the local internal stabilizer of the connected label $v_j$. Identify it with its image in $Z$. Choose lifts $e_\gamma,e_f$ in its actual inertia extension, including rational corrections fixing the parameter and preserving $v_j$. Choose a geometric spin lift $\check s$ of the parameter. Lift each corrected map to the simply connected cover using the pinned graph and the relevant power of prime Frobenius. Write $z_a=\dot a(\check s)\check s^{-1}\in Z$ in additive notation for $a=\gamma,f$. Then the commutator in $A_j$ has image
\begin{equation}\label{e:ncspincomm}
     w=(1-f)z_\gamma+(\gamma-1)z_f,\qquad
     \Delta_j(\gamma,f)_{\rm alt}=\varepsilon_j(w).
\end{equation}
For the first identity compose the two corrected maps in both orders on $\check s$. The uncorrected geometric graph and field maps commute, so their corrected commutator is inner by a lift of the rational commutator. Its defect is the displayed difference, independently of central changes in the inner lifts. Changing $\check s$ adds commuting coboundary terms which cancel. Changing the inertia representatives changes $w$ by $[A_j,T_j]$, on which $\varepsilon_j$ is trivial. The second identity is Proposition~\ref{p:ncorbit} at the local reference. The extendible transversal member used in \eqref{e:ncfactors} is fixed on $T_j$; the same formula applies there even if a different fixed reference was used to compute $\varepsilon_j$.

For even $n$, $Z=C_2^2$, $f$ acts trivially on it, and $\gamma$ interchanges the two spin nodes. Thus $w=(\gamma-1)z_f$ lies in the vector-kernel line $\langle\epsilon\rangle=(\gamma-1)Z=Z^\gamma$. If $A_j=Z$ this line is $[A_j,T_j]$, and if $A_j=1$ there is nothing to test. The only intermediate stable line is $\langle\epsilon\rangle$. On that line a correction of $f$ centralizing the chosen vector lift gives $w=0$, because then $z_f\in\langle\epsilon\rangle$. This must be a correction preserving the connected label. For odd $n$, $Z=C_4$, $\gamma=-1$ and $f$ acts by its odd field exponent $q_0$. Both summands of $w$ belong to $2Z$, which again equals $[Z,T_j]$. Thus only $A_j=2Z$ can contribute and, in a cyclic coordinate,
\[
              w=(1-q_0)z_\gamma-2z_f \pmod4 .
\]
These calculations and \eqref{e:ncfactors} prove the assertion for every central gluing.
\end{proof}

The Clifford classes therefore agree on every orbit if each rational factor stabilizer acts through a cyclic group, or if no split spin factor has the indicated action. This includes split connected finite quotients for algebraic pinned vertex actions: on each absolute factor stabilizer only the abelian diagram image acts. The comparison also holds for arbitrary central gluings of type $A$ factors. At every vertex under consideration the odd-primary parts of the two classes agree. If $B_0$ is elementary abelian of exponent two, only factors fixed as rational factors by all of $B_0$ can contribute. Indeed every alternating character on a proper subgroup extends to $B_0$ via a vector-space complement, and corestriction of the restriction is the even-index power. Even for the surviving factors \eqref{e:ncfactors} takes the product of the signs, allowing cancellation at a particular vertex.

\begin{example}[All labels of the two unitary triples]\label{ex:ncD8all}
Return to the $D_8(25)$ parameter of Example~\ref{ex:small}, with $T=\langle\gamma,F_5\rangle$. Its connected unipotent labels are the nine ordered pairs of the partitions of three. Each unitary factor has labels $1$, $\mathrm{St}$ and $w=(2,1)$; the two sign planes contribute only tori. The internal component has order two and acts through the simultaneous reflection on the sign planes, fixing all nine pairs. There are two internal members above each. The smaller-field correction exchanges the two triples whereas the vector graph preserves their factors; the individual unitary labels are fixed by the induced transports. Each of the six unequal ordered pairs therefore has cyclic orbit stabilizer in $T$. This proves comparison for its two members. Among the three equal pairs, $(1,1)$ and $(\mathrm{St},\mathrm{St})$ give the semisimple and regular covering orbits, respectively (use the torus identities for $1$ and Steinberg). Theorems~\ref{t:ncreg} and~\ref{t:ncflags} give equality of classes on both orbits. For the cuspidal orbit $(w,w)$ the equality follows from Theorem~\ref{t:eight} and the inverse diagonal slope. This accounts for all $18$ members of the series. As in Example~\ref{ex:small}, this is a rational-factor calculation.
\end{example}

\begin{example}[An exceptional spin series with fifty noncuspidal members]\label{ex:ncD10all}
In the same construction over $\F_{25}$ take $m=4$. The source is now split $\Spin_{20}(25)$. In the vector lift the two anisotropic sign planes are followed by two primary spaces, each a four-dimensional hermitian space over $\F_{625}/\F_{25}$. The connected unipotent labels are pairs of unipotent labels of $\mathrm U_4(25)$. The negative vector spectrum differs from the original even geometrically: the selected order-thirteen eigenvalues have exponents $\pm1$ and the negatives of those with exponents $\pm5$. Thus the internal component is just the simultaneous reflection on the sign planes and fixes all labels. The fifth power has the negative spectrum up to permutation, with the same rational primary types. As in Example~\ref{ex:small} it exchanges the two primary labels. In particular for every equal pair its stabilizer has $A_j=\langle\epsilon\rangle$ and $w=\epsilon$ in \eqref{e:ncspincomm}: a correcting smaller-field map must take the vector lift to its negative. Here the value of the prescribed character on the nonidentity commutator matters.

There are five unipotent labels on a unitary four-space. They all belong to its principal series: the five partitions of four exhaust the unipotent labels, and the relative Weyl group of type $B_2$ has five simple modules in its positive Hecke algebra. Apart from trivial and Steinberg, each label occurs exactly once in the permutation character of isotropic $k$-spaces for some $k=1$ or $2$. Indeed at parameter one the two remaining linear characters of the dihedral group of order eight are trivial on exactly one of its two simple reflections; the two-dimensional reflection representation has a one-dimensional fixed space for each. Restriction to a rank-one parabolic Hecke algebra preserves these multiplicities by deformation. This gives the claim at the finite unitary parameters.

Fix an equal pair of one of those three middle labels and let $u$ be either internal member. In each hermitian primary space choose a pair of opposite totally isotropic $k$-spaces for the same $k$ as above, and take their sums across the two primary spaces. These are opposite totally isotropic spaces of dimension $r=4k$ over $\F_{25}$ in the natural orthogonal space. The vector parameter stabilizes both. Move this ordered pair to the standard pair by a rational isometry of determinant one (the remaining nondegenerate space has positive dimension and supplies a determinant correction). The stabilizer of the ordered pair is the Levi of the node $r=4$ or $8$ in $D_{10}$; both nodes are fixed by the pinned graph. The source and dual standard parabolic and Levi are consequently stable under graph and field. In the connected centralizer, the first parabolic cuts out the two unitary $k$-space parabolics and the full sign-plane tori.

Corrections of the graph and smaller field can be chosen inside the dual Levi. To check this, transport the ordered pair with any rational correction fixing the projective parameter. Its two spaces have the same dimension $k$ in each hermitian primary space and zero sign-plane part: the corrected automorphism permutes the primary spaces and respects the rational form. The connected vector centralizer is transitive on such ordered pairs, by Witt extension on each hermitian space. These unitary isometries have determinant one on the underlying orthogonal space, and their images are rational elements of $K$. Adjust the correction by such an element to preserve the ordered pair. This proves the rational Levi assertion, including for the smaller field which negates the vector lift.

Write $P_K=K_L U_H$ for the connected parabolic. Inside $u|_K$ there is just the chosen connected constituent, since the internal component fixes it. Hence $\dim (V_u)^{P_K}=1\cdot1=1$. Its $H_L$-character $\eta$ is trivial on $K_L$ and fixed by the corrected transports. The coefficient $(J^L)^{-1}(\eta)$ is on the semisimple orbit: its connected-cover unipotent label is trivial by orbit descent, and the trivial unipotent character is uniform, so its torus scalar products distinguish it from every other irreducible. The corresponding covering member is the semisimple character. By Theorem~\ref{t:ncflags} the Levi classes agree. Inducing from this stable parabolic gives the two prescribed constituents with multiplicity one, by reciprocity and the prescribed induction identity. Proposition~\ref{p:ncHC}, in its multiplicity-one form, now proves equality for each middle equal pair. In particular $\varepsilon_j(\epsilon)=1$ on these three orbits.

The equal trivial and Steinberg pairs are the semisimple and regular orbits. The twenty unequal ordered pairs have cyclic stabilizer, as above. Each of the $25$ pairs has two internal members, so the Clifford classes agree for all $50$ characters. All are noncuspidal: no connected unipotent label on the unitary four-space is cuspidal, and the connected-centre cuspidality criterion applies to a covering character. The calculation takes place on the rational return factor.
\end{example}

\subsection{A free connected normalization detected by the spin commutator}
The quantifier on $\mathcal D_{\rm HL}$ matters in the noncuspidal construction. We first construct the two choices on a single Harish--Chandra series, then check coherence beyond that series and realize the difference at a vertex.

\begin{lemma}[The rational vector lift on the residual locus]\label{l:nc-vector-lift}
In the residual spin situation of Corollary~\ref{c:ncspinonly} take $Q=q_0^h$ with $f=F_{q_0}$ of even order $h$, and $A_j=\langle\epsilon\rangle$. Every vector lift $t$ of $s_j$ is rational over $\F_Q$. There is a label-preserving correction of the vector graph fixing $t$. In either parity of the spin rank, $w=\epsilon$ precisely when a label-preserving correction of $f$ carries $t$ to $-t$. In that case the two sign spaces are nonzero, have equal dimension, and have the same rational Witt type.
\end{lemma}
\begin{proof}
Take a rational adjoint correction $m$ so that $mf$ fixes the parameter and preserves the connected label. Its action on vector lifts sends $t$ to $\pm t$. Its $h$th power sends $t$ to itself, since $h$ is even. This power is $\operatorname{Int}(m_h)F_Q$, where $m_h=m f(m)\cdots f^{h-1}(m)$ is rational, centralizes $s_j$, and fixes the label: $F_Q$ is the identity on the finite adjoint group. Thus $m_h$ lies over $A_j$ and its vector action fixes $t$, by the definition of the vector-kernel line. Consequently $F_Q(t)=t$.

An internal representative of $\epsilon$ commutes with $t$ in the vector group and lies outside the connected vector centralizer. Off the sign spaces the vector centralizer is a product of connected general linear groups; the determinant-one condition gives an extra component exactly when both sign spaces occur, represented by simultaneous determinant reversal on them. Both have even dimension. Since $t$ is rational they are separately rational. On the connected unipotent product label the two separate vector graph actions must each fix their label: their product fixes the tensor and the two factors are distinct positions. Inner-diagonal actions have no effect on a connected unipotent label, by unipotent isotypy. A rational reflection in just one sign space therefore preserves the label and fixes $t$. Its product with the inverse of the pinned vector graph representative is a rational proper correction. This gives $z_\gamma\in\langle\epsilon\rangle$ and $(1-f)z_\gamma=0$ in \eqref{e:ncspincomm}, also for odd rank. The kernel of $\gamma-1$ on the spin centre is precisely the vector-kernel line in both parities. This proves the test; different label-preserving corrections differ internally by that line. If $f$ negates the corrected vector lift, it interchanges the sign spaces up to a rational similarity. Indeed a rational adjoint correction is represented by a rational proper similitude, by Lang for the scalar torus. Similarity and field power preserve the discriminant square class in even dimension over a finite field, giving the Witt-type assertion.
\end{proof}

\begin{proposition}[The split sign planes]\label{p:free-spin-pair}
Take $X=\Spin_{16}^+(25)$ and the two unitary triples from Example~\ref{ex:small}, but put the eigenvalues $+1,-1$ on two \emph{hyperbolic} planes. Let $s$ be the projective vector parameter and $T=\langle\gamma,F_5\rangle$. Above the connected unipotent label $(w,w)$, $w=(2,1)$, both members are noncuspidal. There are two supported connected comparisons compatible with the proper Levi prescriptions on this series. Interchanging them reverses the alternating value of the discrepancy on $(\gamma,F_5)$. Exactly one pairs the extendible source member with the extendible target member.
\end{proposition}
\begin{proof}
Let $t\in\SO_{16}^+(25)$ be the vector lift. The other two primary spaces are hermitian triples with eigenvalue pairs $\{\lambda,\lambda^{-1}\}$ and $\{-\lambda^5,-\lambda^{-5}\}$, where $\lambda$ has order $13$. Their six norm planes have even total anisotropic parity. Replacing the two sign planes by hyperbolic planes leaves the ambient space split. The spectra of $t$ and $-t$ differ over the algebraic closure, since $5\not\equiv\pm1\bmod13$. Hence the entire geometric projective centralizer lifts to vector isometries commuting with $t$. Its component group $C=C_2$ is represented by reflecting both sign planes. These reflections can be taken rationally. The component fixes $v=(w,w)$ and $A=C$. The field takes the spectrum of $t$ to the negative spectrum, interchanging the two unitary primary spaces after negation. The primary hermitian forms are isometric and the two sign planes are both hyperbolic. Rational orthogonal conjugacy therefore corrects the field; a sign-space reflection centralizing the parameter corrects its determinant if necessary. The graph can be corrected to a reflection on one sign plane. Both corrected maps preserve $v$. Every field correction takes $t$ to $-t$, so \eqref{e:ncspincomm} gives $w_{\rm comm}=\epsilon$. In particular the two extensions of $v$ to $H_0$ have opposite alternating obstructions over $T$, and both labels are $T$-fixed by the reference actions. The same assertions hold on the source by the self-twist formula of Proposition~\ref{p:ncorbit}.

Let $S$ be the product of the two split sign-plane tori. The centralizer $L^*=C_{\mathbf X^*}(S)$ is a rational Levi with two moving lines and residual orthogonal space of dimension twelve. The connected centralizer of $s$ is contained in $L^*$, and $H_L=C_{L^*}(s)=K$ on rational points, since the nonidentity component inverts $S$. The unipotent coefficient $v$ is cuspidal on $K$. Its source partner in $L$ is cuspidal: in a connected-centre regular embedding the split central ranks of the Levi and its dual centralizer agree (the two sign coordinates), and the connected label is cuspidal \cite[Lemma~2.7]{malle}. The common central torus of the embedding cancels in this rank comparison. The coefficient is nongeneric since its connected centralizer has the two positive-rank unitary factors, by Lemma~\ref{l:nctoralcusp}. Induction on the target is simply $\Ind_K^{H_0}v$, the sum of its two extensions, each once. In particular both source members are induced from a proper rational Levi.

The positive comparison algebra here is scalar, the inducing inertia quotient is trivial and the length-zero group is $C_2$. For a proper intermediate rational Levi containing $L^*$, a nonzero split cocharacter defining it in $Z(L^*)^\circ$ lies in $S$ (the residual orthogonal group is semisimple). Inversion on $S$ fixes no such cocharacter. Thus the nonidentity support occurs in no proper intermediate Levi. The two choices for its unit in the supported comparison algebra differ by the nontrivial character of $C_2$, are covariant whenever one is covariant, and induce the same proper-Levi comparisons, by the support and transport properties of \cite[Theorems~13.1 and~13.5]{AM26}. The Whittaker rule on generic-origin data places no prescription here. Tensoring the target with this character interchanges the two extensions of $v$ and changes the discrepancy by its evaluation on $\epsilon$, namely $-1$. There is a genuine reference extension on each side, by Theorem~\ref{t:ncglobal}. With exactly two fixed labels and opposite multipliers, each side has a unique extendible member.
\end{proof}

\begin{lemma}[Two coherent prescribed systems]\label{l:spin-global-flip}
The two choices of Proposition~\ref{p:free-spin-pair} occur in coherent connected systems with the same cuspidal maps, the same Whittaker prescriptions, and compatibility with rational Harish--Chandra induction. They are distinguished by a determinant character. 
\end{lemma}
\begin{proof}
Start with any system of comparisons obtained by descent as in \cite[Proposition~14.11 and \S15]{AM26}. We construct an involution on such systems. At the split simple spin stages over $\F_{25}$ consider parameter and connected-label pairs with the following properties, phrased symmetrically in the two vector lifts.
\begin{enumerate}
\item There is a rational vector lift $t$. Some non-sign, self-reciprocal Frobenius orbit $a$ of eigenvalues has multiplicity of opposite parity to that of $-a$, counting zero for an absent orbit.
\item At least two distinct unitary primary factors have unipotent labels with $2$-core of size at least three.
\item Both sign spaces are hyperbolic, allowing the zero space, and both their unipotent labels belong to the split principal series. On a torus or a zero space use the trivial label.
\end{enumerate}
Here a unitary primary factor corresponds to a self-reciprocal Frobenius orbit different from $\{1\},\{-1\}$. The first condition implies that $t$ and $-t$ are geometrically nonconjugate. For every vector lift of an internal centralizer element define
\[
                 d_t(h)=\det\bigl(h|_{V_{+1}(t)}\bigr).
\]
Such a lift commutes with $t$. The sign spaces have even dimension, so both lifts of $h$ give the same determinant. The determinant over all non-sign reciprocal pairs is one, and $h$ is proper, so the determinants on the two sign spaces agree. This proves independence of the choice $t$ or $-t$. Thus $d_t$ is a component character on $H_0$, trivial on $K$. Replace $J(\rho)$ by $d_t\otimes J(\rho)$ on the selected pairs. The predicates are constant on the internal orbit: determinant components act on orthogonal factors by inner or graph maps and fix principal-series membership. Field, graph and based isomorphism transports preserve the three conditions and the determinant. A nonidentity twist requires two nonzero sign spaces and the two unitary cores from (2), hence spin rank at least eight. In particular the triality choice at $D_4$ is immaterial.

We verify compatibility with all rational Levi inclusions, since local freedom at one rank by itself would not prove the lemma. In a standard rational parabolic of a split even orthogonal space write its vector Levi decomposition as
\[
             \bigoplus_i(W_i\oplus W_i^\vee)\ \perp\ V_{\rm res}.
\]
The residual vector parameter is the restriction to $V_{\rm res}$. On a self-reciprocal non-sign orbit each hyperbolic pair adds an even multiplicity, since the Frobenius orbit in $W_i^\vee$ is the same as its reciprocal orbit in $W_i$. On the sign spaces it adds hyperbolic summands. Rationality of the vector lift agrees with rationality on the residual space when that space is nonzero: a lift of a rational projective parameter has Frobenius value $t$ or $-t$, with the same sign on the residual block. With no residual block condition (1) is impossible. Thus the parity test and the Witt types in (3) are inherited in both directions.

On a unitary primary space the connected parabolic has Levi consisting of the residual unitary group and general linear factors from the moving isotropic spaces. All unipotent general linear labels are in principal series. Ordinary unitary Harish--Chandra series are indexed by the $2$-core, and transitivity therefore preserves the residual core in every constituent; an orbit appearing only in the hyperbolic part has empty core \cite{unitarybranch}. On a sign space, the same transitivity and uniqueness of cuspidal support show that principal-series membership upstairs is equivalent to principal-series membership on the residual orthogonal group when the sign space is hyperbolic. Indeed the general linear factors again have toral cuspidal support, and a rational Levi of a Borel has split toral support on the residual group. These arguments apply to the restriction to connected groups of the actual centralizer-intersection induction by Mackey: the terms are connected parabolic inductions up to conjugacy. Thus (2) and the label test in (3) hold either on both sides of a branching or on neither. The determinant restricts exactly to its residual version, since the determinants on the sign parts in $W_i$ and $W_i^\vee$ cancel. It restricts trivially if there is no residual sign space. This proves that tensor transport commutes with the connected induction and its actual Levi coefficient, including intermediate Levis.

Every cuspidal member keeps its prescribed value. If $d_t$ can be nontrivial, both sign spaces occur. A positive semisimple-rank sign factor with a principal-series label excludes unipotent cuspidality. A hyperbolic sign plane in a residual semisimple orthogonal factor contributes an extra split central torus to its connected centralizer and is excluded by the regular-embedding cuspidality criterion. The common central torus of the regular embedding contributes the same split rank on both sides. Sign planes in moving general linear factors belong to paired isotropic summands, whose determinants cancel. If the residual orthogonal group is a torus or is trivial, the determinant is one directly. Thus the determinant restricts trivially to the actual cuspidal inducing inertia. The selected series also have nongeneric inducing origin: their two nontrivial unitary cores persist on the cuspidal support, whereas a generic cuspidal origin has toral connected centralizer. Hence the fixed Whittaker prescriptions are unchanged.

We realize the tensor operation on the supported comparison algebras. Fix a cuspidal inducing datum $c$ and its connected coefficient summand in the balanced induction model of \cite[Lemma~12.3 and Proposition~12.4]{AM26}. Let $\mathscr K_c$ be its actual parabolic-preserving support group and $\mathscr I_c$ its inducing inertia. The determinant is a character on $\mathscr K_c$, trivial on $\mathscr I_c$, and therefore defines
\[
 \chi_c:\Omega_c=\mathscr K_c/\mathscr I_c\longrightarrow\{1,-1\}.
\]
It is trivial on the connected positive generators. Writing the comparison algebra as $\mathscr A_c=\bigoplus_{\omega\in\Omega_c}\mathscr B_cU_\omega$, multiply the unit on support $\omega$ by $\chi_c(\omega)$. Lemma~\ref{lem:homogeneous-character-rescaling} gives an algebra involution fixing $\mathscr B_c$ and preserving the identity-support trace. On constituents this is tensoring by $d_t$. The determinant restriction proved above identifies the characters on every intermediate Levi support, so the same lemma makes these changes commute with the homogeneous induction-in-stages inclusions. Torus scalar products are preserved since $d_t$ is trivial on the connected centralizer; transport invariance gives the diagonal and pinning-change laws.

We verify descent on the actual fixed algebras. In the notation of the diagonal-invariant descent construction of \cite[Proposition~14.11]{AM26}, let $\mathbf G_{\rm der}=\mathbf N$ be simply connected, let $\tau$ be the inducing cuspidal character of $L$, and let $\rho$ be its chosen constituent on $N_L=N\cap L$. Then
\[
 \End_G(R_L^G\tau)
   \simeq\End_N(R_{N_L}^N\rho)^{D_\rho},
 \qquad D=G/N.
\]
Under the target comparison, each $d\in D_\rho$ fixes the positive algebra and acts on a length-zero unit by
\[
                  d(U_\omega)=\beta_d(\omega)U_\omega.
\]
Determinant rescaling commutes with this action on every homogeneous component. It therefore restricts to the fixed algebra by Lemma~\ref{lem:homogeneous-character-rescaling}.

This restriction is the determinant change on the actual descended target. To see this at the level of supports, let $A'$ be the component image of the actual rational target for $G$, and let bars denote component images of the support and inducing-inertia groups in the target for $N$. The fixed supports identify by
\[
 \frac{\overline{\mathscr K}_N\cap A'\overline{\mathscr I}_N}
      {\overline{\mathscr I}_N}
 \simeq
 \frac{\overline{\mathscr K}_N\cap A'}
      {\overline{\mathscr I}_N\cap A'}.
\]
A representative on the left is changed to one on the right by multiplication by an element of the inducing inertia. The determinant is trivial there, so both representatives have the same character value. The balanced tensor relation consequently gives the same rescaled operator, with the restricted coefficient extension. Diagonal transport makes the result independent of the constituent chosen below the inducing character. This proves compatibility with coupled central quotients using their actual rational images.

Products use the product character on the product support group. Ordinary tensor permutation and evaluation on rational return factors preserve this prescription. Inflation along a $z$-extension identifies the homogeneous operators in a kernel-trivial series and hence commutes with the rescaling. The common fibre product of two such extensions gives independence of the extension, as in the same descent proposition.

The standard-Levi calculation above verifies compatibility when the ambient simple factor is split spin. A nontrivially modified split $D_r$, $r\ge8$, occurs as a proper rational Levi factor of a rational simple group only in a larger split $D$ return: this follows by inspection of the connected standard subdiagrams; in twisted $D$ the fork of such a subdiagram retains its twist. Exceptional types have rank at most eight. Other simple stages can therefore retain their original comparisons. We have obtained an involution of the full coherent system, with all the stipulated based transports. In Proposition~\ref{p:free-spin-pair} the two unitary triples have core $(2,1)$ and the indicated parity imbalance; the double reflection has $d_t=-1$. The involution interchanges the two local choices.
\end{proof}

\begin{theorem}[A coupled vertex detects the choice]\label{t:spin-BT-choice}
There exist a tamely ramified group over $\mathbb Q_5$ splitting
over an unramified extension, a vertex and a noncuspidal diagonal
orbit for which the Clifford class comparison depends on the
coherent choice of $\mathcal D_{\rm HL}$. For one choice the
source and target classes agree on the full inertia quotient
$C_2^2$. For a second choice their ratio is the nontrivial element
of $H^2(C_2^2,\C^\times)$.
\end{theorem}
\begin{proof}
Take two ambient factors of absolute type $D_{16}$ with cocharacter lattice
\[
 Y=(Q_{16}\oplus Q_{16})+\{(p,p):p\in P_{16}\},
\]
where $Q_{16}\subset P_{16}$ are the root and weight lattices in the usual orthogonal coordinates. We construct the inner form and the component representatives together. Put $F=\mathbb Q_5$, $\pi=5$, and let $(U,q)$ be a split $16$-dimensional quadratic space with a hyperbolic basis and associated unimodular lattice $U_{\mathcal O}$. A split adjoint $D_{16}$ factor is $D_{\rm ad}=\operatorname{PGSO}(V)$ for
\[
 V=U\oplus U,\qquad q_V(u,w)=q(u)+\pi q(w).
\]
Take $L=U_{\mathcal O}\oplus U_{\mathcal O}$, so that $\pi L^\vee=\pi U_{\mathcal O}\oplus U_{\mathcal O}$. The periodic chain
\[
       L\supset \pi L^\vee\supset \pi L
\]
represents the middle vertex. Indeed, in a hyperbolic apartment the first eight hyperbolic pairs have coordinate zero and the other eight have coordinate one half, up to Weyl conjugacy. The integral roots $\pm e_i\pm e_j$ are exactly those with both indices in the same block. They span a subsystem $D_8\times D_8$ of full rank. The two quadratic spaces for these branches are $L/\pi L^\vee$ with form $q_V$ modulo $\pi$, and $\pi L^\vee/\pi L$ with form $\pi^{-1}q_V$ modulo $\pi$. Both are identified with $(U_{\mathcal O}/\pi U_{\mathcal O},\bar q)$.

Let $r$ interchange the vectors of the last hyperbolic pair in $U$ and fix the other pairs. Consider the projective classes of
\[
        A(u,w)=(ru,rw),\qquad S(u,w)=(\pi w,u).
\]
The first is a proper isometry. The second is a proper similitude of multiplier $\pi$ and determinant $\pi^{16}$. They commute, $A^2=1$ and $S^2=\pi\,1$. Both classes preserve the vertex. Indeed $A$ fixes each lattice, whereas $S(L)=\pi L^\vee$ and $S(\pi L^\vee)=\pi L$. On the two graded spaces $A$ induces $r$ on each, and $S$ interchanges them by the identity in the displayed identifications, using division by $\pi$ on the return. Choose identical split pinnings on the two branches. In the hyperbolic basis take the root maps for $e_i-e_{i+1}$, $1\le i\le7$, in the usual upper-triangular pinning and take the root map for $e_7+e_8$ to be the $r$-conjugate of that for $e_7-e_8$. Then $r$ fixes the first six root maps and exchanges the last two. Thus $A$ acts by the pinned vector graph on both branches and $S$ by their pinned exchange.

Write $D_{\rm sc}=\Spin(V)$. The split group with lattice $Y$ is $(D_{\rm sc}\times D_{\rm sc})/\Delta Z(D_{\rm sc})$, since the added cocharacters modulo $Q_{16}^2$ form the diagonal $P_{16}/Q_{16}$. The diagonal homomorphism from $D_{\rm sc}$ therefore factors through an $F$-embedding $\delta:D_{\rm ad}\hookrightarrow (D_{\rm sc}\times D_{\rm sc})/\Delta Z(D_{\rm sc})$. In particular $\delta(A)$ and $\delta(S)$ are actual $F$-points of this split group. Descend over the unramified quadratic extension by $\operatorname{Int}(\delta(S))\circ\mathrm{Fr}$, where $\mathrm{Fr}$ is the split Frobenius. This is an inner descent datum because $\delta(S)^2=1$. The product of the middle vertices is a stable point facet. It gives a vertex of the inner form by unramified descent of the building \cite{KalethaPrasad2023BT}. Both elements belong to its rational stabilizer since their matrices are defined over $F$ and their projective classes commute with $S$.

The product pinning descends through the central isogeny on the reductive quotients and is stable under the exchange followed by $F_5$. It is therefore a rational pinning for the descended quotient. Let $a,b$ be the components of $\delta(A),\delta(S)$, respectively. Their four products induce distinct based diagram automorphisms on the geometric quotient. Since the connected quotient acts by inner automorphisms, they give four distinct components. The Kottwitz bound of Section~\ref{s:issues} is $|Y/(Q_{16}\oplus Q_{16})|=4$ \cite{HainesRapoport2008Parahoric}. Thus the full rational component group is $B=\langle a,b\rangle\simeq C_2^2$, and the displayed elements give rational pinning-preserving representatives for every component, as required in condition~\textup{(P)}. In each absolute branch pair the quotient Frobenius is $bF_5$. The rational simply connected derived cover consequently has two factors $\Spin_{16}^+(25)$. On each factor $a$ induces $\gamma$ and $b$ induces $F_5$. Both preserve each of the two rational factors.

We check rational parameter descent through this specific lattice. In a pair of $D_8$ branches write $Z(\Spin_{16})=\langle\epsilon,z\rangle$, where $z$ maps to $-I$ in the vector group. Both generators have order two. In the dual simply connected covering group of one pair the annihilator of $Q_{16}$ is
\[
 D_{\max}=\{(\epsilon^i z^u,\epsilon^j z^u):i,j,u\in\F_2\}.
\]
Indeed $Q_{16}/(Q_8\oplus Q_8)$ is generated by a pair of vector weights, imposing equality of the two exponents $u$. The annihilator of $P_{16}$ inside it is $\langle(\epsilon,\epsilon)\rangle$: an ambient vector weight reads $u$, and the half-sum spin weight restricts to a half-sum in each branch and reads $i+j$ once $u=0$. More generally it reads $i+j$ on $D_{\max}$ on choosing the same $z$ and the same half-sum convention in both branches, since the two values on $z^u$ cancel. These assertions also follow directly from $P_{16}=\mathbb Z^{16}\cup(\mathbb Z+\tfrac12)^{16}$. It follows that the finite dual of the coupled quotient is $\Spin_{16}^4/D_Y$ with
\[
 D_Y=\{(d_1,d_2)\in D_{\max}^2:
                 d_1|_{P_{16}}=d_2|_{P_{16}}\}.
\]
In particular $(d,d)\in D_Y$ for every $d\in D_{\max}$; this diagonal inclusion is essential to the parameter construction.

Let $F_0=F_5$ and lift the vector element $t$ of Proposition~\ref{p:free-spin-pair} geometrically to $x\in\Spin_{16}$. Take $s$ to be the image of
\[
                    (x,F_0x;\ x,F_0x).
\]
Since $F_0^2(x)x^{-1}\in\langle\epsilon\rangle$, its Frobenius defect is a diagonal pair from $D_{\max}$. Thus $s$ is rational. For $b$, choose a rational vector isometry $m\in\SO_{16}^+(25)$ with $mF_0(t)m^{-1}=-t$, as in the proposition. Lift $m$ to $y\in\Spin_{16}$ and use the correction represented by $(y,F_0y;y,F_0y)$. Its image is rational for the same reason as $s$. After exchange the vector defect on each branch is $-I$: on the second branch apply $F_0$ to the first equation and use $F_0^2(t)=t$. Hence the two central defects in one spin pair have the same $z$-exponent and belong to $D_{\max}$. Duplication kills them in $D_Y$. For $a$ use a rational proper vector correction making the graph a reflection on a sign plane, and use the same duplicate-lift construction. Both vector defects are then $+I$. This proves full external rational stability in the coupled group itself.

Choose the connected unipotent label $(w,w)$ on the first rational factor and $(1,1)$ on the second. These labels define one on the connected centralizer of $s$: the adjoint projections identify its connected root factors up to central isotypy, which preserves their unipotent labels. Each displayed transporter preserves them. By the common orbit identification of Theorem~\ref{t:ncglobal} the corresponding source diagonal orbit has $B_0=B$ and a reference with full inertia. It is noncuspidal: for example its covering label has the two split sign-plane tori, giving positive split rank in the centre of the semisimple-source connected centralizer, contrary to the cuspidality criterion. In \eqref{e:ncfactors} both stabilizers are the whole of $B$, each effective map identifies $B$ with $T$, and there is no even-index transfer. The second local label is on the semisimple orbit and contributes one in both systems. On the first, Lemma~\ref{l:spin-global-flip} multiplies the alternating discrepancy by $d_t(\epsilon)=-1$. Since $H^2(C_2^2,\C^\times)$ has order two, exactly one system gives equality of the classes. On the group itself, changing the comparison tensors the target character with the pullback of $d_t$ from the first rational factor. On the commutator of the two displayed external lifts that pullback has value $-1$ by \eqref{e:ncspincomm}. The scalar obstruction of this one-dimensional internal character therefore reverses the alternating value, independently of a choice of section. The common scalar class from the source cancels in the ratio by \eqref{e:classes}. 
\end{proof}

\subsection{Propagation to all sizes in the two-primary family}
\begin{proposition}\label{p:spin-core-propagation}
Retain the eigenvalues of Proposition~\ref{p:free-spin-pair}, now with any common multiplicity $m\ge1$ on the two unitary primary spaces. Allow either two anisotropic sign planes or two hyperbolic sign planes. The ambient group is split of rank $2+2m$ and the external group here is $T=\langle\gamma,F_5\rangle$. For unequal unitary partitions the two Clifford classes agree for every coherent normalization under consideration. For an equal pair $(\alpha,\alpha)$ its full-inertia discrepancy equals the discrepancy at its common unitary $2$-core, with the same choice of sign planes. Use value one at the empty core. In particular, the classes agree for every member of the anisotropic-plane family and every $m$. For hyperbolic planes it suffices to compare the classes at each staircase core. For core $(2,1)$ exactly one of the two normalizations in Lemma~\ref{l:spin-global-flip} gives equality for every partition with that core.
\end{proposition}
\begin{proof}
For $m>0$, $t$ and $-t$ still have different spectra and the internal component fixes every connected unipotent label. The field correction interchanges the two unitary factors. This gives the cyclic assertion for unequal labels. On an equal label both internal members are fixed, with the same discrepancy by Proposition~\ref{p:ncorbit}.

If $\alpha$ is outside its core, choose one predecessor $\mu$ in ordinary Harish--Chandra restriction from $\mathrm U_m(25)$ to $\mathrm{GL}_1(625)\times\mathrm U_{m-2}(25)$. It occurs with multiplicity one and trivial general linear coefficient: within the series of a fixed staircase the relative Weyl groups form the tower of signed permutation groups. Restriction from rank $k$ to $k-1$ removes one corner of the ordered bipartition with multiplicity one. This follows from the ordinary wreath-product branching rule (induce the two symmetric-group labels from their two colour stabilizers and restrict by Mackey), and deformation of the positive Hecke algebras preserves these multiplicities. Here the wreath product is $C_2\wr S_k$ and the two colours are the two characters of $C_2$. This step proceeds to the same $2$-core \cite{unitarybranch}.

Choose a pair of opposite isotropic hermitian lines in each primary space. Their sums are opposite orthogonal isotropic spaces of dimension four over $\F_{25}$. Their common stabilizer is a Levi of the standard node $4$ after rational conjugacy. For $m\ge2$ this node is fixed by the graph, since the ambient rank is at least six and the two fork nodes are the last two. The vector parameter stabilizes the ordered pair. Corrections of graph and field can be taken in the dual Levi: after an ambient correction the transported pair has one hermitian line on each primary space in each of its two entries. Witt transitivity on the two hermitian spaces returns it to the original pair by an element of $K$, exactly as in Example~\ref{ex:ncD10all}. The split source uses the same based standard parabolic and its Levi.

The restriction of $u$ to $K$ is irreducible. Its unipotent-radical invariants contain the connected Levi coefficient $\mu\boxtimes\mu$ with trivial labels on the moving torus and sign tori, exactly once, by the product of the two branching multiplicities. The moving general linear block has four distinct eigenvalues, so its connected centralizer is a torus. The coefficient is fixed by $H_L$ and the corrected generators; its unique isotypic space gives an actual irreducible $H_L$-module $\eta$ fixed by those transports. Frobenius reciprocity and the connected induction law give multiplicity one on both sides for the prescribed pair induced from $(J^L)^{-1}(\eta),\eta$. Projective induction followed by restriction to that unique space identifies the upper and lower discrepancies even if the lower class ratio is nontrivial.

Apply Theorem~\ref{t:ncdescent} on this Levi. The moving special-linear factor contributes one. On the residual spin factor the parameter has two multiplicities $m-2$, with both sign planes unchanged, and the connected label there is $(\mu,\mu)$ by the branching property of Lemma~\ref{l:ncbranch} and connected unipotent isotypy. The standard pinned graph restricts to the residual vector graph, and the field restricts to the same fifth-power map. For $m-2>0$ the two possible internal members have the same discrepancy. For $m-2=0$ the derived residual group is of type $D_2=A_1^2$ and its discrepancy is one by \eqref{e:ncfactors}. This proves the recurrence. At a nonempty staircase in the anisotropic case the connected unipotent label is cuspidal and the connected centre is anisotropic, so the source orbit is cuspidal by the connected-centre criterion and multiplicity-free descent. Item~1 applies. For the hyperbolic case the recurrence retains the actual value at the staircase, as asserted.
\end{proof}

\subsection{A simultaneous normalization for paired unitary core profiles}
The determinant construction can be made separately on each unitary cuspidal-support profile. This removes the parity restriction used in Lemma~\ref{l:spin-global-flip}. The relevant determinant is defined on the inertia of the connected label even when other components of the centralizer negate the vector lift.

Fix the two $25$-Frobenius eigenvalue orbits
\[
 a=\{\lambda,\lambda^{-1}\},\qquad
 b=\{-\lambda^5,-\lambda^{-5}\},\qquad |\lambda|=13.
\]
The four orbits $a,b,-a,-b$ are distinct. The fifth-power map takes $(a,b)$ to $(-b,-a)$. For a rational vector lift $t$ and a connected unipotent label $v$, let $k_{t,v}(c)$ be the $2$-core of the partition on the unitary primary factor indexed by a self-reciprocal non-sign Frobenius orbit $c$. Put $k_{t,v}(c)=\varnothing$ for an absent primary factor. Put $\delta_0=\varnothing$ and $\delta_r=(r,r-1,\ldots,1)$ for $r\ge1$. For an unordered pair $\{r,s\}$ with $r\ne s$ and $\max(r,s)\ge2$, define the condition $\mathcal P_{r,s}$ by requiring
\begin{enumerate}
\item a rational vector lift over $\F_{25}$ and core profile $\delta_r$ at $a,b$ and $\delta_s$ at $-a,-b$, with empty core at every other unitary primary factor, or the profile obtained by negating all eigenvalues;
\item hyperbolic sign spaces, allowing dimension zero, and principal-series unipotent labels on the sign factors.
\end{enumerate}
There is no restriction on the unipotent labels on the nonunitary general linear primary factors. The two possible profiles in (1) are distinct. The condition is invariant under changing $t$ to $-t$, internal conjugacy and the stipulated field and graph transports.

\begin{lemma}[Determinant on label inertia]\label{l:spin-core-twist}
For each unordered pair $\{r,s\}$ above there is an involution $\mathfrak t_{r,s}$ on coherent prescribed systems which preserves the fixed cuspidal maps and Whittaker prescriptions and commutes with rational Levi inclusions and the stipulated transports. On a split spin stage over $\F_{25}$ it acts only on the pairs satisfying $\mathcal P_{r,s}$. On such a pair, choose $v$ below $u$, put $I=I_{H_0}(v)$, and write $u=\Ind_I^{H_0}\sigma$. Then
\begin{equation}\label{e:core-inertia-twist}
 \mathfrak t_{r,s}(u)=\Ind_I^{H_0}(d_t\otimes\sigma),\qquad
 d_t(h)=\det(h|_{V_{+1}(t)})\quad(h\in I).
\end{equation}
The determinant uses a geometric vector lift of $h$. The operation is independent of these choices. The involutions for distinct unordered pairs have disjoint support on every simple stage and commute. On the split-plane orbit with unitary labels $(\delta_r,\delta_r;\delta_s,\delta_s)$, omitting zero-dimensional factors, the operation interchanges the two internal members and reverses the graph--field discrepancy.
\end{lemma}
\begin{proof}
A vector lift of an internal centralizer element takes $t$ to $t$ or $-t$. An element of the second kind carries the unitary core profile to its negation. Those profiles differ in (1), so such an element cannot stabilize $v$. Consequently every element of $I$ has a vector lift commuting with $t$. Both sign spaces have even dimension. Multiplication of the vector lift by $-I$ leaves their determinants unchanged. The determinant on all non-sign primary spaces together is one, and a vector lift is proper. Hence its two sign-space determinants agree. This proves both well-definedness of $d_t$ on $I$ and independence of the choice $t$ or $-t$. It is a character trivial on $K$.

Conjugation by an internal element which negates $t$ exchanges the sign spaces. The equality of their determinants shows that it carries $d_t$ to the determinant for the conjugate label. The same holds for an element fixing $t$. Clifford induction therefore makes \eqref{e:core-inertia-twist} independent of the choice of $v$. Field maps preserve determinants and the two profiles in (1) are exchanged by fifth power. Proper similitudes and the vector graph preserve the determinant, up to the same exchange of sign spaces. This proves transport covariance. The involution squares to the identity since $d_t^2=1$.

We give the compatibility argument on actual induction algebras. For a standard rational Levi use its vector decomposition into paired isotropic summands and a residual orthogonal space. On a unitary primary factor the connected centralizer Levi has the form
\[
       \prod_i\GL_{e_i}(25^d)\times\mathrm U_{m-2\sum_i e_i}(25^{d/2}),
\]
with the evident field notation when the self-reciprocal orbit has degree $d$. Equivalently, each moving summand contributes a general linear factor over the quadratic extension of the unitary defining field. Its unipotent characters have toral cuspidal support. Ordinary Harish--Chandra induction preserves the $2$-core on the residual unitary factor \cite[\S2]{unitarybranch}. In particular an orbit occurring only in moving summands has empty core. The whole function $k_{t,v}$, including its zero values, is therefore preserved along every connected branching. Hyperbolic sign spaces with principal-series labels have the same property on the residual sign factors, by uniqueness of cuspidal support. The two occurrences of the larger core in (1) ensure a nonzero residual orthogonal space. Rationality of a vector lift is then equivalent upstairs and on that residual space, since its Frobenius defect is the same scalar $+1$ or $-1$ on both.

For disconnected induction, restrict to the connected group and apply Mackey. Every term is a connected induction followed by a conjugation, which either fixes the profile or negates it. Thus $\mathcal P_{r,s}$ holds on both ends of each relevant branching, or on neither. A vector element preserving a paired moving summand acts with mutually inverse determinants on its two halves. The determinant $d_t$ on a sign space therefore restricts to the determinant on the residual sign space. This equality also holds after any Mackey conjugation by the preceding choice-independence argument.

Fix an inducing cuspidal datum $c$ and work on its connected coefficient summand in the balanced induction model of \cite[Lemma~12.3 and Proposition~12.4]{AM26}. Every support representative stabilizing that summand preserves its unitary cuspidal-support profile and consequently fixes $t$ in the vector group. Thus the determinant is a character on its actual parabolic-preserving support group $\mathscr K_c$.

Its restriction to the inducing inertia $\mathscr I_c$ is trivial by the cuspidal endpoint argument in Lemma~\ref{l:spin-global-flip}: the profile condition gives principal-series labels on the residual hyperbolic sign factors, and the moving general linear summands occur in dual pairs. That argument includes toral and trivial residual orthogonal groups.

The determinant therefore descends to a character of $\Omega_c=\mathscr K_c/\mathscr I_c$, trivial on the connected positive generators. Lemma~\ref{lem:homogeneous-character-rescaling} gives the supported algebra involution, whose action on constituents is \eqref{e:core-inertia-twist} by Clifford induction from the connected coefficient summand. The determinant restriction on paired summands identifies these characters on every intermediate Levi, so the rescalings commute with the actual homogeneous algebra inclusions. The fixed-algebra and balanced-support calculation in Lemma~\ref{l:spin-global-flip} applies to this character as well, proving compatibility with diagonal-invariant descent and coupled central quotients.

The selected series have nongeneric origin, because at least two unitary cores of size at least three persist on the inducing coefficient. The cuspidal and Whittaker prescriptions are therefore respected. A nontrivial change has rank at least eight. The product, return-factor and diagonal-invariant descent argument of Lemma~\ref{l:spin-global-flip} now applies to these supported characters. Larger ambient simple groups containing such a split spin Levi are the larger split spin stages treated above. This gives an involution of the entire connected system. Distinct unordered pairs $\{r,s\}$ give disjoint profiles, which the operation itself preserves, so the involutions commute. At the indicated split-plane orbit the actual component is the simultaneous reflection, and $d_t$ takes value $-1$ on it. Formula~\eqref{e:ncspincomm} proves the last assertion.
\end{proof}

\begin{proposition}[Reduction for two pairs of primary spaces]\label{p:four-primary-cores}
Give the orbits $a,b$ multiplicity $m$ and the orbits $-a,-b$ multiplicity $n$, where $m,n\ge0$. Put $+1,-1$ on two planes of the same Witt type. The ambient group is $X=\Spin_{4(m+n)+4}^+(25)$ when $m+n>0$. For the connected unipotent labels
\[
                 (\alpha,\alpha;\beta,\beta),\qquad
                      \alpha\vdash m,\quad\beta\vdash n,
\]
the full graph--field discrepancy equals the discrepancy for
$(\delta_r,\delta_r;\delta_s,\delta_s)$, where $\delta_r$ and $\delta_s$ are the respective $2$-cores. Zero-dimensional factors are omitted. If $r=s$, the discrepancy is one for every coherent prescribed system. In the anisotropic-plane case it is one for all $r,s$. The zero-dimensional endpoint has type $D_2=A_1^2$ and discrepancy one.
\end{proposition}
\begin{proof}
The total anisotropic parity of the unitary primary spaces is $2m+2n$, and the two sign planes have the same type, so the ambient space is split. The corrected field can negate the vector parameter, permuting $a,b$ and separately $-a,-b$. The graph is corrected on a sign plane. These transports preserve the displayed connected label.

If $m=n$ and $\alpha=\beta$, the entire component group fixes the label. The simultaneous sign reflection and a rational isometry taking $t$ to $-t$ give $C=A=C_2^2$. All the corresponding discrepancies are one by Corollary~\ref{c:ncspinonly}, including those on proper label inertia. In the remaining cases the connected-label inertia has vector-kernel image $\langle\epsilon\rangle$. If $m\ne n$, the entire component group is this line and $u|_K$ is irreducible. If $m=n$ but $\alpha\ne\beta$, there is a second connected constituent, obtained by interchanging the two pairs.

Suppose $\alpha$ is outside its core. Choose a multiplicity-one unitary predecessor $\mu$ of size $m-2$, as in Proposition~\ref{p:spin-core-propagation}. Remove one pair of opposite hermitian lines from each of the $a,b$ spaces, leaving the $-a,-b$ spaces intact. Their sums give opposite isotropic spaces of dimension four. Their common Levi is the standard node-$4$ Levi, and it is stable under the corrected graph and field maps by Witt transitivity on the selected two spaces. Its moving general linear block has a toral connected centralizer.

The connected Levi coefficient has labels $(\mu,\mu;\beta,\beta)$, and occurs once. When $u|_K$ has two constituents, the second one cannot contribute to this coefficient. On the untouched $-a,-b$ factors it still has labels $(\alpha,\alpha)$, whereas the chosen coefficient has $(\beta,\beta)$ and $\alpha\ne\beta$. This checks multiplicity one in the whole restriction, rather than only in one connected constituent. The isotypic space gives an actual irreducible $H_L$-coefficient fixed by the corrected transports. Connected induction supplies the same multiplicity on the prescribed source side. Projective induction and Theorem~\ref{t:ncdescent} therefore identify the discrepancy with that on the residual spin factor with labels $(\mu,\mu;\beta,\beta)$. Any increase of the component stabilizer on that residual factor is handled by the actual Levi descent theorem. The moving type-$A$ factor contributes one.

The identical argument reduces $\beta$ on the other pair. Repetition reaches the two cores, or a stage where the two partitions coincide and comparison is already established. If the cores are equal, the terminal component inertia is $C_2^2$ (or the $D_2$ endpoint), giving value one. With anisotropic sign planes, distinct cores give a cuspidal connected label with anisotropic connected centralizer centre. The regular-embedding cuspidality criterion and Corollary~\ref{c:fullcus} then give value one. These arguments include the core $(1)$ and omitted empty cores.
\end{proof}

\begin{theorem}[One coherent choice for all paired core profiles]\label{t:spin-family-single}
With the connected Jordan correspondence of Section~\ref{s:issues},
there is a single coherent system $\mathcal D_{\rm HL}^{\dagger}$
for which the source and target Clifford classes agree on every
orbit in Proposition~\ref{p:four-primary-cores}, simultaneously
for all $m,n$ and all pairs of partitions, with either hyperbolic
or anisotropic sign planes. The same system gives equality throughout
the two-primary family of Proposition~\ref{p:spin-core-propagation}
and preserves the connected cuspidal and Whittaker normalizations. The resulting local comparisons remain valid under products, restrictions of the external action, and the central gluings of Theorem~\ref{t:ncdescent}.

For each distinct pair of cores with $\max(r,s)\ge2$, the prescription is to pair the unique source member extendible over $\langle\gamma,F_5\rangle$ with the unique extendible target member at the corresponding hyperbolic staircase orbit. These prescriptions can all be imposed simultaneously.
\end{theorem}
\begin{proof}
Start from any coherent system $\mathcal D_{\rm HL}^0$. For $r\ne s$, $\max(r,s)\ge2$, let $\Delta_{r,s}\in\{1,-1\}$ be its discrepancy on the hyperbolic staircase orbit. Put $m_r=r(r+1)/2$ and $m_s=s(s+1)/2$. Since $m_r\ne m_s$, the spectra of $t$ and $-t$ differ. The internal component is the simultaneous sign reflection, and the corrected field negates $t$. There are two fixed internal members with opposite multipliers on each side, exactly as in Proposition~\ref{p:free-spin-pair}. The reference extension systems of Theorem~\ref{t:ncglobal} give exactly one extendible member on each side. Thus the required pairing is equivalent to $\Delta_{r,s}=1$. Negating the vector lift identifies the tests for $(r,s)$ and $(s,r)$.

Choose $b_{r,s}\in\{0,1\}$ by $(-1)^{b_{r,s}}=\Delta_{r,s}$ and set
\begin{equation}\label{e:single-family-normalization}
 \mathcal D_{\rm HL}^{\dagger}
 =\left(\prod_{\substack{0\le s<r\\r\ge2}}
                  \mathfrak t_{r,s}^{\,b_{r,s}}\right)
                 \mathcal D_{\rm HL}^0 .
\end{equation}
This is a well-defined single system. At each simple datum at most one factor acts, and each finite product or descended datum involves finitely many simple factors. Each change respects all the Levi and transport relations by Lemma~\ref{l:spin-core-twist}. Its value on its own staircase test is $(-1)^{b_{r,s}}$, and its value on every other unordered core-pair test is one. Hence all the corrected $\Delta_{r,s}$ are one.

Equal cores compare for every system by Proposition~\ref{p:four-primary-cores}. If both cores have size at most one, the connected centralizer at the staircase endpoint is toral, or the group has type $D_2$, and the established comparisons apply. The proposition now propagates these statements and the chosen signs to every pair of partitions, including the anisotropic-plane family. For a gluing, each such local discrepancy is one on its full effective group and on all restrictions. Its factor in the transfer product \eqref{e:ncfactors} is therefore one.
\end{proof}

For example the two-primary cores $(2,1)$ and $(3,2,1)$ require tests in $\Spin_{16}^+(25)$ and $\Spin_{28}^+(25)$ respectively. The second has even primary multiplicity six and falls outside the parity construction of Lemma~\ref{l:spin-global-flip}. Lemma~\ref{l:spin-core-twist} handles it by its asymmetric core profile. The four-primary comparison also includes $(\alpha,\alpha;\beta,\beta)$ with distinct partitions having the same core. For these orbits the classes agree by descent to the enlarged internal stabilizer at the common core. Thus \eqref{e:single-family-normalization} makes all these prescriptions before passage to individual vertices or induction paths. Further choices away from these profiles remain part of $\mathcal D_{\rm HL}^0$.

\subsection{Compatibility of the sign choices}
A rescaling that reverses one sign can change others, since the
comparisons on different Levi subgroups are related by restriction
and transport. We describe the relations among signs that a single
coherent rescaling must satisfy.

Fix one coherent prescribed system $\mathcal D_{\rm HL}^0$. Let $d$ run through the marked cuspidal-series data used in its construction, including the simple stages and their rational Levis. Write $X_d=\Hom(\Omega_d,\C^\times)$ for the finite character group of supported rescalings. Let
\[
 X_{\rm coh}\ \le\ \prod_d X_d
\]
consist of all families satisfying the homogeneous transport and Levi-restriction equations of \cite[Theorem~13.5, Corollary~14.9 and Theorem~14.15]{AM26}, the fixed Whittaker equations and the stipulated product and descent equations. Thus its elements are exactly the allowed changes of coherent supported comparisons with the same connected input. The equations each involve finitely many coordinates. Give the finite factors the discrete topology. Then $X_{\rm coh}$ is a compact abelian group, being a closed subgroup of their product.

Index the required sign tests by $\nu$. At a vertex, a test $\nu$ consists of the admissible vertex datum, a semisimple parameter, a diagonal orbit and two elements of a generating set for its stabilizer $B_0$. Let $\Delta_\nu\in\{1,-1\}$ be the alternating value of the discrepancy for $\mathcal D_{\rm HL}^0$. Theorem~\ref{t:ncdescent} and Corollary~\ref{c:ncspinonly} show that the values are signs and that equality to $1$ for every such pair implies equality of Clifford classes on every label inertia group. It suffices, more strongly, to impose the sign conditions separately on all split spin factors.

\begin{proposition}[Finite relations detect simultaneous existence]\label{p:HL-simultaneous-signs}
For every test there is a continuous character
\[
       \ell_\nu:X_{\rm coh}\longrightarrow\{1,-1\}
\]
such that the changed discrepancy is $\Delta_\nu\ell_\nu(c)$. A single coherent system satisfying every test exists if and only if
\begin{equation}\label{e:HL-sign-relations}
 \prod_{\nu\in S}\ell_\nu=1\text{ on }X_{\rm coh}
       \quad\Longrightarrow\quad
             \prod_{\nu\in S}\Delta_\nu=1
 \qquad\text{for every finite set }S.
\end{equation}
If a solution exists, all solutions form a torsor under $\bigcap_\nu\ker\ell_\nu$. Thus a failure of simultaneous existence is witnessed by finitely many related sign tests. The statement includes the constraints imposed by every larger Levi and transport, through the definition of $X_{\rm coh}$.
\end{proposition}
\begin{proof}
A supported rescaling fixes the positive connected-cover label. On the two-member internal orbit of each residual spin factor it is a translation by an internal character. Composition of rescalings composes these translations, and hence multiplies their values on the vector-kernel commutator. Proposition~\ref{p:ncorbit} identifies that value with the ratio of the two discrepancies. All other rational simple factors contribute one. Products and corestrictions in \eqref{e:ncfactors} preserve multiplicativity. This defines $\ell_\nu$ and proves the claimed change formula. A fixed test uses only finitely many comparisons on finite rational groups, so the character is continuous.

Necessity of \eqref{e:HL-sign-relations} follows by evaluating a relation on a solution. For sufficiency consider any finite set $T$ of tests. The image of
\[
 X_{\rm coh}\longrightarrow\{1,-1\}^T,
             \qquad c\longmapsto(\ell_\nu(c))_{\nu\in T},
\]
is an elementary abelian two-group. A vector belongs to this image exactly when every linear character trivial on the image takes value one on that vector. Such characters are the products indexed by subsets $S\subseteq T$. Condition~\eqref{e:HL-sign-relations} therefore gives a solution to every finite set of tests. Their solution sets are closed subsets of the compact group $X_{\rm coh}$ and have the finite intersection property. Their total intersection is nonempty. The common-kernel assertion follows by taking the quotient of two solutions.
\end{proof}

For the family in Theorem~\ref{t:spin-family-single}, each
$\mathfrak t_{r,s}\in X_{\rm coh}$ has value $-1$ on the test for
the unordered pair $\{r,s\}$ and $1$ on every other such test.
Thus the signs in this family can be prescribed independently.
For a general family the relations in \eqref{e:HL-sign-relations}
describe the possible dependence among the signs.

\section{A coherent normalization for all characters under pinned actions}\label{s:universal-HL}
Assume \textup{(F)}, \textup{(C)}, \textup{(P)} and \textup{(R)} of
Section~\ref{s:issues}. We construct one Howlett--Lehrer normalization
for which the Clifford classes agree at every vertex under
consideration. By Theorem~\ref{t:ncdescent} and
Corollary~\ref{c:ncspinonly}, it suffices to make the choices on
split spin factors. We first reduce the orthogonal and unitary
labels to cuspidal labels and unitary staircase cores. At these
cores we match the characters that extend to the full graph--field
stabilizer. We then treat the general linear factors, where the
field automorphism can move the inducing parabolic.

\subsection{Orthogonal branching and unitary primary factors}
Write $Q=q_0^h$ with $h$ even when a noncyclic graph--field test occurs. On the residual locus of Corollary~\ref{c:ncspinonly}, Lemma~\ref{l:nc-vector-lift} gives a rational vector lift $t$, with equal-dimensional sign spaces of the same Witt type. The two sign labels are graph-invariant and are carried to one another by the corrected field map. In the usual unipotent labelling they are equal. On a non-sign self-reciprocal $Q$-Frobenius eigenvalue orbit $c$ of degree $2e_c$, the connected factor is $\mathrm U_{m_c}(Q^{e_c})$. We call these the unitary primary factors. The other non-sign factors, attached to a pair of distinct reciprocal Frobenius orbits, are general linear.

\begin{lemma}[A graph-stable orthogonal predecessor]\label{l:orth-predecessor}
Let $v$ be a vector-graph-invariant unipotent character of $\SO_{2d}^{\pm}(Q)$. Unless it is cuspidal or is the trivial character of a two-dimensional torus, there is a graph-invariant unipotent $v'$ on $\SO_{2d-2}^{\pm}(Q)$ with
\[
 \bigl\langle{}^*R_{\GL_1\times\SO_{2d-2}}v,
                         1\boxtimes v'\bigr\rangle=1.
\]
One can iterate this choice to a cuspidal unipotent character. In the split principal series the iteration ends at the split plane. In the twisted principal series it ends at the anisotropic plane.
\end{lemma}
\begin{proof}
Outside the split principal series the ordinary relative Hecke tower is of type $B$. Its irreducibles are indexed by bipartitions, and the graph acts trivially on the relative labels and fixes the cuspidal unipotent coefficient. Removing a corner gives multiplicity one and a graph-invariant predecessor. The positive-parameter comparison transports the ordinary wreath-product branching multiplicities. This is the ordinary Harish--Chandra description by cuspidal symbols and bipartitions, see \cite[\S2.2]{orthbranch} and \cite[\S3]{extendedunip}.

In the split principal series the relative tower is $D_d$. Graph-invariant irreducibles have unequal bipartitions $\{\mu,\nu\}$. The two constituents associated with equal bipartitions are exchanged by the graph. An unequal bipartition of total size at least two has a one-box predecessor which is still unequal. If the two sizes differ by one, remove from the smaller nonempty partition. If the smaller partition is empty, remove from the larger, which has size at least two. In all other cases any corner removal leaves unequal sizes, or one can choose either partition. The ordinary $D_d$ branching rule gives multiplicity one for this unequal predecessor. At $d=2$ the two graph-invariant principal-series characters restrict with multiplicity one to the split torus in the line-stabilizing Borel. Stop at $d=1$. The type-$B$ tower for the twisted principal series similarly ends at $\SO_2^-(Q)$. Nonprincipal towers end at the unique cuspidal unipotent label of their residual orthogonal group.
\end{proof}

For a vector parameter with only unitary non-sign primary factors define its core profile $k$ by assigning to every such Frobenius orbit the staircase $2$-core of its unipotent partition, with the empty core on absent orbits. Write $-k$ for the profile obtained by negating eigenvalues. In the following construction profiles are also used on parameters having general linear factors, which are ignored by $k$.

\begin{lemma}[All unitary and orthogonal reductions]\label{l:unitary-all-reduction}
Suppose that the rational vector parameter has only unitary non-sign primary factors. Its remaining graph--field discrepancy reduces, by multiplicity-one rational Levi steps, to the profile of unitary staircase labels and to two equal cuspidal orthogonal labels, allowing sign-plane tori as endpoints. If the orthogonal endpoint is nonprincipal, or consists of anisotropic planes, the discrepancy is one for every coherent system. With split-plane endpoints it is also one whenever $k=-k$, or all the cores have size at most one.
\end{lemma}
\begin{proof}
Use the signed field permutation $T(c)=-F_{q_0}(c)$ on the unitary primary orbits. A label-preserving corrected field map makes the partitions constant on its $T$-cycles. On one cycle whose partitions are outside their cores choose the same multiplicity-one unitary predecessor on every factor. Remove a pair of opposite hermitian lines on each factor. Their sums are opposite rational isotropic subspaces. The resulting rational Levi has a general linear moving block with toral connected centralizer. The graph is corrected on a remaining sign space. After moving the resulting ordered isotropic pair to a standard pair, the source graph and field preserve its standard parabolic. The moving block contains a full Frobenius orbit from each chosen unitary factor, rather than one half of a reciprocal pair. Its eigenvalue multiset is therefore preserved by the signed field permutation. Rational general linear conjugacy corrects the field on this block inside the Levi. On the residual unitary factors, Witt transitivity supplies the corresponding correction preserving the chosen ordered pairs. Together these are a correction in the dual Levi. Its prescribed coefficient has multiplicity one by the product of the unitary branching rules.

We check the whole restriction when $u|_K$ has two connected constituents. Negation commutes with $T$, so a selected $T$-cycle is either preserved by negation or disjoint from its negative. In the first case the two constituents have equal labels on the selected cycle, and any difference remains on untouched factors. In the second case a difference on that cycle also occurs on its negative, which is untouched. Thus the other connected constituent cannot contribute to the chosen coefficient. The unique actual inertia coefficient is fixed by the corrected transports. Connected induction and Theorem~\ref{t:ncdescent} transfer the discrepancy to the residual spin factor. Repeating reaches the unitary cores.

Apply Lemma~\ref{l:orth-predecessor} simultaneously on the two equal sign labels. Choose one opposite isotropic line in each sign space. Their sum gives the moving block of a node-$2$ Levi, with two distinct eigenvalues $+1,-1$, so its connected centralizer is toral. The corrected graph can be realized on a residual sign space and the corrected field interchanges the two chosen pairs. Witt transitivity returns the pairs to the chosen ones by an element of the connected centralizer. The coefficient has multiplicity one, and any second connected constituent differs on untouched non-sign factors. Hence these steps also transfer the actual discrepancy. The residual sign spaces remain nonzero throughout. If a residual group has type $D_2$ or $D_3$, the product or type-$A$ result supplies its comparison and the iteration stops.

At a nonprincipal endpoint the orthogonal labels are cuspidal on positive semisimple-rank factors. At an anisotropic-plane endpoint their toral labels are cuspidal. With unitary staircase labels all connected unipotent factors are cuspidal and the connected centralizer centre is anisotropic. The regular-embedding criterion and Corollary~\ref{c:fullcus} apply. At a split-plane endpoint with $k=-k$, there is a rational proper isometry taking $t$ to $-t$ and preserving the labels. One first matches primary spaces, and then corrects its determinant on a sign space. Thus the internal stabilizer strictly contains the vector-kernel line, and Corollary~\ref{c:ncspinonly} gives comparison. If all cores have size at most one, the endpoint connected centralizer is toral and Theorem~\ref{t:ncreg} applies. When the residual spectrum is empty the reduction terminates in the low-rank cases described above.
\end{proof}

\begin{lemma}[A simultaneous choice on all unitary core profiles]\label{l:all-core-choice}
There is a single coherent system $\mathcal D_{\rm HL}^{\star}$ satisfying every comparison in Lemma~\ref{l:unitary-all-reduction}, over all finite fields under consideration. It is obtained from any coherent system by determinant twists on core-profile orbits. These twists also define compatible supported comparisons on data with general linear primary factors.
\end{lemma}
\begin{proof}
Start with a coherent system $\mathcal D_{\rm HL}^{0}$. For each field $Q$, take the orbits $\mathcal O$ of finite unitary core profiles under prime-field Frobenius and negation. Select profiles with $k\ne-k$ and at least two cores of size at least three. On split spin stages select the labels in this profile orbit with rational vector lift and hyperbolic sign spaces carrying principal-series unipotent labels; zero-dimensional sign spaces are allowed. Define $d_t$ on actual label inertia and twist by \eqref{e:core-inertia-twist}.

The proofs of Lemmas~\ref{l:spin-global-flip} and~\ref{l:spin-core-twist} apply with $Q$ in place of $25$ and this profile orbit in place of the specified eigenvalue orbits. In particular, an element preserving the profile fixes $t$; the determinant restricts to the residual sign space on every rational Levi and is trivial on the inducing cuspidal inertia. It therefore defines a character on the actual length-zero support quotient. The associated homogeneous rescaling fixes the positive generators, commutes with Levi inclusions and with the fixed-algebra descent, and respects products and return factors. Selection by the profile orbit makes it invariant under the stipulated transports. A nontrivial change has rank at least eight, so larger simple ambient groups are covered by the same split-spin calculation. Denote this coherent involution by $\mathfrak t_{Q,\mathcal O}$.

Each selected profile occurring with hyperbolic sign spaces has a split core model with two hyperbolic sign planes and precisely its unitary staircase factors. Removing hyperbolic summands from sign spaces and removing two from unitary multiplicities preserve the ambient Witt type. The spectrum of this model differs from its negative because staircase sizes determine their cores. Its internal component group is consequently
\[
                   A=\langle\epsilon\rangle\simeq C_2.
\]
Let $B_{Q,\mathcal O}$ be the full stabilizer of its core orbit in the standard graph--field group. The graph involution belongs to this stabilizer and the field subgroup is cyclic, so write $B_{Q,\mathcal O}=\langle\gamma\rangle\times\langle f\rangle$. The action on $A$ is trivial. In the common extension of Theorem~\ref{t:ncglobal}, choose lifts $e_\gamma,e_f$ and put
\[
                       w=[e_\gamma,e_f]\in A.
\]
If $w=1$, the alternating test is trivial. If $w=\epsilon$, the two source members are fixed by $B_{Q,\mathcal O}$ and have opposite alternating obstruction values; the same holds for the two target members. The genuine reference systems of Theorem~\ref{t:ncglobal} supply an extendible member on each side. Since the scalar degree-two class of $C_2\times\langle f\rangle$ is determined by this generator-pair value, exactly one member of each pair is extendible to its full stabilizer.

Let $\varepsilon$ be the reference character of Proposition~\ref{p:ncorbit} for $\mathcal D_{\rm HL}^{0}$ on this core orbit. Define
\[
 \Delta_{Q,\mathcal O}=\varepsilon(w),\qquad
 b_{Q,\mathcal O}=
 \begin{cases}
 0,&\Delta_{Q,\mathcal O}=1,\\
 1,&\Delta_{Q,\mathcal O}=-1.
 \end{cases}
\]
When $w=\epsilon$, the determinant takes value $-1$ on $w$, so this is equivalently the unique exponent for which the extendible source member is paired with the extendible target member. When $w=1$, it gives exponent zero. The trace formula \eqref{e:nctrace}, evaluated at $w$, computes $\Delta_{Q,\mathcal O}$ from the prescribed central idempotent. Thus the rule is a finite prescription on every based model. Transport preserves extendibility and the alternating pairing, making the rule independent of the profile representative. Comparison on the full stabilizer gives comparison on every subgroup.

The selected profiles contain every residual split-plane endpoint of Lemma~\ref{l:unitary-all-reduction}. To verify the only additional size condition, let $Q=q_0^h$, $h$ even, and suppose a label-preserving field lift negates $t$. Every $T=-F_{q_0}$ cycle on unitary $Q$-Frobenius orbits has even length. If such a cycle had odd length $r$, choose an eigenvalue $\lambda$ in it. There would be an integer $j$ with $F_{q_0}^{r-hj}(\lambda)=-\lambda$. If $L$ is the order of $F_{q_0}$ on $\lambda$, then $L\mid2(r-hj)$, so $v_2(L)\le1$. But the unitary $Q$-orbit has even length, forcing $v_2(L)>v_2(h)\ge1$. This is a contradiction. A core of size at least three therefore occurs at least twice. If every core has size at most one, the endpoint is toral and Theorem~\ref{t:ncreg} gives equality of classes.

Now set
\begin{equation}\label{e:global-core-choice}
 \mathcal D_{\rm HL}^{\star}
   =\left(\prod_{Q,\mathcal O}
          \mathfrak t_{Q,\mathcal O}^{\,b_{Q,\mathcal O}}\right)
          \mathcal D_{\rm HL}^{0}.
\end{equation}
The profile supports are disjoint on every simple datum and are preserved by the involutions. Hence the involutions commute, and every product or descended datum uses only finitely many of them. The displayed product defines one coherent system on the connected groups and rational Levi subgroups of Section~\ref{s:issues}, with discrepancy one at every selected endpoint. Lemma~\ref{l:unitary-all-reduction} propagates the result to all unitary-primary data, including arbitrary graph-invariant orthogonal labels. The proof of coherence allowed arbitrary general linear factors throughout.
\end{proof}

\subsection{Moving parabolics and general linear primary factors}
The remaining reduction requires a field map which may move the inducing parabolic. It suffices to make the averaging operators equivariant for the graph generator.

\begin{lemma}[One fixed generator and a gallery]\label{l:one-fixed-gallery}
Consider a multiplicity-one Harish--Chandra comparison with a common rational Levi on the source and actual centralizer-intersection target. Pull back the external action to $\mathbb Z^2$ with generators $g,f$. Suppose both generators preserve the inducing coefficient, $f$ preserves the Levi, and $g$ fixes every parabolic in a rational gallery from the chosen parabolic to its $f$-translate. Suppose the analogous target gallery is fixed by its corrected $g$-lift. Then equality of the inducing alternating multipliers implies equality on the two prescribed $g,f$-invariant multiplicity-one constituents. Actual inner section defects in the Levi are included in this statement.
\end{lemma}
\begin{proof}
For two adjacent parabolics in the gallery, induce the invertible opposite-unipotent averaging map in the intermediate reductive Levi. Its invertibility over $\C$ is the ordinary opposite-parabolic theorem \cite{HL1994}. The map is natural for automorphisms fixing the two parabolics and intertwining the coefficient. It therefore commutes with the implementing $g$-operators. Compose along the chosen gallery to obtain an invertible $g$-equivariant map $A$ from the $f$-translated induction to the original induction.

For the target the same construction is valid on the centralizer intersections. An adjacent ambient wall gives equal parabolics or opposite parabolics in the connected centralizer inside the intermediate Levi. Decompose the actual induced-function model over cosets of $H_LK$. On each piece the averaging is the connected map, with coefficients from $\eta|_{K_L}$. Thus it is invertible and is natural also for the components in $H_L$ and the corrected $g$-lift.

Write $V_0,V_1$ for the original and $f$-translated induced modules on either side, with kernel representations $\pi_0,\pi_1$ and implementing operators $G_0,G_1$ for $g$. Let $F:V_0\to V_1$ be induced from the coefficient's $f$-operator. The inducing alternating scalar $\zeta$, including its actual inner defect $d$ in the Levi kernel, gives a relation of the form
\[
                    G_1F=\zeta\,\pi_1(d)FG_0.
\]
The gallery map is equivariant for $g$ and intertwines the kernel representations, so
\[
 G_0A=AG_1,\qquad A\pi_1(d)=\pi_0(d)A.
\]
Consequently
\[
 G_0(AF)=AG_1F
       =\zeta\,A\pi_1(d)FG_0
       =\zeta\,\pi_0(d)(AF)G_0.
\]
Thus composing with $A$ preserves both the alternating scalar and the actual inner defect. The same calculation applies to the source and the actual centralizer-intersection target. Each prescribed invariant constituent occurs once, so its unique isotypic subspace is preserved by these operators, and restriction retains the displayed relation. Equality of the inducing alternating scalars therefore gives equality on the two constituents.

The calculation uses one $g$-equivariant gallery map; it imposes no relation between maps from distinct galleries. On an irreducible constituent, powers of the implementing operators have the prescribed inner action up to scalars by Schur's lemma. The scalar degree-two class of the finite abelian graph--field group is determined by its alternating bicharacter, and its value on the generating pair is detected by pullback to $\mathbb Z^2$. This proves the asserted comparison.
\end{proof}

\begin{lemma}[The vector kernel and normalizer corrections]\label{l:vector-kernel-correction}
On the residual spin locus every source character is trivial on $\epsilon_X=\ker(\Spin\to\SO)$. Let $L$ be a standard rational Levi whose residual orthogonal factor is nonzero, and let $w$ permute its general linear blocks, with any specified inversions of their paired isotropic spaces. One can choose a rational lift $n\in\Spin$ of this normalizer operation, including a residual reflection when the determinant requires it, such that
\[
                   \gamma(n)n^{-1}\in\langle\epsilon_X\rangle.
\]
Consequently replacing the field generator by $\operatorname{Int}(n)f$ leaves its alternating multiplier with $\gamma$ unchanged on these source characters. On the adjoint dual the corresponding inner correction commutes with the vector graph and identifies the actual centralizer extensions over the pulled-back two-generator base. The same comparison is valid for an inducing coefficient on which $\epsilon_X$ acts trivially.
\end{lemma}
\begin{proof}
The dual of the central isogeny $\Spin\to\SO$ is the vector isogeny $\SO^*\to\PSO^*$. The rational lift $t$ in Lemma~\ref{l:nc-vector-lift} implies that the common series central character is trivial on $\epsilon_X$. This follows directly from torus duality and the Deligne--Lusztig central-character formula. Equivalently, pullback of the corresponding torus characters through $\Spin\to\SO$ kills this kernel. Every irreducible in the series has that central character. This uses a rational vector lift, without imposing a rational spin lift.

Represent the pinned vector graph by a reflection $r_0$ on a coordinate of the residual hyperbolic space. On the moving blocks realize $w$ by block permutations and exchanges of a block with its dual. Multiply by $r_0$ on the residual space if its determinant is negative. The resulting proper isometry commutes with $r_0$. Take $r_0$ to be the reflection in a residual hyperbolic vector of norm $-1$. Exchanging a block of dimension $d$ with its dual has spinor norm $(-1)^d$. Use the signed antidiagonal matrix of determinant one to realize the pinned inverse-transpose map on that block. The residual reflection compensating its determinant has the same spinor norm, so these contributions cancel. Permutations of equal-dimensional blocks contribute $(-1)^d$ for a block transposition. A remaining nonsquare contribution can therefore occur only when an odd-dimensional block exists. Multiplication by the scalar $-I$ on such a block cancels it. This adjustment is central in the Levi and preserves its pinning. The resulting matrix, defined over the prime field, has square spinor norm and lifts rationally to $n\in\Spin$, with the required pinned block maps. Its graph commutator belongs to the vector kernel. The two resulting automorphisms of $L$ commute, since this commutator is central. On the pullback to $\mathbb Z^2$, their chosen source lifts may still have this kernel element as their commutator. It acts trivially on every coefficient under consideration. Thus the induced scalar comparison is the split pinned Levi comparison; no relation involving a finite power of the corrected field generator is imposed in this pullback. Since this kernel acts trivially, the operators for $\gamma$ and multiplication by $n$ commute on the representation. This proves invariance of the alternating multiplier.

The dual normalizer operation is represented by the same block permutation and inversions, with the residual reflection, in the projective proper isometry group. It commutes with the vector graph. The scalar block adjustments preserve the same based Levi maps. Thus replacing the dual field action by this inner correction is an isomorphism of the pulled-back ambient extensions over $\mathbb Z^2$, and hence of their actual centralizers. The restrictions on moving blocks are the usual general linear graph, field and permutation maps. On the residual spin factor the field action is $f$ or $\gamma f$, up to rational inner Levi transport.
\end{proof}

\begin{theorem}[Removal of all general linear primary factors]\label{t:remove-GL-primary}
For the coherent system $\mathcal D_{\rm HL}^{\star}$ of \eqref{e:global-core-choice}, the local comparison holds on every remaining split-spin graph--field inertia. This includes general linear primary factors whose signed field return exchanges reciprocal eigenspaces.
\end{theorem}
\begin{proof}
It suffices to treat the residual locus with $A=\langle\epsilon\rangle$ and nontrivial commutator in \eqref{e:ncspincomm}. Let $\rho,u=J(\rho)$ be a prescribed pair. Take the rational vector lift $t$. For every general linear primary pair choose one of its two Frobenius eigenvalue orbits $c$, of degree $e_c$, and write $\lambda(c)$ for the unipotent partition of its $\GL_{m_c}(Q^{e_c})$ factor. In its chosen isotropic half decompose the multiplicity space into blocks of dimensions $\lambda_i(c)$. Use a separate rational block, of dimension $e_c\lambda_i(c)$ over $\F_Q$, for each row and each primary pair. Adjoin their dual blocks. Retain all unitary primary and sign spaces in the residual orthogonal space. This gives a rational Levi, conjugated to a standard one, with only general linear moving factors and with no general linear primary factors on its residual spin factor. The residual space is split since every removed pair is hyperbolic, and it contains both sign spaces.

On the target connected Levi coefficient take the trivial unipotent character on each row block and keep the residual connected label. Its multiplicity in the corresponding Harish--Chandra restriction of the chosen connected constituent is
\[
                    \prod_c K_{\lambda(c),\lambda(c)}=1.
\]
Here Young's rule identifies the multiplicities with ordinary Kostka numbers, by positive Hecke deformation, as in Theorem~\ref{t:ncA}. Any second connected constituent is obtained by negating the vector spectrum. If its residual label differs, it contributes zero. Otherwise contribution requires its partition to dominate the prescribed row partition at every general linear primary pair. Going around the permutation induced by negation forces equality everywhere. It would then be the same connected constituent. Thus the connected coefficient occurs exactly once in the whole restriction $u|_K$.

There is consequently a unique actual irreducible $H_L$-coefficient $\eta$ containing this connected coefficient, and it occurs once. Put $\tau=(J^L)^{-1}(\eta)$. The connected induction identity gives multiplicity one for $\rho$ in $R_L^X\tau$. On the derived cover of $L$, the moving factors have type $A$, and the residual spin factor has only unitary non-sign primary factors. Theorem~\ref{t:ncA}, Lemma~\ref{l:all-core-choice}, and actual descent in Theorem~\ref{t:ncdescent} therefore give equality of the inducing classes whenever the required transports preserve $\eta$.

We construct those transports, including the reciprocal exchanges. The corrected field permutes the primary pairs and preserves their partitions. It therefore permutes equal-dimensional row blocks, with a possible exchange of an isotropic block and its dual. Choose the source normalizer correction $n$ and its dual operation as in Lemma~\ref{l:vector-kernel-correction}, and replace $f$ by the corrected field $f'$. On the dual, $f'$ now carries the chosen row decomposition to itself. On each row block its transformed eigenvalue multiset agrees with the original after the same scalar negation that occurs on the residual vector parameter. Rational general linear conjugacy gives a blockwise correction. On the residual space the original label-preserving field correction, composed with the possible residual graph, gives the correction there. Together they give a rational element of the dual Levi correcting $f'$ to fix $s$ and the connected coefficient. Correct the graph to a reflection on a residual sign space, also inside the dual Levi. The field may move the parabolic. Invertible unipotent averaging along a rational gallery identifies the two Harish--Chandra restrictions as $H_L$-modules, by the adjacent opposite-parabolic theorem used in Lemma~\ref{l:one-fixed-gallery}. Thus the unique actual coefficient containing the chosen connected coefficient is the same in both restrictions. This proves that both transports fix $\eta$. Connected equivariance then fixes $\tau$. Their restrictions to the rational source factors are the allowed graph--field and permutation actions, with the indicated rational inner transports. The preceding inducing comparison applies to their actual extensions. The inducing character also kills $\epsilon_X$, since it occurs below $\rho$ and this central element acts by the same scalar on an induction. Thus the central kernel in the source normalizer correction acts trivially on the inducing coefficient as well.

The graph fixes the connected centre of the source Levi pointwise and hence every rational parabolic with that Levi: such parabolics are defined by cocharacters of that centre, and the graph fixes these cocharacters. Its corrected target lift does the same on the relative parabolic chambers. Choose any rational gallery from the chosen parabolic to its $f'$-translate. Every member is graph-stable. Apply Lemma~\ref{l:one-fixed-gallery} on the source and on the target centralizer intersections. It transfers equality of the inducing alternating values to $\rho$ and $u$. Lemma~\ref{l:vector-kernel-correction} identifies these with the original graph--field values. This proves the theorem. The small residual spin ranks are products of type-$A$ factors and use the already established type-$A$ comparison.
\end{proof}

\begin{theorem}[Existence of a coherent connected normalization]\label{t:unrestricted-HL-existence}
Under \textup{(F)}, \textup{(C)}, \textup{(P)} and \textup{(R)}
of Section~\ref{s:issues}, there is a single coherent system
$\mathcal D_{\rm HL}^{\star}$ of Howlett--Lehrer comparisons
extending the prescribed cuspidal and Whittaker normalizations
such that
\[
 [\kappa_\rho]=[c^H_{J^N_{s,\cP}(\rho)}]
 \quad\text{on the full inertia of every }\rho\in\mathcal E(N,s)
\]
at every vertex satisfying these conditions. Equivalently, the actual source and the prescribed sector of $\hH$ have equal Clifford classes over every connected character. The same choice is compatible with rational Levi inclusions, the stipulated transports, products and central descent as in Theorem~\ref{t:ncdescent}.
\end{theorem}
\begin{proof}
Construct the single connected system by \eqref{e:global-core-choice}. All modifications are coherent supported character rescalings with the original cuspidal and Whittaker prescriptions. Corollary~\ref{c:ncspinonly} reduces the comparison to the split-spin cases, Lemma~\ref{l:all-core-choice} handles their unitary and orthogonal parts, and Theorem~\ref{t:remove-GL-primary} removes the general linear parts. Every local discrepancy on a full effective inertia is therefore one. The transfers and products in \eqref{e:ncfactors} give the assertion for every central gluing and every full connected-label inertia. Formula~\eqref{e:classes} gives the equivalent assertion for the actual source and $\hH$.
\end{proof}

The nontrivial commutators at the cores determine which characters
must be paired there. The remaining freedom is the common kernel
of the characters in Proposition~\ref{p:HL-simultaneous-signs}.
The gallery argument compares the alternating scalar on a
multiplicity-one constituent. Compatibility of induction along
chains of disconnected Levi subgroups involves the actions on
the entire multiplicity spaces, as explained in
Appendix~\ref{s:disconnected-HC}.

\subsection{Relative normalization and assembly for all connected labels}
Fix $\mathcal D_{\rm HL}^{\star}$ as in
Theorem~\ref{t:unrestricted-HL-existence}. Equality of the Clifford
classes guarantees that the two systems of intertwining lines admit
a multiplicative identification. To specify such an identification,
we extend the construction of Section~\ref{s:relative} to the
noncuspidal orbits. We work first with the full stabilizer on a
simple factor and then restrict to the component groups at the
vertices.

\begin{lemma}[The prescribed target on a full factor stabilizer]\label{l:all-full-stabilizer}
Let $X$ be a rational simply connected simple return factor as in Section~\ref{s:relative}, and choose an extendible transversal member $\theta$ of a diagonal orbit. Let $\mathcal A_\theta$ be its full stabilizer in the allowed pinned graph--field group. For a parameter $s_X$ of its series put
\[
 H_0^X=C_{X^*}(s_X),\qquad
 H_\theta^X=C_{X^*\rtimes\mathcal A_\theta}(s_X),\qquad
 u_\theta=J^X(\theta).
\]
Then $u_\theta$ extends to $H_\theta^X$. This holds also for the nonabelian full stabilizers in type $D_4$.
\end{lemma}
\begin{proof}
The source $\theta$ extends to $X\rtimes\mathcal A_\theta$ by the chosen extendible transversal, whose existence is \cite[Theorem~A]{spath}. Connected equivariance makes $u_\theta$ invariant, and the projection $H_\theta^X\to\mathcal A_\theta$ is onto. Write $a_\theta\in H^2(\mathcal A_\theta,\C^\times)$ for its obstruction.

Every Sylow subgroup $P$ of $\mathcal A_\theta$ is abelian. Indeed the standard split pinned group is the product of a cyclic field group with a diagram group of order at most two, or with $S_3$ in type $D_4$; every Sylow subgroup of these products is abelian. For the twisted groups under consideration the pinned images are cyclic. Apply the local class comparison of Section~\ref{s:universal-HL} and Corollary~\ref{c:ncspinonly} to $P$. The source class restricts to one, so $\operatorname{res}_P a_\theta=1$. Restriction--corestriction multiplies the corresponding primary part by the prime-to-$|P|$ index $[\mathcal A_\theta:P]$, and thus detects that part. All primary parts vanish. Hence $a_\theta=1$ and the prescribed character $u_\theta$ extends to $H_\theta^X$.
\end{proof}

\paragraph{The global data $\mathcal D_{\rm ext}^{\rm all}$.}
On each standard rational simple factor choose an equivariant
transversal of the diagonal orbits whose members extend to their
stabilizers. Use the distinguished cuspidal characters on the
cuspidal orbits and the prescribed Whittaker and other distinguished
characters wherever these have been fixed. Each such choice is
invariant under the full orbit stabilizer and extends to it.
The transversal selects the representatives on which we normalize
the intertwining lines for the fixed connected map $J$.

For each selected $\theta$ form
\[
 P_\theta^X=(X\rtimes\mathcal A_\theta)
                    \times_{\mathcal A_\theta}H_\theta^X,
 \qquad W_\theta=\theta^\vee\boxtimes u_\theta.
\]
Its kernel over $\mathcal A_\theta$ is $X\times H_0^X$. Lemma~\ref{l:all-full-stabilizer} implies that $W_\theta$ extends to $P_\theta^X$. Choose one extension class on one representative of each orbit of these marked data under based transports and rational conjugacy of $s_X$. On the cuspidal orbits choose the class already determined by $\mathcal D_{\rm ext}$ and the target tests. Otherwise a least character row on the finite models, as in Section~\ref{s:relative}, is one possible convention. Equivalently, one fixes a point of the nonempty torsor of such extension classes under $\widehat{\mathcal A_\theta}$. A single extension of $W_\theta$ thus identifies the source and target intertwining lines by Proposition~\ref{p:pairedtest}.

A loop in the marked transport orbit is implemented on $P_\theta^X$ by an element whose two coordinates are the source and corrected target transports. It acts by inner conjugation and fixes the chosen extension character. Consequently transport of its extension class is unambiguous. A chosen source extension may be used to realize this class as its dual tensored with a target extension. Changing this source extension by $\nu\in\widehat{\mathcal A_\theta}$ changes the target extension by the same $\nu$, so leaves the relative class unchanged. These choices, made on full stabilizers before passage to vertex subgroups, constitute $\mathcal D_{\rm ext}^{\rm all}$.

\begin{theorem}[Simultaneous relative identifications on all labels]\label{t:relativeall}
Under \textup{(F)}, \textup{(C)}, \textup{(P)} and \textup{(R)}, the data $\mathcal D_{\rm HL}^{\star}$, $\mathcal D_{\rm ext}^{\rm all}$ and the rational pinning determine multiplicative identifications of the actual scalar Clifford extensions on every matched connected-label inertia for $\widehat H_{x,s}$. They extend the cuspidal identifications of Theorem~\ref{t:relativeglobal}. They commute with the stipulated based transports, restriction of component subgroups, products and the actual derived-cover descent of Theorem~\ref{t:ncdescent}.
\end{theorem}
\begin{proof}
Fix a diagonal orbit $O$ in $\mathcal E(N,s)$ and its stabilizer $B_0$. In the pullback of its regular-embedding character $\Pi$ to $D=(\mathbf N_{\rm der}^{\rm sc})^F=\prod_jX_j$, choose the tensor of the prescribed transversal members $\theta_j$. Equivariance of the transversals makes $\theta=\boxtimes_j\theta_j$ fixed by $B_0$. It occurs once, and determines the unique constituent $\rho_0$ of $\Pi|_N$ containing it. In particular $\rho_0$ is $B_0$-stable.

The full factor relative extensions give a relative comparison for $\theta$ and $u_D=J^D(\theta)=\boxtimes_jJ^{X_j}(\theta_j)$. Use ordinary tensor permutations and the full factor operators. Their multiplication is the same cancellation identity used in Theorem~\ref{t:relativeglobal}. This constructs the comparison on the stabilizer of the entire marked product, and then restricts it to $B_0$. It remains compatible when a subgroup splits a factor orbit into smaller orbits. The construction includes the rational return-field actions.

For clarity, choose source factor extensions temporarily and use the prescribed relative classes to obtain the paired target extensions. Their tensor constructions give an extension of $\theta$ for the split action of $B_0$ and an extension of $u_D$ on its actual dual centralizer above $B_0$. Restriction to the unique $\theta$-subspace identifies the source covariance line of $\rho_0$ with that of $\theta$. This nonzero map of one-dimensional lines respects composition and so extends $\rho_0$ to $N\rtimes B_0$, as in Theorem~\ref{t:relativeglobal}.

On the target put $u_0=J^N(\rho_0)$. By Lemma~\ref{l:ncbranch}, $u_0$ occurs once in the pullback of $u_D$ along the actual rational map of centralizers. Pull the full extension of $u_D$ back to $H_{B_0}$ and restrict it to that unique isotypic space. Since $u_0$ is $B_0$-stable, this gives an extension of $u_0$ to $H_{B_0}$. Thus the two unique-subspace restrictions descend the factor relative identification to the pair $(\rho_0,u_0)$. They are independent of the scalars of the embeddings. A simultaneous change of the temporary factor extensions multiplies the two descended splittings by the same tensor-transport character and cancels in their relative identification. The two restrictions take place on the multiplicity-one subspaces for the rational images of the covering maps.

We propagate this comparison to every internal member of $O$. Choose $v$ below $u_0|_K$, put $I=I_{H_0}(v)$ and $J_v=I_{H_{B_0}}(v)$. In the extension of $u_0$ just constructed, the unique $v$-isotypic space gives a genuine extension $V_0$ of $v$ to $J_v$. Its restriction to $I$ induces to $u_0$. Normalize the regular-embedding twisting operators $S_e$ by the source extension on the unique $\theta$-space. Theorem~\ref{t:ncglobal} gives the genuine system on the same actual group
\[
 1\longrightarrow A=I/K\longrightarrow E=J_v/K=E_\Pi
                  \longrightarrow B_0\longrightarrow1.
\]
With $\rho_\chi$ the $\chi$-eigenspace constituent for $S_A$, Proposition~\ref{p:ncorbit} now reads
\begin{equation}\label{e:all-internal-pairing}
 J(\rho_\chi)=\Ind_I^{H_0}(V_0|_I\otimes\chi^{-1}).
\end{equation}
The offset character is one because $\rho_1=\rho_0$ and $V_0$ was obtained from its prescribed target $u_0$.

Let $B_\chi=(B_0)_\chi$. Choose a section of $E\to B_0$ with defect $d$, and the pinned source section used to define $\beta_s$. The genuine systems $S_e,V_0$ give the same explicit multiplier on the actual source and enriched target:
\begin{equation}\label{e:all-common-multiplier}
 c_\chi(b,c)=\chi\bigl(d(b,c)\bigr)\,\beta_s(b,c)^{-1}
                     \qquad(b,c\in B_\chi).
\end{equation}
Indeed the split source contributes $\chi(d)$, the ordinary target contributes $(\chi^{-1}(d))^{-1}$, and both actual extensions contribute the inverse source pushout. Identify scalar multiples of the operators supplied by these two genuine reference systems. Formula~\eqref{e:all-common-multiplier} makes this identification multiplicative. A change of either section produces the corresponding common change of coordinates, so the identification is independent of the sections. Equivalently, one uses the same projective multiplicity module for the common orbit extension, as in Theorem~\ref{t:relativeglobal}.

For compatibility on all internal labels under central descent, first use a common connected-centre regular embedding when the derived group is simply connected. The downstairs self-twists form the subgroup of the covering self-twists trivial on $N$. Their genuine operators are the restrictions of the same $S_e$, since both are normalized on the unique $\theta$-space. Internal characters restrict along this subgroup. The dual map of actual centralizers induces the same map of the common orbit extensions, and the target operators restrict on the unique spaces of Lemma~\ref{l:ncbranch}. Hence the relative identifications, including their internal transgressions, agree under descent. For a general derived group use the equivariant $z$-extension and its unipotent isotypy from that lemma, then descend by the same argument.

All the operations are transport of full factor classes, tensor products, restriction to unique isotypic subspaces, inflation, and the common orbit construction. They commute with the stated transports and subgroup restrictions. The source central extension is retained through $Q_s$, so central shears are transported as well. On cuspidal data the chosen full classes and these operations are those of Theorem~\ref{t:relativeglobal}; hence the construction extends it.
\end{proof}

\begin{theorem}[The full prescribed vertex correspondence]\label{t:all-vertex-packets}
Assume \textup{(F)}, \textup{(C)}, \textup{(P)} and \textup{(R)}, and fix the global data of Theorem~\ref{t:relativeall}. There is a prescribed bijection
\begin{equation}\label{e:all-vertex-map}
 \mathcal J_{x,s,\cP}:
 \Irr\bigl(E_{x,s}\mid\mathcal E(N,s)\bigr)
 \longrightarrow
 \Irr\bigl(\widehat H_{x,s}\mid
                    \operatorname{Uch}(H_0)\boxtimes\iota_s\bigr).
\end{equation}
It lies over the connected map $J^N_{s,\cP}$, with the corresponding orbits of connected constituents, and, on the cuspidal subset, agrees with the specialization of Theorem~\ref{diag:thm:main} to rational pinned lifts. It is compatible with the stipulated based transports, products, actual central descent, component-subgroup restriction and induction with their Mackey decompositions, and tensoring by characters of the common component quotient. Induction from $E_{x,s}$ to $E_x$ gives the corresponding bijection above the $\Omega_x$-orbit of $\mathcal E(N,s)$.
\end{theorem}
\begin{proof}
For a connected constituent $\rho_\chi$ use its full inertia $B_\chi$ and the projective covariance operators of Theorem~\ref{t:relativeall}. For each simple module $\tau$ of the inverse twisted group algebra $\C^{c_\chi^{-1}}[B_\chi]$, pair
\[
 \Ind_{(E_{x,s})_{\rho_\chi}}^{E_{x,s}}
       (\widetilde\rho_\chi\otimes\tau)
 \quad\text{with}\quad
 \Ind_{(\widehat H_{x,s})_{J(\rho_\chi)\boxtimes\iota_s}}^{\widehat H_{x,s}}
       \bigl(\widetilde{J(\rho_\chi)\boxtimes\iota_s}\otimes\tau\bigr).
\]
The tildes denote projective extensions with multiplier $c_\chi$. Tensoring with $\tau$ cancels this multiplier on both sides. Clifford theory gives every irreducible once after choosing one connected constituent per $B_s$-orbit. The multiplicative line identifications remove the dependence on realizations and on these orbit representatives. Proposition~\ref{p:assembly} formulates this construction for a union of component orbits.

Under component restriction use the same operators on each subgroup. The ordinary Mackey decomposition has the same double-coset indices on the two sides because $J$ identifies the actions on connected constituents. It restricts the same inverse projective multiplicity modules, so gives the same irreducible multiplicities. Component induction follows by adjunction, or from the same induced-function construction. This concerns preimages of component subgroups with the connected groups fixed. Tensoring by a component character tensors the common multiplicity module by that character. All other claimed compatibilities follow from Theorem~\ref{t:relativeall}. For the final assertion the inertia of the rational series in $E_x$ is $E_{x,s}$, and ordinary Clifford induction on the union of the disjoint conjugate series applies.

If $\pi$ and $\mathcal J_{x,s,\cP}(\pi)$ lie over $\rho$ and $u=J(\rho)$, their equal inertia indices and common multiplicity-module dimension give
\begin{equation}\label{e:all-degree-ratio}
 \frac{\pi(1)}{\mathcal J_{x,s,\cP}(\pi)(1)}
       =\frac{\rho(1)}{u(1)}
       =\frac{|N|_{p'}}{|H_0|_{p'}}.
\end{equation}
After induction to $E_x$ the ratio gains the factor $[\Omega_x:B_s]$.
\end{proof}

\begin{corollary}[Pinning change on every packet]\label{c:all-pinning}
For the full correspondence of Theorem~\ref{t:all-vertex-packets} and two admissible pinnings, the character $\Theta_{10}$ in Theorem~\ref{t:pinningline} satisfies
\[
 p_1^*\mathcal J_{x,s,\cP_1}(\pi)
       \simeq\Theta_{10}\otimes
                     p_0^*\mathcal J_{x,s,\cP_0}(\pi)
\]
for every source irreducible in the common series sector, with the global data transported as specified there. The successive-change characters multiply on triple fibre products.
\end{corollary}
\begin{proof}
In the proof of Theorem~\ref{t:pinningline} the only use of cuspidality in the packet calculation was the provision of transported genuine reference systems. Theorem~\ref{t:relativeall} provides them on every orbit. Transport of their normalized restrictions gives the same identity
\[
 S_e^1=\Pi(t)S_e^0\Pi(t)^{-1}
       =\eta_h(\sigma_b(t))^{-1}\Pi(k_b)S_e^0.
\]
Consequently the two source multiplicity operators satisfy $L_1(e)=h_{10}(h)L_0(e)$. The paired target class is transported with the based data and the two tautological central actions contribute $z_1/z_0$. This proves the displayed identity with the same $\Theta_{10}$. The algebraic calculation of multiplicativity and the triple-change identity in Theorem~\ref{t:pinningline} did not use cuspidality and applies unchanged.
\end{proof}

At the inertia quotient $B_\chi$, two relative identifications
differ by a character $\nu$ of $B_\chi$. By
Proposition~\ref{p:visibletwist}, they give the same pairing of
irreducibles precisely when $\nu$ is trivial on the commutator
radical $R_{c_\chi}$ of \eqref{e:all-common-multiplier}.
The characters arising from global choices are obtained by tensor
transport and restriction from the full factor stabilizers.

\section{The series-preserving enhanced correspondence}\label{s:serieswise}
Fix the normalization $\mathcal D_{\rm tot}$ under \textup{(F)},
\textup{(C)}, \textup{(P)} and \textup{(R)}. We describe how the
bijection of Theorem~\ref{t:all-vertex-packets} decomposes according
to Harish--Chandra support in $N$. A component can carry a series
to a different series, so the natural index on $E_{x,s}$ is the
orbit of a connected cuspidal support under $B_s$. We first recall
the Clifford construction for one orbit of characters and then
apply it to the constituents of a whole series.

\subsection{Clifford assembly with fixed relative identifications}
Write $B=B_s$, $E=E_{x,s}$ and $K_H=H_0\times Z_s$. Thus the two
groups $E$ and $\widehat H_{x,s}$ have kernels $N$ and $K_H$ and
the same component quotient $B$. All target characters considered
have central character $\iota_s$ on $Z_s$.

\begin{proposition}[Clifford assembly]\label{p:assembly}
Let $X\subseteq\mathcal E(N,s)$ be $B$-stable and let
$J:X\to J(X)$ be the prescribed equivariant connected bijection.
Suppose that the actual scalar intertwining extensions on the full
inertia of every $\rho\in X$ and $J(\rho)\boxtimes\iota_s$ have
specified multiplicative relative identifications, compatible with
transport. Then they determine a bijection
\[
 \Irr(E\mid X)\xrightarrow{\sim}
 \Irr(\widehat H_{x,s}\mid J(X)\boxtimes\iota_s).
\]
In common cocycle coordinates it sends $[\rho,\eta]$ to
$[J(\rho),\eta]$, where $\eta$ has the inverse of the matched
actual multiplier. The bijection is independent of realizations,
sections and orbit representatives.
\end{proposition}
\begin{proof}
Choose one $\rho$ in each $B$-orbit. Equivariance identifies its
stabilizer $B_\rho$ with that of the target label. Choose temporary
projective extensions with common multiplier $c_\rho$ using the
specified relative identification. Each irreducible above this orbit
is uniquely obtained by tensoring that extension with an irreducible
module for $\C^{c_\rho^{-1}}[B_\rho]$ and inducing from inertia.
Apply the same construction on the target with the same multiplicity
module. This is a bijection by Clifford theory. A simultaneous
rescaling of the temporary operators changes the two multiplicity
coordinates by the same inverse cochain and hence leaves the map
unchanged. A change of section is the corresponding coordinate
change for the actual extension. Transporting an orbit representative
transports both line systems and projective labels; changing the
transporter by an inertia element acts by an inner equivalence on
the induced representation. These observations prove all asserted
independences. Equality of cohomology classes alone would not specify
this map: the relative identifications are part of the data.
\end{proof}

Theorems~\ref{t:unrestricted-HL-existence} and~\ref{t:relativeall}
supply these hypotheses on the whole series with
$\mathcal D_{\rm tot}$ from Section~\ref{s:issues}.
With these identifications the proposition gives the map of
Theorem~\ref{t:all-vertex-packets}.

\subsection{The component orbit of a connected series}
Let $\mathscr{HC}_s(N)$ be the partition of $\mathcal E(N,s)$ by
its connected Harish--Chandra cuspidal supports. If $(L,\tau)$ is
a representative support, write
\[
 \Sigma=\Irr(N\mid L,\tau).
\]
The inducing rational parabolic does not enter this set: ordinary
connected Harish--Chandra theory makes it depend only on the
$N$-conjugacy class of the cuspidal pair. Automorphisms transport
cuspidal supports, so $B$ acts on $\mathscr{HC}_s(N)$. Put
\begin{equation}\label{e:series-orbit-data}
 B_\Sigma=\operatorname{Stab}_B(\Sigma),\qquad
 X_\Sigma=\bigcup_{b\in B}{}^b\Sigma,\qquad
 \Sigma^J=J^N_{s,\cP}(\Sigma),\qquad
 Y_\Sigma=J^N_{s,\cP}(X_\Sigma).
\end{equation}
For $\rho\in\Sigma$ one has $B_\rho\subseteq B_\Sigma$:
an automorphism fixing $\rho$ fixes its unique connected cuspidal
support. Equivariance of $J$ identifies the setwise stabilizers of
$\Sigma$ and $\Sigma^J$, and
$Y_\Sigma=\bigcup_{b\in B}{}^b\Sigma^J$.

\begin{lemma}[The target support and independence of presentation]
\label{l:series-target-support}
Choose the representative of $s$ in the dual of $L$ as in the
connected induction identity, and put $u_\tau=J^L(\tau)$.
Then
\begin{equation}\label{e:series-target-support}
 \Sigma^J=
 \Irr\bigl(R_{H_L\subseteq P_H}^{H_0}u_\tau\bigr),
 \qquad H_L=C_{L^*}(s),\quad P_H=C_{P^*}(s),
\end{equation}
where the induction is along the centralizer intersections of \cite[Theorem~1.1, (1.1)]{AM26}.
The right side is independent as a set of the source parabolic,
the conjugate cuspidal-support representative and the corresponding
dual corrections, after their stipulated transports. The sets
$\Sigma^J$, as $\Sigma$ varies, form a partition of
$\operatorname{Uch}(H_0)$ permuted by $B$.
\end{lemma}
\begin{proof}
Write $R_L^N\tau=\sum_{\rho\in\Sigma}m_\rho\rho$, with
all $m_\rho>0$. The connected identity in Section~\ref{s:issues}
gives
\[
 R_{H_L\subseteq P_H}^{H_0}u_\tau
       =\sum_{\rho\in\Sigma}m_\rho J^N(\rho).
\]
Since $J^N$ is a bijection on irreducibles, its constituent set is
exactly $\Sigma^J$. Ordinary connected support is independent of
the chosen source presentation, and the stipulated covariance of
the connected map transports the equality. This proves the stated
independences. Injectivity and surjectivity of $J^N$ transport the
source partition to a partition of its target, and equivariance
transports the $B$-action.
\end{proof}

The induction on the dual side of \cite[Theorem~1.1, (1.1)]{AM26} takes place in
the full rational centralizer $H_0$. Thus $\Sigma^J$ retains the
action of the internal component group $H_0/K$ on the multiplicity
spaces over $K$.

The following elementary lemma makes construction over one series
precise, even when no component-stable parabolic has been selected.

\begin{lemma}[Induction from a family stabilizer]
\label{l:series-family-induction}
Let $K\triangleleft F$ be finite groups, and let
$\Sigma\subseteq\Irr(K)$ have the property that two $F$-translates
are equal or disjoint. Let $F_\Sigma$ be its setwise stabilizer and
$X=F\cdot\Sigma$. Induction induces a bijection
\begin{equation}\label{e:series-family-induction}
 \Ind_{F_\Sigma}^F:
       \Irr(F_\Sigma\mid\Sigma)\xrightarrow{\sim}\Irr(F\mid X).
\end{equation}
Its inverse takes the sum of the $K$-isotypic subspaces with labels
in $\Sigma$. More generally these operations are inverse
equivalences between the corresponding semisimple representation
sectors.
\end{lemma}
\begin{proof}
For a module $V$ supported on $X$, let $V_\Sigma$ be the indicated
isotypic sum. It is $F_\Sigma$-stable. The translates $gV_\Sigma$
for $g\in F/F_\Sigma$ have disjoint $K$-supports and their direct
sum is $V$. Consequently
\[
 \C[F]\otimes_{\C[F_\Sigma]}V_\Sigma\longrightarrow V,
 \qquad g\otimes v\longmapsto gv,
\]
is an isomorphism. Conversely the $\Sigma$-isotypic part of an
induced module is its identity-coset summand, because every other
coset has disjoint support. These statements are natural in the
modules, proving the equivalence and its restriction to irreducibles.
In particular an induction in \eqref{e:series-family-induction}
is irreducible.
\end{proof}

\subsection{The correspondence for an orbit of Harish--Chandra series}
Let $E_\Sigma$ and $\widehat H_\Sigma$ denote the inverse images
of $B_\Sigma$ in $E_{x,s}$ and $\widehat H_{x,s}$ respectively.
Their kernels over $B_\Sigma$ are $N$ and $H_0\times Z_s$,
respectively. Induction from these stabilizers therefore enlarges
the component group while keeping the two kernels fixed.

\begin{theorem}[Series-preserving enhanced Jordan decomposition]
\label{t:serieswise-main}
For a collection of vertex data satisfying \textup{(F)}, \textup{(C)},
\textup{(P)} and \textup{(R)} in Section~\ref{s:issues}, fix one global normalization
$\mathcal D_{\rm tot}$ as specified there. A rational admissible
pinning $\cP$ determines, for every $x,s$ and every
$\Sigma\in\mathscr{HC}_s(N)$, bijections
\begin{align}
 \mathcal J_\Sigma:
 \Irr(E_\Sigma\mid\Sigma)
 &\xrightarrow{\sim}
 \Irr(\widehat H_\Sigma\mid\Sigma^J\boxtimes\iota_s),
                                      \label{e:serieswise-stabilizer-map}\\
 \mathcal J_{[\Sigma]}:
 \Irr(E_{x,s}\mid X_\Sigma)
 &\xrightarrow{\sim}
 \Irr(\widehat H_{x,s}\mid Y_\Sigma\boxtimes\iota_s).
                                      \label{e:serieswise-orbit-map}
\end{align}
They have the following properties.
\begin{enumerate}
\item They lie over the prescribed connected map and send
      $[\rho,\eta]$ to $[J^N_{s,\cP}(\rho),\eta]$ in the
      projective coordinates fixed by the relative normalization.
\item They commute with induction from the family stabilizers:
\begin{equation}\label{e:serieswise-induction-square}
 \mathcal J_{[\Sigma]}\Ind_{E_\Sigma}^{E_{x,s}}
   =\Ind_{\widehat H_\Sigma}^{\widehat H_{x,s}}\mathcal J_\Sigma.
\end{equation}
\item They are independent of the representative of the component
      orbit of $\Sigma$, of a cuspidal-support presentation, and of
      all temporary projective realizations. Their disjoint union
      over $\mathscr{HC}_s(N)/B_s$ is exactly
      $\mathcal J_{x,s,\cP}$ of Theorem~\ref{t:all-vertex-packets}.
\item They inherit the stipulated based transport, component-subgroup
      restriction and induction, tensoring by component characters,
      products and actual central descent of that theorem. Where an
      operation splits a support family, use its corresponding
      refinement on both sides. They also inherit the pinning-change
      law of Corollary~\ref{c:all-pinning}.
\end{enumerate}
The same choices on the standard factor models apply to the entire
collection of vertices and series.
\end{theorem}
\begin{proof}
Theorems~\ref{t:unrestricted-HL-existence} and~\ref{t:relativeall}
provide the matched actual cocycles and their fixed multiplicative
relative identifications. For $\rho\in\Sigma$ its full inertia
$B_\rho$ is already contained in $B_\Sigma$. Thus restricting
to $E_\Sigma$ and $\widehat H_\Sigma$ does not change its
inertia or its projective multiplicity algebra. Apply
Proposition~\ref{p:assembly} with component group $B_\Sigma$ to
construct \eqref{e:serieswise-stabilizer-map}.

The connected support partition and Lemma~\ref{l:series-target-support}
show that distinct translates of $\Sigma$ and of $\Sigma^J$
are disjoint. Apply Lemma~\ref{l:series-family-induction} on both
sides. This defines \eqref{e:serieswise-orbit-map} and proves
\eqref{e:serieswise-induction-square}. More explicitly, induction
from a connected-label inertia to the family stabilizer, followed
by induction to the full group, is induction directly from that
same label inertia. The target has the identical property and
uses the same inverse-cocycle module $\eta$. This is exactly the
formula in Theorem~\ref{t:all-vertex-packets}.

Every source irreducible restricts to one $B$-orbit of connected
constituents. Each connected constituent has a unique cuspidal
support, so that orbit belongs to exactly one $X_\Sigma$.
The same assertion holds for the target partition. Consequently
the component orbits of series partition both sides of the
correspondence. Changing the representative
of a component orbit transports the same inertia module before
induction and gives an isomorphic result. Changing a parabolic or
a conjugate cuspidal-pair representative leaves $\Sigma$ unchanged
after the stipulated transport, by
Lemma~\ref{l:series-target-support}. The map depends only on this
set of constituents and the relative identifications on their
inertia groups.

All formulas are restrictions of the single global map of
Theorem~\ref{t:all-vertex-packets}. For a component subgroup
$C\le B$, a $B$-orbit of supports can split into $C$-orbits.
Project its common Mackey restriction onto these connected-support
sectors. Connected equivariance pairs the projections, so the
component restriction and induction identities hold separately on
each refined sector. Tensoring by a component character changes
only $\eta$. Product and actual-descent compatibility are inherited
in the precise sense of Theorem~\ref{t:relativeall}, with the
corresponding support refinements when necessary. Finally apply
Corollary~\ref{c:all-pinning} to each source irreducible. Its
transported target lies in the family determined by the new
connected map, so the pinning-change identity restricts to these
families as well. This proves all assertions.
\end{proof}

For the whole stabilizer quotient $E_x$, induce from $E_{x,s}$ and
take the $\Omega_x$-orbit of the rational semisimple series as in
Theorem~\ref{t:all-vertex-packets}. Distinct rational semisimple
series are disjoint, so the same family-induction argument applies.
Changing the chosen parameter representative uses the stipulated
source and target transports, including the source scalar extension.

\subsection{Dependence on the normalization and the role of induction}
The normalization $\mathcal D_{\rm tot}$ fixes the relative
identification of each pair of intertwining lines. Changing both
projective extensions by the same scalar cochain preserves this
identification and the resulting bijection. Changing the relative
extension class can permute the enhancements, as described in
Proposition~\ref{p:visibletwist}.

In \eqref{e:serieswise-induction-square} only the component
subgroup changes. Parabolic induction from a proper disconnected
Levi changes the connected group as well. Even
the occurrence of a specified enhanced constituent can then
depend on the component action on an induction multiplicity space.
Appendix~\ref{s:disconnected-HC} gives the precise trace criterion,
and Example~\ref{ex:HC-phase} illustrates the distinction.

\begin{corollary}[Cuspidal restriction of the serieswise correspondence]
\label{c:serieswise-cuspidal}
Under \textup{(P)} and \textup{(R)}, the restriction of
Theorem~\ref{t:serieswise-main} to cuspidal connected characters agrees
with the source-pushout specialization of
Theorem~\ref{diag:thm:main}. Its normalization is
$\mathcal D_{\mathrm{cusp}}$; the extra noncuspidal choices in
$\mathcal D_{\rm tot}$ do not affect this restriction.
\end{corollary}
\begin{proof}
For a cuspidal $\rho$, its connected series is $\{\rho\}$, and the
family-stabilizer construction is Clifford induction from its inertia.
Theorem~\ref{t:relativeall} uses on these data the relative
identification of Theorem~\ref{t:relativeglobal}.
The specialization in Subsection~\ref{diag:sec:recovery} identifies
its scalar sector and actual multiplicity module with those of
Theorem~\ref{diag:thm:main}. The two maps are therefore equal.
\end{proof}

For arbitrary rational component actions the cuspidal map is
constructed directly in Theorem~\ref{diag:thm:main}. Its connection
with depth-zero inducing data is described in
Section~\ref{sec:cuspidal-langlands-interface}.

\section{Regular finite sums and cuspidal inducing data}
\label{sec:finite-packet-sums-stability}
The relative extension classes determine individual enhancements.
Regular sums over the projective multiplicity modules have a simpler
description which also applies when the common multiplier is nontrivial.

\begin{lemma}[Clifford regular sums]\label{lem:clifford-regular-sum-independent}
Let $N\lhd E$ be finite and let $\rho\in\Irr(N)$.
Put $I=I_E(\rho)$ and $B=I/N$. Choose a projective extension
$\widetilde\rho$ to $I$ with multiplier $c$ inflated from $B$.
For $\eta\in\Irr(\C^{c^{-1}}[B])$, set
\[
 \pi_\eta=\Ind_I^E(\widetilde\rho\otimes\eta).
\]
Then
\begin{equation}\label{eq:regular-Clifford-sum}
 \Ind_N^E\rho=\sum_{\eta\in\Irr(\C^{c^{-1}}[B])}
                        \dim(\eta)\,\pi_\eta.
\end{equation}
This identity is independent of the projective extension, the cocycle
representative and the representative of the $E$-orbit of $\rho$.
\end{lemma}
\begin{proof}
The regular module of $\C^{c^{-1}}[B]$ decomposes with
multiplicities $\dim\eta$. Its trace is zero on every nonidentity
group basis element and equals $|B|$ at the identity.
Consequently its tensor product with $\widetilde\rho$ has character
$|B|\rho$ on $N$ and zero on $I\setminus N$. This is
$\Ind_N^I\rho$, since $\rho$ is $I$-invariant. Induction in stages
gives \eqref{eq:regular-Clifford-sum}. The right-hand construction
therefore equals an intrinsic induced character.
\end{proof}

\begin{proposition}[Regular sums under the enhanced correspondence]
\label{prop:enhanced-regular-sums}
Under Theorem~\ref{t:all-vertex-packets}, put $u=J^N_{s,\cP}(\rho)$,
$K_H=H_0\times Z_s$, and $u^\#=u\boxtimes\iota_s$.
Extend $\mathcal J_{x,s,\cP}$ linearly to the character span of its
source sector. Then
\[
 \mathcal J_{x,s,\cP}\bigl(\Ind_N^{E_{x,s}}\rho\bigr)
       =\Ind_{K_H}^{\widehat H_{x,s}}u^\#.
\]
The two regular sums are independent of the temporary Clifford
coordinates and of the relative extension classes used to pair the
individual enhancements, with the connected labels held fixed.
They are functorial under the stipulated transports of the finite data.
\end{proposition}
\begin{proof}
The correspondence uses the same inverse-projective multiplicity module
$\eta$ on the two full inertias. Thus it preserves $\dim\eta$.
Apply Lemma~\ref{lem:clifford-regular-sum-independent} to both normal
inclusions. Changing a relative identification twists the projective
labels by a linear character and permutes them without changing their
dimensions. Transport commutes with the two ordinary induction functors.
\end{proof}

By linearity the same identity holds for a finite linear combination
of connected orbit sums. To deduce stability of a distribution, one
must in addition establish stability for the connected sums and
compatibility with transport between the groups involved.

\begin{corollary}[Cuspidal regular sums for arbitrary component actions]
\label{cor:diagonal-cuspidal-regular-sums}
For the correspondence of Theorem~\ref{diag:thm:main}, let
$\rho\in\mathcal E_{\mathrm{cusp}}(N,s)$ and
$u=J^N_{s,\cP}(\rho)$. After linear extension,
\[
 \mathcal J^{\mathrm{cusp}}_{x,s,\cP}
       \bigl(\Ind_N^{E_{x,s}}\rho\bigr)
 =\Ind_{H_0\times\mu_s}^{\widehat H^{\mathrm{diag}}_{x,s,\cP}}
       (u\boxtimes\iota_s).
\]
The sums are independent of temporary Clifford coordinates and of
relative extension choices with the connected labels fixed.
\end{corollary}
\begin{proof}
Theorem~\ref{diag:thm:main} transports the same actual simple
multiplicity module and hence preserves its dimension. Apply
Lemma~\ref{lem:clifford-regular-sum-independent} on both sides.
A relative twist permutes the projective simple modules and preserves
their dimensions.
\end{proof}

The regular sum forgets which simple multiplicity module is attached
to an individual enhancement. In the compact inducing datum one
needs the individual representation of $E_x$, and hence the action
on its multiplicity space described in
Section~\ref{sec:cuspidal-langlands-interface}.

\subsection{The connected label used by the affine construction}
For the affine Hecke algebra the relevant invariant is a ratio of
degrees. Let $\overline\rho_M$ be the finite representation of the
compact Levi stabilizer defined in
Section~\ref{sec:padic-depth0-to-unipotent-hecke}, and choose a
cuspidal constituent $\bar\rho$ of its restriction to the connected
quotient. When $p\geq5$, put $u=J(\bar\rho)$. By
\cite[Corollary~12.14]{AM26}, the constituents of $u$ on the rational
points of the identity component of the semisimple centralizer form
the ordinary Jordan orbit $\mathcal O_s(\bar\rho)$. Any member $v$
of this orbit may be used in \eqref{eq:constituent}.

The source type still uses $\overline\rho_M$ with its full component
action. Lemma~\ref{lem:clifford-Q} explains why passing to $\bar\rho$
preserves the rank-one degree ratio. On the target side it therefore
suffices to transport $v$ by the identification of root directions
constructed in the next section.

\section{Depth-zero data and unipotent realization}
\label{sec:padic-depth0-to-unipotent-hecke}
\label{sec:finite-depthzero-to-unipotent-hecke}

We construct a connected reductive group and a depth-zero unipotent type
whose affine Hecke factor agrees with that of a given depth-zero type.
The construction uses a connected representative of an ordinary finite
Jordan orbit and the relative Bruhat--Tits geometry of its Levi datum.
The affine comparison is proved in Section~\ref{sec:affine-comparison},
and its canonicity in Section~\ref{sec:affine-canonicity}.

\subsection{Source data and the AFMO--Morris presentation}
\label{subsec:AFMO-relative-chamber-notation}
Let $F$ be a non-archimedean local field with residue field $\ff$ of
characteristic $p$, and use complex coefficients. Write $G=\cG$ for the
source connected reductive $F$-group and assume
\begin{equation}\label{eq:tameness}
 G\text{ splits over a tamely ramified extension of }F,
 \qquad p\nmid |W_{\mathrm{abs}}(G)|.
\end{equation}
We use the Iwahori--Matsumoto-type presentation developed by Morris and,
under these ambient hypotheses, Adler--Fintzen--Mishra--Ohara
\cite{AFMO24a,AFMO24b}. We call this the AFMO--Morris presentation.

Fix a depth-zero inertial class $\mathfrak s=[M,\sigma]_G$ and its AFMO
datum
\[
 \Sigma=((G,M),(x_0,\iota),(K_M,\rho_M)).
\]
Here $[x_0]_M$ is a vertex of the reduced building
$\mathcal B^{\mathrm{red}}(M,F)$, and the admissible embedding
$\iota:\mathcal B(M,F)\hookrightarrow\mathcal B(G,F)$ is $0$-generic
at $x_0$. The inclusion therefore identifies the connected reductive
quotients at $x_0$; see \cite[Definition 5.1.1]{AFMO24a}.
We identify $x_0$ with its image when convenient. We use the full compact
Levi stabilizer
\begin{equation}\label{eq:full-source-convention}
 K_M=M(F)_{x_0},\qquad K_M^+=M(F)_{x_0,0+}.
\end{equation}
The irreducible representation $\rho_M$ is inflated from a representation
$\overline\rho_M$ of the finite quotient $\overline K_M=K_M/K_M^+$.
Fix an irreducible cuspidal constituent $\bar\rho$ of the restriction of
$\overline\rho_M$ to
$\mathbf M_{x_0}^{\circ}(\ff)=M(F)_{x_0,0}/K_M^+$.
The depth-zero cover construction gives the $\mathfrak s$-type
$(K_{x_0},\rho_{x_0})$.

Let $A_M$ be the maximal $F$-split subtorus of $Z(M)$ and put
\[
 V_M=X_*(A_M)\otimes_{\Z}\mathbb R,\qquad
 \mathcal A_M=x_0+V_M.
\]
Restrict the ambient affine roots to $\mathcal A_M$ and discard constant
functions. Their zero sets form the relative hyperplane arrangement
$\mathfrak H$. Its generic locus is
\[
 \mathcal A_{M,\mathrm{gen}}
 =\mathcal A_M\setminus\bigcup_{H\in\mathfrak H}H.
\]
For a generic point $z\in\mathcal A_M$, the AFMO compact subgroup is
$K_z=K_MG(F)_{z,0}$, and $\rho_z$ is its representation obtained from
the Levi datum by the depth-zero construction.

Let $W(\rho_M)^\heartsuit_{[x_0]_M}$ be the stabilizer of $\rho_M$ in
the AFMO relative normalizer quotient. The relevant hyperplanes determine
an affine Coxeter subgroup $W(\rho_M)_{\aff}$ and a chamber $C_\rho$
containing $x_0$. Define
\[
 \Omega(\rho_M)
 =\Stab_{W(\rho_M)^\heartsuit_{[x_0]_M}}(C_\rho).
\]
Then
\[
 W(\rho_M)^\heartsuit_{[x_0]_M}
 =W(\rho_M)_{\aff}\rtimes\Omega(\rho_M).
\]
The chamber here is defined by the relevant hyperplanes; its construction
and the numerical relevance criterion are recalled in
Subsection~\ref{subsec:relevance-parameters}.
The AFMO--Morris structure theorem gives
\begin{equation}\label{eq:AFMO-depth0-structure}
 \cH_{\mathfrak s}(G)
 :=\cH(G(F),(K_{x_0},\rho_{x_0}))
 \simeq\C[\Omega(\rho_M),\mu_\rho]\rtimes
 \cH_\C(W(\rho_M)_{\aff},q).
\end{equation}
Here $q$ is the positive parameter function, with $q_s>1$ for simple
relevant reflections, and $\mu_\rho$ is the multiplier of the length-zero
intertwining lines. The group $\Omega(\rho_M)$ can be infinite: for
$G=M=\mathbb G_m$, it is $F^\times/\mathcal O_F^\times\cong\Z$,
while the affine Coxeter group is trivial.

\subsection{Finite toral data and connected Jordan labels}
\label{sec:realization-input}
Choose a finite elliptic torus $\bar T\subset\mathbf M_{x_0}^{\circ}$ and a
character $\bar\theta$ with
\[
 \langle\bar\rho,R_{\bar T}^{\mathbf M_{x_0}^{\circ}}(\bar\theta)\rangle\ne0.
\]
Lift $\bar T$ to an $F$-torus $T\subset M$ which is maximal split over
$F^{\unr}$ and whose apartment contains $x_0$, where $F^{\unr}$ is the
maximal unramified extension of $F$. For a ramified source, $T$ is the
maximal unramified subtorus of the corresponding maximally unramified
maximal torus. The torus-lifting and ellipticity statements for a cuspidal
vertex datum give
\begin{equation}\label{eq:elliptic}
 \bigl(X_*(T)\otimes\mathbb R\bigr)^\Gamma
 =X_*(A_M)\otimes\mathbb R=V_M,
 \qquad \Gamma=\operatorname{Gal}(F^{\unr}/F);
\end{equation}
see \cite{DeBacker2006UnramifiedTori,Kaletha2019Regular}.
The root system over $F^{\unr}$ can be nonreduced.
Identify $\bar\theta$ with its inflation $\theta$ to $T(F)_0$.

Let $s\in\bar T^*(\ff)$ be the finite dual parameter and put
\[
 C_M=C_{(\mathbf M_{x_0}^{\circ})^*}(s),\qquad
 C_M^\circ=C_{(\mathbf M_{x_0}^{\circ})^*}(s)^\circ.
\]
The ordinary Jordan orbit $\mathcal O_s(\bar\rho)$ is the orbit of
unipotent characters of $C_M^\circ(\ff)$ under $C_M(\ff)$ defined through
regular embeddings; see \cite[Proposition 5.1 and \S\S8--11]{Lus88}.
Fix a representative
\begin{equation}\label{eq:constituent}
 v\in\mathcal O_s(\bar\rho)\subset\Uch(C_M^\circ(\ff))_{\cusp}.
\end{equation}
Its cuspidality follows from ordinary cuspidal Jordan decomposition
\cite[\S3.2]{Book:GeckandMalle}. When $p\geq5$, let
$u_{\rho_M,0}^{\vee}=J(\bar\rho)\in\Uch(C_M(\ff))$
be the pinned Jordan label of \cite[Theorem~1.1 and Corollary~9.2]{AM26}.
Then any irreducible constituent of its restriction to $C_M^\circ(\ff)$ is
an allowed choice of $v$.

\paragraph{Comparison convention for connected finite groups.}
Write $D_1\veeU D_2$ if, after passage to adjoint groups and decomposition
into rational simple factors, each pair of corresponding factors is
isomorphic over $\ff$, or one is the adjoint dual of the other.
The factor isomorphisms are part of the comparison data. Unipotent
characters are transported using invariance under central isogeny and,
on dual factors, finite Jordan decomposition at $s=1$. These bijections
preserve cuspidality \cite[Proposition 2.3.15 and Theorem 3.2.22]{Book:GeckandMalle}.
The notation suppresses central tori, whose only unipotent character is trivial.

\subsection{Selected affine roots}

Put $V_{\Q}=X_*(T)\otimes\Q$, $V=V_{\Q}\otimes\mathbb R$, and
$\mathscr A=\mathcal A(G,T,F^{\unr})$. Choose a finite unramified extension $E/F$
splitting $T$. The coroot-orthogonality condition defines
\begin{align}
 R_\theta
   &=\{\alpha\in\Phi(G,T,F^{\unr}):
       \theta\circ N_{E/F}\circ\alpha^\vee|_{\mathcal O_E^\times}=1\},
       \label{eq:roots}\\
 \mathscr R_\theta
   &=\{a\in\Phi_{\aff}(G,T,F^{\unr}):Da\in R_\theta\}.
       \label{eq:affine-roots}
\end{align}
Enlarging $E$ does not change this condition: norms for unramified extensions
are surjective on units. We use the Bruhat--Tits affine-root convention for
which the roots of a connected reductive quotient are the gradients of the
affine roots vanishing at its point; see \cite[Proposition 9.4.23]{KalethaPrasad2023BT}.

\subsection{Realization of the unipotent Levi datum}
\label{sec:replacement-realization}

\begin{proposition}[Realization of a connected unipotent Levi datum and its cover]
\label{prop:restricted-BT-realization}
For the source datum and choices in Subsection~\ref{sec:realization-input}, there exist a connected
reductive $F$-group $H_\theta$, an $F$-Levi $M_\theta\subset H_\theta$,
a point $y_0\in\mathcal B(M_\theta,F)$, and a $0$-generic admissible embedding
$\iota_\theta:\mathcal B(M_\theta,F)\hookrightarrow\mathcal B(H_\theta,F)$ at $y_0$, with
the following properties.
\begin{enumerate}[label=\textup{(\roman*)}]
\item The group $H_\theta$ splits over a finite unramified extension and has
simply connected derived group. The reduced point $[y_0]_{M_\theta}$ is a
vertex. Its image $z_0=\iota_\theta(y_0)$ need not be a vertex of
$\mathcal B^{\red}(H_\theta,F)$.

\item The connected reductive quotient
\[
 \mathbf L_\theta(\ff):=
 M_\theta(F)_{y_0,0}/M_\theta(F)_{y_0,0+}
\]
is related to $C_M^{\circ}$ by \eqref{eq:finite-comparison}. It carries the
cuspidal unipotent representation $\bar u_\theta$ transported from $v$.

\item Put
\[
 K_{M,\theta}=M_\theta(F)_{y_0,0}=M_\theta(F)_{y_0},\qquad
 u_{M,\theta}=\infl_{\mathbf L_\theta(\ff)}^{K_{M,\theta}}\bar u_\theta,
\]
and
\[
 K_\theta=K_{M,\theta}H_\theta(F)_{z_0,0}
          =H_\theta(F)_{z_0,0},\qquad
 K_\theta^+=H_\theta(F)_{z_0,0+}.
\]
The inclusion of the Levi induces
\begin{equation}\label{eq:cover-quotient}
 K_{M,\theta}/M_\theta(F)_{y_0,0+}
       \xrightarrow{\sim}K_\theta/K_\theta^+.
\end{equation}
Inflating $\bar u_\theta$ through this isomorphism defines $u_\theta$.
The pair $(K_\theta,u_\theta)$ is the depth-zero unipotent type obtained by
the cover construction from $(K_{M,\theta},u_{M,\theta})$, for a single
unipotent Bernstein block of $H_\theta(F)$.

\item Its Hecke algebra has the AFMO--Morris presentation
\begin{equation}\label{eq:target-AFMO-restricted}
 \cH(H_\theta(F),(K_\theta,u_\theta))
 \simeq
 \C[\Omega(u_{M,\theta}),\mu_\theta]\rtimes
 \cH_{\C}(W(u_{M,\theta})_{\aff},q_\theta).
\end{equation}
Its ambient relative affine hyperplanes are those obtained from the selected
source arrangement by restriction to $x_0+V_M$ and omission of the constant
functions, via \eqref{eq:apartment} and \eqref{eq:relative-space}.
\end{enumerate}
\end{proposition}

\subsection{Supporting geometric lemmas}
\begin{lemma}[Normalization and a useful isogeny choice]
\label{lem:normalized-lattice}
The arrangement of hyperplanes defined by $\mathscr R_\theta$ admits a reduced
crystallographic affine-root normalization $\mathscr R_\theta^{\mathrm{n}}$ with
gradient root system $R_\theta^{\mathrm{n}}\subset V_{\Q}^*$. Both are
$\Gamma$-stable, and
\begin{equation}\label{eq:same-rays}
 \{\Q a:a\in\mathscr R_\theta\}
 =\{\Q b:b\in\mathscr R_\theta^{\mathrm{n}}\}.
\end{equation}
Let
\[
 Z_\theta=\bigcap_{\beta\in R_\theta^{\mathrm{n}}}\ker\beta\subset V_{\Q},
 \qquad
 L_Z=Z_\theta\cap X_*(T).
\]
There is a full $\Gamma$-stable lattice
\begin{equation}\label{eq:lattice}
 \Lambda_\theta=Q^\vee(R_\theta^{\mathrm{n}})\oplus L_Z\subset V_{\Q},
\end{equation}
commensurable with $X_*(T)$, such that
\[
 \bigl(\Lambda_\theta^*,R_\theta^{\mathrm{n}},\Lambda_\theta,
                      (R_\theta^{\mathrm{n}})^\vee\bigr)
\]
is a root datum with simply connected derived group.
\end{lemma}

\begin{proof}
The selected affine-root system is the one treated in
\cite[\S4.3]{ohara2025}, including when the source is ramified and its
relative root system is nonreduced. Choose a special point $o$ after
quotienting by the common constant directions. For
$a\in\mathscr R_\theta$ with $a(o)=0$, let $r_a>0$ be the least number
such that
\[
 \{a+r_a,\,2(a+r_a),\,(a+r_a)/2\}\cap\mathscr R_\theta\ne\varnothing.
\]
The reduced normalization of
\cite[Chapter VI, \S2.5, Proposition 8]{Bourbaki1968Lie}, as applied there,
is
\[
 R_\theta^{\mathrm n}
   =\{Da/r_a:a\in\mathscr R_\theta,\ a(o)=0\},\qquad
 \mathscr R_\theta^{\mathrm n}
   =\{a/r_a+k:a\in\mathscr R_\theta,\ a(o)=0,\ k\in\Z\}.
\]
It is reduced and crystallographic and satisfies \eqref{eq:same-rays}.
Equivalently, each normalized affine root is the function that is zero
on one selected wall and one on an adjacent parallel wall. This
description is preserved by affine symmetries of the selected arrangement,
so the normalization is $\Gamma$-stable. Its spacings are rational in the
source apartment. We retain the source reflections; these determine the
coroots for the normalized gradients. The empty-root case has the empty
normalization.

The span of the normalized coroots and $Z_\theta$ give a rational direct-sum
decomposition of $V_{\Q}$. Consequently \eqref{eq:lattice} is a full lattice.
Roots take integral values on the coroot lattice and vanish on $L_Z$, so they
belong to $\Lambda_\theta^*$. The root-datum axioms now follow from those of the
normalized root system. Both summands are $\Gamma$-stable. Finally its
semisimple cocharacter lattice is exactly the coroot lattice, which is the
simply connected condition. The commensurability gives the rational
cocharacter identification used in the construction.
\end{proof}

\begin{lemma}[Realizing the affine Galois action]
\label{lem:descent}
There exist a connected reductive $F$-group $H_\theta$, split by a finite
unramified extension, a maximal $F$-torus $T_\theta\subset H_\theta$, and a
$\Gamma$-equivariant identification
\begin{equation}\label{eq:apartment}
 \mathcal A(H_\theta,T_\theta,F^{\unr})\simeq\mathscr A
\end{equation}
whose derivative identifies $X_*(T_\theta)$ with $\Lambda_\theta$ in $V_{\Q}$.
Under it the affine roots of $H_\theta$ are $\mathscr R_\theta^{\mathrm{n}}$.
The derived group of $H_\theta$ is simply connected.
\end{lemma}

\begin{proof}
Put $R=R_\theta^{\mathrm n}$ and introduce the lattice used in
\cite[\S4.3]{ohara2025}:
\[
 \Lambda_O=\langle X_*(T),R^\vee\rangle\subset V_{\Q}.
\]
The same construction gives the root datum
$(\Lambda_O^*,R,\Lambda_O,R^\vee)$. The normalized coroots and
$L_Z\subseteq X_*(T)$ lie in $\Lambda_O$, so
\[
 \Lambda_\theta=Q^\vee(R)\oplus L_Z\subseteq\Lambda_O.
\]
This inclusion has finite index because both sides span $V_{\Q}$.
It identifies the roots and coroots and induces the identity on the
rational cocharacter space. The corresponding morphism of split
reductive groups is therefore a central isogeny.

We describe the descent compatibly for the two lattices. On
$\mathscr A_\theta=\mathscr A/(Z_\theta\otimes\mathbb R)$ choose a
special point $o$ and a positive system $\Delta$. As in
\cite[Lemma 4.3.1]{ohara2025}, every $\gamma\in\Gamma$ has a unique
decomposition
\[
 \gamma=w_\gamma\delta_\gamma,\qquad
 w_\gamma\in W_{\mathrm{ext}}=P^\vee\rtimes W,
\]
where $\delta_\gamma$ fixes $o$ and preserves $\Delta$. Translations in
$P^\vee$ move between the special origins, and $W$ acts simply
transitively on the chambers at an origin. Uniqueness gives an action
$\delta$ on the based root datum and
$w_{\gamma\eta}=w_\gamma\delta_\gamma(w_\eta)$. Both lattices are
stable under this based action; on the central summand use the original
Galois action.

Let $H_{\theta,\qs}$ and $H_{O,\qs}$ be the resulting quasi-split
groups. Their central isogeny is defined over $F$, and their adjoint
groups coincide. For their common adjoint maximal torus the normalizer
sequence is
\[
 1\longrightarrow T_{\ad}(F^{\unr})_0
 \longrightarrow N_{H_{O,\qs,\ad}}(T_{\ad})(F^{\unr})
 \longrightarrow W_{\mathrm{ext}}\longrightarrow1.
\]
The normalizer-cocycle lifting in \cite[\S4.3]{ohara2025} supplies a
continuous cocycle $n_\gamma$ lifting $w_\gamma$. Its obstruction and
uniqueness arguments use the vanishing of $H^2$ and $H^1$ of the integral
points of the corresponding unramified tori.

Conjugation by an adjoint element defines an automorphism of
each central cover. Hence $\operatorname{Ad}(n_\gamma)\delta_\gamma$
defines descent data on both quasi-split groups, with the same
adjoint cocycle $n_\gamma$. The central isogeny descends to
\[
 f:H_\theta\longrightarrow H_O.
\]
The two groups have the same roots, coroots, and affine root functions
on the common reduced apartment, with the prescribed Galois action.
Choose a finite unramified extension through which the based action and
the continuous cocycle factor; both descended groups become split over
this extension.

To restore the central affine directions, the difference between the
source action and the lifted apartment action is a continuous
one-cocycle in $Z_\theta\otimes\mathbb R$. Its finite Galois quotient
can be averaged, so a central translation identifies these actions.
Use the same translation for both lattice models. This gives
\eqref{eq:apartment}, with derivative the indicated rational
cocharacter identification, and identifies all the affine root
functions with $\mathscr R_\theta^{\mathrm n}$. Finally,
\[
 \Lambda_\theta\cap\operatorname{span}_{\Q}(R^\vee)=Q^\vee(R),
\]
so $H_\theta^{\mathrm{der}}$ is simply connected.
\end{proof}

\begin{lemma}[The target Levi, vertex, and generic embedding]
\label{lem:levi-vertex}
Let $A\subset T_\theta$ be its maximal $F$-split subtorus, identified rationally
with $A_M$ by \eqref{eq:elliptic}, and set
\begin{equation}\label{eq:levi}
 M_\theta=C_{H_\theta}(A).
\end{equation}
Then $M_\theta$ is an $F$-Levi subgroup. The point corresponding to $x_0$
is the image of a point $y_0\in\mathcal B(M_\theta,F)$ under an admissible embedding
$\iota_\theta$, with
\[
 [y_0]_{M_\theta}\text{ a vertex},\qquad
 \iota_\theta\text{ $0$-generic at }y_0.
\]
The split center of $M_\theta$ is $A$, and the relative central affine spaces
are identified:
\begin{equation}\label{eq:relative-space}
 y_0+X_*(A)\otimes\mathbb R\simeq x_0+V_M.
\end{equation}
\end{lemma}

\begin{proof}
The centralizer of an $F$-split torus is an $F$-Levi. Its roots are exactly
those normalized roots vanishing on $V_M$, or equivalently the normalized
directions belonging to the source Levi $M=C_G(A_M)$.
The affine action in \eqref{eq:apartment} fixes $x_0$, and unramified building
descent places this point in the $F$-building. Choose an admissible Levi
embedding compatible with the identified apartments and write $y_0$ for its
preimage.

The maximal split subtorus of $T_\theta$ is $A$, by
\eqref{eq:elliptic}. It is central in $M_\theta$ by construction.
Conversely, the split center of $M_\theta$ lies in every maximal torus,
in particular in $T_\theta$, so it is contained in $A$. This proves the
split-center assertion and \eqref{eq:relative-space}.

To check the vertex assertion, let $\mathfrak f_0$ be the facet containing
$y_0$ in the reduced apartment of $M_\theta$ over $F^{\unr}$. It is
$\Gamma$-stable. The invariant subspace of the apartment's translation space
is zero: before dividing by the central directions the invariant space is
$V_M$, and all of it is central in $M_\theta$. Exactness of invariants over
$\mathbb R$ justifies taking this quotient. The fixed facet therefore has dimension
zero. The unramified descent description of facets proves that
$[y_0]_{M_\theta}$ is a vertex.

Finally, a target affine root vanishing at $x_0$ is proportional to a selected
source affine root vanishing there. Source $0$-genericity forces that source
root to belong to $M$. The target root thus belongs to $M_\theta$.
The reductive-quotient root formula, together with the common torus, gives
\begin{equation}\label{eq:generic-quotient}
 \mathbf M_{\theta,y_0}^{\circ}
       \xrightarrow{\sim}\mathbf H_{\theta,\iota_\theta(y_0)}^{\circ}.
\end{equation}
This is the required $0$-genericity.
\end{proof}

\begin{lemma}[The connected finite comparison]
\label{lem:finite-quotient}
The target connected reductive quotient satisfies
\begin{equation}\label{eq:finite-comparison}
 \mathbf M_{\theta,y_0}^{\circ}\veeU C_M^{\circ}.
\end{equation}
After fixing the factor identifications, $v$ in \eqref{eq:constituent}
therefore determines an irreducible cuspidal unipotent representation
$\bar u_\theta$ of $\mathbf M_{\theta,y_0}^{\circ}(\ff)$.
\end{lemma}

\begin{proof}
Use the central isogeny $f:H_\theta\to H_O$ of
Lemma~\ref{lem:descent}, and let $M_O$ be the Levi corresponding to
$M_\theta$. The argument applies at every point $x\in x_0+V_M$.
In both lattice models the roots of the connected finite ambient
quotient are
\[
 \{Db:b\in\mathscr R_\theta^{\mathrm n},\ b(x)=0\},
\]
and the finite Levi subsystem consists of those gradients which vanish
on $V_M$. The affine root functions, their coroots, and their Frobenius
actions coincide in the two models. Thus their adjoint finite root
data, together with the marked Levi subsystems, are identified. The
classification of connected reductive groups over finite fields gives
the corresponding identification of finite pairs after passage to
adjoint groups.

For $H_O$, the root-based comparison with the connected source
centralizer--Levi pair is
\cite[Proposition 4.3.4]{ohara2025}. It compares rational simple factors
up to duality, using the same source root rays. Composing with the
identification of the two lattice models gives the comparison for
$H_\theta$. At $x=x_0$, the finite Levi comparison is precisely
\eqref{eq:finite-comparison}.

Transport $v$ using these factor identifications and the unipotent
duality convention of Subsection~\ref{sec:realization-input}, and then
through the common adjoint finite Levi model. Unipotent characters are
invariant under central isotypies, with irreducible pullback, and these
operations preserve cuspidality
\cite[Proposition 2.3.15 and Theorem 3.2.22]{Book:GeckandMalle}.
Thus pullback from the common adjoint model defines
$\bar u_\theta$ even when the map on rational points has proper image.
\end{proof}

\begin{lemma}[Equality of the parahoric and the compact point stabilizer]
\label{lem:fixer}
If $J/F$ splits over a finite unramified extension and $J^{\mathrm{der}}$ is
simply connected, then for every enlarged building point $z$,
\[
 J(F)_z=J(F)_{z,0}.
\]
This applies to $H_\theta$ and to $M_\theta$.
\end{lemma}

\begin{proof}
The group $\pi_1(J)$ is torsion-free because $J^{\mathrm{der}}$ is simply
connected. Inertia acts trivially on it because $J$ splits over an unramified
extension. Hence the target
$\pi_1(J)^{\mathrm{Fr}}$ of the Kottwitz homomorphism on $J(F)$ is
torsion-free. The enlarged point stabilizer is compact, so its image under
this continuous homomorphism into a discrete group is finite, hence zero.
The intersection of the point stabilizer with the Kottwitz kernel is its
connected parahoric; see \cite[Proposition 3]{HainesRapoport2008Parahoric}. Thus the two groups agree.
The derived group of a Levi in a group with simply connected derived group
is again simply connected, so the argument applies to $M_\theta$ as well.
\end{proof}

\begin{proof}[Proof of Proposition~\ref{prop:restricted-BT-realization}]
Lemmas~\ref{lem:normalized-lattice}--\ref{lem:levi-vertex} construct the
group, Levi, point, and embedding and prove (i).
Lemma~\ref{lem:finite-quotient} proves (ii).
The parahoric of the Levi is contained in the ambient parahoric for the
compatible admissible embedding. Equality of the connected reductive
quotients in \eqref{eq:generic-quotient} gives
\eqref{eq:cover-quotient}; its kernel on the Levi is exactly the Levi
pro-unipotent radical. This proves the definitions and quotient assertions
in (iii).

The tuple
\[
 ((H_\theta,M_\theta),(y_0,\iota_\theta),
                         (K_{M,\theta},u_{M,\theta}))
\]
is a depth-zero datum in the sense of
\cite[Definition 5.1.1]{AFMO24a} by the vertex and genericity
properties above and the cuspidality of $\bar u_\theta$. Applying the depth-zero
cover construction \cite[\S5.1]{AFMO24a} gives $(K_\theta,u_\theta)$.
By Lemma~\ref{lem:fixer}, $K_{M,\theta}$ is the full compact
stabilizer of the enlarged Levi point. The resulting type therefore
corresponds to a single Bernstein block, which is unipotent by the
choice of $\bar u_\theta$.

Finally \cite[Theorem 5.3.6]{AFMO24a} gives \eqref{eq:target-AFMO-restricted}.
The last assertion is geometric: normalization changes the affine functions
by nonzero scalar factors and hence does not change their zero hyperplanes.
The source and target Levi directions agree by \eqref{eq:relative-space}.
This identifies the ambient relative hyperplanes as claimed. Their relevance
is determined in Section~\ref{sec:affine-comparison}.
\end{proof}

\begin{remark}[The isogeny choice]
The lattice in \eqref{eq:lattice} gives a target with simply connected
derived group. Central-isogeny invariance transports the finite unipotent
label to this model, and Lemma~\ref{lem:fixer} identifies its compact point
stabilizers with connected parahorics.
\end{remark}

\begin{example}[Principal series of $\mathrm{GL}_2$]
For $G=\mathrm{GL}_2$, $M$ the diagonal torus and $\theta=1$, all the source
roots are selected. The lattice \eqref{eq:lattice} gives a permissible target
$H_\theta=\mathrm{SL}_2\times\mathbb G_m$, with $M_\theta$ its split maximal
torus. The reduced Levi building is a point, while $z_0$ lies in the interior
of an ambient alcove. Thus $K_\theta$ is an Iwahori and $u_\theta=1$; its
affine factor is of type $\widetilde A_1$.
\end{example}

\paragraph{Connected comparisons at nearby walls.}
At every $x\in x_0+V_M$, including a point on a single relative wall,
the proof of Lemma~\ref{lem:finite-quotient} compares the connected
target quotient and its finite Levi with the connected
source-centralizer pair determined by the finite torus parameter $s_x$.
The Levi roots vanish on $V_M$, so their identification is constant
along this relative apartment. Section~\ref{sec:wall-label} uses this
fixed identification to transport the same cuspidal unipotent Levi
label at all walls.

\section{Affine Hecke algebra comparison}
\label{sec:affine-comparison}
At a wall, the rank-one induction is either irreducible or has
two constituents, counted with multiplicity. The ratio of the
larger degree to the smaller one detects relevance and, at a
relevant wall, gives the Hecke parameter. Following Ohara
\cite[\S\S2--4]{ohara2025}, we compare these ratios for the source
type and the unipotent type of
Section~\ref{sec:finite-depthzero-to-unipotent-hecke}. We give the
argument for the full compact Levi stabilizer. Clifford theory
accounts for the components of this stabilizer, and ordinary Jordan
decomposition compares the degrees on the connected quotients.

\subsection{The numerical invariant and a Clifford lemma}
For a nonzero semisimple complex representation $V$ of length at most two,
put
\[
 Q(V)=\begin{cases}
 1,&V\text{ irreducible},\\
 \max(\dim V_1,\dim V_2)/\min(\dim V_1,\dim V_2),
       &V=V_1\oplus V_2\text{ with }V_i\text{ irreducible}.
 \end{cases}
\]
Length counts multiplicity. Thus two equal-degree constituents also give
$Q(V)=1$.

\begin{lemma}[Abelian extensions preserve the rank-one degree ratio]
\label{lem:clifford-Q}
Let $N\triangleleft E$ be finite groups with $E/N$ abelian, let $B\subset E$
satisfy $E=NB$, and put $P=B\cap N$. Let $\sigma\in\Irr(B)$ and let
$\tau$ be an irreducible constituent of $\sigma|_P$. If
\[
 V=\operatorname{Ind}_P^N\tau,\qquad
 V'=\operatorname{Ind}_B^E\sigma
\]
both have length at most two, then $Q(V')=Q(V)$.
\end{lemma}
\begin{proof}
We first record a consequence of the abelian quotient. If $X,Y\in\Irr(E)$
have a common constituent on $N$, then the nonzero space
$\operatorname{Hom}_N(X,Y)$ is an $E/N$-module, with action
$g\cdot A=Y(g)AX(g)^{-1}$. A character eigenspace supplies a nonzero
intertwiner $X\otimes\chi\to Y$ for a character $\chi$ of $E/N$.
Consequently $Y\simeq X\otimes\chi$, and in particular $\dim X=\dim Y$.

Clifford theory on $P\triangleleft B$ gives
\[
 \sigma|_P=e\bigoplus_{b\in B/I}{}^b\tau,
 \qquad I=\operatorname{Stab}_B(\tau),\quad e\geq1.
\]
Mackey restriction, using $E=NB$, yields
\begin{equation}\label{eq:clifford-restriction}
 V'|_N=e\bigoplus_{b\in B/I}{}^bV.
\end{equation}
If the irreducible constituents of $V$ belong to a single $E$-orbit in
$\Irr(N)$, they have equal degree, so $Q(V)=1$. Equation
\eqref{eq:clifford-restriction} and Clifford theory show that every
irreducible constituent of $V'$ lies over that same orbit. Any two such
constituents have a common constituent on $N$, and hence equal degree by
the preceding argument. Therefore $Q(V')=1$.

Otherwise $V=V_1\oplus V_2$, with $V_1,V_2$ in distinct $E$-orbits.
An irreducible $E$-representation restricts to a single orbit, so $V'$ must
have exactly two constituents $X_1,X_2$, one over each orbit. Separating
\eqref{eq:clifford-restriction} into its two orbit parts gives
\[
 \dim X_i=e[B:I]\dim V_i\quad(i=1,2).
\]
The common multiplier cancels. This proves the lemma in all cases, including
nontrivial Clifford multiplicities.
\end{proof}

\begin{corollary}[Homomorphism form]\label{cor:homomorphism-Q}
The same conclusion holds for a homomorphism $j:N\to E$ whose image is
normal with abelian quotient, with $E=Bj(N)$ and $P=j^{-1}(B)$, provided
$\tau$ occurs in $\sigma\circ j|_P$ and both inductions have length at most
two.
\end{corollary}
\begin{proof}
The representation $\tau$ is trivial on $\ker j$. Quotienting by this kernel
reduces to Lemma~\ref{lem:clifford-Q}; inflation changes neither length nor
degree.
\end{proof}

\subsection{Finite Jordan decomposition: the degree calculation}
All groups in this subsection are connected reductive groups over $\ff$;
$R_L^D$ denotes Harish--Chandra induction along an $\ff$-rational parabolic.
For $s\in L^*(\ff)$ put
\[
 C=C_{D^*}(s)^\circ,\qquad C_L=C_{L^*}(s)^\circ.
\]
For $\tau\in\mathcal E(L,s)$, let $\mathcal O_s(\tau)$ be its ordinary
Lusztig Jordan orbit in $\Uch(C_L)$, under $C_{L^*}(s)(\ff)$.
We use the orbit defined through regular embeddings
\cite[Proposition 5.1 and \S\S8--11]{Lus88}.

\begin{proposition}[Connected finite rank-one comparison]
\label{prop:finite-connected-Q}
Suppose $L=D$ or $L$ is a maximal proper rational Levi of $D$, and
$\tau\in\mathcal E(L,s)$ is irreducible and cuspidal. For
$v\in\mathcal O_s(\tau)$, the representation $v$ is cuspidal and
\begin{equation}\label{eq:finite-Q}
 Q(R_L^D\tau)=Q(R_{C_L}^{C}v).
\end{equation}
The two inductions have length at most two. Their lengths need not agree.
\end{proposition}
\begin{proof}
If $L=D$, both inductions are irreducible and both ratios are $1$.
Assume henceforth that $L$ is maximal proper.

\emph{The connected-centre calculation.}
First assume $Z(D)$ is connected and $D_{\ad}$ is absolutely simple.
Then $C_{D^*}(s)$ is connected. Use ordinary Jordan decomposition with
Harish--Chandra compatibility
\cite[Corollary 4.7.6]{Book:GeckandMalle}. It matches the constituents, with their
multiplicities, of $R_L^D\tau$ and $R_{C_L}^{C}v$.
The ordinary Jordan degree formula \cite[Corollary 2.6.6]{Book:GeckandMalle} is
\begin{equation}\label{eq:Jordan-degree-factor}
 \chi(1)=c_{D,s}J_s^D(\chi)(1),\qquad
 c_{D,s}=\frac{|D(\ff)|_{p'}}{|C(\ff)|_{p'}}.
\end{equation}
The factor $c_{D,s}$ is independent of $\chi$ in this Lusztig series.
If the induction has two constituents, their degree ratio is therefore
unchanged. In the irreducible case both sides have $Q=1$.

For a connected-centre group with several rational simple factors, use its
standard central-torus cover by a product of connected-centre groups with
rationally simple adjoint groups. Central-torus quotients commute with
induction, and the Jordan maps commute with those quotients and products
\cite[Theorem 7.1(vi),(vii)]{DM90}. Since $L$ is maximal, only one rational
simple factor contributes a proper Levi; the other factors contribute a
common tensor factor, whose degree cancels from $Q$. A rationally simple
factor is reduced by restriction of scalars to an absolutely simple adjoint
factor over a finite extension of $\ff$. Its rational group, induction, and
degrees are unchanged. The absolutely simple adjoint case above
therefore gives the equality for every $D$ with connected centre.

\emph{Regular embedding.}
Choose a regular embedding $D\hookrightarrow\widetilde D$ with connected
centre, and let $\widetilde L,\widetilde P$ correspond to $L,P$.
Choose a cuspidal $\widetilde\tau$ above $\tau$ and its semisimple parameter
$\widetilde s$ above $s$. Cuspidality is preserved here: restriction commutes
with Harish--Chandra restriction, so nonzero proper restriction upstairs
would give one for a conjugate of $\tau$ downstairs.
The quotient $\widetilde D(\ff)/D(\ff)$ is abelian, and
\[
 \widetilde D(\ff)=D(\ff)\widetilde P(\ff).
\]
For the last equality, the flag varieties are identified and every rational
flag has a representative in $D(\ff)$ by Lang's theorem for $P$.
Lemma~\ref{lem:clifford-Q} now gives
\begin{equation}\label{eq:regular-Q}
 Q(R_L^D\tau)=Q(R_{\widetilde L}^{\widetilde D}\widetilde\tau).
\end{equation}
The source inductions have length at most two by cuspidal Mackey theory:
$N_D(L)(\ff)/L(\ff)$ has order at most two for a maximal rational Levi,
and the intertwining space for each normalizer coset has dimension at most
one. The same argument applies upstairs.

The dual of the regular embedding has central-torus kernel and induces
surjective central-torus maps
\[
 \widetilde C=C_{\widetilde D^*}(\widetilde s)\longrightarrow C,
 \qquad
 \widetilde C_L=C_{\widetilde L^*}(\widetilde s)\longrightarrow C_L.
\]
These maps are also surjective on rational points by Lang's theorem.
The unipotent Jordan label of $\widetilde\tau$ is the inflation of a
representative $v_0$ of $\mathcal O_s(\tau)$
\cite[\S8]{Lus88}. Induction through these maps is inflation, so it
preserves degrees and length. Applying the connected-centre calculation to
$\widetilde D$ therefore proves \eqref{eq:finite-Q} for $v_0$.

Every other $v$ in the orbit is conjugate to $v_0$ by an element of
$C_{L^*}(s)(\ff)$. This element normalizes both $C$ and $C_L$; conjugation
preserves Harish--Chandra induction and degrees. The equality holds for every
$v$ in the orbit, and the length bound follows from the upstairs calculation.
Cuspidality follows from ordinary cuspidal Jordan decomposition and the same
central-torus and orbit operations.
\end{proof}

\begin{lemma}[Transport through isogeny and duality]
\label{lem:dual-Q}
Suppose $(D_1,L_1)\veeU(D_2,L_2)$ as connected \emph{pairs}, using fixed
factor identifications and their restrictions to the Levis. Suppose $L_1$ is
maximal proper or equal to $D_1$. If $v_i$ are corresponding cuspidal
unipotent labels under the convention of
Subsection~\ref{sec:realization-input}, then
\[
 Q(R_{L_1}^{D_1}v_1)=Q(R_{L_2}^{D_2}v_2).
\]
\end{lemma}
\begin{proof}
Pass to adjoint groups using central-isogeny invariance of unipotent
characters \cite[Proposition 2.3.15]{Book:GeckandMalle}. The map on rational groups has
normal image and abelian cokernel, and its image together with the rational
parabolic is the full adjoint rational group, by the flag-variety argument
above. Corollary~\ref{cor:homomorphism-Q} preserves $Q$.
On a pair of isomorphic rational simple factors, the assertion follows from
transport of representations. On dual factors, apply
Proposition~\ref{prop:finite-connected-Q} with $s=1$, followed by passage
to the adjoint quotient. This proves the assertion for each factor.
Factors on which the Levi is the whole group contribute the same tensor
factor to all constituents and cancel from the degree ratio.
\end{proof}

\paragraph{Equal degree ratios for inductions of different lengths.}
Let $D=\mathrm{SL}_2$ over an odd finite field, $L$ its diagonal torus, and
$\tau$ the nontrivial quadratic character of $L(\ff)$. Lift it along
$\mathrm{SL}_2\hookrightarrow\mathrm{GL}_2$ to the torus character
$(\tau,1)$. Its induction in $\mathrm{GL}_2(\ff)$ is irreducible, since the
two torus characters are distinct. In $\mathrm{SL}_2(\ff)$ the inducing
character is fixed by the nontrivial Weyl element; the endomorphism algebra
has dimension two. Its induction therefore has two distinct constituents.
Lemma~\ref{lem:clifford-Q} forces these to have equal degrees
$(|\ff|+1)/2$. The connected dual centralizer is a torus, so its induction is
irreducible. Both ratios are $1$. Thus the equality of degree ratios in \eqref{eq:finite-Q} is compatible
with different induction lengths.

\subsection{A single target label for all the wall comparisons}
\label{sec:wall-label}
For the affine comparison, use the representative $v$ of
$\mathcal O_s(\bar\rho)$ chosen in \eqref{eq:constituent}. Fix the
finite factor identifications by the common rational apartment and its
root rays, using standard unipotent duality $J_1$ when the normalization
interchanges roots and coroots. Use their restrictions on the Levi factors
to define $\bar u_\theta$.

\begin{lemma}[The wall comparisons use the fixed Levi label]
\label{lem:wall-pairs-label}
Identify the relative central spaces with
$\mathcal A_M=x_0+V_M$. At a point $h\in\mathcal A_M$, put
\[
 D_h=\mathbf G_h^\circ,\quad L=\mathbf M_{x_0}^\circ,\quad
 D_{\theta,h}=\mathbf H_{\theta,h}^\circ,\quad
 L_\theta=\mathbf M_{\theta,y_0}^\circ.
\]
The connected centralizer--Levi pair
\[
 (C_{D_h^*}(s_h)^\circ,C_{L^*}(s)^\circ)
\]
is related to $(D_{\theta,h},L_\theta)$ by $\veeU$ as a pair. With the
root-ray convention just fixed, the induced correspondence on its Levi
unipotent characters carries $v$ to the same $\bar u_\theta$ for every $h$.
If $h$ lies on exactly one source relative hyperplane, $L$ is a maximal
proper rational Levi of $D_h$, while $L_\theta$ is maximal proper or equal
to $D_{\theta,h}$.
\end{lemma}
\begin{proof}
For the lattice model $H_O$, use the finite-pair comparison of
\cite[Proposition 4.3.4]{ohara2025}. Its composition with the common
adjoint finite-pair identification for $H_\theta\to H_O$ is the
comparison proved in Lemma~\ref{lem:finite-quotient}. Concretely, after
duality the source connected centralizer has roots $Da$ with
$a\in\mathscr R_\theta$ and $a(h)=0$, while the target has the
normalized gradients $Db$ with $b(h)=0$. Their rational rays agree by
\eqref{eq:same-rays}, and the Levi roots are exactly those vanishing
on $V_M$.

If such a Levi affine root vanishes at one point of $x_0+V_M$, it
vanishes throughout that space. Hence its finite Levi root datum,
Frobenius action, and root-ray identification are independent of $h$.
The factor maps in the ambient comparisons restrict to this same
Levi identification. On each component the normalization is a common
rescaling or a root/coroot interchange; central-isogeny transport and
the ordinary unipotent duality convention are compatible with these
restrictions, and applying duality twice is the identity. Their
composition on each Levi component is therefore the fixed transport
of $v$. Passing from $H_O$ to $H_\theta$ uses the same adjoint finite
Levi model at every $h$, so it transports one label
$\bar u_\theta$ simultaneously at all wall points. Inner changes in
the factor-map representatives do not change the unipotent
characters. This proves the label assertion.

Finally, the rational split-centre directions of $L$ are $V_M$: the finite
torus used in its cuspidal datum is elliptic modulo its centre. The split
centre of $D_h$ is the subspace of $V_M$ on which the additional root
gradients vanish. At a point on just one relative hyperplane, this subspace
has codimension one. For a rational Levi over a finite field, that
codimension is its rational semisimple corank. Hence $L$ is maximal proper.
The same argument applies to the target: its additional gradients are
restrictions from a subset of the source arrangement, so their span has
dimension at most one. Its Levi is therefore maximal proper or the whole
group.
\end{proof}

\subsection{From compact wall induction to finite connected induction}
Let $\mathfrak H$ be the set of source relative hyperplanes in
$\mathcal A_M$, and let $\mathfrak H_\theta\subseteq\mathfrak H$ be the
target ambient relative hyperplanes. The inclusion follows from
\eqref{eq:same-rays}. Given $H\in\mathfrak H$, choose a point $h\in H$
on no other source hyperplane and nearby generic points $x,y$ on opposite
sides of $H$. Set
\[
 K_h=K_MG(F)_{h,0},\quad K_x=K_MG(F)_{x,0},\quad
 I_{\rho,H}=\operatorname{Ind}_{K_x}^{K_h}\rho_x.
\]
These are the AFMO compact wall groups and representations, with the
full compact Levi label $\rho_M$.
On the target put
\[
 K_{\theta,h}=H_\theta(F)_{h,0},\quad
 K_{\theta,x}=H_\theta(F)_{x,0},\quad
 I_{u,H}=\operatorname{Ind}_{K_{\theta,x}}^{K_{\theta,h}}u_x.
\]
All points on the target are interpreted via the apartment identification.
If $H\notin\mathfrak H_\theta$, these target groups agree for sufficiently
close $x,h$, and $I_{u,H}=u_x$.

\begin{lemma}[Compact-to-connected reduction]\label{lem:compact-connected-Q}
The two compact inductions have length at most two, and
\begin{align}
 Q(I_{\rho,H})&=Q(R_L^{D_h}\bar\rho),\label{eq:source-compact-Q}\\
 Q(I_{u,H})&=Q(R_{L_\theta}^{D_{\theta,h}}\bar u_\theta).
 \label{eq:target-compact-Q}
\end{align}
\end{lemma}
\begin{proof}
The depth-zero support description in \cite[Proposition 3.4.18]{AFMO24a}
identifies a basis of the local compact endomorphism algebra with the
intertwining normalizer cosets in $K_h/K_M$. Such a coset acts faithfully
on $\mathcal A_M$. The argument of
\cite[Proposition 5.3.5]{AFMO24a} applies to any nonidentity such coset: it
fixes an open subset of the single wall $H$, and is an isometry, hence acts
as its reflection. There is therefore at most one nonidentity coset.
The endomorphism algebra has dimension one or two. Since compact induction
between these compact groups is semisimple, its length is at most two.
The same argument applies to the target. This length bound is obtained
before making any relevance assumption.

For the numerical reduction take the finite groups
\[
 E=K_h/G(F)_{h,0+},\quad N=D_h(\ff),\quad
 B=K_xG(F)_{h,0+}/G(F)_{h,0+}.
\]
The pro-unipotent radical $G(F)_{h,0+}$ is contained in $K_x$ and acts
trivially on $\rho_x$. The inclusion follows from the adjacent-facet
filtration, and triviality from depth zero. Moreover $N\triangleleft E$,
$E=NB$, and $P=B\cap N$ is the rational parabolic in $D_h$ determined by
$x$, with Levi $L$. The group $E/N=K_h/G(F)_{h,0}$ is abelian: it embeds
in the component quotient of the enlarged point stabilizer, which injects
into the abelian Kottwitz group \cite{HainesRapoport2008Parahoric}. An irreducible constituent of
$\rho_x|_P$ is the inflation of $\bar\rho$.
Lemma~\ref{lem:clifford-Q} proves \eqref{eq:source-compact-Q}; the finite
connected induction has length at most two by the maximal-Levi assertion
and cuspidal Mackey theory.

On the target the compact stabilizers are connected parahorics by
Lemma~\ref{lem:fixer}. Passing to the finite quotient directly identifies
$I_{u,H}$ with the inflation of the finite induction in
\eqref{eq:target-compact-Q}. This also covers the case $L_\theta=D_{\theta,h}$.
\end{proof}

\begin{proposition}[Equality at every source wall]\label{prop:all-wall-Q}
For every $H\in\mathfrak H$,
\begin{equation}\label{eq:all-wall-Q}
 \boxed{Q(I_{\rho,H})=Q(I_{u,H}).}
\end{equation}
In particular, if $H\notin\mathfrak H_\theta$, then $Q(I_{\rho,H})=1$.
\end{proposition}
\begin{proof}
Combine \eqref{eq:source-compact-Q} with
Proposition~\ref{prop:finite-connected-Q} for $(D_h,L,\bar\rho)$.
Lemma~\ref{lem:wall-pairs-label} supplies the connected finite pair and
fixed target Levi label, so Lemma~\ref{lem:dual-Q} transports its ratio to
$Q(R_{L_\theta}^{D_{\theta,h}}\bar u_\theta)$.
Equation~\eqref{eq:target-compact-Q} completes the comparison.
If $H\notin\mathfrak H_\theta$, the target Levi is the entire
connected quotient at the wall. The target induction is therefore
irreducible and its ratio is $1$.
\end{proof}

\subsection{Relevance, reflections, and normalized parameters}
\label{subsec:relevance-parameters}
\begin{lemma}[The numerical relevance criterion]\label{lem:relevance-Q}
For an AFMO depth-zero datum over $\C$ and a relative hyperplane $H$,
\[
 H\text{ is relevant}\quad\Longleftrightarrow\quad Q(I_{\rho,H})>1.
\]
For a simple relevant reflection $s_H$, the normalized AFMO parameter is
$q_{s_H}=Q(I_{\rho,H})$.
\end{lemma}
\begin{proof}
If the local compact endomorphism algebra is one-dimensional, the product
of the two wall-crossing operators is scalar, so $H$ is not relevant.
Suppose it is two-dimensional. The support description gives a basis
$1,B_H$, with $B_H$ supported on the nonidentity intertwining double coset.
Its trace on $I_{\rho,H}$ is zero: in the coset model of induction, a Hecke
operator supported away from the identity double coset has zero diagonal
blocks. Write $I_{\rho,H}=V_1\oplus V_2$, with distinct irreducibles and
$d_1=\dim V_1\geq d_2=\dim V_2$. If $b_1,b_2$ are the scalars of $B_H$
on these constituents, then
\[
 d_1b_1+d_2b_2=0.
\]
Neither scalar is zero, since the algebra acts faithfully and $B_H\ne0$.
Rescale $B_H$ to make $b_1=-1$. Its other eigenvalue is $d_1/d_2=Q$, so
\begin{equation}\label{eq:trace-quadratic}
 B_H^2=(Q-1)B_H+Q\,1.
\end{equation}

The normalizer representative for this double coset acts as $s_H$. Choose
$x,y=s_Hx$ sufficiently close to a generic point of $H$. The composition
identities for the averaging and conjugation operators
\cite[Lemmas 3.5.19 and 3.6.2]{AFMO24a} give
\[
 B_H^2=c\,\Theta_{x\mid y}\Theta_{y\mid x},\qquad c\in\C^\times,
\]
after identifying the support line and extending the local compact operator
to the full induced representation. Since the representative acts
by the reflection $s_H$ with $s_H^2=1$, the identity holds before
we decide whether $H$ is relevant. The definition of relevance and
\eqref{eq:trace-quadratic} give the claimed equivalence.
The parameter assertion is the degree-ratio normalization of
\cite[Proposition 3.9.1 and Lemma 3.9.2]{AFMO24a}, also exhibited in
\eqref{eq:trace-quadratic}. Of the two reciprocal ratios we take the one greater than $1$.
\end{proof}

\begin{corollary}[Based affine Coxeter and parameter comparison]
\label{cor:affine-Coxeter-Q}
The source and target relevant hyperplanes coincide in $\mathcal A_M$.
Using the chamber containing $x_0$, there is an identification
\[
 f:(W(\rho_M)_{\aff},S_\rho)
       \xrightarrow{\sim}(W(u_{M,\theta})_{\aff},S_u),\qquad
 q_s=q_{\theta,f(s)}.
\]
\end{corollary}
\begin{proof}
For each target ambient wall, Proposition~\ref{prop:all-wall-Q} and
Lemma~\ref{lem:relevance-Q} equate the relevance conditions. A source wall
absent from the target has ratio $1$, hence is not relevant. This proves
equality of the full relevant arrangements, including absence of extra
source walls.

Use a common inner product obtained from a source Weyl- and Galois-invariant
inner product on the rational apartment. The normalized selected roots have
the same reflections as the corresponding source roots, so this metric is
also admissible on the target. Restrict it to $V_M$. Reflections in the
common relevant hyperplanes are then literally the same affine isometries.
AFMO identifies the affine factors with the groups generated by these
reflections \cite[Propositions 3.7.4 and 5.3.5]{AFMO24a}. Quotient both relative
spaces by the common constant directions. The common chamber containing
$x_0$ supplies the same simple reflections and braid relations. This defines
$f$. Finally the parameter formula in Lemma~\ref{lem:relevance-Q}, applied
on both sides of \eqref{eq:all-wall-Q}, proves parameter equality.
The empty-arrangement case gives the trivial affine Coxeter group on both
sides and is included.
\end{proof}

\subsection{The affine comparison theorem}
\label{sec:affine-theorem-setup}

\paragraph{Choice of the unipotent datum.}
Fix a source depth-zero datum
\[
 \Sigma=((G,M),(x_0,\iota),(K_M,\rho_M))
\]
under \eqref{eq:tameness}. The choices for its unipotent target are
collected in the following convention.
\begin{enumerate}[label=\textup{(\alph*)}]
\item \emph{Finite label.}
Choose a cuspidal constituent $\bar\rho$ of $\rho_M$ on the connected
finite Levi quotient, and a Deligne--Lusztig toral occurrence determining
its semisimple parameter $s$.
Choose a representative $v$ of the ordinary Jordan orbit
$\mathcal O_s(\bar\rho)$.

\item \emph{Unipotent realization.}
Lift the toral data and apply Proposition~\ref{prop:restricted-BT-realization}
to obtain $H_\theta$, its Levi $M_\theta$, and the point $y_0$ with its
generic embedding. Transport $v$ using the common root rays and unipotent
duality on dual factors, as in Subsection~\ref{sec:wall-label}. This gives
the cuspidal unipotent Levi datum $(K_{M,\theta},u_{M,\theta})$ and its
ambient type $(K_\theta,u_\theta)$.

\item \emph{Apartment convention.}
Retain the relative-apartment identification
\[
 y_0+X_*(A_{M_\theta})\otimes\mathbb R
       \simeq x_0+V_M
\]
supplied by the construction. Use the relevant chambers containing $y_0$
and $x_0$ to define the respective sets of simple reflections, and use
the parameter normalization $q_s>1$.
\end{enumerate}
We call the resulting target datum, together with this apartment
identification, a \emph{unipotent realization of $\Sigma$}.
Proposition~\ref{prop:restricted-BT-realization} ensures that such
realizations exist. All choices allowed by this convention are permitted
in the following theorem.

\begin{theorem}[Affine comparison with a unipotent type]
\label{thm:affine-actual-unipotent-type}
Let $(K_\theta,u_\theta)$ be the type of a unipotent realization of $\Sigma$.
The relative-apartment identification induces an isomorphism of based
affine Coxeter systems
\[
 f:(W(\rho_M)_{\aff},S_\rho)
       \xrightarrow{\sim}(W(u_{M,\theta})_{\aff},S_u),
 \qquad q_s=q_{\theta,f(s)}.
\]
Consequently, $T_s\mapsto T_{f(s)}$ extends uniquely to an algebra
isomorphism
\begin{equation}\label{eq:main-affine-isomorphism}
 \boxed{\Psi_f:\cH_\C(W(\rho_M)_{\aff},q)
   \xrightarrow{\sim}\cH_\C(W(u_{M,\theta})_{\aff},q_\theta).}
\end{equation}
It sends $T_w$ to $T_{f(w)}$ and preserves the standard anti-involutions
$T_w\mapsto T_{w^{-1}}$.
\end{theorem}
\begin{proof}
For every unipotent realization, Corollary~\ref{cor:affine-Coxeter-Q}
provides the based Coxeter identification and parameter equality.
The Iwahori--Matsumoto presentations therefore have identical braid and
quadratic relations under $f$, giving \eqref{eq:main-affine-isomorphism}.
Applying $f^{-1}$ gives its inverse, and the generators give uniqueness.
The formula on standard bases is $T_w\mapsto T_{f(w)}$, which also proves
the anti-involution assertion.
\end{proof}

\begin{corollary}[The source crossed-product presentation]
\label{cor:source-rewritten-affine-only}
Let $\alpha_\omega$ be the source action on its affine factor and put
$\alpha^{u,\mathrm{src}}_\omega=\Psi_f\alpha_\omega\Psi_f^{-1}$. Then
\[
 \cH_{\mathfrak s}(G)\simeq
 \C[\Omega(\rho_M),\mu_\rho]\rtimes_{\alpha^{u,\mathrm{src}}}
 \cH_\C(W(u_{M,\theta})_{\aff},q_\theta).
\]
Here $\Omega(\rho_M)$ and $\mu_\rho$ are the source length-zero group
and multiplier, and $\alpha^{u,\mathrm{src}}$ is its transported action.
\end{corollary}
\begin{proof}
Apply $\Psi_f$ to the affine factor in \eqref{eq:AFMO-depth0-structure} and
transport its action, leaving the twisted group-algebra basis unchanged.
\end{proof}

Section~\ref{sec:affine-canonicity} identifies these affine factors as
canonical subalgebras of the type Hecke algebras and constructs compatible
comparison maps as the unipotent realization varies.

\section{Canonicity of the affine comparison}
\label{sec:affine-canonicity}

Fix the source datum $\Sigma$ with the full compact Levi stabilizer
$K_M=M(F)_{x_0}$ as in \eqref{eq:full-source-convention}.
The target data satisfy the same convention by Lemma~\ref{lem:fixer}.
Put $K=K_{x_0}$ and $\rho=\rho_{x_0}$, and give each compact type subgroup
volume one. Use the positive-real normalization $q_s>1$ throughout.

To characterize the affine comparison inside the type Hecke
algebras, we first recover the support line of a simple reflection
from its wall. The quadratic relation then selects a unique
generator on that line. Indexing the walls of each unipotent
realization by the same source walls will allow us to compare any
two realizations.

\subsection{Intrinsic supports and normalized affine generators}

\begin{lemma}[Unique lifts of the relevant reflections]
\label{lem:faithful-support-canonicity}
Under \eqref{eq:full-source-convention}, the group
\[
 N_G(M)(F)_{[x_0]_M}/K_M
\]
acts faithfully on $\mathcal A_M$. In particular, each geometric relevant
reflection has a unique lift to the source intertwining normalizer quotient.
Its Hecke support line, and the affine subgroup generated by these lifts,
are intrinsic to the source datum. The same conclusions hold for every
target constructed above.
\end{lemma}
\begin{proof}
The full point stabilizer $K_M$ is normal in the displayed normalizer:
elements preserving $[x_0]_M$ move $x_0$ only in central directions, which
do not change its stabilizer in $M(F)$.
Suppose $n$ acts trivially on $\mathcal A_M$. Its linear action on
$X_*(A_M)\otimes\mathbb R$ is trivial, so it centralizes $A_M$. Hence
$n\in C_G(A_M)(F)=M(F)$. It also fixes $x_0$, so $n\in K_M$.
This proves faithfulness.

AFMO supplies a normalizer lift for every relevant reflection
\cite[Proposition 5.3.5]{AFMO24a}; faithfulness makes it unique.
The one-dimensional Hecke support spaces are indexed by the intertwining
normalizer quotient \cite[Proposition 3.4.18]{AFMO24a}. Thus the support
attached to a relevant reflection is independent of its representative.
The reflections themselves do not depend on the auxiliary invariant metric:
their normalizer actions are isometries for every such metric, and an affine
reflection fixing a specified hyperplane is the unique orthogonal reflection
in that hyperplane. The target assertion follows in the same way from
Lemma~\ref{lem:fixer}.
\end{proof}

Write $W_\rho=W(\rho_M)_{\aff}$ and let $S_\rho$ be its simple reflections
for the relevant chamber containing $x_0$. For $w\in W_\rho$, denote its
support line in $\cH(G(F),(K,\rho))$ by $\mathscr L_{\rho,w}$.
These are spaces of functions supported on the corresponding single
intertwining double coset. In particular,
$\mathscr L_{\rho,1}=\C\,1$.

\begin{lemma}[Rigid normalization of a relevant support line]
\label{lem:rigid-affine-normalization}
For every $s\in S_\rho$ there is a unique nonzero element
$\mathsf T_{\rho,s}\in\mathscr L_{\rho,s}$ satisfying
\begin{equation}\label{eq:intrinsic-quadratic}
 (\mathsf T_{\rho,s}+1)(\mathsf T_{\rho,s}-q_s)=0,
 \qquad q_s>1.
\end{equation}
The element and the number $q_s$ are independent of all initial choices of
normalizer representatives and nonzero intertwiners.
\end{lemma}
\begin{proof}
Existence with $q_s=Q(I_{\rho,H_s})>1$ follows from
Lemma~\ref{lem:relevance-Q} and
\cite[Propositions 3.8.21 and 3.9.1]{AFMO24a}.
For completeness, suppose $T$ satisfies \eqref{eq:intrinsic-quadratic} with
parameter $q>1$, and $cT$, with $c\ne0$, satisfies the same form of relation
with parameter $q'>1$. Comparing the independent coefficients of $T$ and $1$
gives
\[
 c(q-1)=q'-1,\qquad c^2q=q'.
\]
Consequently $(c-1)(qc+1)=0$. The possibility $c=-q^{-1}$ gives
$q'=q^{-1}<1$, so $c=1$ and $q'=q$.
Changing either a representative or an intertwiner leaves the support line
unchanged and therefore leaves this unique element unchanged.
\end{proof}

\begin{proposition}[A canonical affine subalgebra]
\label{prop:canonical-embedded-affine}
The elements $\mathsf T_{\rho,s}$ generate an intrinsic unital subalgebra
\[
 \cH^{\aff}_\rho\subseteq\cH(G(F),(K,\rho)).
\]
There is a canonical isomorphism
\begin{equation}\label{eq:canonical-affine-presentation}
 j_\rho:\cH_\C(W_\rho,q)\xrightarrow{\sim}\cH^{\aff}_\rho,
 \qquad T_s\longmapsto\mathsf T_{\rho,s}.
\end{equation}
For a reduced expression $w=s_1\cdots s_r$, the product
$\mathsf T_{\rho,w}=\mathsf T_{\rho,s_1}\cdots\mathsf T_{\rho,s_r}$
is independent of the expression and spans $\mathscr L_{\rho,w}$.
Every positive-parameter, support-preserving AFMO presentation restricts to
the inverse of \eqref{eq:canonical-affine-presentation} on this subalgebra.
\end{proposition}
\begin{proof}
Choose any AFMO presentation with $q_s>1$. Its simple affine generators lie
in the prescribed support lines and satisfy \eqref{eq:intrinsic-quadratic};
Lemma~\ref{lem:rigid-affine-normalization} identifies them with
$\mathsf T_{\rho,s}$. The braid relations, reduced-product assertion, and
injectivity now follow from that presentation
\cite[Corollary 3.10.2 and Theorem 3.10.10]{AFMO24a}.
Repeating the argument with a different presentation gives the same
generators, hence the same subalgebra and map.
This is also the affine part of
\cite[Remark 3.10.5 and Propositions 3.12.1--3.12.2]{AFMO24a}.
\end{proof}

The construction depends only on the isomorphism class of $\rho$ as a
representation of the fixed compact group. Indeed, an isomorphism between
two models induces conjugation on their endomorphism-valued Hecke functions;
Schur's lemma makes the induced map independent of the scalar ambiguity
in the representation isomorphism. The argument applies verbatim to each
target, producing an intrinsic subalgebra $\cH^{\aff}_c$ and basis
$\mathsf T_{c,w}$.

\subsection{Geometric independence of normalization and descent lifts}

\begin{lemma}[Normalization and the relative apartment marking]
\label{lem:normalization-marking-canonical}
For a fixed lifted toral pair $(T,\theta)$, the reduced normalization with
unit parallel-wall periods in Lemma~\ref{lem:normalized-lattice} and the
lattice prescription \eqref{eq:lattice} introduce no choice of special
origin or positive roots. Every realization $c$ constructed above has a
specified relative apartment identification
\begin{equation}\label{eq:canonical-relative-marking}
 \beta_c:\mathcal A_c\xrightarrow{\sim}\mathcal A_M,
 \qquad y_c+v\longmapsto x_0+v,
\end{equation}
where the vector $v$ on the left is interpreted through the rational
cocharacter identification in the construction. It is uniquely determined
by this derivative and by $\beta_c(y_c)=x_0$.
\end{lemma}
\begin{proof}
For each wall $H$ of the selected arrangement, take either of its adjacent
parallel walls $H'$. There is a unique affine functional vanishing on $H$
and equal to $1$ on $H'$. Taking all $H$ and both adjacent choices recovers
exactly the normalized affine roots; the parallel walls are equally spaced
in the reduced normalization of Lemma~\ref{lem:normalized-lattice}.
This description uses no origin or positive system.
The gradient coroot is determined by the associated source reflection and
the identity $s_\beta(v)=v-\beta(v)\beta^\vee$.
Thus the normalized coroot lattice and \eqref{eq:lattice} are determined
by the fixed toral data.
Equation~\eqref{eq:relative-space} gives \eqref{eq:canonical-relative-marking}.
The central isogeny in Lemma~\ref{lem:descent} has identity derivative
on the common rational cocharacter space, so both lattice models use
this same marking. Its value at the marked point also fixes the
translation in the central affine directions. An affine map is
determined by its derivative and its value at one point.
Different source tori all contain $A_M$, so the common space $V_M$ in this
formula is part of the original source datum.
\end{proof}

\begin{proposition}[Changing a normalizer cocycle lift]
\label{prop:descent-lift-independence}
Fix the normalized root datum and the based description
$\gamma=w_\gamma\delta_\gamma$ in Lemma~\ref{lem:descent}.
Two continuous adjoint-normalizer cocycle lifts of the same $w$ give
$F$-isomorphic realizations. An isomorphism can be chosen to induce the
identity on the identified apartment, and it carries the Levi, point,
parahoric, and unipotent label to their counterparts. All such isomorphisms
arising from the integral-torus comparison induce the same map on the
normalized affine Hecke subalgebras.
\end{proposition}
\begin{proof}
Write the two lifts as $n_\gamma$ and $n'_\gamma$, and put
$a_\gamma=n'_\gamma n_\gamma^{-1}\in T_{\ad}(F^{\unr})_0$.
For the action
$\gamma\star t=n_\gamma\delta_\gamma(t)n_\gamma^{-1}$, the cocycle
identities give
\[
 a_{\gamma\eta}=a_\gamma(\gamma\star a_\eta).
\]
The twisted action is the Galois action on the integral points of an
unramified torus $D$. A cocycle with these values descends to a torsor
under the smooth connected $\mathcal O_F$-model of $D$. Lang's theorem
gives a point on its special fibre, and smooth Hensel lifting gives an
$\mathcal O_F$-point. Thus
$H^1(\Gamma,D(F^{\unr})_0)=1$, the integral-torus vanishing used in
\cite[\S4.3]{ohara2025}. It gives
$t\in T_{\ad}(F^{\unr})_0$ such that
\[
 a_\gamma=t(\gamma\star t)^{-1},\qquad
 n'_\gamma=t n_\gamma\delta_\gamma(t)^{-1}.
\]
Conjugation by $t$ is an $F$-isomorphism between the two descended groups.
It acts trivially on their identified apartment, since $t$ is integral.
It consequently preserves the point and the Levi determined by the split
central directions, and identifies their parahoric group schemes.
On the reductive quotients this isomorphism respects the common torus and
root identifications used for unipotent transport, and therefore transports
the labels to one another. Two choices of $t$ differ, after this
identification, by a rational adjoint-torus inner automorphism. Its action
on unipotent characters is trivial by central-isogeny invariance
\cite[Proposition 2.3.15]{Book:GeckandMalle}.

The resulting isomorphism of type Hecke algebras carries every affine
support line to its counterpart. An isomorphism of the irreducible label
models is unique up to scalar, which cancels on the Hecke functions.
Lemma~\ref{lem:rigid-affine-normalization} then identifies the images of
every simple affine generator. They generate, so the induced affine map is
independent of the choice of $t$.
\end{proof}

We next compare the affine algebras for all unipotent realizations of the
fixed source datum, including different Deligne--Lusztig toral occurrences.

\subsection{Canonical comparisons between the realized affine algebras}

Let $c$ range over the unipotent realizations of the fixed source datum
defined in Subsection~\ref{sec:affine-theorem-setup}.
Use \eqref{eq:canonical-relative-marking} to label every target relevant
wall by the corresponding source wall. Proposition~\ref{prop:all-wall-Q}
identifies all these relevant arrangements with the one determined by the
full source compact label; it also identifies their parameters.
Write
\[
 f_c:W_\rho\xrightarrow{\sim}W_c,
 \qquad f_c(w)=\beta_c^{-1}w\beta_c.
\]
The relevant chambers containing $x_0$ and $y_c$ give the corresponding
simple reflections.

\begin{theorem}[Canonical affine comparison for a fixed source datum]
\label{thm:canonical-affine-comparison}
For every realization $c$ there is a unique unital algebra isomorphism
\begin{equation}\label{eq:canonical-actual-affine-map}
 \Psi_c:\cH^{\aff}_\rho\xrightarrow{\sim}\cH^{\aff}_c
\end{equation}
which carries each simple source support line
$\mathscr L_{\rho,s}$ to $\mathscr L_{c,f_c(s)}$.
It is characterized by
\[
 \Psi_c(\mathsf T_{\rho,w})=\mathsf T_{c,f_c(w)}
 \qquad(w\in W_\rho).
\]
For any two realizations $c,d$ there is a unique isomorphism
$\Theta_{d,c}:\cH^{\aff}_c\xrightarrow{\sim}\cH^{\aff}_d$ preserving
these source-indexed simple support lines. These maps satisfy
\begin{equation}\label{eq:canonical-transition-cocycle}
 \Theta_{c,c}=1,\qquad
 \Theta_{e,d}\Theta_{d,c}=\Theta_{e,c},\qquad
 \Theta_{d,c}\Psi_c=\Psi_d.
\end{equation}
The maps are independent of intertwiner normalizations and AFMO
presentations. They preserve the standard involutions and the normalized
trace $\tau(\mathsf T_w)=\delta_{w,1}$.
\end{theorem}
\begin{proof}
Apply Proposition~\ref{prop:canonical-embedded-affine} on both sides of
Theorem~\ref{thm:affine-actual-unipotent-type}. Its parameter-preserving
Coxeter identification gives the isomorphism in
\eqref{eq:canonical-actual-affine-map} with the displayed formula.
For uniqueness, an isomorphism preserving a simple support line must send
$\mathsf T_{\rho,s}$ to a nonzero multiple of
$\mathsf T_{c,f_c(s)}$. It preserves the unit and the quadratic relation,
so Lemma~\ref{lem:rigid-affine-normalization} forces that multiple to be
one. The simple generators generate the algebra.

The same argument defines the unique maps $\Theta_{d,c}$, explicitly by
\[
 \Theta_{d,c}(\mathsf T_{c,f_c(w)})=\mathsf T_{d,f_d(w)}.
\]
All identities in \eqref{eq:canonical-transition-cocycle} follow on these
generators. The canonical normalized generators show independence of presentations
and intertwiners.

The standard linear anti-involution takes $\mathsf T_w$ to
$\mathsf T_{w^{-1}}$, so it is preserved. The same holds for the
conjugate-linear star operation from unitary compact label models:
it fixes the normalized simple generators and conjugates scalars
\cite[Section 3.11]{AFMO24a}.
The normalized trace is the identity-support coefficient and is therefore
preserved by the displayed basis formula.
\end{proof}

The source walls give a common indexing of the simple generators
for all realizations. Changing the toral occurrence, its lift, the
representative of the Jordan orbit or the geometric realization
therefore gives the unique transition isomorphism preserving this
indexing. The composition law \eqref{eq:canonical-transition-cocycle}
makes the result independent of intermediate realizations.

\begin{corollary}[Compatibility with pinned Jordan labels]
\label{cor:pinning-affine-canonicity}
Assume $p\geq5$ and fix the connected cuspidal normalization
$\mathcal D$ of \cite[Corollary~9.2]{AM26}. Each constituent of
$J(\bar\rho)$ on the rational points of the identity component of
the dual centralizer gives the canonical affine comparison of
Theorem~\ref{thm:canonical-affine-comparison}. Changing the
constituent, or changing the pinning within the same ordinary
Jordan orbit, gives the transition maps
\eqref{eq:canonical-transition-cocycle}. These maps carry each
normalized generator to the generator with the same source wall.
\end{corollary}
\begin{proof}
The ordinary-orbit condition puts each construction in the range of
Theorem~\ref{thm:canonical-affine-comparison}. That theorem compares them
using the same source walls and the same source degree ratios, which do
not depend on a pinning. The conclusion follows from its uniqueness and
composition assertions.
\end{proof}

\begin{remark}[Indexed supports and normalization]
Preserving the indexed supports matters for uniqueness. For example, the
abstract affine Hecke algebra of type $\widetilde A_1$ with equal parameters
admits the automorphism interchanging its two simple generators. The source
wall indexing rules out this permutation. Also, if a support generator had
parameter $1$, its quadratic relation would allow a sign change. The AFMO
affine factor uses only relevant walls, whose parameters exceed one.

\end{remark}

\subsection{The source length-zero intertwining lines}
\label{subsec:source-length-zero-lines}
The comparison $\Psi_c$ determines the affine factor in
\eqref{eq:AFMO-depth0-structure}. To describe the multiplier on
the length-zero group we return to the source Levi representation
$\rho_M$. Choose normalizer representatives
$\omega\mapsto\dot\omega$ for $\Omega(\rho_M)$ and put
\[
 \mathcal L_\rho(\omega)
 =\Hom_{K_M}({}^{\dot\omega}\rho_M,\rho_M).
\]
These are one-dimensional spaces. The AFMO product gives maps
\[
 m^\rho_{\omega,\eta}:\mathcal L_\rho(\omega)\otimes
 \mathcal L_\rho(\eta)\longrightarrow\mathcal L_\rho(\omega\eta).
\]
Writing
\[
 \dot\omega\dot\eta=d_\rho(\omega,\eta)\dot{\omega\eta},
 \qquad d_\rho(\omega,\eta)\in K_M,
\]
this product is composition of intertwiners followed by the inner-conjugacy
identification determined by $d_\rho(\omega,\eta)$.
For nonzero bases $b_\omega$ the multiplier is defined by
\[
 m^\rho_{\omega,\eta}(b_\omega,b_\eta)
 =\mu_\rho(\omega,\eta)b_{\omega\eta}.
\]

\begin{lemma}[Reduction of the source intertwining lines]
\label{lem:source-length-zero-reduction}
Let $\overline\rho_M$ be the representation of
$\overline K_M=K_M/K_M^+$ whose inflation is $\rho_M$.
The automorphism $\bar\omega$ induced by $\dot\omega$ gives a canonical
identification
\[
 \mathcal L_\rho(\omega)\cong
 \Hom_{\overline K_M}({}^{\bar\omega}\overline\rho_M,
 \overline\rho_M).
\]
These identifications preserve the multiplication maps when the products
on the right use the reduced defects
$\bar d_\rho(\omega,\eta)\in\overline K_M$, with the lines still indexed
by $\Omega(\rho_M)$.
\end{lemma}
\begin{proof}
The normalizer representatives preserve $K_M^+$, so both representations
in each intertwining space are inflated from $\overline K_M$.
Inflation identifies their intertwining spaces. It also identifies the
action of $\bar d_\rho(\omega,\eta)$ with that of
$d_\rho(\omega,\eta)$. Consequently it respects the inner-conjugacy
correction in the product, proving compatibility.
\end{proof}

Rescaling $b_\omega$ by a cochain changes $\mu_\rho$ by its coboundary.
In a fixed support-preserving AFMO presentation the remaining scalar
automorphisms have the form
\[
 b_\omega T_w\longmapsto\chi(\omega)b_\omega T_w,
 \qquad\chi\in\Hom(\Omega(\rho_M),\C^\times);
\]
see \cite[Propositions 3.12.1--3.12.2]{AFMO24a}.
They restrict to the identity on the canonical affine subalgebra.

\appendix
\section{Finite-group extension and descent arguments}\label{app:finite-background}
The first two subsections describe the same extension in two
ways, using self-twists on the source and the stabilizer of a
unipotent character on the target. We then study how intertwiners
behave under restriction, permutation of simple factors and
descent through central coverings. The final two subsections treat
transport between opposite parabolics and rescaling of Hecke
operators.

\subsection{The group of self-twists and component automorphisms}

Let $N\lhd Y$ be finite with abelian quotient, and let $B_0$ act
on this inclusion by $\sigma$. Put $D=\Irr(Y/N)$, with the action
$ {}^b\eta=\eta\circ\sigma_b^{-1}$, and fix $\Pi\in\Irr(Y)$
with multiplicity-free restriction to $N$. Define
\begin{equation}\label{eq:patch-twist-inertia}
 E_\Pi=\{(\eta,b)\in D\rtimes B_0:
       \Pi\circ\sigma_b^{-1}\simeq\Pi\otimes\eta\},
 \qquad A=E_\Pi\cap D .
\end{equation}
We restrict $B_0$ to the image of $E_\Pi$ under the second
projection, so that $E_\Pi/A\simeq B_0$.

\begin{lemma}[Simultaneous normalization by one constituent]
\label{lem:patch-uniform-twist-anchor}
Suppose $Q\lhd Y$, $Q\leq N$, is $B_0$-stable, and $\Pi|_Q$
contains a $B_0$-fixed irreducible $\theta$ with multiplicity one
which extends to $Q\rtimes B_0$. There are operators $S_e$,
$e=(\eta,b)\in E_\Pi$, satisfying
\begin{align}
 S_e\Pi(y)S_e^{-1}&=\eta(\sigma_b(y))\Pi(\sigma_b(y)),
       \label{eq:patch-twist-covariance}\\
 S_eS_f&=S_{ef}. \label{eq:patch-twist-ordinary}
\end{align}
Put $T_a=S_{(a,1)}$. Their eigenspaces $W_\chi$,
$\chi\in\Irr(A)$, are exactly the irreducible $N$-constituents,
with characters $\rho_\chi$. Their component action is the
ordinary action on $\Irr(A)$. On the full inertia
$B=(B_0)_\chi$, choose a section $e_b$ and write
$d(b,c)=e_be_ce_{bc}^{-1}\in A$. Then
\begin{equation}\label{eq:patch-uniform-source-transgression}
 \kappa_{\rho_\chi}(b,c)=\chi(d(b,c)).
\end{equation}
\end{lemma}
\begin{proof}
On the unique $\theta$-isotypic space $W_\theta$, an extension
of $\theta$ gives operators $R_b$ with $R_bR_c=R_{bc}$.
An intertwiner in \eqref{eq:patch-twist-covariance} preserves
$W_\theta$ because $\eta|_Q=1$ and $\theta$ is fixed.
Normalize its restriction to equal $R_b$. The operators
$S_eS_f$ and $S_{ef}$ satisfy the same covariance, using
$(\eta,b)(\nu,c)=(\eta\,{}^b\nu,bc)$.
Their ratio is scalar by Schur's lemma and is one on
$W_\theta$, proving the group law.

The $T_a$ are linearly independent: conjugation by $\Pi(Y)$
has distinct eigencharacters $a^{-1}$ on them.
Frobenius reciprocity gives
\[
 \dim\End_N(\Pi)=
 \sum_{\eta\in D}\dim\Hom_Y(\Pi,\Pi\otimes\eta)=|A|.
\]
Thus $\C[A]\to\End_N(\Pi)$, $a\mapsto T_a$, is an algebra
isomorphism. Multiplicity-freeness gives the asserted
eigenspaces. Conjugation by $S_e$ sends $T_a$ to $T_{{}^ba}$,
so the full inertia is as stated.
Finally $S_{e_b}S_{e_c}=T_{d(b,c)}S_{e_{bc}}$ proves the formula.
\end{proof}

The same proof works with a one-dimensional Whittaker isotypic
space preserved by $B_0$: normalize every $S_e$ to act as one.
In this variant normality of the unipotent subgroup is unnecessary;
its preservation and the triviality of all twists on it suffice.

\begin{lemma}[Projective normalization at a fixed source origin]
\label{lem:patch-projective-origin-anchor}
In the finite-group setup of \eqref{eq:patch-twist-inertia}, assume only
that $\Pi|_N$ is multiplicity-free and contains a $B_0$-fixed
constituent $\rho_*$. Choose normalized intertwiners $R_b$ on its
space with multiplier $\kappa_*(b,c)$. There are unique operators
$S_e$ satisfying \eqref{eq:patch-twist-covariance} and restricting
to $R_b$ on that constituent, for $e=(\eta,b)$. They satisfy
\begin{equation}\label{eq:patch-projective-twist-law}
 S_eS_f=\kappa_*(b,c)S_{ef}.
\end{equation}
The operators $T_a=S_{(a,1)}$ form an ordinary representation of $A$,
their eigenspaces are the irreducible $N$-constituents, and the
origin has eigenspace coordinate $1$. On $B=(B_0)_\chi$,
\begin{equation}\label{eq:patch-projective-source-variation}
 \kappa_{\rho_\chi}(b,c)=\kappa_*(b,c)\chi(d(b,c)).
\end{equation}
In particular, the same formula applies when the obstruction
class $[\kappa_*]$ is nontrivial.
\end{lemma}
\begin{proof}
Every covariance operator preserves the unique $\rho_*$-isotypic
space: the twists are trivial on $N$ and $\rho_*$ is $B_0$-fixed.
Its restriction is a nonzero intertwiner, so a unique scalar makes
that restriction $R_b$. Comparing products on this space and then
using Schur's lemma on $\Pi$ proves
\eqref{eq:patch-projective-twist-law}.
Since $\kappa_*(1,b)=\kappa_*(b,1)=1$, this gives
$T_aT_{a'}=T_{aa'}$ and $S_eT_a=T_{{}^ba}S_e$.
The independence and dimension argument of
Lemma~\ref{lem:patch-uniform-twist-anchor} identifies
$\C[A]$ with $\End_N(\Pi)$. All $T_a$ restrict to the identity
on the origin space, proving its coordinate and the ordinary
component action on the other coordinates. Finally
\[
 S_{e_b}S_{e_c}=\kappa_*(b,c)T_{d(b,c)}S_{e_{bc}}
\]
gives \eqref{eq:patch-projective-source-variation}.
In the forward-pairing convention of Section~\ref{s:issues}, the common internal label is $\xi=\chi^{-1}$.
\end{proof}

\begin{proposition}[Arbitrary connected sources]
\label{prop:patch-uniform-twist-source}
Choose an equivariant regular embedding
$\mathbf N\hookrightarrow\widetilde{\mathbf N}$ with connected
centre, and put $Y=\widetilde{\mathbf N}^F$.
Assume that the rational simply connected factors admit
extendible transversals as in \cite[Theorem~A]{spath}, equivariant
for the given graph, field and factor-permutation actions.
For every $\Pi\in\Irr(Y)$ there is a $B_0$-fixed constituent of
$\Pi|_N$ to which Lemma~\ref{lem:patch-projective-origin-anchor}
applies. More precisely, one can normalize the operators for the
full group $E_\Pi$ by Lemma~\ref{lem:patch-uniform-twist-anchor}.
\end{proposition}
\begin{proof}
For completeness, choose an $F$-rational $B_0$-torus $\mathbf S$
containing $Z(\mathbf N)$: on character modules take a surjection
from a permutation lattice, using finite orbits of generators.
Then
\[
 \widetilde{\mathbf N}
  =(\mathbf N\times\mathbf S)/
      \{(z,z^{-1}):z\in Z(\mathbf N)\}
\]
is an equivariant regular embedding with connected centre.
The construction uses group schemes and also permits a nonsmooth centre.
Put $Q=\operatorname{im}(\mathbf N_{\mathrm{sc}}^F\to N)$.
Restriction to $Q$ is multiplicity-free by
Proposition~\ref{prop:patch-isotypy-multiplicity}.
Connectedness of $Z(\widetilde{\mathbf N})$ gives a surjection
$Y\to\mathbf N_{\mathrm{ad}}^F$, hence full independent
diagonal actions on the rational simply connected factors.
The constituents of the pullback of $\Pi$ form a full product
of diagonal orbits. This set is $B_0$-stable, since twisting
by $D$ is trivial on $Q$.

Choose an extendible transversal member on one factor in each
$B_0$-orbit and transport it to the other factors. Tensoring the
extensions and permuting the tensor factors gives a $B_0$-fixed
constituent extending to $\mathbf N_{\mathrm{sc}}^F\rtimes B_0$. Its kernel contains
the kernel of the map to $Q$, because it occurs in the
pullback of $\Pi$; its extension descends to $Q\rtimes B_0$.
Thus the constituent on $Q$ satisfies the hypotheses of
Lemma~\ref{lem:patch-uniform-twist-anchor}. The resulting $A$-action on $V_\Pi$ has a
$B_0$-stable trivial eigenspace, which is an irreducible $N$-module.
The normalization depends on the chosen transversal and extensions.
\end{proof}

\subsection{The stabilizer extension on the dual side}

Let $\pi:\widetilde{\mathbf M}\to\mathbf M$ be dual to the regular
embedding and let $\mathbf T=\ker\pi$, a connected central torus.
The derived group of $\widetilde{\mathbf M}$ is simply connected.
Since $\mathbf T$ is connected, Lang's theorem gives a rational
lift $\widetilde s$ of $s$ along $\pi$. Connectedness of the kernel
is essential to this argument. A central isogeny with finite kernel
can have proper image on rational points.
Write $\tau$ for the dual action, with the convention that
$\Pi\circ\sigma_b^{-1}$ has parameter $\tau_b(\widetilde s)$.
Finite-torus duality identifies $\mathbf T^\Phi$ with $D$;
write $\eta_z$ for the corresponding character.
For $h=(g,b)\in H$ choose a rational lift $\widetilde g$ and set
\begin{equation}\label{eq:patch-regular-central-defect}
 z_s(h)=\widetilde g\,\tau_b(\widetilde s)\,
       \widetilde g^{-1}\widetilde s^{-1}\in\mathbf T^\Phi .
\end{equation}

\begin{lemma}[Identification of the stabilizer with the self-twist extension]
\label{lem:patch-actual-twist-identification}
Let $v\in\Uch(K)$ and let $\Pi$ correspond under connected-centre
JD to its pullback to
$C_{\widetilde{\mathbf M}}(\widetilde s)^\Phi$.
Set $J=I_H(v)$ and $I=I_{H_0}(v)$. Under the connected
automorphism and central-twist equivariance in \textup{(C)},
\[
 J/K\xrightarrow{\sim}E_\Pi,\quad
 hK\longmapsto(\eta_{z_s(h)},b),\qquad I/K\xrightarrow{\sim}A .
\]
These isomorphisms identify the extension laws.
\end{lemma}
\begin{proof}
The central kernel makes $z_s$ independent of the lift, and
$z_s(hh')=z_s(h)\tau_b(z_s(h'))$.
The kernel with $b=1$ is $K$: the connected centralizer of
$\widetilde s$ maps onto $C_{\mathbf M}(s)^\circ$, with
connected kernel $\mathbf T$. Lang's theorem gives the same
assertion on rational points. For $b=1$ this is the standard
regular-embedding commutator map; see \cite[\S8.A]{Bon05}.
If $(\eta_z,b)$ stabilizes $\Pi$, its parameters show that
$\tau_b(\widetilde s)$ and $z\widetilde s$ are rationally
conjugate. A rational conjugator $\widetilde g$ supplies
$h=(g,b)\in H$ with $z_s(h)=z$.
Connected-centre JD equivariance says exactly that $h$ fixes
$v$. Conversely such an $h$ gives equality of those
parameters. This proves the assertion.
\end{proof}

Choose an ordinary extension $V$ of $v$ to $J$, using
\cite[Theorem~3.3]{spath}, and set
\[
 \lambda_0=V|_I,\qquad
 u_\eta=\Ind_I^{H_0}(\lambda_0\otimes\eta),\quad\eta\in\Irr(A).
\]
This is an auxiliary origin, not necessarily the prescribed
$\lambda_1$. On $B=(B_0)_\eta$, the actual section defect $d$ gives
\begin{equation}\label{eq:patch-uniform-target-transgression}
 [c_{u_\eta}^{H_B}]=[\eta\circ d]^{-1}.
\end{equation}

\subsection{Elementary extension tools}
\begin{lemma}[Multiplicity and the obstruction]
\label{lem:patch-equivariant-multiplicity}
Let a finite group $B$ act on a finite group $Q$, and let
$\theta\in\Irr(Q)$ be $B$-stable, with intertwiner class $[\kappa_\theta]$.
If an honest $Q\rtimes B$-module contains $\theta$ with multiplicity $m$,
then $[\kappa_\theta]^m=1$. The same assertion holds for the signed
multiplicity in a virtual $Q\rtimes B$-module.
Consequently a multiplicity prime to $|B|$ forces $[\kappa_\theta]=1$.
For multiplicity one in an honest module, its $\theta$-isotypic subspace
itself is an extension of $\theta$.
\end{lemma}
\begin{proof}
On that isotypic subspace write the action of $b$ as $T_b\otimes S_b$,
where $T_b$ intertwines $\theta$ and
$T_bT_c=\kappa_\theta(b,c)T_{bc}$.
The genuine group law gives
$S_bS_c=\kappa_\theta(b,c)^{-1}S_{bc}$.
Taking determinants on the $m$-dimensional multiplicity space proves
$[\kappa_\theta]^m=1$. Apply this separately to the positive and negative
parts of a virtual module and divide. Positive-degree cohomology of a
finite group with trivial coefficients is annihilated by $|B|$;
Bezout's identity proves the coprime assertion. When $m=1$, the isotypic
subspace restricts irreducibly to $Q$, proving the last assertion.
\end{proof}

For a projective ambient module of class $[h]$, the same proof gives $([\kappa_\theta][h]^{-1})^m=1$.
In particular, when $m=1$ the obstruction class of $\theta$ is
the ambient class $[h]$, which can be nontrivial.

\begin{lemma}[Whittaker normalization and the semisimple companion]
\label{lem:patch-whittaker}
Suppose $B$ preserves a pair $(U,\psi)$ in $N$ and
$\dim\Hom_U(\rho,\psi)=1$, with $\rho$ $B$-stable.
There are unique intertwiners $T_b$ satisfying
$\ell T_b=\ell$ for a nonzero $\ell\in\Hom_U(\rho,\psi)$, and
$T_bT_c=T_{bc}$. This normalization is independent of the scaling of $\ell$.
If $B$ preserves the rational pinning, the semisimple Alvis--Curtis
companion of a $B$-stable generic irreducible also has trivial
pinned-action class.
\end{lemma}
\begin{proof}
The line $\Hom_U(\rho,\psi)$ is preserved by composition with every
intertwiner. Its eigenvalue is nonzero, so the normalization exists and
is unique. The product $T_bT_c$ has the same normalization as $T_{bc}$.
Schur's lemma gives equality.

For the last assertion, Alvis--Curtis duality lifts to virtual modules
for $N\rtimes B$. Explicitly, for each $B$-orbit of rational standard
parabolic types choose $I$, let $B_I$ be its stabilizer and
$P_I=L_IU_I$. If $V$ is the extension just constructed, the term
\[
 \Ind_{P_I\rtimes B_I}^{N\rtimes B} V^{U_I}
\]
is an honest module, with $V^{U_I}$ viewed as an $L_I\rtimes B_I$-module
and inflated to $P_I\rtimes B_I$. Its restriction is the sum of the
Harish--Chandra terms over that orbit. The usual signs, constant on
these orbits, therefore give a virtual lift of the Alvis--Curtis dual.
Its restriction is the signed irreducible companion. Apply
Lemma~\ref{lem:patch-equivariant-multiplicity} with signed multiplicity
$1$ or $-1$.
\end{proof}

\begin{lemma}[Inflation from the actual automorphism image]
\label{lem:patch-source-effective-image}
Let $B$ act on a finite group $X$, let $C$ be its image in
$\Aut(X)$, and let $\theta\in\Irr(X)$ be $B$-stable. Then
$[\kappa_\theta]_B$ is the inflation of $[\kappa_\theta]_C$.
In particular it vanishes if $C$ is cyclic. More generally, for
abelian $C$ it suffices to verify extension on its noncyclic Sylow
subgroups.
\end{lemma}
\begin{proof}
Choose intertwiners indexed by $C$ and pull them back along $B\to C$.
Their products give exactly the inflated cocycle. For a cyclic image
$C=\langle c\rangle$ of order $d$, choose an intertwiner $T$ for $c$.
Schur's lemma gives $T^d=a\,\id$; replacing $T$ by $a^{-1/d}T$
gives an extension. Restriction to a Sylow $\ell$-subgroup is injective on the
$\ell$-primary part of scalar $H^2$: restriction followed by
corestriction multiplies by its prime-to-$\ell$ index.
\end{proof}

Cyclicity in this argument concerns the image in
$\operatorname{Aut}(X)$. If only the image in $\operatorname{Out}(X)$
is cyclic, the intertwiners implementing inner automorphisms can
contribute central scalars. The choice of a $d$-th root of $a$
accounts for the ambiguity in the extension in the cyclic case.

\begin{lemma}[Tensor permutation and finite quotients]
\label{lem:patch-source-tensor}
Let $Q=\prod_{t\in T}Q_t$ be a product of finite groups, with a finite
group $B$ permuting the factors by isomorphisms. Let
$\theta=\boxtimes_t\theta_t$ be $B$-stable. If, for each $B$-orbit,
$\theta_{t_0}$ extends to $Q_{t_0}\rtimes B_{t_0}$ for its actual
factor-stabilizer action, then $\theta$ extends to $Q\rtimes B$.
If $D\lhd Q$ is $B$-stable and is killed by $\theta$, this same
extension descends to $(Q/D)\rtimes B$.
\end{lemma}
\begin{proof}
Choose $b_t\in B$ carrying $t_0$ to $t$, with $b_{t_0}=1$, and use
them to identify the representation spaces with the $t_0$-space.
Put $c_{b,t}=b_{bt}^{-1}bb_t\in B_{t_0}$. On the tensor product, the
operator for $b$ carries the $t$-space to the $bt$-space by the chosen
extension operator for $c_{b,t}$. Since
\[
 c_{bc,t}=c_{b,ct}c_{c,t},
\]
these operators multiply exactly and implement the given action on $Q$.
Tensor over the orbits. Each $d\in D$ acts as the identity on the
underlying space, so the extension factors through the asserted
quotient. Centrality of $D$ is not needed for this finite-group assertion.
\end{proof}

A stable linear character of an abelian factor extends with trivial
complement action. For rational reductive covering groups, use their
actual factors indexed by Frobenius orbits and their full stabilizers.
For a central covering of algebraic groups this lemma gives
descent to the image on rational points.
Proposition~\ref{prop:patch-zero-coset-descent} explains how to
identify the distinguished constituent when that image is proper.

\subsection{The fixed-character calculation in split type $E_6$}

\begin{lemma}[An orbit-size bound on the obstruction]
\label{lem:patch-orbit-torsion-bound}
Let $X\lhd Y$ be finite with $Y/X$ abelian, and let a finite group
$C$ act on this inclusion. Let $\Pi\in\Irr(Y)$ restrict
multiplicity-freely to a $C$-stable orbit $O\subset\Irr(X)$ of size
$m$. Suppose $O$ contains a $C$-fixed member $\theta_0$ extending
to $X\rtimes C$. For every $C$-fixed $\theta\in O$, its
split-action Clifford class satisfies
\[
 [\kappa_\theta]^m=1.
\]
In particular it vanishes if $\gcd(m,|C|)=1$.
\end{lemma}
\begin{proof}
The self-twist extension $E_\Pi\to C$ is onto: two irreducible
$Y$-characters lying over the same $X$-orbit differ by a character
of $Y/X$. One can see the latter assertion by Frobenius reciprocity:
their restrictions have nonzero inner product, and
$\Ind_X^Y\operatorname{Res}_X^Y\Pi
=\sum_{\eta\in\Irr(Y/X)}\Pi\eta$.
Apply Lemma~\ref{lem:patch-uniform-twist-anchor} with $Q=X$ and
anchor $\theta_0$. Its self-twist group $A$ has order $m$, and
on the fixed member $\theta$ the class is $[\chi d]$ for
$\chi\in\Irr(A)$. Since $\chi^m=1$, the asserted power is one.
Positive-degree cohomology of the finite group $C$ with trivial
$\C^\times$ coefficients is killed by $|C|$, by restriction and
corestriction. The coprime assertion follows.
\end{proof}

\begin{proposition}[Every fixed split $E_6$ character extends]
\label{prop:patch-E6-fixed-extension}
Let $X=E_{6,\mathrm{sc}}(q)$, with $q=p^f$ and $p>3$, and let
$C$ be a subgroup of its standard graph--field automorphism group
$\langle\gamma\rangle\times\langle F_p\rangle\simeq C_2\times C_f$.
Every $C$-fixed $\theta\in\Irr(X)$ extends to $X\rtimes C$.
The assertion also holds for an action that factors through
this subgroup.
\end{proposition}
\begin{proof}
Every odd Sylow subgroup of $C$ is cyclic, so the obstruction
restricts trivially there. Let $P$ be a Sylow $2$-subgroup.
The full rational diagonal orbit $O$ of $\theta$ has size $m$
dividing $\gcd(3,q-1)$, hence $m$ is odd. It is $P$-stable.
Theorem~A of \cite{spath}, applied to this standard simply connected
group and its standard regular embedding, supplies an
$E(X)$-stable diagonal transversal with extendible members.
Its unique member $\theta_0$ in $O$ is $P$-fixed and extends to
$X\rtimes P$. The finite rational regular embedding has
multiplicity-free restriction with orbit $O$, so
Lemma~\ref{lem:patch-orbit-torsion-bound} gives
$[\kappa_\theta|_P]^m=1$. Its order is also a power of two,
and therefore this restriction is trivial. Sylow detection proves
$[\kappa_\theta]=1$ on $C$.

The hypothesis $p>3$ puts $E_{6,\mathrm{sc}}(q)$ in the
universal-cover case of \cite[Theorem~A]{spath}. The odd orbit
size is what transfers extendibility from $\theta_0$ to the given
$\theta$. Pullback along the homomorphism to $C$ gives the final
assertion.
\end{proof}

\subsection{Rational covering images and descent}
\begin{lemma}[Restriction detects the same source obstruction]
\label{lem:patch-restriction-one}
Let $Q\le N$ be $B$-stable, and let $\rho\in\Irr(N)$ be $B$-stable.
If $\theta\in\Irr(Q)$ is $B$-stable and occurs in $\rho|_Q$ with
multiplicity one, then
\[
 [\kappa_\rho]=[\kappa_\theta]\quad\hbox{in }H^2(B,\C^\times).
\]
In particular, an extension of $\theta$ to $Q\rtimes B$ implies an
extension of $\rho$ to $N\rtimes B$.
\end{lemma}
\begin{proof}
Intertwiners for $\rho$ preserve the $\theta$-isotypic subspace.
Multiplicity one makes their restrictions intertwiners on an
irreducible $Q$-space. Their products have exactly the original scalar
$\kappa_\rho(b,c)$, proving equality of the classes.
If operators for an extension of $\theta$ are prescribed, each
restricted intertwiner can be uniquely rescaled to equal the prescribed
one; the same rescaling makes the operators on $\rho$ multiplicative.
\end{proof}

\begin{proposition}[Multiplicity one for every rational isotypy image]
\label{prop:patch-isotypy-multiplicity}
Let $f:(\widehat{\mathbf N},\widehat F)\to(\mathbf N,F)$ be an
isotypy of connected reductive groups and put
$Q=f(\widehat{\mathbf N}^{\widehat F})$. For every
$\rho\in\Irr(N)$, both $\rho\circ f$ and $\rho|_Q$ are
multiplicity-free. In particular this holds for every central
covering isogeny, even when $Q<N$.
\end{proposition}
\begin{proof}
Apply \cite[Theorem~4.12]{Klu21} over $\C$ to the isotypy $f$.
The pullback is the inflation of $\rho|_Q$ along the surjective
finite-group map $\widehat{\mathbf N}^{\widehat F}\to Q$.
Inflation preserves constituent multiplicities, proving the assertion
on $Q$ as well.
\end{proof}

\begin{proposition}[Descent of an extendible distinguished origin]
\label{prop:patch-zero-coset-descent}
Let $\mathbf L$ be connected reductive with simply connected
derived group $\mathbf D$, and put $L=\mathbf L^F$, $D=\mathbf D^F$.
Let a finite group $B$ act by rational pinned automorphisms.
For a $B$-stable cuspidal $\rho_1\in\Irr(L)$ let $O_D$ be the
diagonal orbit containing the constituents of $\rho_1|_D$.
Write
\[
 \mathcal A_D=\mathbf L_{\mathrm{ad}}^F/\operatorname{ad}(D),
 \quad H_D=\operatorname{ad}(L)/\operatorname{ad}(D),
 \quad A_0=\operatorname{Stab}_{\mathcal A_D}(\theta_0),
\]
where $\theta_0$ is the chosen pinned origin in $O_D$.
Assume that the source coordinate is obtained by the quotient formula
in the proof of \cite[Proposition~7.1]{AM26},
\begin{equation}
\label{eq:patch-zero-coset-coordinate}
 c_L(\rho)=c_D(\theta)\pmod{H_DA_0}
 \quad (\theta\in\Irr(D\mid\rho)),
 \qquad c_L(\rho_1)=H_DA_0.
\end{equation}
Then $\theta_0$ occurs in $\rho_1|_D$ with multiplicity one.
If the factorwise origins are covariant for the pinned $B$-action,
$\theta_0$ is $B$-fixed. If each such origin extends to its full
factor stabilizer, then
\begin{equation}
\label{eq:patch-zero-coset-extension}
 \rho_1\text{ extends to }L\rtimes B.
\end{equation}
Here the orbit of constituents of $\rho_1|_D$ may be a proper
subset of $O_D$.
\end{proposition}
\begin{proof}
Clifford theory identifies $\Irr(D\mid\rho_1)$ with one
$H_D$-orbit in $O_D$. The displayed zero-coordinate condition says
that the coordinate of any member lies in $H_DA_0/A_0$.
This coset describes the $H_D$-orbit of the origin, so
$\theta_0$ occurs in $\rho_1|_D$. Restriction along the inclusion
$\mathbf D\hookrightarrow\mathbf L$ is multiplicity-free by
Proposition~\ref{prop:patch-isotypy-multiplicity}.
The group $B$ preserves $O_D$, and covariance of the factorwise
origins makes their tensor product $\theta_0$ fixed. Full
factor-stabilizer extensions and ordinary tensor permutation give
an extension of $\theta_0$ to $D\rtimes B$ by
Lemma~\ref{lem:patch-source-tensor}. Now apply
Lemma~\ref{lem:patch-restriction-one}.
\end{proof}

\begin{lemma}[An equivariant $z$-extension and independence of descent]
\label{lem:patch-equivariant-z-extension}
Let $B$ act on $\mathbf N$ by a finite group of $F$-rational pinned
algebraic automorphisms. A $B$-equivariant $z$-extension
\[
 1\longrightarrow\mathbf Z\longrightarrow\mathbf L
 \xrightarrow{f}\mathbf N\longrightarrow1
\]
exists, with $\mathbf Z$ a connected torus and $\mathbf L_{\mathrm{der}}$
simply connected. On rational points $f:L\twoheadrightarrow N$
is surjective. If $\rho_1$ is defined by the quotient coordinate
\eqref{eq:patch-zero-coset-coordinate} after inflation to such a
$z$-extension, and the factor origins satisfy the preceding
proposition, then $\rho_1$ extends to $N\rtimes B$.

The quotient coordinate is independent of the $z$-extension,
provided the factor origins are natural under pinned isomorphisms
and the descended coordinate is a torsor coordinate as in
\cite[Proposition~7.1]{AM26}. This includes the distinguished
characters of the spin factors.
\end{lemma}
\begin{proof}
Start with any $F$-defined $z$-extension
$f_0:\mathbf L_0\to\mathbf N$. An explicit equivariant refinement is
\[
 \mathbf L=\{(n,(l_b)_{b\in B}):
               f_0(l_b)=\sigma_b(n)\text{ for every }b\in B\}.
\]
Its kernel over $\mathbf N$ is the product of the connected
central tori $\ker(f_0)$, so $\mathbf L$ is connected reductive.
The action of $c\in B$ is
\[
 (n,(l_b)_b)\longmapsto(\sigma_c(n),(l_{bc})_b).
\]
It is a genuine action commuting with Frobenius. Projection to
the identity coordinate is a central surjection onto $\mathbf L_0$
with connected torus kernel. Its derived-group map is a central
isogeny onto the simply connected group $(\mathbf L_0)_{\mathrm{der}}$,
and hence an isomorphism. Thus $\mathbf L_{\mathrm{der}}$ is
simply connected. Lift the pinning of $\mathbf N$; the displayed
action preserves it. Lang's theorem gives the asserted rational
surjection.

Inflate $\rho_1$ to $L$. The preceding proposition gives an
extension to $L\rtimes B$. Its representation kills
$\mathbf Z^F$, already in the kernel on $L$, so it descends to
$N\rtimes B$.
For independence, the derived group of every $z$-extension is
canonically the pinned simply connected cover of
$\mathbf N_{\mathrm{der}}$. Its rational character constituents
under the inflated $\rho$ are therefore canonically the same.
Rational surjectivity identifies the image of $L$ in
$\mathbf N_{\mathrm{ad}}^F$ with that of $N$, so also identifies
the subgroup $H_D$ and the quotient in
\eqref{eq:patch-zero-coset-coordinate}. Natural factor origins
give the same coordinate on the common simply connected group,
and hence the same quotient coordinate. The stipulated torsor
bijection then identifies its distinguished point uniquely.
\end{proof}

The quotient construction of \cite[Proposition~7.1]{AM26} thus
gives the extension result even when the rational covering orbit is
a proper subset of the full diagonal orbit. The Bruhat--Tits factor
set $z_x$ remains on the original group throughout this argument.

\subsection{Opposite parabolics}
\begin{theorem}[Transport through an unordered opposite pair]
\label{thm:patch-opposite-pair-operators}
Let $N\lhd E$ with quotient $B$, and let $P^\pm=LU^\pm$
be opposite rational parabolic subgroups of the connected finite
reductive group $N$. Suppose an actual subgroup
$\mathscr L\leq E$ satisfies
\[
       N\mathscr L=E,\qquad \mathscr L\cap N=L,
\]
and preserves the unordered pair $\{P^+,P^-\}$. Fix an invariant
irreducible $\tau$ of $L$ with prescribed unitary projective
extension $T$ to $\mathscr L$, of multiplier
$c_\tau\in Z^2(B,\mathrm U(1))$.
Then $R_{L\subset P^+}^N\tau$ has prescribed projective
$E$-operators with exactly the same multiplier. The operators
are natural under transport of the data and common scalar
changes of $T$. They agree with ordinary induced operators
on components preserving $P^+$.
\end{theorem}
\begin{proof}
Work in the common unitary space
\[
 \mathcal K=\{f:N\to V_\tau:f(lg)=\tau(l)f(g)\},
 \qquad (R(n)f)(g)=f(gn),
\]
with the counting inner product. A $\tau$-invariant Hermitian
form is unique up to a positive scalar, which has no effect
on the constructions below. Averaging on the left over $U^\pm$
gives orthogonal projections $e_\pm$ commuting with $N$; write
$I_\pm=e_\pm\mathcal K$ for the two induced representations.
For $t\in\mathscr L$ set
\[
        (C_t f)(g)=T_t f(t^{-1}gt).
\]
These unitary projective operators satisfy
$C_t e_P C_t^{-1}=e_{tP}$, and $C_l=R(l)$ for $l\in L$.

The actual averaging map
$J_{Q,P}=e_Q|_{I_P}:I_P\to I_Q$ is invertible for an opposite
pair. This is Howlett--Lehrer's theorem
\cite[Theorem 2.4]{HL1994}, in the explicit form recalled in
\cite[Example 2.10 and (2.9)]{CMO19}. Define its unitary part
\[
       K_{Q,P}=J_{Q,P}(J_{Q,P}^*J_{Q,P})^{-1/2},
       \qquad K_{P,P}=1.
\]
Here the positive inverse square root is unique. Since
$J_{P,Q}=J_{Q,P}^*$, one has $K_{P,Q}=K_{Q,P}^{-1}$.
There are only two objects, so these identities imply
$K_{R,Q}K_{Q,P}=K_{R,P}$ for all three choices from the pair.
Uniqueness of polar decomposition gives
\[
        C_tK_{Q,P}C_t^{-1}=K_{tQ,tP}.
\]
Consequently the operators on $I_+$ defined by
\[
       \mathcal P_t=K_{P^+,tP^+}C_t
\]
satisfy
$\mathcal P_t\mathcal P_v
 =c_\tau(\bar t,\bar v)\mathcal P_{tv}$.
They intertwine the $N$-action with conjugation by $t$ and
restrict to $R(l)$ on $L$. Thus
$\mathcal P_{nt}=R(n)\mathcal P_t$ is well-defined on
$E=N\mathscr L$ and has the asserted multiplier. Every map
used is intrinsic to the given inducing operators and averaging
projections. The assertions about naturality and common twists
follow from the formula.
\end{proof}

\subsection{Characters on supported algebras}

\begin{lemma}[Homogeneous character rescaling]
\label{lem:homogeneous-character-rescaling}
Let
\[
             \mathscr A=\bigoplus_{\omega\in\Omega}\mathscr B U_\omega
\]
be an algebra graded by a group $\Omega$, with identity component $\mathscr B$ and invertible homogeneous units $U_\omega$. A scalar cocycle in their multiplication is allowed. For a character $\chi:\Omega\to\C^\times$, the map
\[
                  T_\chi(bU_\omega)=\chi(\omega)bU_\omega
\]
is an algebra automorphism fixing $\mathscr B$ and preserving every trace supported on the identity component. If $\iota:\mathscr A'\to\mathscr A$ is a homogeneous algebra inclusion with grading map $j:\Omega'\to\Omega$, then
\[
                     T_\chi\iota=\iota T_{\chi\circ j}.
\]
Suppose a group $D$ acts on $\mathscr A$ by algebra automorphisms and sends the homogeneous component of degree $\omega$ to that of degree $d\omega$. If $\chi(d\omega)=\chi(\omega)$ for all $d\in D$ and $\omega\in\Omega$, then $T_\chi$ commutes with $D$ and restricts to an automorphism of $\mathscr A^D$. In particular this holds when $D$ preserves every homogeneous component. If $\chi^2=1$, all these automorphisms are involutions.
\end{lemma}
\begin{proof}
For homogeneous $x\in\mathscr A_\omega$ and $y\in\mathscr A_\nu$, the grading and character laws give
\[
 T_\chi(xy)=\chi(\omega\nu)xy
           =\chi(\omega)\chi(\nu)xy
           =T_\chi(x)T_\chi(y).
\]
The inverse is $T_{\chi^{-1}}$. Since $\chi(1)=1$, the map fixes $\mathscr B$ and preserves an identity-supported trace. Evaluation on each homogeneous component gives the inclusion identity. Finally
\[
 dT_\chi(x)=\chi(\omega)d(x),\qquad
 T_\chi d(x)=\chi(d\omega)d(x),
\]
which proves commutation and the assertion about fixed algebras. Taking $\chi^{-1}=\chi$ proves the last assertion.
\end{proof}

\section{Parabolic induction from a specified enhanced character}\label{s:disconnected-HC}
Assume \textup{(F)}, \textup{(C)}, \textup{(P)} and \textup{(R)}.
Theorem~\ref{t:serieswise-main} identifies the families of
irreducibles above corresponding connected Harish--Chandra series.
We now fix an enhancement of the inducing character on a
disconnected Levi and ask when each enhanced constituent occurs
with the same multiplicity on the two sides. First we put the
scalar extensions for the Levi and the ambient group over a common
central subgroup. Proposition~\ref{p:HC-multiplicity-test} then
expresses the desired equality in terms of traces on the induction
multiplicity spaces.

\subsection{The common scalar enhancement along a Levi inclusion}
Let $P=LU$ be a based rational parabolic of $N$, preserved by pinned
representatives $r_b$ for $b\in B$. Suppose that the cuspidal coefficient
$\tau\in\Irr(L)$ is $B$-invariant. The same argument below applies to a
noncuspidal coefficient. Let $\rho$ be a constituent of $R_L^N\tau$.
Write $Z_N=Z(\mathbf N)^F$ and $Z_L=Z(\mathbf L)^F$, and form the inherited
groups of pinned lifts
\[
 P_N=Z_N\langle r_b:b\in B\rangle\ \subseteq\
 P_L=Z_L\langle r_b:b\in B\rangle.
\]
These are groups inside the actual source transporter, with quotients $B$.
The notation $P_N,P_L$ here denotes groups of pinned lifts, not parabolics.

\begin{lemma}[Compatible scalar pushouts]\label{l:HC-scalar-pushout}
Put $Z_\rho=\omega_\rho(Z_N)$ and $Z_\tau=\omega_\tau(Z_L)$, as subgroups
of $\C^\times$, and put $Q_\rho=P_N/\ker\omega_\rho$ and
$Q_\tau=P_L/\ker\omega_\tau$. There is a canonical isomorphism of
central extensions of $B$
\begin{equation}\label{e:HC-scalar-pushout}
 Z_\tau\mathop{\times}_{Z_\rho}Q_\rho\ \simeq\ Q_\tau.
\end{equation}
The left side denotes the central pushout, namely the quotient of
$Z_\tau\times Q_\rho$ by $\{(z,z^{-1}):z\in Z_\rho\}$. Thus the
tautological sectors of the two scalar enhancements can be compared after
extension to one common finite cyclic subgroup of $\C^\times$.
These identifications are transitive along a compatible Levi chain.
\end{lemma}
\begin{proof}
A central element of $N$ acts on $R_L^N\tau$ by its action on $\tau$.
Consequently $\omega_\tau|_{Z_N}=\omega_\rho$ and
$Z_\rho\subseteq Z_\tau$. Moreover
$P_L=Z_LP_N$ and $Z_L\cap P_N=Z_N$. The map from the central
pushout in \eqref{e:HC-scalar-pushout} to $Q_\tau$ is therefore
surjective, and induces the identity both on its kernel $Z_\tau$ and on
its quotient $B$. It is an isomorphism. Equivalently both groups have
the same pushout to a central $\C^\times$-extension. This description
also proves transitivity without a choice of sections.
\end{proof}

For finite scalar groups $Z\subseteq Z'$, a representation $\pi$
of $Q$ on which $Z$ acts tautologically extends uniquely to the
tautological sector of $Z'\times_Z Q$ by $[z',q]\mapsto z'\pi(q)$.
Restriction is the inverse equivalence. The same holds after taking a
fibre product with an ordinary target centralizer. Thus for an actual
paired parabolic transporter one defines the target induction by first
enlarging the scalar kernels on both sides to a common $Z'$, performing
parabolic induction there, and returning to the tautological sectors.
The result is independent of $Z'$. Along a chain one can use a single
$Z'$ throughout. The ordinary target Levi and parabolic in this
construction are the centralizer intersections of
\cite[Theorem~1.1, (1.1)]{AM26},
with corrections chosen in the dual Levi. One must check geometrically that their transporter maps onto
the same group $B$. The pushout then identifies the scalar kernels
for induction even when the groups $\widehat H_L$ and $\widehat H_N$
with their original kernels are not nested.

\subsection{A trace criterion for equality of induction multiplicities}
Fix a paired stable parabolic presentation over a common subgroup $S$,
and a fixed constituent pair $\rho,u=J(\rho)$ above the inducing pair
$\tau,u_\tau=J^L(\tau)$. Use the common scalar enhancement just
constructed. Choose covariance operators for the inducing and
constituent pairs with matched actual factor sets $c_\tau,c_\rho$;
the noncuspidal construction permits this after cochain adjustment.
For abelian $S$, Theorem~\ref{thm:abelian-interface-cochain} makes
this adjustment explicit. Set
\[
 M_N=\Hom_N(V_\rho,R_L^N V_\tau),\qquad
 M_H=\Hom_{H_0}(V_u,R_{H_L}^{H_0}V_{u_\tau}).
\]
The scalar central character on the target is understood. If
$R_\tau(b)$ denotes the operator induced from the coefficient and
$T_\rho(b)$ a constituent covariance operator, the action is
\begin{equation}\label{e:HC-multiplicity-action}
 b\cdot f=R_\tau(b)fT_\rho(b)^{-1},\qquad
 \mu(b,c)=c_\tau(b,c)c_\rho(b,c)^{-1}.
\end{equation}
The section defect is absorbed by the intertwining property of $f$.
Thus these are two projective $S$-modules with the same multiplier $\mu$.

\begin{proposition}[Induction multiplicities at fixed inertia]\label{p:HC-multiplicity-test}
Let $\eta_\tau$ and $\eta_\rho$ be irreducible projective $S$-modules
with multipliers $c_\tau^{-1}$ and $c_\rho^{-1}$, respectively.
In this fixed-inertia presentation the source induction multiplicity is
\begin{equation}\label{e:HC-packet-multiplicity}
 \dim\Hom_S(\eta_\rho,M_N\otimes\eta_\tau),
\end{equation}
and the target multiplicity is the same expression with $M_H$.
In particular $M_N\simeq M_H$ as projective $S$-modules suffices.
For abelian $S$, equality of \emph{all} the multiplicities in
\eqref{e:HC-packet-multiplicity} is equivalent to
\begin{equation}\label{e:HC-visible-traces}
 \operatorname{tr}M_N(b)=\operatorname{tr}M_H(b)
 \quad(b\in R_{c_\tau}\cap R_{c_\rho}),\qquad
 R_c=\{b:c(b,d)=c(d,b)\text{ for every }d\in S\}.
\end{equation}
Changing the chosen target covariance operators by characters
$\nu_\tau,\nu_\rho\in\widehat S$ changes $M_H$ to
$(\nu_\tau\nu_\rho^{-1})\otimes M_H$.
\end{proposition}
\begin{proof}
The $\rho$-isotypic part of the induction of
$V_\tau\otimes\eta_\tau$ is
$V_\rho\otimes M_N\otimes\eta_\tau$. Its multiplicity against
$V_\rho\otimes\eta_\rho$ is \eqref{e:HC-packet-multiplicity}.
The product of the two multipliers on $M_N\otimes\eta_\tau$ is
$c_\rho^{-1}$, as required. The same calculation holds on the target.
The last assertion follows directly from \eqref{e:HC-multiplicity-action}.

For the abelian assertion choose unitary representatives of the factor
sets. An irreducible projective character with multiplier $c$ vanishes
off $R_c$: conjugation by a group basis element multiplies its trace
by the alternating pairing with that element. On $R_c$ its value is
its degree times its nonzero projective central character. Hence the
character inner product computing \eqref{e:HC-packet-multiplicity}
only sees $R_{c_\tau}\cap R_{c_\rho}$. Conversely fix
$\eta_\tau$ and vary $\eta_\rho$. The ratios of the projective
central characters of the latter run through all ordinary characters
of $R_{c_\rho}$; their restrictions run through all characters of the
intersection. Fourier inversion there, after dividing by the fixed
nonzero factors, recovers the two traces. This proves the equivalence.
\end{proof}

For larger inducing and constituent orbits the Mackey decomposition
gives one term for each relevant double coset. Apply the proposition
on the corresponding common stabilizer and sum these terms.
At fixed abelian inertia the multiplicities in
\eqref{e:HC-packet-multiplicity} are determined by the traces on
$R_{c_\tau}\cap R_{c_\rho}$ in \eqref{e:HC-visible-traces}. Equality of dimensions and multiplier
classes alone need not imply equality of these traces. Conversely,
when the intersection is proper, the traces there can agree even
if the projective modules $M_N$ and $M_H$ are not isomorphic.

\begin{example}[A relative twist that changes parabolic induction]\label{ex:HC-phase}
Take $X=\operatorname{SL}_3(25)$, $B=\langle F_5\rangle\simeq C_2$,
and $s=1$. Its dual unipotent target is $\operatorname{PGL}_3(25)$.
The source and target complete flag sets identify, including their
field actions. Their common flag Hecke algebra has type $A_2$ and
parameter $25$. The field acts trivially on its standard generators.
Using the three simple Hecke modules, the flag representations give
extensions of $1$, the middle unipotent character $\rho_{(2,1)}$,
and the Steinberg character with
\[
 R_{T\rtimes B}^{X\rtimes B}(1)
     =\widetilde 1+2\widetilde\rho_{(2,1)}+\widetilde{\mathrm{St}},
\]
and the identical formula on the target. Here the notation denotes
induction from the corresponding Borel transporter, inflated from
its torus quotient. The multiplicity modules have dimensions $1,2,1$;
choose the extensions by putting the field action in the constituent
factor and the identity in each multiplicity factor.

Now change only the middle relative extension by the nontrivial
character $\varepsilon$ of $B$. The connected map, all Clifford
classes, and the torus, cuspidal and Whittaker prescriptions are
unchanged, while the image of the displayed induction has middle
term $2(\widetilde u_{(2,1)}\otimes\varepsilon)$. The target
induction still has middle term $2\widetilde u_{(2,1)}$.
The two induced characters therefore differ. The twist is allowed
by $\mathcal D_{\rm ext}^{\rm all}$ because the field character
extends to the full pinned graph--field group and its extension
class transports along the marked orbit. The middle label is
neither cuspidal, regular nor semisimple. Thus the normalizations
on these three kinds of characters leave the field action on the
middle multiplicity space undetermined. This example concerns the
rational simple factor with its field action. Whether this field action occurs at a given vertex depends on
the action of its component group on the rational factors.
\end{example}

\section*{Acknowledgements}

The author is grateful to Maarten Solleveld and Amoru Fujii for their
careful reading of the May 2026 version of his joint paper with Prashant
Arote, \emph{Pinned Jordan Decomposition of Characters and Depth-Zero
Hecke Algebras} (\href{https://arxiv.org/pdf/2605.03036v2}{arXiv:2605.03036v2}).
They pointed out several errors and gaps in the arguments. The present
paper grew out of the author's efforts to resolve these issues while
he and Arote revised and extended their joint work~\cite{AM26}.

The author used ChatGPT to explore proof strategies, develop and revise
parts of the arguments, and edit the exposition. The author takes
responsibility for the statements and proofs in this paper.

\providecommand{\bysame}{\leavevmode\hbox to3em{\hrulefill}\thinspace}
\providecommand{\MR}{\relax\ifhmode\unskip\space\fi MR }
\providecommand{\MRhref}[2]{%
  \href{http://www.ams.org/mathscinet-getitem?mr=#1}{#2}
}
\providecommand{\href}[2]{#2}

\end{document}